\documentclass[12pt,centertags,oneside]{amsart}

\usepackage{tikz,float}

\usetikzlibrary{decorations.pathreplacing,calligraphy}
\usetikzlibrary{arrows}
\usetikzlibrary{positioning,decorations.text}
\usetikzlibrary{matrix}

\usepackage{xcolor}
\usetikzlibrary{arrows.meta}

\usepackage{lmodern}
\usepackage[T1]{fontenc}

\usepackage[mathscr]{eucal}
\usepackage{asymptote}
\usepackage{caption}
\usetikzlibrary{arrows}
\usepackage{import}
\usepackage{graphicx,graphics,array,booktabs}

\usepackage{amsmath,amstext,amsthm,amscd,typearea}
\usepackage[backref=page]{hyperref}
\usepackage{amssymb}
\usepackage{a4wide}
\usepackage[mathscr]{eucal}
\usepackage{mathrsfs}
\usepackage{typearea}
\usepackage{charter}
\usepackage{pdfsync}
\usepackage{multirow}
\usepackage{array}
\usepackage{amsmath, amssymb, latexsym, amscd, amsthm,amsfonts,amstext}
\usepackage[mathscr]{eucal}

\usepackage{amsmath,amstext,amsthm,amscd,typearea,stmaryrd,mathabx}
\usepackage{amssymb}
\usepackage{a4wide}
\usepackage[mathscr]{eucal}
\usepackage{mathrsfs}
\usepackage{typearea}
\usepackage{charter}
\usepackage{pdfsync}
\usepackage[a4paper,width=16.2cm,top=3cm,bottom=3cm,lines=50]{geometry}

\numberwithin{equation}{section}

\newtheorem{theorem}{Theorem}[section]
\newtheorem{definition}[theorem]{Definition}
\newtheorem{proposition}[theorem]{Proposition}
\newtheorem{corollary}[theorem]{Corollary}
\newtheorem{lemma}[theorem]{Lemma}
\newtheorem{remark}[theorem]{Remark}

\newtheorem{problem}{Problem}

\newtheorem{notation}[theorem]{Notation}

\newcommand{\cali}[1]{\mathscr{#1}}
\newcommand{\Tan}{\mathop{\mathrm{Tan}}\nolimits}

\newcommand{\comp}{{\mathop{\mathrm{comp}}\nolimits}}
\usepackage{graphicx}

\newcommand{\AB}{{\rm AB}}

\newcommand{\Leb}{{\rm Leb}}

\newcommand{\Tube}{{\rm Tube}}

\newcommand{\supp}{{\rm supp}}

\newcommand{\dist}{{\rm dist}}

\newcommand{\ver}{{\rm ver}}
\newcommand{\hor}{{\rm hor}}

\renewcommand{\top}{{top}}
\newcommand{\ddc}{{dd^c}}

\newcommand{\dc}{{d^c}}

\newcommand{\ddbar}{{\partial\overline\partial}}

\newcommand{\SH}{{\rm SH}}
\newcommand{\PH}{{\rm PH}}
\newcommand{\CL}{{\rm CL}}

\newcommand{\tot}{{\rm tot}}
\newcommand{\ind}{{\bf 1}}

\newcommand{\bfx}{{\bf x}}
\newcommand{\id}{{\rm id}}

\newcommand{\bfc}{{\rm \mathbf{c}}}

\newcommand{\bfr}{{\rm \mathbf{r}}}

\newcommand{\bfj}{{\rm \mathbf{j}}}
\newcommand{\bfU}{{\rm \mathbf{U}}}
\newcommand{\bfW}{{\rm \mathbf{W}}}

\newcommand{\upm}{{\mathrm{ \overline{m}}}}
\newcommand{\lowm}{{\mathrm{ \underline{m}}}}

\newcommand{\Cc}{\cali{C}}
\newcommand{\Dc}{\cali{D}}

\newcommand{\Kc}{\cali{K}}

\renewcommand{\Mc}{\cali{M}}

\newcommand{\Uc}{\cali{U}}
\newcommand{\Vc}{\cali{V}}
\newcommand{\Sc}{\cali{S}}
\newcommand{\Ic}{\cali{I}}

\newcommand{\FS}{{\rm FS}}
\newcommand{\DS}{{\rm DS}}

\newcommand{\C}{\mathbb{C}}

\newcommand{\E}{\mathbb{E}}
\renewcommand{\H}{\mathbb{H}}
\newcommand{\N}{\mathbb{N}}

\newcommand{\R}{\mathbb{R}}
\newcommand{\T}{\mathbb{T}}
\newcommand{\B}{\mathbb{B}}

\newcommand{\U}{\mathbb{U}}

\renewcommand{\P}{\mathbb{P}}

\title[]{Uniqueness of tangent currents for positive  plurisubharmonic  currents}

\author{Zhangchi Chen}
\address{School of Mathematical Sciences, Key Laboratory of MEA (Ministry of Education) and Shanghai Key Laboratory of PMMP, East China Normal University, Shanghai 200241, China}
  \email{zcchen@math.ecnu.edu.cn}

\author{Vi{\^e}t-Anh Nguy{\^e}n}
\address{Universit\'e de Lille, 
Laboratoire de math\'ematiques Paul Painlev\'e, 
CNRS U.M.R. 8524,  
59655 Villeneuve d'Ascq Cedex, 
France. }

\address{and Vietnam Institute for Advanced Study in Mathematics (VIASM),  157 Chua Lang Street, Hanoi, Vietnam.
}

\email{Viet-Anh.Nguyen@univ-lille.fr, {\tt   https://pro.univ-lille.fr/viet-anh-nguyen/}}

  \author{Guokuan Shao}
 
  \address{School of Mathematics (Zhuhai), Sun Yat-sen University, Guangdong, 519082, China}
  \email{shaogk@mail.sysu.edu.cn}

\date{\today}

\begin{document}

\begin{abstract}
    Let $X$ be a complex  manifold of dimension $k,$ 
and let $V\subset X$ be   a  K\"ahler submanifold  of dimension $l,$ and let   $B\subset V$ be  a piecewise $\Cc^2$-smooth  domain.  
  Let $T$ be a positive plurisubharmonic current of bidegree $(p,p)$ in $X$  such that $ T$ satisfies a mild reasonable assumption  in a neighborhood of  $\partial B$ in $X$ and that
  the $j$-th average mean  $\nu_j( T, B,r)$ for every $j$  with $\max(0,l-p)\leq j\leq \min(l,k-p) $   converges  sufficiently  fast   to the  $j$-th generalized  Lelong number  $\nu_j(T, B )$ as $r$ tends to $0$ 
so that  $r^{-1}(\nu_j(T, B,r)-\nu_j( T,B))$  is  locally integrable near $r=0.$ 
Then  we  show that $T$  admits  a unique tangent current along $B.$
Our result may be viewed as a natural  generalization of  Dabbek-Ghiloufi-Hbil's criterion from the case $l=0$ to the case   $l>0.$
It may also be regarded as  a very strong and  effective  generalization of  a criterion  (only) for positive closed  currents which  the second named author obtained  jointly with Truong in \cite{NguyenTruong}. As an application, we provide a sufficient condition to define the intersection of any positive closed  currents  (of arbitrary bidegree) with  a positive pluriharmonic  current on a compact K\"ahler manifold in the sense of the theory of tangent and density currents.
\end{abstract}

\maketitle

\medskip\medskip


 \medskip


\tableofcontents

%%%%%%%%%%%%%%%%%%%%%%%%%%%%%%%%%%%%%%%%%%%%%%%%%%%%%%%%%%%%%
%%%%%%%%%%%%%%%%%%%%%%%%%%%%%%%%%%%%%%%%%%%%%%%%%%%%%%%%%%%%%
\section{Introduction} \label{S:Intro}

  \subsection{A prelude}
 Let $X$ be a   complex   manifold of dimension $k.$ Let   $d,$ $\dc$ denote the  real  differential operators on $X$  defined by
$d:=\partial+\overline\partial,$  $\dc:= {1\over 2\pi i}(\partial -\overline\partial) $  with $i:=\sqrt{-1}$ so that 
$\ddc={i\over \pi} \partial\overline\partial.$  We start with the  following basic definitions.

\begin{definition}\label{D:positive-currents}\rm  A  $(p,p)$-current  $T$ defined on $X$  is  said to be
 positive  if $\langle T,\Phi\rangle \geq 0$  for every smooth  test form  $\Phi$  of the type
$$
\Phi=f\cdot (i\phi_1\wedge \bar \phi_1)\wedge  \ldots\wedge  (i\phi_q\wedge \bar\phi_q), 
$$
 where $q:=k-p$ and $\phi_1,\ldots, \phi_q$ are smooth $(1,0)$-forms on $X,$ $f$ is  a non-negative smooth function compactly supported on $X.$  
 \end{definition}
 
 \begin{definition}\label{D:3-classes-of-currents} \rm A   $(p,p)$-current  $T$ defined on $X$  is  said to be
 {\it closed}  (resp. {\it  pluriharmonic,\footnote{Some  authors
use the  terminology  {\it harmonic} instead of {\it pluriharmonic}.}} resp. plurisubharmonic) 
if $dT=0$  (resp. $\ddc T=0,$ resp. $\ddc T\geq 0$).  
\end{definition}
 
 If $S$ is a  subvariety of $X$ of pure codimension $p,$  then  the current of integration
 associated to $S,$ denoted by $[S],$ is a positive closed $(p,p)$-current. Moreover, if $T$ is  positive  closed, then
 it is clearly positive pluriharmonic.   If $T$ is a positive  pluriharmonic current, then
 it is clearly positive plurisubharmonic.  
 
 In \cite{Nguyen21} the second named author has developed   a theory of  tangent  currents for positive plurisubharmonic  currents. Roughly  speaking,
given  such a current $T$  on an ambient  complex  manifold $X,$  this theory  studies  the behaviour of    $T$  in the  normal direction
 along  a complex  submanifold $V\subset X.$
 The main purpose of our present  work  is to    explore further  this  theory  focusing  on  its effective aspects.

 This section is  organized  as  follows.

\smallskip

 In Subsection \ref{SS:Tangent-currents-l=0}  we  review  the  classical  theory of tangent  currents
 where $V$ is  reduced to a  single point. In this  special  context,   we  address  the  problem of uniqueness  of tangent  currents
 by  stating   a result of   Blel-Demailly-Mouzali for positive  closed currents
(see Theorem \ref{T:BDM}) and
 a  result of Dabbek-Ghiloufi-Hbil
(see Theorem \ref{T:DGH}) for positive  plurisubharmonic currents.

In Subsection \ref{SS:Dinh-Sibony} we   speak about the  recent theory of  tangent  currents for positive closed  currents  introduced by Dinh-Sibony \cite{DinhSibony18} dealing with  the general case
 where $V$ is  a submanifold of dimension $l > 0.$

In Subsections \ref{SS:generalized-Lelong-numbers}, we  recall a notion of Lelong number  of   positive plurisubharmonic currents  introduced  by  Alessandrini and Bassanelli \cite{AlessandriniBassanelli96}  and present a  short digression
of the results for positive  plurisubharmonic   currents  which  have recently  obtained  by the second named  author in  his work \cite{Nguyen21}.

In Subsection  \ref{SS:Uniqueness-closed}  we review  the uniqueness criteria  of the tangent current  for positive closed  currents obtained by  the second  named author and Truong  in \cite{NguyenTruong} both in global context and in semi-local one.

Having all these preparations  at hand, Subsection \ref{SS:Main-results} is  devoted to the statement of the main results  of this  work.
Finally, Subsection  \ref{SS:Organization}  gives  an outline of this  work.

\subsection{Tangent  currents  for  $l=0$}\label{SS:Tangent-currents-l=0}

In this case  $V$ is reduced  to a single point $x\in X.$
Let $X$ be an  open  neighborhood of $x$ in $\C^k.$

Choose a local holomorphic coordinate system $z$ near $x$ such that $x=0$ in these coordinates. 
The Lelong number $\nu(T,x)$ of $T$ at $x$ is the limit of the normalized
mass of $\|T \|$  on the ball $\B(0, r)$ of center $0$ and radius $r$ when $r$ tends to $0.$ More
precisely, we have
\begin{equation}\label{e:Lelong-number-point}
\nu(T , x) := \lim\limits_{r\to 0}\nu(T,x,r),\quad\text{where}\quad \nu(T,x,r):=
{\sigma_T(\B(0,r))\over 
(2\pi)^{k-p} r^{ 2k-2p}}. 
\end{equation}
Here, $\sigma_T:={1\over (k-p)!}\, T\wedge ({i\over 2}\ddbar \|z\|^2)^{k-p}$ is  the trace measure of $T.$
Note that $(2\pi)^{k-p} r^{2k-2p}$  is the mass on $\B(0, r)$ of the $(p , p  )$-current of
integration on a linear subspace of dimension $k - p$ through $0.$  When $T$ is a positive closed current, Lelong establishes  in \cite{Lelong} (see also \cite{Lelong68})
that 
the  {\it  average mean} $\nu(T,x,r)$  is a  non-negative-valued  increasing function in the  radius $r.$
So  the limit \eqref{e:Lelong-number-point} always exists.
 Applications of the Lelong numbers in Complex  Geometry, Algebraic Geometry and in Complex  Dynamics are discussed in Griffiths-Harris \cite{GriffithsHarris},
 Demailly\index{Demailly}  \cite{Demailly12} and  Dinh-Sibony  \cite{DinhSibony10} etc.

Let $A_\lambda : \C^k \to  \C^k$ be defined by
$A_\lambda (y) := \lambda y$ for $y\in\C^k$  with $\lambda \in \C^* .$  When $\lambda$ goes to infinity, the domain of definition
of the current $T_\lambda := (A_\lambda)_* (T)$ converges to $\C^k .$ This family of currents
is relatively compact,  and any limit current $T_\infty$ for $\lambda \to\infty,$ is  
called a {\it tangent current} to $T.$ 
A tangent  current  is defined on the  whole $\C^k,$ and it is 
conic  in the  sense  that  it is  invariant under $(A_\lambda)_* .$  The existence of   tangent currents  was initiated by many authors,  in particular 
by Harvey's exposition \cite{Harvey}.
Given a  tangent  current $T_\infty$  to $T,$  we can
extend it to $\P^k$ with zero mass on the hyperplane at infinity. Thus, there is a
positive closed current $\T_\infty$ on $\P^{k-1}$  such that $T_\infty=\pi^*_\infty
(\T_\infty).$ Here we identify the hyperplane at infinity with $\P^{k-1},$
and we denote by $\pi_\infty: \P^k \setminus \{0\} \to \P^{k-1}$
the canonical central projection. The class of $\T_\infty$ (resp. of $T_\infty$) in the de Rham
cohomology of $\P^{k-1}$ (resp. of $\P^k$) is equal to $\nu(T , x)$ times the class of a
linear subspace. So these cohomology classes do not depend on the choice of
$T_\infty.$ In  general, the tangent current $T_\infty$ is not unique, see  Kiselman   \cite{Kiselman}. 
The  following    question  arises  naturally:

\begin{problem}
 Find  effective conditions  guaranteeing the uniqueness of the tangent currents.
\end{problem}

The  following  results (see also Blel \cite{Blel89} for an earlier seminal result)
give  a partial  answer  to  this  problem.
This is one of  the main motivations  for our work.
The first set of  results  deals only with positive  closed currents.  The first result of this  set provides a  sufficient condition
for the uniqueness of the tangent currents.

\begin{theorem}\label{T:BDM} {\rm (Blel-Demailly-Mouzali  \cite[Th\'eor\`eme 1]{BlelDemaillyMouzali})}
 Let $T$ be a  positive closed $(p,p)$ current on $X$  and $x$  a point in $X.$  Suppose that  one
 of  the  following  conditions  is  satisfied for  some $r_0>0.$
 \begin{equation}
 (i)\quad  \int_0^{r_0} {\sqrt{\nu(T,x,r) - \nu(T,x,r/2)}\over r}dr <\infty;\qquad  (ii)\qquad
  \int_0^{r_0} {\nu(T,x,r) - \nu(T,x)\over r}dr <\infty.
 \end{equation}
 Then $T$ admits a unique  tangent current.
\end{theorem}
The second  of this set shows that   the above   sufficient condition is essentially  optimal.
\begin{theorem}\label{T:BDM-bis} {\rm (Blel-Demailly-Mouzali  \cite[Th\'eor\`eme 2]{BlelDemaillyMouzali})}
For every dimension $k>1$ and every continuous
increasing function $\eta:(0,r_0]\to[0,+\infty)$ with $\eta(r)\to0$ as
$r\to0+$, there is a positive closed $(1,1)$-current $T=T_{k,\eta}$ on $\C^k$
with non-unique tangent currents at the origin $0,$ such that
\begin{equation*}
 \int_0^{r_0}\eta(r)
 {\left|\nu(T,0,r)-\nu(T,0)\right|\over r}
 \,dr<+\infty.
 \end{equation*}
\end{theorem}

The second set of results  deals with positive plurisubharmonic  currents.
We recall here the most significant theorem in this  direction.
\begin{theorem}\label{T:DGH} {\rm (Dabbek-Ghiloufi-Hbil  \cite{Dabbek GhiloufiHbil})}
 Let $T$ be a  positive  plurisubharmonic  $(p,p)$ current on $X$  and $x$  a point in $X.$  Suppose that     the  following  condition  is  satisfied for  some $r_0>0.$
 \begin{equation}
  \int_0^{r_0} {\nu(T,x,r) - \nu(T,x)\over r}dr <\infty.
 \end{equation}
 Then $T$ admits a unique  tangent current.
\end{theorem}

\subsection{Tangent  currents     for $l > 0$ and   Dinh-Sibony theory}\label{SS:Dinh-Sibony}

Next,  we deal with  the  situation where    the single point $x$ in the  previous  subsection  is  replaced  by   a submanifold $V\subset X$ of positive dimension $l$  ($1\leq l< k$).
Only recently,   Dinh and  Sibony \cite{DinhSibony18} have  developed  a  satisfactory  theory of tangent  currents and  density currents   for  positive  closed currents  in  this
context.

  Let $\E$ be the normal
vector bundle to $V$ in $X$ and $\pi:\ \E\to V$ be the  canonical projection.
Consider a point $x\in V.$ If $\Tan_x(X)$  and $\Tan_x(V)$ denote, respectively, the tangent spaces of $X$ and of $V$ at $x,$
the  fiber $\E_x$ of $\E$ over $x$ is canonically  identified  with the quotient space $\Tan_x(X)/\Tan_x(V).$

For $\lambda \in \C^\ast ,$ let $A_\lambda :\ \E \to  \E$ be the multiplication by $\lambda$ in fibers of $\E,$
that is, 
\begin{equation}\label{e:A_lambda} A_\lambda(y):=\lambda y\qquad\text{for}\qquad y\in \E.
\end{equation}
A  current $T$ on $\E$ is  said to be {\it $V$-conic} if $T$ is  invariant under  the action of  $A_\lambda,$ that is,
$(A_\lambda)_*T=T$ for all $\lambda\in\C^*.$
We identify $V$ with the zero section of $\E.$  
Let $\pi_0:\ \overline \E:=\P(\E\oplus\C)\to V$ be its canonical compactification. 

We  expect as  in  Harvey's exposition \cite{Harvey} that every  tangent  current  $T_\infty$ lives on $\E.$
However,  a basic difficulty arises.  When $V$ has
positive dimension, in general, no neighbourhood of $V$ in $X$ is biholomorphic
to a neighbourhood of $V$ in $\E.$

To  overcome  this  difficulty,  Dinh and  Sibony propose  a  softer  notion:  {\it the  admissible maps.}  More  precisely, let $\tau$  be a diffeomorphism between a neighbourhood of $V$ in $X$ and a
neighbourhood of $V$ in $\E$ whose restriction to $V$ is identity. We assume that
$\tau$ is admissible in the sense that the endomorphism of $\E$ induced by the
differential of $\tau$  when restricted to $V$ is the identity map from $\E$ to $\E.$ For a  precise formulation of this  notion,  see Definition \ref{D:admissible-maps} below.

 Fix $0\leq p\leq  k$ and set
\begin{equation}\label{e:m}\upm:= \min(l,k-p)\qquad\text{and}\qquad
  \lowm:=\max(0,l-p).
  \end{equation}
Here is  the main result of  Dinh and  Sibony.
\begin{theorem}\label{T:Dinh-Sibony}{\rm  (Dinh-Sibony \cite[Theorems 1.1, 4.6   and Definition 4.8]{DinhSibony18})}  Let $X,$ $V,$ $\E,$  $\overline \E,$ $A_\lambda$ and $\tau$ be as above. 
Let $T$ be  a positive closed $(p,p)$-current on $X.$
Assume in addition  that $X$ is  K\"ahler and  $\supp(T)\cap V$ is  compact. Then:
\begin{enumerate} \item The family
of currents $T_\lambda:= (A_\lambda)_* \tau_* (T )$ is relatively compact and any limit current, for
$\lambda\to\infty,$ is a positive closed $(p, p)$-current on $\E$ whose trivial extension is a
positive closed $(p, p)$-current on $\overline \E.$   Such a limit current $R$ is  called a {\rm tangent current to $T$ along $V.$} 
\item If $R$ is a tangent current to $T$ along $V$, then it is
$V$-conic, i.e., invariant under $(A_\lambda)_* ,$  and its de Rham cohomology class $\{R\}$ in the cohomology group with compact support
$H^{2p}_\comp (\E, \C)$ does not depend on the choice of $\tau$ and $R.$   We denote $\{R\}$ by $\bfc^\DS(T,V)$ (or simply by $\bfc^\DS(T)$  if there is  no confusion on $V$), and call it  {\rm the  total  tangent class of $T$  along $V$}, or equivalently, {\rm  Dinh-Sibony (total) cohomology class of $T$ along $V.$}
In fact, $\bfc^\DS(T,V)\in H^{p,p}_\comp(\overline\E,\C).$

\end{enumerate}
\end{theorem}

 When $V$  has positive dimension $l,$
 according   to  Dinh  and Sibony,  the    notion of Lelong number of the current $T$ at a single point should be replaced by
 the   de Rham cohomology class $\{R\}$  of a  tangent current $R$  to $T$ (or equivalently, the class $\bfc^\DS(T,V)$)  given by Theorem \ref{T:Dinh-Sibony} (2) above.
This is an important and original viewpoint  of  Dinh and Sibony. 
 
To prove  their theorem,  Dinh and  Sibony develop a cohomological calculus on positive closed currents $T$ when    $\supp(T)\cap V$ is  compact.
It is  worthy noting that later on  Vu \cite{Vu21a} weakens the K\"ahlerian  assumption   on $X.$

 Dinh-Sibony  theory  has  numerous applications in Complex Analysis  and  Algebraic  Geometry, especially in  Complex  Dynamics and the theory of foliations. For  example, Dinh and  Sibony apply their theory in order to obtain  the  equidistribution  of  saddle periodic points for  regular H\'enon type  automorphisms of  $\C^k$
 (see \cite{DinhSibony16}), which generalizes  the case of  dimension
 $k=2$ obtained  by Bedford-Lyubich-Smillie  \cite{BedfordLyubichSmillie}.
Dinh, Huynh, Kaufmann, the second named   author, Truong, Vu  and  several other authors  find many interesting applications,  see \cite{DinhNguyenTruong15, DinhNguyenTruong17,HuynhKaufmannVu,HuynhVu,Kaufmann,KaufmannVu,Vu21a,Vu21b,Vu22}  etc.

\subsection{The generalized Lelong numbers} \label{SS:generalized-Lelong-numbers}
Alessandrini and Bassanelli introduced in \cite{AlessandriniBassanelli96} a remarkable notion of Lelong number of positive plurisubharmonic currents.
Let $T$  be a positive plurisubharmonic $(p,p)$-current on an open  neighborhood $\Omega$ of $0$ in $\C^{k-l}\times \C^l\ni(z,w)$, they proved that, for  
every open ball $B$ in $\{z=0\},$ $B\Subset \Omega,$ the  following limit  exists
$$
 \nu_\AB(T,B):=\lim_{r\to 0+} {1\over r^{2(k-l-p)}}\int_{\Tube(B,r)}  T(z,w)\wedge (\ddc \|z\|^2)^{k-l-p}\wedge (\ddc \|w\|^2)^{l},
 $$
where  $0\leq p<k-l$ and 
\begin{equation} \label{e:Tube-AB}
\Tube(B,r):=\left\lbrace (z,w)\in \C^{k-l}\times\C^{l}:\ \|z\|<r,\ w\in B\right\rbrace .
\end{equation}
Alessandrini--Bassanelli theory may be regarded as the first  effort to elaborate  the notion of  numerical Lelong numbers  when the dimension of $V$ is positive. The reader   may  consult their  related  works \cite{AlessandriniBassanelli93, Bassanelli}.

\begin{figure}[h]
 \begin{center}

\begin{tikzpicture}[scale=1.4]
\definecolor{plum}{rgb}{0.36078, 0.20784, 0.4}
\definecolor{chameleon}{rgb}{0.30588, 0.60392, 0.023529}
\definecolor{cornflower}{rgb}{0.12549, 0.29020, 0.52941}
\definecolor{scarlet}{rgb}{0.8, 0, 0}
\definecolor{brick}{rgb}{0.64314, 0, 0}
\definecolor{sunrise}{rgb}{0.80784, 0.36078, 0}
\definecolor{lightblue}{rgb}{0.15,0.35,0.75}
\definecolor{carolina}{RGB}{153, 186, 221}

\tikzstyle{axisarrow} = [-{Latex[inset=0pt,length=5pt]}]

	\draw [cornflower!20,step=0.25,thin] (-3,-2) grid (3,3);
	\draw [cornflower!40,step=1.0,thin] (-3,-2) grid (3,3);

	\draw[semithick,opacity=0.6,dashed] (0,1.5) -- (0,-2);
	\draw[semithick] (0,-.6) -- (0,-2);
	\draw[semithick,axisarrow,dashed,opacity=0.6] (-2.5,1) -- (2.5,-1);
	\draw[semithick] (-2.5,1) -- (-1.5,0.6);
	\draw[semithick,axisarrow,dashed,opacity=0.6] (2.5,1) -- (-2.5,-1);
	\draw[semithick] (1.5,0.6) -- (2.5,1);

 \shade[shading=radial, inner color=pink!20!white, outer color=pink!60!white, opacity=0.70] (1.5,1.5) -- (1.5,0) arc (360:180:1.5cm and 0.5cm) -- (-1.5,1.5) arc (180:360:1.5cm and 0.5cm) ;

  \shade[shading=radial, inner color=gray!20!white, outer color=gray!60!white, opacity=0.70] (1.5,1.5) arc (0:360:1.5cm and 0.5cm);

  \shade[shading=radial, inner color=black!20!white, outer color=black!60!white, opacity=0.70] (1.5,0) arc (0:360:1.5cm and 0.6cm);

    \draw[dashed] (1.5,0) arc (0:180:1.5cm and 0.6cm);

  \draw (1.5,1.5) arc (0:360:1.5cm and 0.5cm);

\draw (1.5,0) arc (360:180:1.5cm and 0.6cm);
  \draw [dashed] (0,1.5)--(1.5,1.5);
	\node at (1.0,1.7) {$\rho$};
\node at (1.0,0) {$B$};
\node[above] at (0,0) {$0$};

	\draw[semithick,axisarrow] (0,1.5) -- (0,2.8);
	\node at (.2,2.5) {$|z|$};
	\draw[axisarrow] (1.1,-.44) -- (2.5,-1);
	\node at (2.5,-1.2) {$w_2$};
	\draw[axisarrow] (-1.1,-.44) -- (-2.5,-1);
	\node at (-2.5,-0.8) {$w_1$};

	\draw[dashed] (-1.5,-1.5) edge[out=90,in=250,axisarrow] (-1,-.5);
	\node[] at (-1.6,-1.7) {$z=0,\ w\in\partial B$};

	\draw[dashed] (-2,2.5) edge[out=270,in=110,axisarrow] (-1.2,1.85);  
	\node[] at (-1.8,2.7) {$|z|=r,\ w\in\partial B$};

	\node at (1,-1) {$w=(w_1,w_2)$};
	 \draw [<->, > = stealth, red] (1.8, 0) -- (1.8, 1.5) node [midway, fill = white] {$r$};
	 \draw (1.5,0)--(1.5,1.5);
	 \draw (-1.5,0)--(-1.5,1.5);

\end{tikzpicture}

\caption{An illustration of a tube  $\Tube(B,r)$ in $\C^3$ with coordinates $(z,w)\in\C\times \C^2,$  where the base $B$ is a ball  with center $0\in\C^2$ and radius $\rho$ in the plane  $V=\{(0,w):\ w=(w_1,w_2)\in\C^2\}\simeq \C^2$  (Adapted from \cite[Fig. 1.2]{Nguyen21})}
\label{F:Tube}
\end{center}
\end{figure}
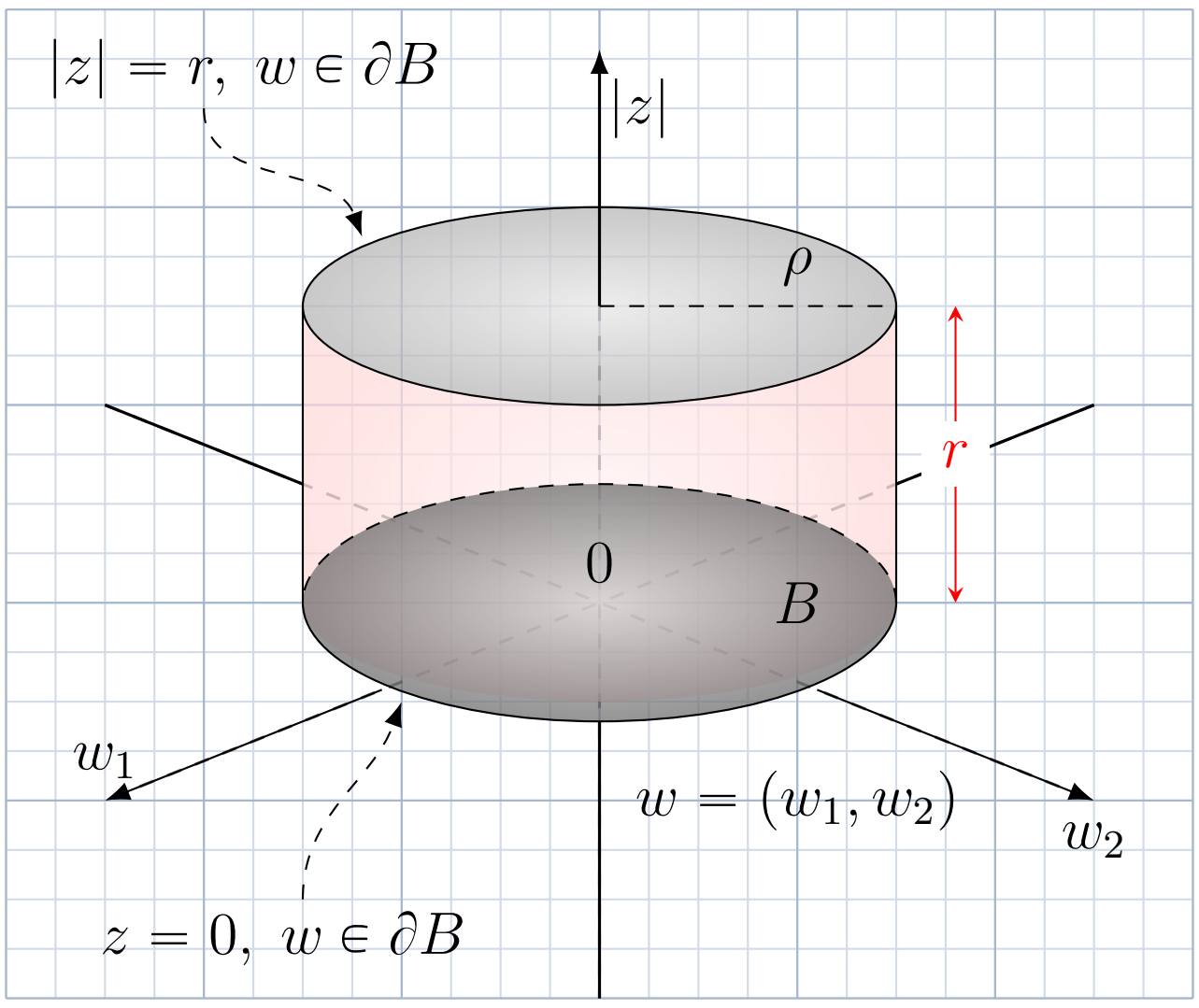

The second  named  author introduces in \cite{Nguyen21} a concept of  Lelong numbers which generalizes  Alessandrini-Bassanelli's  Lelong  number
in  a general setting of pairs of manifolds $(X,V).$  Instead of only one  Lelong number as in Alessandrini--Bassanelli theory, he defines a finite  set of cardinality $\leq  \dim V+1=l+1$ generalized Lelong numbers.
 We recall here  the formulation of these characteristic  numerical quantities.
 
Let $X$ be a complex  manifold of dimension $k,$
 $V\subset  X$    a submanifold  of dimension $l,$ and $B\subset V$ a  relatively compact piecewise  $\Cc^2$-smooth open subset.
Let  $V_0$ be  a relatively compact  open subset of $V$ such that  $\overline B\subset V_0.$ Let $\omega$ be a Hermitian form on $V.$
Let $\tau:\ U\to\tau(U)$ be  an admissible  map along $B$
 on an open neighborhood $U$ of $\overline B$ in $X,$ see Definition \ref{D:admissible-maps} below for a  precise formulation.

  Denote by $\pi:\ \E\to V$ the canonical projection.
Consider a Hermitian metric  $h=\|\cdot\|$  on the  vector bundle  $\E_{\pi^{-1}(V_0)}$  and    let   $\varphi:\ \E_{\pi^{-1}(V_0)}\to \R^+$ be the function defined by  
\begin{equation}\label{e:varphi-spec}
 \varphi(y):=\|y\|^2\qquad \text{for}\qquad  y\in \pi^{-1}(V_0)\subset \E.
\end{equation}
Consider also the following  closed  $(1,1)$-forms on  $ \pi^{-1}(V_0)\subset \E $
\begin{equation}\label{e:alpha-beta-spec}
 \alpha:=\ddc\log\varphi\quad\text{and}\quad \beta:= \ddc\varphi.
\end{equation} 
So, for every $x\in V_0\subset  X$  the  metric $\| \cdot\|$  on the fiber $\E_x\simeq \C^{k-l}$ is  an Euclidean metric (in a suitable basis). In particular, we have
\begin{equation}\label{e:varphi_bis-spec}  \varphi(\lambda y)=|\lambda|^2\varphi(y)\qquad\text{for}\qquad  y\in \pi^{-1}(V_0)\subset \E,\qquad\lambda\in\C. 
\end{equation}
For $r>0$ 
consider the  following {\it tube with base $B$ and radius $r$}
\begin{equation}
\label{e:tubular-nbh-0}
\Tube(B,r):=\left\lbrace y\in \E:\    \pi(y)\in B\quad\text{and}\quad  \|y\|<r  \right\rbrace.
\end{equation}
So   this is  a  natural generalization of Euclidean  tubes   considered by  Alessandrini-Bassanelli  in \eqref{e:Tube-AB}.
For  all $0\leq s<r<\infty,$  define also the  corona tube
\begin{equation}\label{e:tubular-corona-0}\Tube(B,s,r):=\left\lbrace y\in \E:\   \pi(y)\in B\quad\text{and}\quad   s<\|y\|<r \right\rbrace.
\end{equation}
Since  $V_0\Subset V,$ there  is  a constant $c>0$ large enough such that 
$c\pi^*\omega+\beta$
is  positive on $\pi^{-1}(V_0).$  Moreover,   the latter  form defines
a K\"ahler metric there  if  $\omega$ is  K\"ahler on $V_0.$

 Let $\bfr>0$ be small enough such that $\Tube(B,\bfr)\subset  \tau(U),$  see \eqref{e:tubular-nbh-0}.
 Fix $0\leq p\leq k.$
 Let $T$ be a real  current of degree $2p$ and  of  order $0$    on    $U.$ 
 For $0\leq j\leq \upm$ and  $0<r\leq \bfr,$   consider 
\begin{equation}\label{e:Lelong-numbers}
 \nu_j(T,B,r,\omega,\tau,h):=  {1\over r^{2(k-p-j)}}\int_{\Tube(B,r)} (\tau_*T)\wedge \pi^*(\omega^j) \wedge \beta^{k-p-j}.  
\end{equation} 
When $j=\upm$  we  also denote  $\nu_\upm(T,B,r,\tau)$    by $\nu_\top(T,B,r,\tau).$

Let  $0\leq j\leq \upm.$ For  $0\leq s<r\leq \bfr,$   consider
\begin{equation}\label{e:Lelong-corona-numbers}
 \kappa_j(T,B,s,r,\omega, \tau,h):=   \int_{\Tube(B,s,r)} (\tau_*T)\wedge \pi^*(\omega^j) \wedge \alpha^{k-p-j}. 
\end{equation} 
Let $0<r\leq\bfr.$   Consider
\begin{equation}\label{e:Lelong-log-bullet-numbers}
 \kappa^\bullet_j(T,B,r,\omega, \tau,h):= \limsup\limits_{s\to0+}   \kappa_j(T,B,s,r,\tau)
\end{equation} 
provided that the RHS side makes sense.
We  also consider
\begin{equation}\label{e:Lelong-log-numbers}
 \kappa_j(T,B,r,\omega,\tau,h):= \int_{\Tube(B,r)} (\tau_*T)\wedge \pi^*(\omega^j) \wedge \alpha^{k-p-j},  
\end{equation}
provided that the RHS side makes sense.

The existence of both tangent currents and  the generalized Lelong numbers with positive plurisubharmonic currents is established in \cite[Tangent Theorem I (Theorem 1.5)]{Nguyen21}. The main idea  for the  proof is a systematic use of some  new  Lelong--Jensen type formulas for holomorphic  vector bundles, see Theorem \ref{T:Lelong-Jensen} below  (which is \cite[Theorem 4.1]{Nguyen21}) for a particular form of these formulas.

\subsection{Uniqueness of tangent currents for positive closed currents} \label{SS:Uniqueness-closed}

Recall that $l:=\dim V.$
The theory of tangent currents  for $l=0$ has    Theorem \ref{T:Dinh-Sibony} as its analogue for $l>0.$
The classical  Lelong number   for $l=0$  has  Alessandrini--Bassanelli's Lelong number and Nguyen's generalized Lelong number as its analogues for $l>0.$
Therefore, we may  expect  that Theorem  \ref{T:BDM} has also an  analogue for $l>0.$

Strongly based on the  technique and the results developed in \cite{Nguyen21,Nguyen25}, the second author  and  Truong
have found  in \cite{NguyenTruong}  an effective  sufficient condition ensuring  the uniqueness of the tangent currents when  the  currents are positive  closed.
It may be regarded as  a counterpart of  Theorem  \ref{T:BDM} for the case of  positive closed currents where $l >0.$
\begin{theorem}{\rm (\cite[Theorem 1.10]{NguyenTruong})}\label{T:CL-1} Let $X$ be a complex  manifold of dimension $k.$
Let $V\subset  X$ be   a K\"ahler submanifold  of dimension $l,$ $\omega$ a K\"ahler form on $V,$
and $B\subset V$
a  relatively compact piecewise  $\Cc^2$-smooth open subset.
Let $\tau$ be a  strongly admissible map for $B.$
  Let $h$  be a Hermitian metric  on $\E|_{\overline B}.$
Let $T$ be a positive closed current of bidegree $(p,p)$ on $X$
 such that      $T =T^+-T^-$ on a  neighborhood of $\overline B$ in $X,$
 where $T^\pm\in \CL^{p;1,1} (B),$ and that
        one of the  following two conditions is  fulfilled:
  \begin{itemize}
  \item [(a)] $$\int_0^{r_0} {\sqrt{|\nu_j(T, B,r,\tau, h)-\nu_j(T, B,r/2,\tau,h)|}\over  r}dr <\infty\qquad \text{for all}\qquad \lowm\leq j\leq \upm;$$
  \item [(b)]  $$ \int_0^{r_0} {\big |\nu_j(T,B,r,\tau,h)-\nu_j(T, B,h)\big|\over  r}dr <\infty\qquad \text{for all}\qquad \lowm\leq j\leq \upm.$$
  \end{itemize}
for some $r_0>0$  small  enough.
Then $T$ admits a  unique  tangent  current along $B.$
\end{theorem}
\begin{remark}
 \rm
 By \cite[Theorem 1.6]{Nguyen21}, the assumption on $T$ in Theorem  \ref{T:CL-1}  even without any conditions (a) or (b) ensures that the generalized Lelong numbers $\nu_j(T, B,h)$'s exist.
Their dependence on the metric $h$ and the admissible map $\tau$ will be  discussed in Remark \ref{R:Lelong-independence} below.
\end{remark}
\begin{remark}
 \rm
 By \cite[Remark 3.7]{BlelDemaillyMouzali}, the two conditions (a) and (b) in Theorem  \ref{T:CL-1} are
independent.
\end{remark}

 The next  result of \cite{NguyenTruong} provides a relevant ``local'' sufficient  condition for    the uniqueness of the tangent currents.
 Its proof  also
 relies strongly on the  technique and the results developed in \cite{Nguyen21,Nguyen25}.  The  result
 is very convenient in practice, see  \cite{Nguyen25} for  applications in the intersection theory of positive closed currents.

\begin{theorem}\label{T:CL-2} {\rm (\cite[Theorem 1.12]{NguyenTruong})} Let $X$ be a complex manifold of dimension $k.$
Let $V\subset  X$ be   a  K\"ahler submanifold  of dimension $l,$ and  $\omega$ a K\"ahler form on $V,$
and $B\subset V$
a  relatively compact piecewise  $\Cc^2$-smooth open subset admitting a  strongly admissible map.
Suppose in addition   that   $\overline B$ can be covered  by a finite collection of    $\Cc^2$-smooth  domains $(B_i)_{i\in I}$ with $B_i\Subset V$  such that $B_i\cap B$ is  a  $\Cc^2$-smooth open subset in $V.$  Let $\tau_i$ be a  strongly admissible  map for $B_i,$ and $h_i$   a Hermitian metric  on $\E|_{\overline B_i}$ for $i\in I.$
Let $T$ be a positive closed current of bidegree $(p,p)$
 such that
     $T =T^+-T^-$ on a  neighborhood of $\overline B$ in $X,$
 where $T^\pm\in \CL^{p;1,1} (B),$ and that
    for every $i\in I,$   one of the  following two conditions is  fulfilled:
  \begin{itemize}
  \item [(a-i)] $$\int_0^{r_0} {\sqrt{|\kappa_j(T,B_i\cap B,r/2, r,\tau_i,h_i)|}\over  r}dr <\infty\qquad\text{ for all}\qquad \lowm\leq j\leq \upm;$$
  \item [(b-i)]  $$ \int_0^{r_0} {|\kappa^\bullet_j(T,B_i\cap B,r,\tau_i,h_i)|\over  r}dr <\infty \qquad\text{ for all}\qquad \lowm\leq j\leq \upm    ;$$
  \end{itemize}
for some $r_0>0$  small  enough.
Then $T$ admits a  unique  tangent  current along $B$.
\end{theorem}

The  following consequence    captures the  essential points of the above  two  results in the  special but important context where the ambient manifold $X$ is K\"ahler. 
\begin{corollary}\label{C:CL}{\rm (\cite[Corollary 1.13]{NguyenTruong})}
 Let $X,V$ be as above   and  suppose that $X$ is K\"ahler and that $(V,\omega)$ is K\"ahler  and  that $B\subset V$ is
a  relatively compact piecewise  $\Cc^2$-smooth open subset.  Let $T$ be a  positive closed current of bidegree $(p,p)$ on $X$ such that there is a neighborhood $W$ of $\partial B$ in $X$ such that the restriction of $T$ on $W$ is    a $\Cc^1$-smooth form. Then $T$  admits a unique  tangent current  along $B$ if at least one of the  following item $\bullet$  is  fulfilled:
\begin{itemize}
 \item either condition (a) or condition (b) in Theorem \ref{T:CL-1} is  satisfied;

 \item  for every $i\in I,$   either  condition (a-i) or condition (b-i) in Theorem \ref{T:CL-2} is  satisfied.
\end{itemize}
\end{corollary}

 \begin{remark}
  \rm In \cite{Vu21b}  under the assumption that $\supp T\cap V\Subset V,$ Vu  proves the  existence of tangent  currents which are $V$-conic, using  a Hermitian
  metric  form $\hat\omega$ on $X$  such that  $\ddc \hat\omega^j=0$ on $V$ for $1\leq j\leq \upm-1.$
  Instead of  the K\"ahlerian assumption  on $(V,\omega),$  we may assume  the following weaker assumption $\ddc \omega^j(x)=0$ for all $x\in V$ and  for $1\leq j\leq \upm-1.$  Note that this  assumption is  weaker than that of Vu \cite{Vu21b} since  $\omega$ is  only defined on $V$ whereas $\hat\omega$ is defined on $X.$    However, we do require  the existence of a strongly admissible map whereas Vu only needs  admissible ones.
  Moreover, we  assume that $T\in\CL^{p;1,1}(B).$ Then  the conclusions of Theorems \ref{T:CL-1} and \ref{T:CL-2} still hold. However, we do not enter into details for such a  result.
 \end{remark}

\subsection{Statement of the  main results}\label{SS:Main-results}

Recall that $l:=\dim V.$
The theory of tangent currents  for positive closed currents in the case  $l=0$ has    Theorem \ref{T:Dinh-Sibony} as its analogue in the case  $l>0.$
The classical  Lelong number   for $l=0$  has  Alessandrini--Bassanelli's Lelong number and the generalized Lelong numbers as its analogues for $l>0.$
Therefore, we may  expect  that Theorem  \ref{T:DGH} has also an  analogue for $l>0$ in the case of positive plurisubharmonic currents.

Our  following main  result gives an effective  sufficient condition ensuring  the uniqueness of the tangent currents.
It may be regarded as  a counterpart of  Theorem  \ref{T:BDM} for the case where $l >0.$
\begin{theorem}\label{T:main_1}{\rm (Main Theorem I)} Let $X$ be a complex  manifold of dimension $k.$
Let $V\subset  X$ be   a K\"ahler submanifold  of dimension $l,$ $\omega$ a K\"ahler form on $V,$ 
and $B\subset V$
a  relatively compact piecewise  $\Cc^2$-smooth open subset. 
Let $\tau$ be a  strongly admissible map for $B.$
  Let $h$  be a Hermitian metric  on $\E|_{\overline B}.$ 
Let $T$ be a positive  current of bidegree $(p,p)$ on $X$
 such that      $T =T^+-T^-$ on a  neighborhood of $\overline B$ in $X,$
 where $T^\pm\in \SH^{p;3,3} (B),$ and that the  following integrability conditions are fulfilled:
\[
\int_0^{r_0} {\big |\nu_j(T,B,r,\tau,h)-\nu_j(T, B,h)\big|\over  r}dr <\infty\qquad \text{for all}\qquad \lowm\leq j\leq \upm.
\]
for some $r_0>0$  small  enough.
Then $T$ admits a  unique  tangent  current along $B.$  
\end{theorem}
\begin{remark}
 \rm
 By \cite[Theorem 1.5]{Nguyen21} (see Theorem \ref{T:Nguyen} below), the assumption on $T$ in Theorem  \ref{T:main_1}  even without any integrability conditions ensures that the generalized Lelong numbers $\nu_j(T, B,h)$'s exist.
Their dependence on the metric $h$ and the admissible map $\tau$ will be  discussed in Remark \ref{R:Lelong-independence} below.
\end{remark}
Here  is the  semi-local  counter-part of  Theorem \ref{T:main_1}.
 
\begin{theorem}\label{T:main_2} {\rm (Main Theorem II)} Let $X$ be a complex manifold of dimension $k.$
Let $V\subset  X$ be   a  K\"ahler submanifold  of dimension $l,$ and  $\omega$ a K\"ahler form on $V,$
and $B\subset V$
a  relatively compact piecewise  $\Cc^2$-smooth open subset admitting a  strongly admissible map.
Suppose in addition   that   $\overline B$ can be covered  by a finite collection of    $\Cc^2$-smooth  domains $(B_i)_{i\in I}$ with $B_i\Subset V$  such that $B_i\cap B$ is  a  $\Cc^2$-smooth open subset in $V.$  Let $\tau_i$ be a  strongly admissible  map for $B_i,$ and $h_i$   a Hermitian metric  on $\E|_{\overline B_i}$ for $i\in I.$
Let $T$ be a positive  current of bidegree $(p,p)$
 such that
     $T =T^+-T^-$ on a  neighborhood of $\overline B$ in $X,$
 where $T^\pm\in \SH^{p;3,3} (B),$ and that
    for every $i\in I,$    the  following integrability condition is  fulfilled:
   $$ \int_0^{r_0} {\kappa^\bullet_j(T,B_i\cap B,r,\tau_i,h_i)\over  r}dr <\infty \qquad\text{ for all}\qquad \lowm\leq j\leq \upm    ;$$
for some $r_0>0$  small  enough.
Then $T$ admits a  unique  tangent  current along $B$.
\end{theorem}

\begin{remark}\label{R:square-root}\rm
It is  worth  noting that  analogous  versions  of Theorem \ref{T:CL-1} and \ref{T:CL-2}   with  condition  (a)   does  not  hold  for the  general class of positive  plurisubharmonic  currents. We will explain  this  fact  in Remark  \ref{R:square-root-bis} below.
\end{remark}

\begin{remark}\rm Comparing   Theorems \ref{T:CL-1} and \ref{T:CL-2} with our  Main Theorems I and II, we have  the following observations:
 \begin{itemize}
  \item Although the classes  of currents $\SH^p$ involved in our Main Theorems I and II are  much larger  than   the classes  of currents $\CL^p$
  involved in  Theorems \ref{T:CL-1} and \ref{T:CL-2}, the  regularity of approximating currents $\SH^{p;3,3}$  in our present theorems is a little more demanding than
   the  regularity $\CL^{p;1,1}$ in the former theorems.

   \item As  already observed in  Remark \ref{R:square-root},  Theorems \ref{T:CL-1} and \ref{T:CL-2} provide two criteria (a) and (b), whereas
   our  Main Theorems I and II only provide criterion (b).
  \item   Our work  and   the  work in  \cite{NguyenTruong}  are complementary. Indeed, our work adapts the  work in  \cite{NguyenTruong}
  to do analysis  for terms which are similar to the context of positive closed currents.  However, the main  point of our work is  to analyze and to handle  the curvature terms  $\ddc( \tau_*T),$ which vanish simply in the context of positive closed currents as in the  work  \cite{NguyenTruong}.
  This is  one of the novelties of our work. Observe that  the  work in  \cite{NguyenTruong}
  cannot extend to the case of positive pluriharmonic  currents $\PH^p$  when the  admissible map $\tau$ is  not holomorphic (the general case).
 \end{itemize}

\end{remark}

We  arrive  at the  third main result of our work where we discuss the optimality of the   sufficient  condition in our Main Theorem I (Theorem \ref{T:main_1}).
When $V=\{0\}\subset\C^k$ and $p=1$, Kiselman \cite{Kiselman} and Blel--Demailly--Mouzali \cite{BlelDemaillyMouzali} constructed explicit examples showing that condition~(ii) in Theorem~\ref{T:BDM} is optimal  (see Theorem \ref{T:BDM-bis} above).
Moreover, the latter construction characterizes
the  set of tangent currents to a  positive closed current of bidegree $(1,1),$
see \cite[Theorem~4.1]{BlelDemaillyMouzali}.
The following definition is needed.
The choices of $\omega$, $\tau$, and $h$ in the mass indicators are fixed and suppressed from the notation.

\begin{definition}[Prescribed-set and singleton optimality]
\label{D:prescribed-set-optimality}
Let $\varnothing\ne\mathcal S\subset [\lowm,\upm]$.  We say that
\emph{$\mathcal S$ satisfies prescribed-set optimality (for $(X,V)$)} if, for every continuous
increasing function $\eta:(0,r_0]\to[0,+\infty)$ with $\eta(r)\to0$ as
$r\to0+$, there is a positive closed $(p,p)$-current $T=T_{\mathcal S,\eta}$ on $X$
with non-unique tangent currents, such that for every
$j\in\mathcal S$,
\begin{equation}\label{E:7-projective-simultaneous-status-1}
 \int_0^{r_0}\eta(r)
 {\left|\nu_j(T,V,r)-\nu_j(T,V)\right|\over r}
 \,dr<+\infty,
 \qquad
 \int_0^{r_0}
 {\left|\nu_j(T,V,r)-\nu_j(T,V)\right|\over r}
 \,dr=+\infty,
\end{equation}
whereas for every $j'\in[\lowm,\upm]\setminus\mathcal S$,
\[
 \int_0^{r_0}
 {\left|\nu_{j'}(T,V,r)-\nu_{j'}(T,V)\right|\over r}
 \,dr<+\infty.
\]
When $\mathcal S=\{j\}$, we say that \emph{$j$ satisfies singleton optimality}.
\end{definition}

Our following  third main result    states that the   sufficient  condition in our Main Theorem I (Theorem \ref{T:main_1}) is  essentially optimal
in the following  linear  situation in   projective geometry:

\begin{theorem}[Main Theorem III - Optimality of prescribed sets]
\label{T:projective-prescribed-set-optimality}
Let
\[
X=\P^k,\qquad V=\P^l\subset X,\qquad 1\leq p\leq k-1.
\]
Use the normalized Fubini--Study form $\omega$ on $V$, the holomorphic admissible map $\tau$, and the product Fubini--Study metric $h$ specified in Subsection~\ref{SS:projective-geometry}.
\begin{enumerate}
\item If $p>l$, every nonempty subset
$\mathcal S\subset  [\lowm,\upm] $ satisfies prescribed-set optimality.
\item If $p\leq l$, a nonempty subset
$\mathcal S\subset  [\lowm,\upm] $ satisfies prescribed-set optimality if and only if
$|\mathcal S|\geq2$.
\end{enumerate}
\end{theorem}

The restriction $|\mathcal S|\geq2$ in assertion~{\rm (2)} of Theorem~\ref{T:projective-prescribed-set-optimality} follows from the following binomial conservation law, which prevents singleton optimality when $p\leq l$.

\begin{proposition}[Binomial conservation for $p\leq l$]
\label{P:FS-binomial-conservation}
In the setting and with the choices of Theorem~\ref{T:projective-prescribed-set-optimality}, assume $p\leq l$.
Outside the usual countable exceptional set of radii,
every positive closed $(p,p)$-current $T$ satisfies
\begin{equation}\label{E:7-projective-simultaneous-status-2}
 \sum_{j=l-p}^{\upm}\binom{k-l}{j-(l-p)}
 \bigl(\nu_j(T,V,r)-\nu_j(T,V,s)\bigr)=0.
\end{equation}
\end{proposition}

As an application, we study the intersection theory of positive currents. The theory of wedge products of currents dates back to the intersection of subvarieties. A foundational work due to Bedford-Taylor \cite{BedfordTaylor} defined wedge product of positive closed $(1,1)$-currents with locally bounded potentials. Demailly \cite{Demailly92,Demailly93}  and  Forn{\ae}ss-Sibony \cite{FornaessSibony95}  generalized the work to intersections with unbounded loci   (see also  \cite{Sibony}). 
For positive closed currents of higher bidegree, there are no good  definition of potentials. Dinh-Sibony \cite{DinhSibony09} addressed this difficulty by developing their theory of super-potentials and established the intersection theory in this setting. Later on  Dinh-Sibony \cite{DinhSibony18}  developed a density theory for intersection of currents based on the  uniqueness of tangent currents. The super-potential approach and density approach coincide under a mild assumption, see Dinh-Nguyên-Vu \cite{DinhNguyenVu}. However, the latter method is  more general than the former one.
All the previous works concern closed currents. Recently, the second named author \cite{Nguyen25} has laid down  the intersection theory for  any collection of   $m\geq 2$  positive  currents among them  $m-1$ currents are closed and the last one is    pluriharmonic. His approach is  based on his previous  work \cite{Nguyen21}. With uniqueness results for positive plurisubharmonic currents, we can provide an effective criterion under which the intersection for several positive closed currents and a positive pluriharmonic current can be defined (cf. Subsection \ref{SS:Fourth-main-results}).

To state  our effective criterion for the intersection of positive currents, let $X$ be a compact K\"ahler manifold of dimension $k$ and $m\geq 2$ be an integer, and $\Delta:=\{(x,\ldots,x):\ x\in X\}$  be the diagonal of $X^m,$ and $\omega_\Delta$ be a K\"ahler form on $\Delta,$   and $\tau$  be a  strongly admissible map  along $\Delta$ in $X^m.$
 Let $\pi:\ \E\to\Delta$ be the normal bundle to $\Delta$ in $X^m.$
 Let $h$ be a Hermitian metric on $\E.$
 Using formula \eqref{e:alpha-beta-spec} we define  $\alpha$ and $\beta$ on $\E.$

 \begin{theorem}[Main Theorem IV]\label{T4:Nguyen-intersection}
  Let
  $T_j\in \CL^{p_j}(X)$ for $1\leq j\leq m-1$ and  $T_m\in \PH^{p_m}(X)$ with $m\geq 2,$ and
consider $\T:=T_1\otimes\ldots\otimes T_m\in \PH^p(X^m).$
  Suppose that
  \begin{enumerate}
   \item $\kappa^\bullet_j(-\log\dist(\cdot,\Delta)\cdot\T,\Delta,\omega_\Delta,\bfr,\tau,h)<\infty$ for some  $\bfr>0$ and for all  $ k-p< j\leq k-\max_{1\leq i\leq m} p_i$;
   \item  $\nu_j(\T,\Delta,\omega_\Delta,\tau,h)=0$ for all  $ k-p<j\leq k-\max_{1\leq i\leq m} p_i.$
   \end{enumerate}
  Then   $T_1\curlywedge\ldots  \curlywedge T_m$  exists in the sense of  the theory of tangent currents (see Definition \ref{D:DS-wedge-prod}).
  \end{theorem}

 \subsection{Organization of the article and acknowledgments}\label{SS:Organization}
The work is organized as follows.
In Section~\ref{S:Background} we provide the essential preliminary on the theory of currents and admissible maps.

In Section~\ref{S:Lelong-Jensen} we state the Lelong-Jensen formulas developed by the second author in~\cite{Nguyen21}, which is the key tool in analysing the mass indicators of currents over tubular domains.

In Section~\ref{S:Local-Case} we prove Theorem~\ref{T:Local-Crit}, a local criterion for the uniqueness of tangent currents.

In Section~\ref{S:Holomorphic-Admissible} we prove Theorem~\ref{T:holomorphic-admissible-case}, a special case of Main Theorem I for positive plurisubharmonic currents when the submanifold $V$ is of general dimension and there is a {\em holomorphic} admissible map.

In   Section~\ref{S:General}  we  first
explain  why even  using  the   local  case  Section~\ref{S:Local-Case},  the  proof of the  case of positive closed  currents established in \cite{NguyenTruong} does  not work  any more  for
the  more general class of positive plurisubharmonic  currents.  This relies on  deep and complicated phenomena about  the curvature  $\ddc T$  of a positive plurisubharmonic  current $T.$
The  remainder of the  section is devoted to the  proof of the Main Theorem I (Theorem  \ref{T:main_1}) in
 the most general case when the submanifold  $V$ is of general dimension and there is only a {\em strongly} admissible map.

 In  Section~\ref{S:Semi-local-context}  we  prove Main Theorem II (Theorem  \ref{T:main_2}).

 In Section~\ref{S:Optimality} we prove Main Theorem~III
(Theorem~\ref{T:projective-prescribed-set-optimality}) together with the
binomial conservation law in Proposition~\ref{P:FS-binomial-conservation}.
We first obtain the lowest optimality from the K-BDM construction, then establish descending optimality and the restrictions imposed by binomial conservation.
Singletons and adjacent pairs, followed by finite positive sums, give the prescribed-set classification.

Finally, Section~\ref{S:Applications} presents an application of the results  obtained in this work  to the intersection  theory of positive  currents. We  prove Main Theorem IV (Theorem \ref{T4:Nguyen-intersection}).

\subsection{Perspectives of the present work}
The main theorems open several promising applications for future research.

 The uniqueness of tangent currents is a crucial ingredient in the intersection theory for positive currents, particularly in the study of wedge products of currents.
We  hope  to develop  further   application
outlined  in Section~\ref{S:Applications}.  We also hope to apply  the  result  in Section~\ref{S:Applications} to
concrete  situations.

 The fields  where  our results on the uniqueness of tangent currents may apply are  Complex dynamics, Singular  holomorphic  foliations and Pluripotential theory.

 When one  investigates  a singular holomorphic  foliation by Riemann surfaces, one often studies  positive harmonic currents directed by it, see for example \cite{BerndtssonSibony, FornaessSibony05, FornaessSibony08,FornaessSibony10}. These currents  are  positive $\ddc$-closed of bidimension $(1,1).$
 In a remarkable  work on  singular holomorphic  foliations on compact K\"ahler  surfaces, Dinh and  Sibony  \cite{DinhSibony18} introduce a theory of tangent currents
in the  following new context:  $X$ is a  compact K\"ahler surface, $V$ is a  curve and  $T$ is a positive  harmonic $(1,1)$-current. Next,
in order to  establish   the unique  ergodicity  in the theory of singular  holomorphic  foliations, Dinh, Sibony and   the author \cite{DinhNguyenSibony}   develop  a theory
of tangent and  density  currents for  tensor  product of  positive $\ddc$-closed currents on  compact K\"ahler surfaces.  A more complete and general  tangent theory
for  positive $\ddc$-closed currents has been recently obtained by the second named author in \cite{Nguyen21,Nguyen25}.
 Moreover, for a  singular  holomorphic  foliation by Riemann surfaces, the Nevalinna currents coming from hyperbolic leaves are   positive pluriharmonic, but   in general not closed.

 For pluripotential theory and the theory of singularities, the generalized Lelong numbers and tangent currents give refined invariants of singularities of the  currents in question. The uniqueness criteria developed here can be applied to study the behavior of positive plurisubharmonic currents with prescribed singularities.

  It is  worth noting that  Siu's analyticity theorem for positive closed currents on complex manifolds \cite{Siu} is a fundamental tool in Complex Analysis  and Complex  Geometry.
 Dinh, Nguyen and the second named author in \cite{DinhNguyenNguyen} have recently established a  Siu's analyticity theorem for positive pluriharmonic currents on compact K\"ahler manifolds.
We hope that  this  theorem together with the results obtained in our present work   will provide  motivations for further development in this  direction.

 There are  works  related to  the existence  of holomorphic  admissible maps
 along a compact  submanifold $V\subset X.$ Namely, these works  address  the question of under which   conditions  on $(X,V),$  a neighborhood of $V$ in $X$  is  biholomorphically  equivalent to a neighborhood of the  zero section of the  normal bundle  to $V$ in $X$?
 Gong-Stolovitch \cite{GongStolovitch} provide  several   sufficient conditions  in terms of geometrical and topological characteristics.
 On the other hand, Hwang \cite{Hwang} establishes a  formal  principle  ensuring  when a formal equivalence  implies  a holomorphic  equivalence.

\smallskip

\noindent
{\bf Acknowledgments. }   The    authors   acknowledge support from the Labex CEMPI (ANR-11-LABX-0007-01)
and from  the project QuaSiDy (ANR-21-CE40-0016).
The paper was partially prepared 
during  the visit of the first and   third  authors at the University of Lille  and  the visit of the second author at the Vietnam  Institute for Advanced Study in Mathematics (VIASM). They  would like to express their gratitude to these organizations 
for hospitality and  for  financial support.
The first author is supported by the National Key R\&D Program of China (grant No.~2025YFA1018300), the National Natural Science Foundation of China (grant No.~12501104), the Science and Technology Commission of Shanghai Municipality (No.~22DZ2229014), the Shanghai Sailing Program (No.~24YF2709900) and the Shanghai Pujiang Program (No.~24PJA023).
The third author is supported by National Key R\& D Program of China No.2024YFA1015200, National Natural Science Foundation of China No. 12471082 and Guangdong Basic and Applied Basic Research Foundation No. 2024A1515011223.

 \bigskip
\noindent
\textbf{Declaration on the use of AI.}
The results in Sections~\ref{S:Local-Case}--\ref{S:Semi-local-context}, the intersection results in Section~\ref{S:Applications}, and the K-BDM constructions and the lowest optimality in Section~\ref{S:Optimality} have been accomplished by the authors without AI assistance. In particular, the Main Theorems I, II and IV  have been established without AI assistance.
The authors formulated the research directions and statements for descending optimality and prescribed-set optimality.
In August 2026, AI assisted the development of the proofs of these two optimality results, including the combinatorial and beta-density arguments now presented in Subsections~\ref{SS:common-smooth-alternating}, \ref{SS:singletons-adjacent-pairs}, and~\ref{SS:prescribed-set-classification}. In particular,
part of the Main Theorem III (optimality) has  been established with AI assistance, and
this is the only mathematical part in which AI is involved. Part of Section~\ref{S:Optimality} has been  written by the authors with AI assitance.
%The authors designed the Figure~\ref{fig:tube-riemann-surface} and the figures in Section~\ref{S:Optimality}, and the source code of the figures are generated %with AI assistance.
All other parts of this article have been entirely written by the authors.

 %%%%%%%%%%%%%%%%%%%%%%%%%%%%%%%%%%%%%%%%%%%%%%%%%%%%%%%%%%%%%%%%%%%%%%%%%%%%%%%%%%%%%%%%%
 %%%%%%%%%%%%%%%%%%%%%%%%%%%%%%%%%%%%%%%%%%%%%%%%%%%%%%%%%%%%%%%%%%%%%%%%%%%%%%%%%%%%%%%%
 
 \section{Background}\label{S:Background}

\subsection{Currents  and positive  currents}\label{SS:currents}

We follow the presentation in \cite[Section 2.1]{Nguyen21}. Let $X$ be a  complex manifold of dimension $k.$
A $(p,p)$-form on  $X$  is {\it strongly
  positive} if it can be written at every point as a combination with
positive coefficients of forms of type
$$i\alpha_1\wedge\overline\alpha_1\wedge\ldots\wedge
i\alpha_p\wedge\overline\alpha_p$$
where the $\alpha_j$ are $(1,0)$-forms. A $(p,p)$-current or a $(p,p)$-form $T$ on $X$ is
{\it  positive} if $T\wedge\varphi$ is a positive measure for
any smooth strongly positive $(k-p,k-p)$-form $\varphi$. A $(p,p)$-current $T$
is {\it strongly positive} if $T\wedge\varphi$ is a positive measure for
any smooth  positive $(k-p,k-p)$-form $\varphi$.
When  $p\in\{ 0,1,k-1,k\},$  the notion of  positive and strongly  positive $(p,p)$-forms coincide,
and  hence the notion of  positive and strongly  positive $(p,p)$-currents also coincide, see for example  \cite{Demailly12}.

If $X$ is given with a Hermitian metric $\beta$ and $T$ is  a positive  $(p,p)$-current on $X,$
$T\wedge \beta^{k-p}$ is a positive measure on
$X$. The mass of  $T\wedge \beta^{k-p}$
on a measurable set $A$ is denoted by $\|T\|_A$ and is called {\it the mass of $T$ on $A$}.
{\it The mass} $\|T\|$ of $T$ is the total mass of  $T\wedge \beta^{k-p}$ on $X.$
A $(p, p)$-current $T$ on $X$  is {\it strictly positive} if  we have locally $T \geq \epsilon \beta^p ,$ i.e., $T -\epsilon \beta^p$
is positive, for some constant $\epsilon > 0.$ The definition does not depend on the
choice of $\beta.$

 The following  elementary lemma whose  proof is left to the interested reader says that  any set of  positive currents with uniformly bounded mass is weakly relatively compact in the weak-$\star$  topology.
 \begin{lemma}{\rm (See \cite[Lemma 2.1]{Nguyen21})}
 \label{L:subsequence}
 Let $(R_n)_{n=0}^\infty$ be  a  sequence of positive $(p,p)$-currents on an  open set $\Omega\subset \C^k$ such that
 $$
 \sup_{n\in\N} \int_\Omega  R_n\wedge (\ddc \|x\|^2)^{k-p}  <\infty.
 $$
 Then there exist a subsequence $(R_{N_n})_{n=0}^\infty$ and a positive current $R$ on $\Omega$  such that $\lim_{n\to\infty}R_{N_n}=R$ weakly in $\Omega.$
\end{lemma}

 Let $R$ be  a current with measure coefficients (or equivalently,  of order $0$) on an open set $\Omega$  in a complex  manifold $X$ of dimension $k.$
 Let $W$ be a relatively compact open subset of $\Omega$ and $\Phi$ a smooth test form  on $\Omega,$ we will  write
 \begin{equation}\label{e;cut-off}
 \int_W  R\wedge \Phi:=  \langle  R,\ind_W\Phi\rangle,
 \end{equation}
 where $\ind_W$ is  the  characteristic  function of $W.$ Let $(R_n)_{n=1}^\infty$ be a  sequence of positive  currents on $\Omega$ such that
 $\lim_{n\to\infty}  R_n=R$  weakly on  $\Omega,$ then  we  see that
 \begin{equation}\label{e:continuity-cut-off}
 \lim_{n\to\infty}\int_W  R_n\wedge \Phi=\int_W  R\wedge \Phi
 \end{equation}
 for every smooth test form $\Phi$  on $\Omega$ and  every relatively compact open subset $W\subset \Omega$ with $\|R\|(\partial W)=0.$
 Here, $\partial W$ is  the topological boundary of $W$ and $\|R\|$ is  the mass-measure of $R.$
 Consequently, if $K$  is a compact subset of $\Omega$ and $(W_i)_{i\in I}$ is a family of open subsets of $\Omega$ such that
 $K\subset  W_i$ for all $i\in I$ and $\partial W_i\cap \partial W_{j}=\varnothing$ for $i\not=j,$ then  we have
 \begin{equation} \label{e:except-countable}
   \lim_{n\to\infty}\int_{W_i}  R_n\wedge \Phi=\int_{W_i}  R\wedge \Phi
 \end{equation}
for every smooth test form $\Phi$  on $\Omega$ and  every $i\in I$  except  for a countable subset of $I.$

  Recall  from  \cite[Definition 2.1]{Nguyen21} the following  notion of weak convergence of quasi-positive currents.
 \begin{definition}\label{D:quasi-positivity}\rm
  We say that   a    current $R$ defined on $\Omega$  is {\it  quasi-positive} if, for every $x\in \Omega,$ there are an open neighborhood $\Omega_x$ of $x$  in $\Omega$ and  a $\Cc^1$-diffeomorphism $\tau_x$
 of $\Omega_x$ such that $\tau_x^*R$ is a  positive current.

 We say that   a  sequence of  currents $(R_n)_{n=1}^\infty$ {\it converge  in the sense of quasi-positive currents  on $\Omega$ to a current $R$}
  if   for every $x\in \Omega,$ there are an open neighborhood $\Omega_x$ of $x$  in $\Omega$ and  a $\Cc^1$-diffeomorphism $\tau_x$
 of $\Omega_x$  and two sequences of  positive  currents $(T^\pm_n)_{n=1}^\infty$  on $\Omega_x$   such that all currents $\tau_x^*(R_n-R)= T^+_n-T^-_n$   and that both sequences $T_n^\pm$ converge  weakly to  a common positive current  $T$ on $\Omega_x.$
 \end{definition}

 The relevance of this notion is justified by the following simple result.
 \begin{lemma}\label{L:quasi-positivity}{\rm (See \cite[Lemma 2.2]{Nguyen21})}
  If  a  sequence of  currents $(R_n)_{n=1}^\infty$  converge  in the sense of quasi-positive currents  on $\Omega$ to a current $R,$ then
  both  \eqref{e:continuity-cut-off} and \eqref{e:except-countable}  hold.
 \end{lemma}

 Let $T$ be  a current of bidegree $(p,p)$ on an open set $U\subset\C^k.$  Write
\begin{equation}\label{e:expression_currents}T=i^{p^2}\sum T_{I,J} dx_I\wedge d\overline x_J\quad\text{with}\quad T_{I,J}\quad \text{a distribution on}\quad U,
\end{equation}
the sum being taken  over all  multi-indices $I,J$ with $|I|=|J|=p.$
Here, for a multi-index $I=(i_1,\ldots,i_p)$  with $1\leq i_1\leq \ldots\leq i_p\leq k,$  $|I|$ denotes the length $p$ of $I,$   $dx_I$ denotes $dx_{i_1}\wedge \ldots  dx_{i_p}$  and
 $d\bar x_I$ denotes $d\bar x_{i_1}\wedge \ldots  d\bar x_{i_p}.$

\begin{proposition}\label{P:Demailly}{\rm (see  e.g.  \cite[Chapter III, Proposition 1.14]{Demailly12}) }
 Let  $T=i^{p^2}\sum T_{I,J} dx_I\wedge d\overline x_J$ of bidegree $(p,p)$ be  a  positive  current on an open  set in $\C^k.$  Then its coefficients $T_{I,J}$ are complex measures
 and satisfy  $\overline T_{I,J}=T_{J,I}$ for all  multi-indices $|I|=|J|=p.$  Moreover,  $T_{I,I}\geq 0,$ and the absolute values $|T_{I,J}|$
 of the measure $T_{I,J}$ satisfy the  inequality
 $$
 \lambda_I\lambda_J|T_{I,J}|\leq 2^{k-p}\sum_M  \lambda_M^2 T_{M,M},  \qquad  I\cap J\subset M\subset I\cup J,
 $$
 where $\lambda_j\geq 0$   are  arbitrary   coefficients and $\lambda_I=\prod_{j\in I}   \lambda_j.$
\end{proposition}

\subsection{Normal bundle and admissible maps}\label{SS:admissible-maps}

Let $X$  be a complex manifold of dimension $k.$   Let  $V$ be a  smooth complex submanifold of
$X$ of dimension $l.$  Let $\E$ be the normal vector bundle to $V$ in $X.$

Consider a point $x\in V.$ If $\Tan_x(X)$  and $\Tan_x(V)$ denote, respectively, the tangent spaces of $X$ and of $V$ at $x,$
the  fiber $\E_x$ of $\E$ over $x$ is canonically  identified  with the quotient space $\Tan_x(X)/\Tan_x(V).$

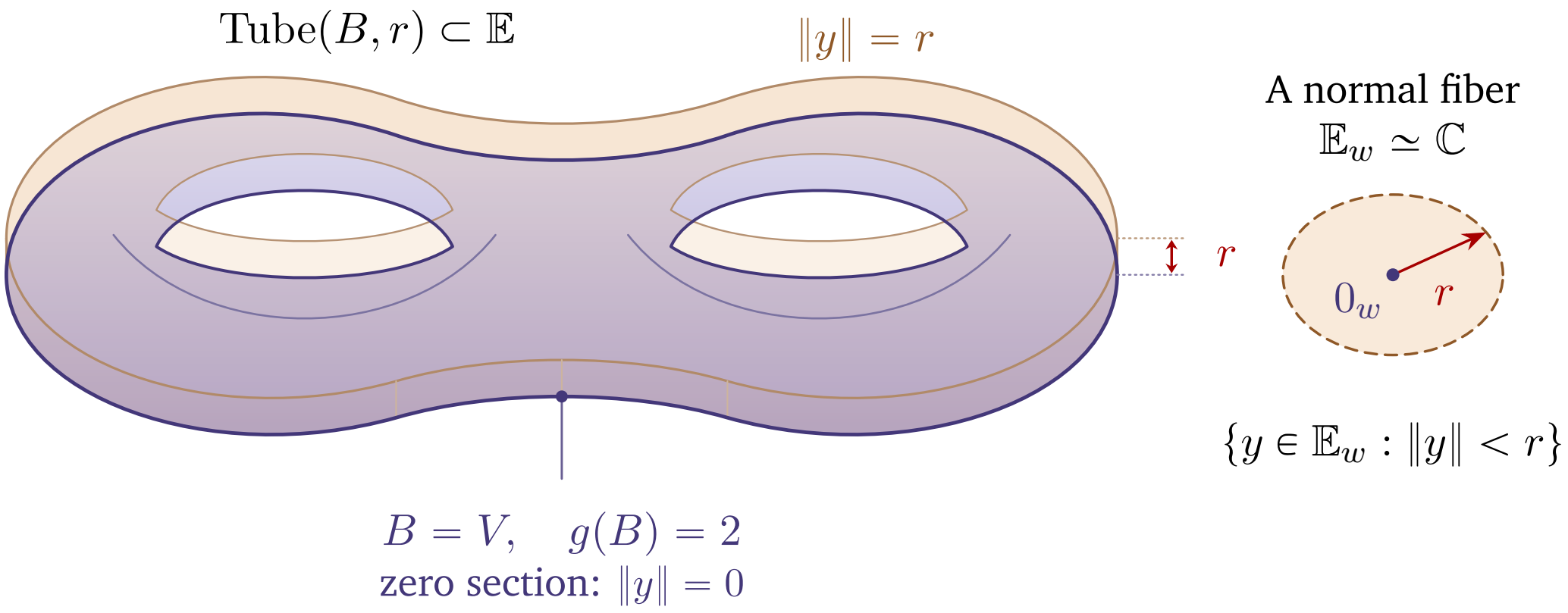
\begin{figure}[htbp]
\centering
\begin{tikzpicture}[x=1cm,y=1cm,line cap=round,line join=round,
  font=\small,>=Stealth]
  \definecolor{tubeamber}{RGB}{223,151,72}
  \definecolor{tubeedge}{RGB}{143,88,39}
  \definecolor{baseviolet}{RGB}{113,99,182}
  \definecolor{baseedge}{RGB}{67,55,121}
  \def\tubeheight{.22}
  \def\backarc#1{
    .. controls (-2.85,{#1+.75}) and (-1.80,{#1+1.21}) .. (-.85,{#1+.84})
    .. controls (-.35,{#1+.64}) and (.35,{#1+.64}) .. (.85,{#1+.84})
    .. controls (1.80,{#1+1.21}) and (2.85,{#1+.75}) .. (2.85,#1)}
  \def\frontarc#1{
    .. controls (2.85,{#1-.74}) and (1.80,{#1-1.17}) .. (.85,{#1-.86})
    .. controls (.35,{#1-.69}) and (-.35,{#1-.69}) .. (-.85,{#1-.86})
    .. controls (-1.80,{#1-1.17}) and (-2.85,{#1-.74}) .. (-2.85,#1)}
  \def\backreturn#1{
    .. controls (2.85,{#1+.75}) and (1.80,{#1+1.21}) .. (.85,{#1+.84})
    .. controls (.35,{#1+.64}) and (-.35,{#1+.64}) .. (-.85,{#1+.84})
    .. controls (-1.80,{#1+1.21}) and (-2.85,{#1+.75}) .. (-2.85,#1)}
  \def\frontreturn#1{
    .. controls (-2.85,{#1-.74}) and (-1.80,{#1-1.17}) .. (-.85,{#1-.86})
    .. controls (-.35,{#1-.69}) and (.35,{#1-.69}) .. (.85,{#1-.86})
    .. controls (1.80,{#1-1.17}) and (2.85,{#1-.74}) .. (2.85,#1)}
  \def\surfaceoutline{(-2.85,0) \backarc{0} \frontarc{0} -- cycle}
  \def\surfaceholes{
    (-2.08,.17) .. controls (-1.91,.62) and (-.73,.62) .. (-.56,.17)
    .. controls (-.88,-.08) and (-1.76,-.08) .. cycle
    (.56,.17) .. controls (.73,.62) and (1.91,.62) .. (2.08,.17)
    .. controls (1.76,-.08) and (.88,-.08) .. cycle}

  \begin{scope}[x=1.70cm,y=1.45cm]
    \path[fill=tubeamber,fill opacity=.12]
      (-2.85,0) -- (-2.85,\tubeheight)
      \backarc{\tubeheight} -- (2.85,0) \backreturn{0} -- cycle;

    \shade[even odd rule,top color=baseviolet!18,bottom color=baseviolet!60]
      \surfaceoutline \surfaceholes;
    \begin{scope}[shift={(0,\tubeheight)}]
      \path[even odd rule,fill=tubeamber,fill opacity=.13]
        \surfaceoutline \surfaceholes;
    \end{scope}
    \path[fill=tubeamber,fill opacity=.17]
      (2.85,0) -- (2.85,\tubeheight)
      \frontarc{\tubeheight} -- (-2.85,0) \frontreturn{0} -- cycle;

    \draw[tubeedge!70,line width=.60pt] (-2.85,\tubeheight) \backarc{\tubeheight} \frontarc{\tubeheight};
    \draw[tubeedge!70,line width=.55pt]
      (-2.85,0) -- (-2.85,\tubeheight)
      (2.85,0) -- (2.85,\tubeheight);
    \begin{scope}[shift={(0,\tubeheight)}]
      \draw[tubeedge!65,line width=.45pt] \surfaceholes;
    \end{scope}
    \foreach \xx/\yy in {-.85/-.86,0/-.7325,.85/-.86}{
      \draw[tubeedge!45,line width=.40pt]
        (\xx,\yy) -- (\xx,{\yy+\tubeheight});
    }

    \draw[baseedge,line width=.9pt] \surfaceoutline;
    \draw[baseedge,line width=.75pt] \surfaceholes;
    \draw[baseedge!70,line width=.5pt]
      (-2.30,.24) .. controls (-1.85,-.43) and (-.79,-.43) .. (-.34,.24)
      (.34,.24) .. controls (.79,-.43) and (1.85,-.43) .. (2.30,.24);
  \end{scope}

  \node at (-1.7,2.12) {$\Tube(B,r)\subset\E$};
  \node[tubeedge] at (2.65,2.05) {$\|y\|=r$};
  \draw[baseedge!80,line width=.55pt]
    (0,-1.062125) -- (0,-1.78);
  \fill[baseedge] (0,-1.062125) circle (1.5pt);
  \node[baseedge,align=center,below=4pt] at (0,-1.78)
    {$B=V,\quad g(B)=2$\\[-1pt]{\footnotesize zero section: $\|y\|=0$}};

  \draw[tubeedge!60,densely dotted,line width=.45pt]
    (4.845,.319) -- (5.42,.319);
  \draw[baseedge!65,densely dotted,line width=.45pt]
    (4.845,0) -- (5.42,0);
  \draw[{Stealth[length=2.4pt,width=3pt]}-{Stealth[length=2.4pt,width=3pt]},
    red!65!black,line width=.65pt] (5.32,.014) -- (5.32,.305);
  \node[red!65!black,right=4pt] at (5.42,.1595) {$r$};

  \begin{scope}[shift={(7.25,0)}]
    \node[align=center] at (0,1.38)
      {\footnotesize A normal fiber\\[-1pt]$\E_w\simeq\mathbb C$};
    \fill[tubeamber!20] (0,0) ellipse (.96 and .70);
    \draw[tubeedge,densely dashed,line width=.65pt]
      (0,0) ellipse (.96 and .70);
    \draw[->,red!65!black,line width=.65pt]
      (0,0) -- ({.96*cos(32)},{.70*sin(32)});
    \fill[baseedge] (0,0) circle (1.6pt);
    \node[baseedge] at (-.30,-.23) {$0_w$};
    \node[red!65!black] at (.45,-.18) {$r$};
    \node[below=6pt] at (0,-.93)
      {$\{y\in\E_w:\|y\|<r\}$};
  \end{scope}
\end{tikzpicture}

\caption{Radial schematic of $\Tube(B,r)$ with $B=V$ a compact Riemann surface of genus $2$, in the case $k=2$ and $l=1$.
The purple surface is the zero section.}
\label{fig:tube-riemann-surface}
\end{figure}

Figure~\ref{fig:tube-riemann-surface} illustrates the tube defined in
\eqref{e:tubular-nbh-0} when the base is a compact Riemann surface.

For $\lambda \in \C^\ast ,$ following  \eqref{e:A_lambda} let $A_\lambda :\ \E \to  \E$ be the multiplication by $\lambda$ in fibers of $\E,$
that is,
\begin{equation}\label{e:A_lambda-bis} A_\lambda(y):=\lambda y\qquad\text{for}\qquad y\in \E.
\end{equation}
A  current $T$ on $\E$ is  said to be {\it $V$-conic} if $T$ is  invariant under  the action of  $A_\lambda,$ that is,
$(A_\lambda)_*T=T$ for all $\lambda\in\C^*.$

The  following notion,  introduced  by  Dinh--Sibony \cite{DinhSibony18}, plays a vital role in their tangent theory for positive closed currents.
\begin{definition}\label{D:admissible-maps} {\rm  (See \cite[Definitions 2.15 and  2.18]{DinhSibony18}) } \rm
 Let $B$ be a relatively compact nonempty open subset of $V.$
An admissible map   along  $B$  is   a $\Cc^1$-smooth diffeomorphism $\tau$  from an open neighborhood  $U$ of    $\overline{B}$ in $X$
onto an open neighborhood of $B\subset V$ in $\E$ (where $V$ is  identified with the zero section $0_\E$) which is identity on an open neighborhood of  $\overline B\subset V$ such that the  endomorphism   on $\E$ induced  by the restriction
of the differential $d\tau$ to ${\overline B}$ is identity.  More  specifically, a $\Cc^1$-smooth diffeomorphism $\tau: \ U\to\tau(U)$
is  admissible  if for every $x\in V\cap U,$ the following two conditions hold:

\begin{itemize}
 \item[(i)] $\tau(x)=x;$
\item[(ii)] Let $d\tau_x:\ \Tan_x(X)\to \Tan_x(\E)$ be the  differential $d\tau$ at $x.$ By writing  $\Tan_x(X)=\Tan_x(V)\oplus \E_x$ and
$\Tan_x(\E)=\Tan_x(V)\oplus \E_x,$  $d\tau_x$ induces in a natural way a $\R$-endomorphism on $\E_x.$  This second  condition  requires that this endomorphism is identity $\id_{\E_x}.$
 \end{itemize}

In local coordinates, we can describe an admissible
map $\tau$ as follows: for every  point $x\in V\cap U,$  for every local
chart $y=(z,w)$  on a neighborhood $W$ of   $x$ in $U$  with  $V\cap W=\{z=0\}$,
 we have
\begin{equation}\label{e:admissible-maps}
\tau (y) = \big( z + O(\|z\|^2), w+ O(\|z\|)\big) ,
\end{equation}
and
\begin{equation}
d\tau  (y) = \big( dz + \widetilde O(\|z\|^2), dw + \widetilde O(\|z\| ) \big),
\end{equation}
as $z \to  0$ where for every positive integer $m,$  $\widetilde O(\|z \|^m )$ denotes the sum of $1$-forms with
$O(\|z\|^m )$-coefficients and a linear combination of $dz,$ $d\bar z$  with $O(\|z\|^{m-1} )$-coefficients.
\end{definition}
It  is worthy noting that in  \cite{DinhSibony18}   Dinh--Sibony  used the terminology {\it almost-admissible}  for those
maps satisfying  Definition \ref{D:admissible-maps}.
In general, $\tau$ is not holomorphic. When $U$ is a small enough local chart,
we can choose a holomorphic  admissible map by using suitable holomorphic coordinates
on $U .$   For the  global situation, the following  result gives a positive answer.
\begin{theorem}{\rm (\cite[Lemma 4.2]{DinhSibony18})}
For every  compact  subset $V_0\subset V,$ there always exists  an admissible map $\tau$ defined on a small enough tubular neighborhood  $U$ of $V_0$ in $X.$
\end{theorem}

In order  to  develop   a quantitative theory of  tangent  and density currents for  positive plurisubharmonic currents,  the  second named author has  introduced in \cite[Definition 2.3]{Nguyen21} the following notion,
which is in turn  inspired
by Dinh--Sibony \cite[Proposition 3.8]{DinhSibony18b}.
\begin{definition}
 \label{D:Strongly-admissible-maps}\rm  Let $B$ be a relatively compact nonempty open subset of $V.$
   A {\it strongly admissible} map  along  $B$ is   a $\Cc^2$-smooth diffeomorphism $\tau$  from an open neighborhood $U$ of $\overline B$  in $X$
onto an open neighborhood of $V \cap U$ in $\E$  such that for every  point $x\in V\cap U,$  for every local
chart $y=(z,w)$  on a neighborhood $W$ of   $x$ in $U$  with  $V\cap W=\{z=0\}$,
 we have
 \begin{eqnarray*}
 \tau_{j}(z,w)&= &  z_j+\sum_{p,q=1}^{k-l}  a_{pq}(w) z_pz_{q}  +O(\|z\|^3)\quad\text{for}\quad 1\leq j\leq  k-l,\\
 \tau_{j}(z,w)&= &  w_{j-(k-l)} +\sum_{p=1}^{k-l} b_p(w)z_p 
 +O(\|z\|^2)\quad\text{for}\quad k-l< j\leq  k.
 \end{eqnarray*}
 Here,  we  write $\tau(y)=(\tau_{1}(y),\ldots,\tau_{k-l}(y),\tau_{k-l+1}(y),  \ldots \tau_{k}(y))\in\C^k,$  and $a_{pq},$  $b_p,$ 
 are $\Cc^2$-smooth functions depending only on $w.$
 In other words, if we write $\tau(z,w)=(z',w')\in\C^{k-l}\times \C^l,$ then
 \begin{eqnarray*}
 z'&= &  z+  z A z^T  +O(\|z\|^3),\\
 w'&= &  w + Cz 
 +O(\|z\|^2),
 \end{eqnarray*}
 where  $A$ is a $(k-l)\times(k-l)$-matrix and $C$ is  a $l\times(k-l)$-matrix whose entries are $\Cc^2$-smooth functions in $w,$ $z^T$ is the transpose of $z,$
\end{definition}

Observe  that  a  strongly  admissible map is necessarily  admissible in the sense of Definition \ref{D:admissible-maps}.
 On the  other hand,  holomorphic  admissible maps  are always strongly   admissible. Roughly speaking,  strongly  admissible maps
 are  those  admissible maps which are in some   sense {\it nearly}  holomorphic.

The following result on the existence is the first part of Theorem~\ref{T:approximation}, which is in turn inspired by  \cite[Proposition 3.8]{DinhSibony18b}.

\begin{theorem}\label{T:strong-admissible-maps}{\rm (\cite[Theorem~A.1]{Nguyen21})} Let $X$ be a    K\"ahler manifold of dimension $k.$ Let  $V\subset X$ be  a submanifold
  of dimension $l$ and  $B\subset  V$  a relatively compact piecewisely $\Cc^2$-smooth open subset.
   Then there  exists a  strongly  admissible map  for $B.$
 \end{theorem}

 \subsection{Classes   $\CL^{p;m},$  $\PH^{p;m},$  $\SH^{p;m} $ and  $\CL^{p;m,m'},$  $\PH^{p;m,m'},$  $\SH^{p;m,m'} $   of positive  currents}\label{SS:Classes}
 
 This  subsection  provides the relevant    classes  of positive  currents  studied in this  work. Let $X$ be a complex manifold of dimension $k.$
Let $V\subset  X$ be   a  K\"ahler submanifold  of dimension $l,$ and  $\omega$ a K\"ahler form on $V,$ 
and $B\subset V$
a  relatively compact piecewise  $\Cc^2$-smooth open subset.

\begin{definition}\rm \label{D:Class}{\rm  (See \cite[Section 1.5]{Nguyen21})}
Let $m,m'\in\N$ with $0\leq m'\leq m.$
Let $T$ be a positive   current of bidegree $(p,p)$ on $X.$
We say that {\it $T$ is  approximable along $B$ with $\Cc^m$-smooth positive  closed forms (resp. positive pluriharmonic forms,  resp. positive plurisubharmonic  forms)} if, there are an open neighborhood $U$ of $\overline B$ in $X,$  and  a sequence of $\Cc^m$-smooth positive closed  forms   (resp. positive pluriharmonic forms, resp.  positive plurisubharmonic  forms)           $T_n$ defined on $U,$    such that
 \begin{enumerate}
\item the masses  $\|T_n\|$ on $U$ are uniformly bounded;

\item $T_n$ converge weakly  to $T$ on $U$ as $n$ tends to infinity;
\end{enumerate}
Moreover,
we say that {\it $T$ is  approximable along $B$ with $\Cc^m$-smooth positive  closed forms (resp. positive pluriharmonic forms,  resp. positive plurisubharmonic  forms)   by $\Cc^{m'}$-control on boundary,}
if, there are an open neighborhood $U$ of $\overline B$ in $X,$ and   an open neighborhood $W$ of $\partial  B$ in $X,$  and  a sequence of $\Cc^m$-smooth positive closed  forms   (resp. positive pluriharmonic forms, resp.  positive plurisubharmonic  forms)           $T_n$ defined on $U,$    such that  the above properties (1)-(2) are fulfilled together with the following additional property:
 \begin{enumerate}
\item[(3)]     The $\Cc^{m'}$-norms of $T_n$'s on $W$ are uniformly bounded, that is,
$$\sup_{n\geq 1} \|T_n\|_{\Cc^{m'}(W)} <\infty.$$
 \end{enumerate}

  We denote  by  $\CL^{p;m}( B)$  the class of all positive $(p,p)$-currents which are approximable  along $B$ by  $\Cc^m$-smooth positive closed forms.
We denote  by  $\CL^{p;m,m'}( B)$  the class of all positive $(p,p)$-currents which are approximable  along $B$ by  $\Cc^m$-smooth positive closed forms with  $\Cc^{m'}$-control on boundary.

Analogously, we denote  by  $\PH^{p;m}( B)$  the class of all positive $(p,p)$-currents which are approximable  along $B$ by  $\Cc^m$-smooth positive pluriharmonic forms.
We denote  by  $\PH^{p;m,m'}( B)$  the class of all positive $(p,p)$-currents which are approximable  along $B$ by  $\Cc^m$-smooth positive pluriharmonic forms with  $\Cc^{m'}$-control on boundary.

Analogously, we denote  by  $\SH^{p;m}( B)$  the class of all positive $(p,p)$-currents which are approximable  along $B$ by  $\Cc^m$-smooth positive plurisubharmonic forms.  We denote  by  $\SH^{p;m,m'}( B)$  the class of all positive $(p,p)$-currents which are approximable  along $B$ by  $\Cc^m$-smooth positive plurisubharmonic forms with  $\Cc^{m'}$-control on boundary.
 \end{definition}

\begin{theorem}\label{T:approximation}{\rm  (See \cite[Theorem~B.1]{Nguyen21} which is  in turn inspired by \cite{DinhSibony04})}
Let $X,$ $V$ be as  above.   Assume that  $X$ is  K\"ahler.  Then,  for every  relatively compact open set $B\subset V,$
  the  following assertions hold:
  \begin{enumerate}
  \item There is a strongly  admissible map  for $B.$
   \item Let $m'\in\N.$
   Let $T$ be a   positive plurisubharmonic (resp.  positive  pluriharmonic, resp.  positive closed) $(p,p)$-current   on $X$ which satisfies the following conditions (i)--(ii):
   \begin{itemize}
   \item[(i)] $T$ is  of class $\Cc^{m'}$ near  $\partial B;$
   \item[(ii)] There is   a relatively compact open subset $\Omega$ of $X$ with  $B\Subset \Omega$
   and $dT$ is of class $\Cc^0$ near $\partial\Omega.$
   \end{itemize}
  Then, for every $m\in\N$ with $m\geq m',$ $T$ can be written  in an open neighborhood of $\overline B$ in $X$ as $T=T^+-T^-$  for some $T^\pm  \in  \SH^{p;m,m'}( B)$ (resp. $T^\pm  \in  \PH^{p;m,m'}(\overline B),$ $T^\pm  \in  \CL^{p;m,m'}( B)$).
\end{enumerate}
 \end{theorem}

\subsection{Tangent  currents and  known results} \label{SS:tangent-currents}
For  every  current $T$  of order $0$  on  the open set $U$  given by Definitions \ref{D:admissible-maps} or \ref{D:Strongly-admissible-maps}, let $\U:=\tau(U)$ and consider the
family of  currents  of order $0$ parameterized by $\lambda\in \C^* :$
\begin{equation}\label{e:T_lambda}  T_\lambda:= (A_\lambda)_*(\tau_*  T)\qquad\text{ on}\qquad \E|_{V \cap \U}.
 \end{equation}
\begin{definition}\label{D:tangent-currents} {\rm (\cite{DinhSibony18})}   \rm
Let $B$ be an  open subset of $V.$
A tangent current $T_\infty$ of $T$ along $B$ is a  current on
$\pi^{-1}(B)\subset \E$ such that there are a sequence $(\lambda_n ) \subset \C^*$ converging to $\infty$  and a collection of
admissible maps $\tau_\ell :\ U_\ell \to \U_\ell:=\tau_\ell(U_\ell)\subset \E $ for $\ell \in L,$ where $L$ is an index set, which  satisfy the following two properties:
\begin{enumerate}
\item[(i)]  $(U_\ell)_{\ell\in L}$ covers $B,$ that is,
$B \subset
\bigcup\limits_{\ell\in L} U_\ell ;$
\item  [(ii)]  the masses  of the  currents  $T_{\lambda_n,\ell} $ 
are uniformly bounded  on compact subsets of  $\pi^{-1}(\U_\ell \cap B );$
\item[(iii)] the  following limit exists
$$T_\infty := \lim\limits_{n\to\infty}  T_{\lambda_n,\ell}
\quad\text{on}\quad \pi^{-1}(\U_\ell \cap B )\quad\text{for all}\quad \ell \in  L.$$
Here, $ T_{\lambda_n,\ell}$ is  given  by \eqref{e:T_lambda} associated  to  the admissible map $\tau_\ell$ and  to $\lambda:=\lambda_n.$
\end{enumerate}
\end{definition}
We  record here  basic properties of tangent  currents.
\begin{theorem}\label{T:Dinh-Sibony-bis} {\rm  (Dinh-Sibony  \cite{DinhSibony18})}
Assume  that $X$ is K\"ahler and $\supp(T) \cap V$ is compact. Then for every positive  closed  $(p,p)$-current $T$  on $X,$
the following  assertions hold:
\begin{enumerate}
 \item The masses  of the  currents  $T_{\lambda,\tau_\ell} $ with $\lambda\in\C^*$  are uniformly bounded  on compact subsets of  $\pi^{-1}(\U_\ell \cap 0_\E ).$
 In particular, the cluster limits  of   $T_{\lambda,\tau_\ell} $ as $\lambda\to\infty$ always exist.

 \item   $T_{\lambda,\tau_\ell} -T_{\lambda,\tau_{\ell'}} $ tends weakly to $0$  as $\lambda\to\infty$ on the  overlap   $\pi^{-1}(\U_\ell \cap \U_{\ell'}\cap 0_\E ).$
\item   If  the limit (iii) of Definition \ref{D:tangent-currents} holds for a sequence $(\lambda_n),$ then it still holds for this  sequence  when we replace $(\tau_\ell)_{\ell\in L}$  by another  collection
of admissible maps. In other words, the tangent limits are independent of the  choice of admissible maps.
\item Every tangent current $T_\infty$ is positive closed $V$-conic of bidegree $(p,p).$
\end{enumerate}
\end{theorem}
It  is  interesting  to mention the following  improvement  where $X$ needs not to be K\"ahler.
\begin{theorem}\label{T:Vu} {\rm  (Vu \cite{Vu21a})} Assume that
 there is a Hermitian  metric $\hat\omega$ on $X$
 for which  $(\ddc\hat\omega^j)(x)=0$ for all  $x\in V$ for $1\leq  j\leq k-p-1.$ Then the conclusion of   Theorem \ref{T:Dinh-Sibony} still holds for every positive  closed  $(p,p)$-current $T$  on $X$
 such that  $\supp(T) \cap V$ is compact.
\end{theorem}

 %%%%%%%%%%%%%%%%%%%%%%%%%%%%%%%%%%%%%%%%%%%%%%%%%%%%%%%%%%%%%%%%%%%%%%%%%%%%%%%%%%%%%%%%%%%%%%%%%
 \subsection{Existence of tangent  currents  and the generalized  Lelong numbers}\label{SS:Existence}
 %%%%%%%%%%%%%%%%%%%%%%%%%%%%%%%%%%%%%%%%%%%%%%%%%%%%%%%%%%%%%%%%%%%%%%%%%%%%%%%%%%%%%%%%%%%%%%%%
 We recall from  \cite{Nguyen21} the following  result which  gives the existence of both tangent currents and   the generalized Lelong numbers with positive plurisubharmonic currents.
 \begin{theorem}\label{T:Nguyen} {\rm  (Nguy\^en \cite[Tangent Theorem I (Theorem 1.5)]{Nguyen21})}
 Let $X$ be a complex  manifold of dimension $k.$
Let $V\subset  X$ be   a K\"ahler submanifold  of dimension $l,$  and $\omega$ a K\"ahler form on $V,$
and $B\subset V$
a  relatively compact piecewise  $\Cc^2$-smooth open subset.
   Let $T$ be  a   positive plurisubharmonic   $(p,p)$-current  on a neighborhood of $\overline B$ in $X$ such that       $T =T^+-T^-$ on a  neighborhood of $\overline B$ in $X,$
 where $T^\pm\in \SH^{p;3,3} (B).$
  Then  the following  assertions  hold:
  \begin{enumerate}
  \item For every $\lowm\leq j\leq \upm,$  the following limit  exists and is  finite
  $$    \nu_j(T,B,\omega,h):=\lim\limits_{r\to 0+}\nu_j(T,B,r,\omega,\tau ,h)                              $$
   for  all strongly  admissible maps  $\tau$     for $B$ (see Definition \ref{D:Strongly-admissible-maps}) and for all  Hermitian  metrics  $h$ on $\E.$
 %  Moreover,  the mass indicator $\nu_j(T,V,r,\tau ,h)$  follows  the model of  \eqref{e:Lelong-number-point}
  % whereas the mass indicator $\kappa_j(T,V,r,\tau ,h)$  follows  the model of  \eqref{e:Lelong-number-point-bis}.

  \item  The following  equality holds
  $$\lim\limits_{r\to 0+}\kappa_j(T,B,r,\omega,\tau,h)=\nu_j(T,B,\omega,h)$$
  for all $\lowm\leq j\leq \upm$ with $j>l-p,$  and  for all strongly  admissible maps $\tau$  for $B$ and for all Hermitian  metrics $h$ on $\E.$
  \item   $\nu_{\upm}(T,B,\omega,h)$ is  nonnegative.
   \item
There  exist   tangent currents to $T$  along $B,$   and all tangent  currents $T_\infty$  are  positive plurisubharmonic   on $\pi^{-1}(B)\subset \E.$
Moreover,  $T_\infty$ are partially $V$-conic pluriharmonic on $\pi^{-1}(B)\subset \E$ in the  sense   that
the current   $T_\infty\wedge\pi^*(\omega^{(\lowm)})$ is $V$-conic pluriharmonic on $\pi^{-1}(B)\subset \E$ for every closed smooth $(\lowm,\lowm)$-form $\omega^{(\lowm)}$ on $B.$
  \end{enumerate}
 \end{theorem}

The main idea   in \cite{Nguyen21} for the  proof of Theorem \ref{T:Nguyen}   is a systematic use of some  new  Lelong--Jensen type formulas for holomorphic  vector bundles, see Theorem \ref{T:Lelong-Jensen} below  (which is \cite[Theorem 4.1]{Nguyen21}) for a particular form of these formulas.
 This allows  for  treating   currents  $T$ where  $\supp(T)\cap V$ is  noncompact in $V.$

\begin{remark}\rm
 Since the forms $\alpha$ and $\beta$ are in general not positive and the strongly admissible map $\tau$ is  in general not holomorphic,  the $\nu_j(T,B,\omega,h)$'s for $\lowm\leq j<\upm$  are in general  not nonnegative.
\end{remark}

\begin{remark}\label{R:Lelong-independence}\rm
When  $X$ is a compact K\"ahler manifold, the  work in \cite[Theorem 2.17]{Nguyen25} ensures that $    \nu_j(T,B,\omega,h)$ is totally intrinsic for $\lowm\leq j\leq \upm,$ that is  it is independent of  the choice  of  both  $\tau$ and $h.$ So  we will denote it simply by   $\nu_j(T,B,\omega).$
\end{remark}

 %%%%%%%%%%%%%%%%%%%%%%%%%%%%%%%%%%%%%%%%%%%%%%%%%%%%%%%%%%%%%%%%%%%%%%%%%%%%%%%%%%%%%%%%%
 %%%%%%%%%%%%%%%%%%%%%%%%%%%%%%%%%%%%%%%%%%%%%%%%%%%%%%%%%%%%%%%%%%%%%%%%%%%%%%%%%%%%%%%%%
 \section{Lelong-Jensen formulas for holomorphic vector bundles}\label{S:Lelong-Jensen}

In this  section we recall some basic  Lelong-Jensen formulas for holomorphic vector bundles which have been obtained by the second named author in \cite[Chapter~4]{Nguyen21}. These formulas will play a key role in the sequel.
 We keep the context and the notation introduced in Subsection \ref{SS:generalized-Lelong-numbers}.
Let $X$ be a complex  manifold of dimension $k,$
 $V\subset  X$    a submanifold  of dimension $l,$ and $B\subset V$ a  relatively compact piecewise  $\Cc^2$-smooth open subset.
Let  $V_0$ be  a relatively compact  open subset of $V$ such that  $\overline B\subset V_0.$ Let $\omega$ be a Hermitian form on $V.$
 Denote by $\pi:\ \E\to V$ the canonical projection.
Consider a Hermitian metric  $h=\|\cdot\|$  on the  vector bundle  $\E_{\pi^{-1}(V_0)}$  and    recall the function    $\varphi:\ \E_{\pi^{-1}(V_0)}\to \R^+$  defined by  \eqref{e:varphi-spec}.
 
 Let $B\subset  V$ be a domain and  $r>0.$   Consider the  tube  $\Tube (B,r)\subset \E$ defined by \eqref{e:tubular-nbh-0}. Its  boundary    $\partial \Tube (B,r)$ can be decomposed as the  disjoint union  of the {\it  vertical boundary}   $\partial_\ver\Tube(B,r)$ and
the  {\it horizontal  boundary}    $\partial_\hor\Tube(B,r)$, where
\begin{eqnarray*}
 \partial_\ver\Tube(B,r)&:=&  \left\lbrace y\in \E:\   \pi(y)\in \partial B\quad\text{and}\quad  \varphi(y)\leq r^2  \right\rbrace ,\\
 \partial_\hor\Tube(B,r)&:=&  \left\lbrace y\in \E:\   \pi(y)\in B\quad\text{and}\quad  \varphi(y)=r^2  \right\rbrace .
\end{eqnarray*}
Under the above assumption on $\varphi,$ we see that $\Tube(B,r)$ is a  manifold  with piecewise $\Cc^2$-smooth  boundary
for  every $r\in[r_0,\bfr].$  When  $\partial B=\varnothing,$  we have $\partial_\ver\Tube(B,r)=\varnothing.$

 Recall from  \eqref{e:alpha-beta-spec} the closed $(1,1)$-forms $\alpha$ and $\beta$ on $\E.$

 \begin{notation}
 \label{N:principal}\rm
  Let $S$ be  a current of bidegree $2p$  defined on $\Tube(B,\bfr)\subset \E.$
  We  denote by $S^\sharp$  or equivalently $(S)^\sharp$ its component of bidegree $(p,p).$
\end{notation}
We are in the position to state   the first  Lelong-Jensen  formulas   for  vector bundles.

\begin{theorem}\label{T:Lelong-Jensen}\cite[Theorem~4.1]{Nguyen21}
Let $r\in(0,\bfr]$ and   $B\Subset V$  a relatively compact  open set with piecewise $\Cc^2$-smooth boundary.
Let $S$ be a real current of dimension $2q$ on  a neighborhood of $\overline\Tube(B,r)$ such that $S$ and $\ddc S$ are of order  $0$
and  that  $S$ is of class $\Cc^1$ near $\partial_\ver \Tube( B, r).$  
Suppose that there is a sequence of $\Cc^2$-smooth forms $(S_n)_{n=1}^\infty$ of dimension $2q$, defined on  a neighborhood of $\overline\Tube(B,r)$ 
such  that
\begin{itemize}
 \item[(i)] 
$S_n$ converge to $S$  in the sense of quasi-positive currents   on a neighborhood of  $\overline\Tube(B,r)$ as $n$ tends to infinity (see Definition \ref{D:quasi-positivity});
\item [(ii)]  $\ddc S_n$ converge to $\ddc S$  in the sense of quasi-positive currents   on a neighborhood of  $\overline\Tube(B,r)$ as $n$ tends to infinity;
\item[(iii)] there is an  open neighborhood of $\partial_\ver\Tube(B,r)$  on which  $S_n$  converge to $S$  in  $\Cc^1$-norm.
\end{itemize}
Then,   for  all $r_1,r_2\in  (0,r]$ with  $r_1<r_2$  except for  a  countable set of   values,  we have that  
\begin{equation}\label{e:Lelong-Jensen}\begin{split}
 {1\over  r_2^{2q}} \int_{\Tube(B,r_2)} S\wedge \beta^q- {1\over  r_1^{2q}} \int_{\Tube(B,r_1)} S\wedge \beta^q
 = \lim\limits_{n\to\infty}\Vc(S_n,r_1,r_2)+   \int_{\Tube(B,r_1,r_2)} S\wedge \alpha^q\\
 +  \int_{r_1}^{r_2} \big( {1\over t^{2q}}-{1\over r_2^{2q}}  \big)2tdt\int_{\Tube(B,t)} \ddc S\wedge \beta^{q-1} 
 +  \big( {1\over r_1^{2q}}-{1\over r_2^{2q}}  \big) \int_{0}^{r_1}2tdt\int_{\Tube(B,t)} \ddc S\wedge \beta^{q-1}.
 \end{split}
\end{equation} 
Here the vertical boundary term  $\Vc(S_n,r_1,r_2)$  for a $\Cc^1$-smooth form $S_n$  is  given by the following formula,  where $S_n^\sharp$ denotes the component of bidimension $(q,q)$ of the current $S_n:$
\begin{equation}\label{e:vertical-boundary-term}
\begin{split}
 \Vc(S_n,r_1,r_2)&:=-\int_{r_1}^{r_2} \big( {1\over t^{2q}}-{1\over r_2^{2q}}  \big)2tdt\int_{\partial_\ver\Tube(B,t)} \dc S_n^\sharp\wedge \beta^{q-1} 
 \\ &\quad-  \big( {1\over r_1^{2q}}-{1\over r_2^{2q}}  \big) \int_{0}^{r_1}2tdt\int_{\partial_\ver\Tube(B,t)} \dc S_n^\sharp\wedge \beta^{q-1}\\
 &\quad +{1\over r_2^{2q}} \int_{\partial_\ver \Tube(B,r_2)}\dc\varphi\wedge S_n^\sharp\wedge \beta^{q-1} \\
 &\quad -{1\over r_1^{2q}} \int_{\partial_\ver \Tube(B,r_1)}\dc\varphi\wedge S_n^\sharp\wedge \beta^{q-1}\\
  &\quad -\int_{\partial_\ver \Tube(B,r_1,r_2)}\dc\log\varphi\wedge S_n^\sharp\wedge \alpha^{q-1}.
  \end{split}
\end{equation}
  \end{theorem}

Here is a version of   Theorem  \ref{T:Lelong-Jensen} for smooth  forms when the  minor radius $r_1$  becomes  infinitesimally small.
\begin{theorem}\label{T:Lelong-Jensen-smooth}\cite[Theorem~4.10]{Nguyen21}
Let $\bfr\in\R^+_*$  and let $S$ be a $\Cc^2$-smooth  form of dimension $2q$ on  a neighborhood of $\overline\Tube(B,\bfr).$
Suppose that $q\leq k-l.$
\begin{enumerate}
\item
Then,  for  all $0<r\leq\bfr,$
\begin{equation}\label{e:Lelong-Jensen-smooth}\begin{split}
& {1\over  r^{2q}} \int_{\Tube(B,r)} S\wedge \beta^q -\lim_{s\to 0+} {1\over  s^{2q}} \int_{\Tube(B,s)} S\wedge \beta^q
 =   \int_{\Tube(B,r)} S\wedge \alpha^q\\
 &+  \int_{0}^{r} \big( {1\over t^{2q}}-{1\over r^{2q}}  \big)2tdt\int_{\Tube(B,t)} \ddc S\wedge \beta^{q-1} 
 + \Vc(S,r).
 \end{split}
\end{equation} 
Here, the vertical boundary term  $\Vc(S,r)$ is  given by 
\begin{equation}\label{e:vertical-boundary-term-bis}
\begin{split}
 \Vc(S,r)&:=-\int_{0}^{r} \big( {1\over t^{2q}}-{1\over r^{2q}}  \big)2tdt\int_{\partial_\ver\Tube(B,t)} \dc S^\sharp\wedge \beta^{q-1} 
 -\int_{\partial_\ver \Tube(B,r)}\dc\log\varphi\wedge S^\sharp\wedge \alpha^{q-1}\\
 &+\big( {1\over r^{2q}} \int_{\partial_\ver \Tube(B,r)}\dc\varphi\wedge S^\sharp\wedge \beta^{q-1}-\lim_{s\to 0+} {1\over s^{2q}} \int_{\partial_\ver \Tube(B,s)}\dc\varphi\wedge S^\sharp\wedge \beta^{q-1}\big)
  .
  \end{split}
\end{equation}
\begin{itemize}
\item If   $q<k-l,$ then $\lim_{s\to 0+} {1\over  s^{2q}} \int_{\Tube(B,s)} S\wedge \beta^q=0.$
 \item If   $q=k-l$ and  $S(y)$ is a positive form  for all $y\in \overline B,$   then  the last  limit is nonnegative.
\end{itemize}

\item   Suppose  in addition that  $\supp(S) \cap \partial_\ver \Tube( B, \bfr)=\varnothing.$   
Then,  for  all $0<r<\bfr,$
\begin{eqnarray*}
 &&{1\over  r^{2q}} \int_{\Tube(B,r)} S\wedge \beta^q-\lim_{s\to 0+} {1\over  s^{2q}} \int_{\Tube(B,s)} S\wedge \beta^q\\
& =&\int_{\Tube(B,r)} S\wedge \alpha^q
 + \int_{0}^{r} \big( {1\over t^{2q}}-{1\over r^{2q}}  \big)2tdt\int_{\Tube(B,t)} \ddc S\wedge \beta^{q-1} 
 .
\end{eqnarray*}
\end{enumerate}
\end{theorem}

  we conclude the section with an asymptotic   Lelong--Jensen formula.

\begin{theorem}\label{T:vertical-boundary-terms}{\rm (\cite[Theorem~4.11]{Nguyen21})}
Let $\bfr\in\R^+_*$ and   $0\leq q\leq k-l.$ Let $S$ be a real current of dimension $2q$ on  a neighborhood of $\overline\Tube(B,\bfr)$ such that $S$ and $\ddc S$ are of order  $0.$
Suppose that there is a sequence of $\Cc^2$-smooth forms of dimension $2q$ $(S_n)_{n=1}^\infty$ defined on  a neighborhood of $\overline\Tube(B,\bfr)$
such  that
\begin{itemize}
 \item[(i)]
$S_n$ converge to $S$  in the sense of quasi-positive currents   on a neighborhood of  $\overline\Tube(B,\bfr)$ as $n$ tends to infinity (see Definition \ref{D:quasi-positivity});
\item [(ii)]  $\ddc S_n$ converge to $\ddc S$  in the sense of quasi-positive currents   on a neighborhood of  $\overline\Tube(B,\bfr)$ as $n$ tends to infinity;
\item[(iii)] there is an  open neighborhood of $\partial_\ver\Tube(B,\bfr)$  on which the $\Cc^1$-norms of  $S_n$  are uniformly bounded.
\end{itemize}
Then the following  assertions hold:
\begin{enumerate} \item  for  all $s,r\in  (0,\bfr]$ with  $s<r$  except for  a  countable set of   values,   formula \eqref{e:Lelong-Jensen} for $r_1:=s,$ $r_2:=r$
(resp.  formula  \eqref{e:Lelong-Jensen-smooth})
holds with
\begin{equation*}
 |\Vc(S,s,r)|\leq cr\qquad\big(\text{resp.}\qquad  |\Vc(S,r)|\leq  cr\quad\big).
\end{equation*}
\item  If $q<k-l,$ then $\big| \int\limits_{\Tube(B,r)} S\wedge \alpha^q\big|<cr.$ Here  $c$ is a constant  independent of $s,r.$
\end{enumerate}
\end{theorem}

%%%%%%%%%%%%%%%%%%%%%%%%%%%%%%%%%%%%%%%%%%%%%%%%%%%%%%%%%%%%%%%%%%%%%%%%%%%%%%%%%%%%%%%%%
%%%%%%%%%%%%%%%%%%%%%%%%%%%%%%%%%%%%%%%%%%%%%%%%%%%%%%%%%%%%%%%%%%%%%%%%%%%%%%%%%%%%%%%%

\section{A local criterion}\label{S:Local-Case}

The main result of this section (Theorem  \ref{T:Local-Crit}) provides  an effective  local  criterion ensuring  the uniqueness of the tangent currents. This criterion is one of the main ingredients in the proof of  the Main Theorems.

\subsection{The local settings and the main result}\label{SS:Local-settings}

 We use the standard coordinates $(z,w)\in\C^{k-l}\times\C^l=\C^k.$
Consider  an open set  $U\subset\C^k$ of  the form $U=U'\times U'',$ where $U'$ (resp. $U'')$ is an  open neighborhood of $0'$ in $\C^{k-l}$ (resp. of  $0''$ in $\C^l$),
and let $V:=\{(z,w)\in U:\ z=0\}\simeq U''.$

Let $T$ be a $(p,p)$-current of order $0$  defined on  $U.$  Let $B=B_w\Subset U''$ be a domain with piecewise $\Cc^2$-smooth boundary and $\bfr>0$  such that  $\{ (z,w)\in U'\times U'':\ \|z\|<\bfr\}\times B\Subset U.$
Consider  the trivial  vector bundle $\pi:\ \E \to  U''$ with  $\E\simeq  \C^{k-l}\times U''$ endowed with the canonical Euclidean  metric $h$ on fibers. For $\lambda\in\C^*,$  let $a_\lambda:\ \E\to \E$ be the multiplication by  $\lambda$
on fibers, that is, 
$a_\lambda(z,w):=(\lambda z,w)$ for $(z,w)\in \E.$
The admissible map $\tau$ in this setting is simply the identity $\id.$

Consider the positive closed $(1,1)$-forms
\begin{equation}\label{e:alpha-beta-Upsilon-local}\beta=\omega_z:=\ddc \|z\|^2\quad\text{and}\quad  \pi^*\omega=\omega_w:=\ddc\|w\|^2\quad\text{and}\quad \alpha:=\ddc \log\|z\|^2.
\end{equation}
Let $\lowm\leq j\leq \upm.$ For  $0<r<\bfr,$ consider the quantity 
\begin{equation}\label{e:Lelong-numbers-local}
 \nu_j(T,B,r):=  {1\over r^{2(k-p-j)}}\int_{\|z\|<r,\ w\in B} T\wedge \pi^*\omega^j \wedge \beta^{k-p-j}.
\end{equation}
 For  $0<s<r\leq \bfr,$   consider 
\begin{equation}\label{e:Lelong-corona-numbers-local}
 \kappa_j(T,B,s,r):=   \int_{s<\|z\|<r,\ w\in B}  T\wedge \pi^*\omega^j \wedge \alpha^{k-p-j}. 
\end{equation} 
Let $0<r\leq \bfr.$   Consider
\begin{equation}\label{e:Lelong-log-bullet-numbers-local}
 \kappa^\bullet_j(T,B,r):= \limsup\limits_{s\to0+}   \kappa_j(T,B,s,r). 
\end{equation} 
We  also consider
\begin{equation}\label{e:Lelong-log-numbers-local}
 \kappa_j(T,B,r):=  \int_{\|z\|<r,\ w\in B}  T\wedge \pi^*\omega^j \wedge \alpha^{k-p-j},  
\end{equation}
provided that the right hand  side makes sense.

For $0\leq p\leq k, $ set
\[
\upm^+:= \min(l,k-p-1)\qquad\text{and}\qquad
\lowm^+:=\max(0,l-p-1).
\]
In other words,  $\upm^+$ and $\lowm^+$ are the analogue of $\upm$ and $\lowm$ with respect to the degree $p+1$ in place of the degree $p.$  Consequently, we use  $\upm^+$ and $\lowm^+$ for the $(p+1,p+1)$-current $\ddc T$ in the same way as we did
for the  $(p,p)$-current $T.$

Let $T$ be $(p,p)$-current on $U$  such that  $\ddc T$ is a current of order $0.$
For  $\lowm^+\leqslant j\leqslant \upm^+$ and  for   $0<s<r<{\bf r}$  define
\[
\nu_j(\ddc T,B,r):={1\over r^{2(k-p-j-1)}}\int_{\|z\|<r,\ w\in B} \ddc T\wedge \pi^*\omega^j \wedge \beta^{k-p-j-1};
\]
\[
\kappa_j(\ddc T,B,s,r):=   \int_{s<\|z\|<r,\ w\in B}  \ddc T\wedge \pi^*\omega^j \wedge \alpha^{k-p-j-1};
\]
\[
\kappa^\bullet_j(\ddc T,B,r):= \limsup\limits_{s\to0+}   \kappa_j(\ddc T,B,s,r);
\]
\[
\kappa_j(\ddc T,B,r):=  \int_{\|z\|<r,\ w\in B}  \ddc T\wedge \pi^*\omega^j \wedge \alpha^{k-p-j-1}.
\]

We are in the position to state   the main result of this  section.

\begin{theorem}\label{T:Local-Crit} Let $T$ be a positive plurisubharmonic $(p,p)$-current on an open neighborhood $U=U'\times U''$ of $0=(0',0'')$ in $\C_z^{k-l}\times \C_w^l.$ Let $B=B_w\Subset U''$ be a domain with piecewise $\Cc^2$-smooth boundary and $\bfr>0$  such that  $\{\|z\|<\bfr\}\times B\Subset U.$ Suppose  that $T=T^+-T^-$ with $T^\pm\in\SH^{p;3}(B)$ and   that the following three conditions  are fulfilled:
\begin{enumerate}
\item
\[\limsup\limits_{r\to 0+}\nu_j(T,B,r) <\infty \qquad\text{for}\qquad \lowm\leq j\leq \upm;
\]
 \item
\[
\int_0^{{\bf r}}{\kappa^\bullet_j(T,B,r)\over r}dr<\infty\qquad\text{for}\qquad \lowm\leq j\leq \upm;
\]
\item
\[
\int_0^{{\bf r}}{\kappa^\bullet_j(\ddc T,B,r)\over r}dr<\infty\qquad\text{for}\qquad \lowm^+\leqslant j\leqslant \upm^+.
\]
\end{enumerate}
Then $T$ admits a unique tangent current along $B.$
\end{theorem}

\subsection{Hawari-Hbil-Ghiloufi criteria  on the uniqueness of  tangent  currents}\label{SS:HHG}
Hawari-Hbil-Ghiloufi obtain in \cite[Theorems 2 and 3]{HawariHbilGhiloufi}
some  sufficient conditions for the  uniqueness of  tangent  currents for positive plurisubharmonic currents (resp. positive plurisuperharmonic currents)
in the context of  Alessandrini-Bassanelli's theorem \cite[Theorem I and Definition 2.2]{AlessandriniBassanelli96}.
It is natural  to  compare  their criteria with ours.

Recall that a current $T$ on a complex  manifold is  said to be {\it  positive plurisuperharmonic} if  both $T$ and $-\ddc T$ are positive.
For simplicity we will only state here
their criterion for  positive plurisubharmonic currents. We keep the notation introduced in Subsection \ref{SS:Local-settings}.
\begin{theorem}\label{T:HHG} {\rm (See \cite[Theorems 2 and 3]{HawariHbilGhiloufi}})
  Let $0\leq p<k-l$ and
  let $T$  be    a positive plurisubharmonic $(p,p)$-current on an open  neighborhood $\Omega=U'\times U''$ of $0=(0',0'')$ in $\C^{k-l}\times \C^l.$
  For $0\leq j\leq \upm,$  consider the  positive  current on $U':$
$$
 T_j(z):=\int_{U''} T(z,w)\wedge \omega^{l-j}_w,\qquad z\in U'.$$
Suppose  that either:

 (i) for all $j$, the currents $T_j$ are  positive plurisubharmonic and that
$$
\int_0^{r_0}{|\nu(T_j,0',r)-\nu(T_j,0')|\over r}dr<\infty\qquad \text{for some $r_0>0;$}
$$

or

(ii) $T$ is closed, and for all $j$  the currents $T_j$ are closed and that
$$
\int_0^{r_0}{\sqrt{\nu(T_j,0',r)-\nu(T_j,r/2)}\over r}dr<\infty\qquad \text{for some $r_0>0.$}
$$
Then $T$ admits a unique tangent current  along $U''.$
\end{theorem}

However, even  in the simple  case where $U'$ and $U''$ are  the unit balls, there seems no known effective sufficient condition on a positive plurisubharmonic (resp. positive closed) $(p,p)$-current $T$ on $U'\times U''$ ensuring  that   all $T_j$ are plurisubharmonic (resp. closed). On the other hand,  the condition (1)-(2)-(3) in our Theorem \ref{T:Local-Crit} only requires  a growth control  of  the mass of $T$ and $\ddc T,$ and hence they are more likely  to be patched together in order to obtain a global uniqueness theorem as in  Section \ref{S:General}.

 \subsection{Proof of  Theorem \ref{T:Local-Crit}}  \label{SS:Thm-Local-Crit}

Recall  the analysis in local coordinates introduced in  \cite[Section 5.2]{Nguyen21}. Let $\pi_\FS:\ \C^{k-l}\setminus \{0\}\to  \P^{k-l-1},$  $z\mapsto  \pi_\FS(z):=[z]$   be the canonical projection, and
let $\omega_\FS$ be the  Fubini-Study  form  on  $\P^{k-l-1}.$  So
\begin{equation}\label{e:FS}
\alpha=\ddc (\log{\|z\|^2})=\pi^*_\FS  (\omega_\FS([z]))\qquad\text{for}\qquad  z\in\C^{k-l}\setminus \{0\}.
\end{equation}
We place ourselves on  an open set $U$ of $\C^{k-l}$ defined by $z_{k-l}\not=0.$
We may assume without loss of generality that on $U$ there holds
\begin{equation}\label{e:max-coordinate} 2|z_{k-l}| > \max\limits_{1\leq j\leq k-l}|z_j|.
\end{equation}
and use the ``projective'' coordinates
\begin{equation}\label{e:homogeneous-coordinates}
\zeta_1:={z_1\over z_{k-l}},
\quad \ldots,
\quad \zeta_{k-l-1}:={z_{k-l-1}\over z_{k-l}},
\quad \zeta_{k-l}=z_{k-l}.
\end{equation}
Therefore,  the coordinates  $\zeta=(\zeta_1,\ldots,\zeta_{k-l})=(\zeta',\zeta_{k-l})$ vary in  an open set $ \widetilde U\subset \C^{k-l}$ which  depends only on $U.$  With these new coordinates, the form $\omega_\FS([z])$  can be  rewritten as
\begin{equation}\label{e:FS-zeta} \omega_\FS([z])= \ddc \log{ (1+|\zeta_1|^2+\cdots+|\zeta_{k-l-1}|^2)},
\end{equation}
and a direct computation shows that on $U$
\begin{equation}\label{e:beta'-zeta'}
\alpha=\omega_\FS([z])\geqslant c\frac{1}{(1+\|\zeta'\|^2)^2}\beta'(\zeta')\geqslant\frac{c}{4}\beta'(\zeta'),
\end{equation}
where $\beta'(\zeta'):=\ddc \|\zeta'\|^2=\ddc (|\zeta_1|^2+\cdots+|\zeta_{k-l-1}|^2)$ and $c>0$ is a universal constant depending only on the dimension $k-l.$

Let $S$ be  a differential form (resp.  a  current)   defined on $\Tube(B,r)\subset \E$
for some $0<r\leq\bfr.$
So we can write in a local representation of $S$ in coordinates $y=(z,w)\in\C^{k-l}\times\C^l: $
\begin{equation}\label{e:S_IJKL} S=\sum_{M=(I,J;K,L)} S_Mdz_I\wedge d\bar z_J\wedge dw_K\wedge d\bar w_L,
\end{equation}
where the $S_M=S_{I,J;K,L}(z,w)$  are  the component  functions  (resp.  component  distributions), and the sum is taken over   $M=( I,J;K,L)$ with $I,J\subset\{1,\ldots,k-l\}$ and $K,L\subset \{1,\ldots,l\}.$

Let $\lambda\in\C^*$ and set $t:=\lambda^{-1}.$ So in the coordinates $(\zeta',\zeta_{k-l},w),$ the
 dilation  $A_t$   has  the form
 $$
 A_t:\qquad  (\zeta',\zeta_{k-l},w)\mapsto  (\zeta',t \zeta_{k-l},w).
 $$
 So 
 the coefficients of $(A_\lambda)_*T= (A_t)^*T$ are given  by
 \begin{equation}\label{e:coeff-A-lambda_T}
  T_{I,J;K,L}^t (\zeta',\zeta_{k-l},w)=\begin{cases} T_{I,J;K,L} (\zeta', t\zeta_{k-l},w), & \text{if}\  k-l\not\in I,\ k-l\not\in J;\\
  t T_{I,J;K,L} (\zeta', t\zeta_{k-l},w), & \text{if}\  k-l\in I,\ k-l\not\in J;\\
       \bar t T_{I,J;K,L} (\zeta', t\zeta_{k-l},w), & \text{if}\  k-l\not\in I,\ k-l\in J;\\
        |t|^2 T_{I,J;K,L} (\zeta', t\zeta_{k-l},w), & \text{if}\  k-l\in I,\ k-l \in J.
                       \end{cases}
 \end{equation}

Consider the functions $\widetilde\kappa_T,\ \kappa_T^\bullet, \widetilde\kappa_{\ddc T},\ \kappa_{\ddc T}^\bullet:\ (0,\bfr]\to \R^+$ given by
\begin{equation}\label{e:two-kappa}
\aligned
\widetilde \kappa_T(r)&:=\sum_{j=\lowm}^\upm\kappa_j(T,B,r/2,r),
&
\widetilde\kappa_{\ddc T}(r)&:=\sum_{j=\lowm^+}^{\upm^+}\kappa_j(\ddc T,B,r/2,r);\\
\kappa_T^\bullet(r)&:=\sum_{j=\lowm}^\upm\kappa^\bullet_j(T,B,r),
&\kappa_{\ddc T}^\bullet(r)&:=\sum_{j=\lowm^+}^{\upm^+}\kappa^\bullet_j(\ddc T,B,r).
\endaligned
\end{equation}

Recall from \cite[Theorem~3.6~and~Theorem~3.7]{Nguyen21} that  $\widetilde\kappa_T(r)$, $\kappa^\bullet_T(r)$, $\widetilde\kappa_{\ddc T}(r)$, $\kappa^\bullet_{\ddc T}(r)\to 0$ as $r\to 0.$

The next lemma allows to bound the coefficients in \eqref{e:coeff-A-lambda_T} by the functions in \eqref{e:two-kappa}. This lemma holds for all positive current $T$.

\begin{lemma}\label{L:coeff-Tt}
Let $U$ be an open neighborhood of the given point $z^0$ defined by the inequalities $|z_n|>1/2$ and $|z|<1$.
Then there exist constants $c_1, c_2, c_3\geq 0$ such that for $|t|\leq {\bf r}$,we have
\begin{equation*}
	\int_U |T^t_{I,J;K,L}|\leq\left\{
	\begin{array}{lcl}
		c_1, & &  \text{if}\  k-l\not\in I\ \text{and}\ k-l\not\in J;\\
		c_2\ \widetilde\kappa_T(|t|), & &  \text{if}\  k-l\in I\ \text{and}\ k-l\in J;\\
		c_3 \sqrt{\widetilde\kappa_T(|t|)},  & & \text{if}\  k-l\in I\ \text{or}\ k-l\in J.
			\end{array}\right.
\end{equation*}
\end{lemma}

\proof
We will prove   that there is  a constant depending only on $T$ such that
$\int_U|T_{I,J;K,L}^t|\leq c$ for all multi-indices $I,J\subset \{1,\ldots, k-l\}$ and $K,L\subset \{1,\ldots,l\}$
 with $|I|+|K|=|J|+|L|=p.$
By Proposition \ref{P:Demailly}, the  above inequality is  reduced to showing that
$\int_U T_{I,I;K,K}^t\leq c$ for all multi-indices $I\subset \{1,\ldots, k-l\}$ and $K\subset \{1,\ldots,l\}.$
Next, we  have
\[
\aligned
\int_U \sum_{I,K} T^t_{I,I;K,K}
&\lesssim
 \int_U (A_t)^* T\wedge (\omega+\beta)^{k-p}
\\
&\lesssim
 \int_U (A_t)^* T\wedge (\omega+\alpha)^{k-p}
\\
&\lesssim
 \int_{U} (A_t)^* T\wedge \omega^j\wedge \alpha^{k-p-j}
\\
&\lesssim
 \sum_{j=\lowm}^\upm  \lim\limits_{t\to 0+}\nu_j(T,B,t)
<\infty,
\endaligned
\]
where the last inequality  follows from   the first assumption of Theorem \ref{T:Local-Crit}.

To prove the second estimate, we recall \eqref{e:beta'-zeta'} that on $U$ there holds
\[
\alpha\gtrsim \beta'=\ddc \|\zeta'\|^2.
\]
Hence
\[
\aligned
\int_U \sum_{I\ni k-l} T^t_{I,I;K,K}
&\lesssim
 \int_U (A_t)^* T\wedge (\omega+\beta')^{k-p}
\\
&\lesssim
 \int_U (A_t)^* T\wedge (\omega+\alpha)^{k-p}
\\
&\lesssim
 \int_{\Tube(B,1/2,1)} (A_t)^* T\wedge (\omega+\alpha)^{k-p}
\\
&\lesssim
 \sum_{j=\lowm}^\upm\kappa_j\big((A_t)^* T,B,1/2,1\big)
\approx  \ \widetilde \kappa_T(|t|).
\endaligned
\]
Applying  Proposition  \ref{P:Demailly} yields that
 $ \int_{\widetilde U}|T_{I,J;K,L}^t|< c_2 \widetilde\kappa_T(|t|)$ if $  k-l\in I $ and $k-l\in J.$
 
It remains to treat the case where $ k-l\in I$ and $  k-l\not\in J.$
 Choose $\lambda_1=\ldots=\lambda_{k-l-1}=1$ and $\lambda_{k-l+1}=\ldots=\lambda_k=1.$
 
Applying  Proposition  \ref{P:Demailly} yields that
\begin{equation*}
\aligned
\lambda_{k-l}  \int_{\widetilde U}|T_{I,J;K,L}^t|
&\leqslant
  \int_{\widetilde U\setminus V}  \sum_{M=(I,I;K,K):\ k-l\not\in I}|T_{M}^t|
 +\lambda_{k-l}^2\int_{\widetilde U}  \sum_{M=(I,I;K,K):\ k-l\in I}|T_{M}^t|\\
&\leqslant
c_1+c_2|\lambda_{k-l}|^2 \widetilde\kappa_T(|t|).
 \endaligned
\end{equation*}
The desired  last estimate follows by choosing $\lambda_{k-l}:=1/\sqrt{\widetilde\kappa_T(|t|)}.$
\endproof

Having obtained good local estimates in hands, we employ the limiting argument of Blel-Demailly-Mouzali \cite{BlelDemaillyMouzali} in order to get the 
desired convergence of $(A_\lambda)_*T$ as $\lambda$ tends to infinity.

More  specifically,  we prove that  $T^t_{I,J;K,L}$ converges weakly on $U$ as $t$ tends to $0.$
By Lemma \ref{L:coeff-Tt}, the coefficient $T^t_{I,J;K,L}$ tends to $0$ in mass when either $I$ or  $J$ contains $k-l.$
It remains  to show that  $T^t_{I,J;K,L}$ converges weakly   when neither $I$ nor  $J$ contains $k-l.$
 
 Let $\phi$ be  a smooth function compactly supported in $\E|_B.$  Let  $I,J$ be multi-indices such that $k-l\not\in I,$ $k-l\not\in J.$
 Consider  the  function
  \begin{equation}\label{e:f_I,J;K,L}
  \begin{split}
   f_{I,J;K,L}(t)&:=\int_{\widetilde U} T^t_{I,J;K,L}(\zeta,w)\phi(\zeta,w)d\Leb(\zeta,w)\\
   &=\int_U T_{I,J;K,L}(\zeta',t\zeta_{k-l},w)\phi(\zeta,w)d\Leb(\zeta,w).
  \end{split}
  \end{equation}
The  functions $f_{I,J;K,L}$'s   are of $\Cc^\infty$ class on the  punctured  disc  $\{t\in\C:  0<|t|<1\}$ and is  bounded in a  neighborhood of $0.$
The  problem  is to check if    $f_{I,J;K,L}(t)$  admits a limit    when  $|t|$ tends to $0.$   To this  end  we  estimate  the  derivatives
${\partial^2 f_{I,J;K,L}\over \partial t\partial \bar t}$ in a neighborhood of $0.$ The following lemma holds for all positive plurisubharmonic current $T$.
\begin{lemma}\label{L:f_I,J;K,L}
 There is a constant $c>0$ such that for   $0<|t|\leq \bfr,$  and for 
 $I,J\subset\{1,\ldots,k-l\}$ and $K,L\subset \{1,\ldots,l\}$   satisfying $k-l\not\in I$ and $k-l\not\in J,$  it holds that
 \begin{equation*}
\big| {\partial^2  f_{I,J;K,L} \over
\partial t \partial\bar  t}\big|\leq c \left(\frac{\widetilde\kappa_{\ddc T}(|t|)}{|t|^2}+\frac{\widetilde\kappa_T(|t|)}{|t|^2}+\frac{\sqrt{\widetilde\kappa_T(|t|)}}{|t|}\right)
 \end{equation*}
\end{lemma}
\proof Consider the function $\psi:\ U\to\C$  defined by $\psi(\zeta,w)=|\zeta_{k-l}|^2\phi(\zeta,w),$ $(\zeta,w)\in U.$
By a differentiation under the integral sign we get that
\begin{equation}\label{e:deri_f_I,J;K,L_prem}
\frac{\partial^2 f_{I,J;K,L}}{\partial t\partial \bar{t}}
=\int_U \frac{\partial^2 T_{I,J;K,L}}{\partial \zeta_{k-l}\partial \overline{\zeta}_{k-l}}(\zeta',t\zeta_{k-l},w)\,\psi(\zeta,w)\,d\Leb(\zeta,w).
\end{equation}

 In what follows  we  adopt the  following notation
 \begin{eqnarray*}
  I(q)&:=& (I\setminus \{i_{q}\})\cup\{k-l\}\qquad \text{for}\quad I=(i_1,\ldots,i_{|I|});\\
 J(q)&:=& (J\setminus \{j_{q}\})\cup\{k-l\}\qquad \text{for}\quad J=(j_1,\ldots,j_{|J|});\\
 K(q)&:=& K\setminus \{k_{q}\}\qquad\text{for}\qquad  K=(k_1,\ldots,k_{|K|});\\
  L(q)&:=& L\setminus \{l_{q}\}\qquad\text{for}\qquad  L=(l_1,\ldots,l_{|L|}).
  \end{eqnarray*}
Moreover, we  write  $\widehat I:= I\cup\{k-l\}$ for  $k-l\not\in I,$
and $\widehat J:= J\cup\{k-l\}$ for  $k-l\not\in J.$
 The coefficient of $d\zeta_{I\cup\{k-l\}} \wedge d\bar \zeta_{J\cup\{k-l\}}\wedge dw_K\wedge d\bar w_L$ in $\partial\bar\partial  T$ is  given by
\[
\aligned
\partial\bar\partial  T_{I\cup\{k-l\},J\cup\{k-l\};K,L}
=&\pm
\frac{\partial^2 T_{I,J;K,L}}{\partial \zeta_{k-l}\partial\overline{\zeta_{k-l}}}\\
&+\sum\limits_{q=1}^{|I|} \pm \frac{\partial^2  T_{I(q),J;K,L}}{ \partial \zeta_{i_q}\partial\overline{\zeta_{k-l}} }
+\sum\limits_{q=1}^{|J|}  \pm \frac{\partial^2  T_{I,J(q);K,L}}{ \partial \zeta_{k-l}\partial\overline{\zeta_{j_q}}}\\
&+\sum\limits_{q=1}^{|K|} \pm \frac{\partial^2  T_{\widehat I,J;K(q),L}}{ \partial w_{k_q}\partial\overline{\zeta_{k-l}} }
+\sum\limits_{q=1}^{|L|}  \pm \frac{\partial^2  T_{I,\widehat J;K,L(q)}}{ \partial \zeta_{k-l}\partial\overline{w_{l_q}}}\\
&+\sum\limits_{q=1}^{|I|}\sum\limits_{q'=1}^{|J|}  \pm \frac{\partial^2  T_{ I(q),J(q');K,L}}{ \partial \zeta_{i_q}\partial\overline{\zeta_{j_q'}}}
+\sum\limits_{q=1}^{|I|}\sum\limits_{q'=1}^{|L|}  \pm \frac{\partial^2  T_{ I(q),\widehat J;K,L(q')}}{ \partial \zeta_{i_q}\partial\overline{w_{l_q'}}}\\
&+\sum\limits_{q=1}^{|K|}\sum\limits_{q'=1}^{|J|}  \pm \frac{\partial^2  T_{ \widehat I,J(q');K(q),L}}{ \partial w_{k_q}\partial\overline{\zeta_{j_q'}}}
+\sum\limits_{q=1}^{|K|}\sum\limits_{q'=1}^{|L|}  \pm \frac{\partial^2  T_{ \widehat I,\widehat J;K(q),L(q')}}{ \partial w_{k_q}\partial\overline{w_{l_q'}}}
\endaligned
\]
Moreover, for all $q,q'$ in the sum, we have
\[
\aligned
T_{I(q),J;K,L}(\zeta',t\zeta_{k-l},w)&= t^{-1}T^t_{I(q),J;K,L}(\zeta,w);
&
T_{I,J(q);K,L}(\zeta',t\zeta_{k-l},w)&= \bar t^{-1}T^t_{I,J(q);K,L}(\zeta,w);\\
T_{\widehat I,J;K(q),L}(\zeta',t\zeta_{k-l},w)&= t^{-1}T^t_{\widehat I,J;K(q),L}(\zeta,w);
&
T_{I,\widehat J;K,L(q)}(\zeta',t\zeta_{k-l},w)&= \bar t^{-1}T^t_{I,\widehat J;K,L(q)}(\zeta,w);
\endaligned
\]
and
\[
\aligned
T_{I(q),J(q');K,L}(\zeta',t\zeta_{k-l},w)&=|t|^{-2}T^t_{I(q),J(q');K,L}(\zeta,w);\\
T_{I(q),\widehat J;K,L(q')}(\zeta',t\zeta_{k-l},w)&= |t|^{-2}T^t_{I(q),\widehat J;K,L(q')}(\zeta,w);\\
T_{\widehat I,J(q');K(q),L}(\zeta',t\zeta_{k-l},w)&= |t|^{-2}T^t_{\widehat I,J(q');K(q),L}(\zeta,w);\\
T_{\widehat I,\widehat J;K(q),L(q')}(\zeta',t\zeta_{k-l},w)&=  |t|^{-2}T^t_{\widehat I,\widehat J;K(q),L(q')}(\zeta,w);\\
\ddc T_{\widehat I\widehat J
;K,L}(\zeta',t\zeta_{k-l},w)&=  |t|^{-2} \ddc T^t_{\widehat I,\widehat J
;K,L}(\zeta,w);\\
\endaligned
\]
Inserting this into \eqref{e:deri_f_I,J;K,L_prem} and performing an integration by parts, we obtain that
\begin{equation}\label{e:Hess_f_I,J;K,L}
\aligned
\frac{\partial^2  f_{I,J;K,L}}{\partial t\partial \bar t}
=
&
\pm\frac{2\pi i}{|t|^2}\int_U \ddc T^t_{I\cup\{k-l\},J\cup\{k-l\};K,L}(\zeta,w)\  \psi(\zeta,w)\,d\Leb(\zeta,w)
\\
&+
\frac{1}{t}\sum\limits_{q=1}^{|I|}\pm  \int_U T^t_{I(q),J;K,L}(\zeta,w) \frac{\partial^2   \psi(\zeta,w)}{ \partial \zeta_{i_q}\partial\overline{\zeta_{k-l}} }\,d\Leb(\zeta,w)
\\
&+
\frac{1}{\bar t}\sum\limits_{q=1}^{|J|}\pm  \int_U T^t_{I,J(q);K,L}(\zeta,w) \frac{\partial^2  \psi(\zeta,w)}{ \partial \zeta_{k-l}\partial\overline{\zeta_{j_q}} }\,d\Leb(\zeta,w)
\\
&+
\frac{1}{t}\sum\limits_{q=1}^{|K|}\pm  \int_U T^t_{\widehat I,J;K(q),L}(\zeta,w) \frac{\partial^2   \psi(\zeta,w)}{ \partial w_{k_q}\partial\overline{\zeta_{k-l}} }\,d\Leb(\zeta,w)
\\
&+
\frac{1}{\bar t}\sum\limits_{q=1}^{|L|}\pm  \int_U T^t_{I,\widehat J;K,L(q)}(\zeta,w) \frac{\partial^2   \psi(\zeta,w)}{ \partial \zeta_{k-l}\partial\overline{w_{l_q}} }\,d\Leb(\zeta,w)
\\
&+
\frac{1}{|t|^2}\sum\limits_{q=1}^{|I|}\sum\limits_{q'=1}^{|J|}\pm  \int_U T^t_{I(q),J(q');K,L}(\zeta,w) \frac{\partial^2  \psi(\zeta,w)}{ \partial \zeta_{k-l}\partial\overline{\zeta_{k-l}} }\,d\Leb(\zeta,w)
\\
&+
\frac{1}{|t|^2}\sum\limits_{q=1}^{|I|}\sum\limits_{q'=1}^{|L|}\pm  \int_U T^t_{I(q),\widehat J;K,L(q')}(\zeta,w) \frac{\partial^2  \psi(\zeta,w)}{ \partial \zeta_{k-l}\partial\overline{w_{l_q'}} }\,d\Leb(\zeta,w)
\\
&+
\frac{1}{|t|^2}\sum\limits_{q=1}^{|K|}\sum\limits_{q'=1}^{|J|}\pm  \int_U T^t_{\widehat I,J(q');K(q),L}(\zeta,w) \frac{\partial^2  \psi(\zeta,w)}{ \partial w_{k_q}\partial\overline{\zeta_{k-l}} }\,d\Leb(\zeta,w)
\\
&+
\frac{1}{|t|^2}\sum\limits_{q=1}^{|K|}\sum\limits_{q'=1}^{|L|}\pm  \int_U T^t_{\widehat I,\widehat J;K(q),L(q')}(\zeta,w) \frac{\partial^2  \psi(\zeta,w)}{ \partial w_{k_q}\partial\overline{w_{l_q'}} }\,d\Leb(\zeta,w).
\endaligned
 \end{equation}
 Note that the  function $\psi(\zeta,w)$ and  its derivatives  are bounded on $U.$
Applying Lemma \ref{L:coeff-Tt} to the equality \eqref{e:Hess_f_I,J;K,L}, there is some $c>0$ independent of $t$ such that
\[
\big| {\partial^2  f_{I,J;K,L} \over
\partial t \partial\bar  t}\big|\leq c \left(\frac{\widetilde \kappa_{\ddc T}(|t|)}{|t|^2}+\frac{\widetilde\kappa_T(|t|)}{|t|^2}+\frac{\sqrt{\widetilde\kappa_T(|t|)}}{|t|}\right)
\qedhere
\]

Recall from Blel-Demailly-Mouzali \cite{BlelDemaillyMouzali} the  following key lemma on the convergence.

 \begin{lemma}\label{L:BDM-Hess}  {\rm  \cite[Lemma 3.6]{BlelDemaillyMouzali}}
 Let $f$ be a  complex-valued  function of class $\Cc^2$ defined on  the punctured disc  $\{t\in\C: 0<|t|<\bfr\}.$
 Assume that there exists a  measurable function $u:\ (0,\bfr]\to \R^+$  such that
  \begin{equation*}
   |\Delta f(t)|\leq u(|t|)\qquad\text{and}\qquad  \int_0^\bfr s|\log{s}| u(s)ds<\infty,
  \end{equation*}
where $\Delta$ is  the Laplacian operator in $\C.$
Then $f(t)$ admits a limit as $\C\ni t\to 0.$
 \end{lemma}
 
\proof[End of the proof of Theorem~\ref{T:Local-Crit}] It suffices to show that
\[
\int_0^\bfr s|\log{s}| \left(\frac{\widetilde\kappa_{\ddc T}(s)}{s^2}+\frac{\widetilde\kappa_T(s)}{s^2}+\frac{\sqrt{\widetilde\kappa_T(s)}}{s}\right)
ds<\infty.
\]

Observe that
 \begin{equation}\label{tech-kappa-bullet}
  \int_0^\bfr  {\kappa_T^\bullet(s)\over s}ds=  \int_0^\bfr  {\sum_{n=0}^\infty  \widetilde\kappa_T(2^{-n}s)\over s}ds
  =\sum_{n=0}^\infty \int_0^{2^{-n} \bfr} {\widetilde\kappa_T(s)\over s} ds =
  \int_0^{ \bfr}\left\lbrack  {\log {(2\bfr/s)}\over \log 2} \right\rbrack {\widetilde\kappa_T(s)\over s} ds,
 \end{equation}
where  $[t]$ denotes the  integer part of $t\in\R.$ Since the  first  integral is  finite by  assumption (2),  we  infer that
\begin{equation*}
 \int_0^{ \bfr}{  |\log{ s}| \widetilde\kappa_T(s)\over s} ds<\infty.
 \end{equation*}
 Similarly,  we  infer from assumption (3) that
\begin{equation*}
 \int_0^{ \bfr}{  |\log{ s}| \widetilde\kappa_{\ddc T}(s)\over s} ds<\infty.
 \end{equation*}
Since $\int_{0}^{\bfr} s |\log s|\ ds<+\infty$ it follows from Cauchy-Schwarz inequality  that
\[
\int_{0}^{\bfr} s |\log s| \frac{\sqrt{\widetilde\kappa_T(s)}}{s}\ ds
\leqslant
\frac{1}{2}\int_{0}^{\bfr} s |\log s| \left(1+\frac{\widetilde\kappa_T(s)}{s^2}\right)\ ds<+\infty.
\]
 This completes the proof of the theorem.
 \endproof

\begin{remark}\rm  \label{R:square-root-bis}
We explain  the observation  made  in Remark \ref{R:square-root}. Namely,
analogous  versions  of Theorem \ref{T:CL-1} and \ref{T:CL-2}   with  condition  (a)   does  not exist  for the  general class of positive plurisubharmonic currents.

 Recall from Blel-Demailly-Mouzali \cite[Lemma 3.5]{BlelDemaillyMouzali} the  following    lemma.

 \begin{lemma}\label{L:BDM-deriv}
 Let $f$ be a  complex-valued  function of class $\Cc^1$ defined on  the punctured disc  $\{t\in\C: 0<|t|<\bfr\}.$
 Assume that there exists a  measurable function $u:\ (0,\bfr]\to \R^+$  such that
  \begin{equation*}
   |df(t)|\leq u(|t|)\qquad\text{and}\qquad  \int_0^\bfr  u(s)ds<\infty.
  \end{equation*}
Then  $f(t)$ admits a limit as $\C\ni t\to 0.$
 \end{lemma}
 When $T$ is a positive closed current,  we can apply  Lemma \ref{L:BDM-deriv} to the  estimates obtained Lemma  6.1 in \cite{NguyenTruong}.
 This leads to condition (a) in  Theorem \ref{T:CL-1} and \ref{T:CL-2}.

 When we  work with  a  positive plurisubharmonic current $T,$
 we cannot  repeat the proof of  \cite[Lemma 6.1]{NguyenTruong}  as  its proof is  peculiar  to positive closed currents.
 Therefore, we cannot apply Lemma \ref{L:BDM-deriv} above. This justifies the  observation  made  in Remark \ref{R:square-root}.
\end{remark}

%%%%%%%%%%%%%%%%%%%%%%%%%%%%%%%%%%%%%%%%%%%%%%%%%%%%%%%%%%%%%%%%%%%%%%%%%%%%%%%%%%%%%%%%%
%%%%%%%%%%%%%%%%%%%%%%%%%%%%%%%%%%%%%%%%%%%%%%%%%%%%%%%%%%%%%%%%%%%%%%%%%%%%%%%%%%%%%%%%

\section{Holomorphic Admissible Case}\label{S:Holomorphic-Admissible}

\subsection{The global holomorphic settings and  the main result}
This section treats the global case: the uniqueness of the tangent current of $T$ along a  submanifold $V\subset X$ while maintaining    the assumption that there is a global holomorphic admissible map.

Recall the setting. Let $X$ be a complex manifold of dimension $k$. Let $V\subset X$ be a K\"ahler submanifold of dimension $l$, $\omega$ a K\"ahler form on $V$, and $B\subset V$ a relatively compact domain with piecewise $\Cc^2$-smooth boundary. Let $V_0$ be a relatively compact open subset of $V$ such that $B$ is  relatively compact in $ V_0$. Let $\E$ be the normal vector bundle to $V$ in $X$ and $\pi:\E\to V$ be the canonical projection. Let $\tau:U\to \tau(U)\subset \E$ be a holomorphic admissible map along $B$ on an open neighborhood $U$ of $\overline{B}$ in $X$.

Consider a Hermitian metric $h=\|\cdot\|_h$ on the vector bundle $\pi^{-1}(V_0),$ and recall from
\eqref{e:varphi-spec} the  function  $\varphi:\pi^{-1}(V_0)\to \R^+$  defined by
\[
\varphi(y):=\|y\|_h^2,
\quad
\text{for}
\quad
y\in\pi^{-1}(V_0)\subset\E.
\]
Denote by $\Tube(B,r):=\{y\in \E~:~\pi(y)\in B~,~\|y\|<r\}$ and $\Tube(B,s,r):=\{y\in \E~:~\pi(y)\in B~,~s<\|y\|<r\}$. Recall from
\eqref{e:alpha-beta-spec}
the following closed $(1,1)$-forms on $\pi^{-1}(V_0)\subset\E$
\[
\alpha:=\ddc \log \varphi
\quad
\text{and}
\quad
\beta:=\ddc \varphi.
\]

 Let $\bfr>0$ be small enough such that $\Tube(B,\bfr)\subset  \tau(U),$  see \eqref{e:tubular-nbh-0}.
  Recall from \eqref{e:Lelong-numbers} and \eqref{e:Lelong-corona-numbers} that  for $0\leq p\leq k,$ for $0\leq j\leq \upm,$  and
for $0\leq s <r\leq \bfr,$  and  for  a real  current $T$  of degree $2p$ and  of  order $0$    on    $U,$ we  define
\[
\aligned
\nu_j(T,B,r,\omega,\tau,h)
&=
\frac{1}{r^{2(k-p-j)}}\int_{\Tube(B,r)}\tau_* T\wedge\pi^*\omega^j\wedge\beta^{k-p-j},\\
\kappa_j(T,B,s,r,\omega,\tau,h)
&=
\int_{\Tube(B,s,r)}\tau_* T\wedge\pi^*\omega^j\wedge\alpha^{k-p-j}
.
\endaligned
\]

In the global case when $\tau$ is holomorphic admissible, we have the following theorem on the uniqueness of the tangent currents.

\begin{theorem}\label{T:holomorphic-admissible-case} {\rm (Main Theorem I in the holomorphic admissible case)}
Suppose $\tau$ is a holomorphic admissible map and $0\leq p\leq k.$
Let $T$ be a  positive plurisubharmonic  $(p,p)$-current  such that $T=T^+-T^-$ with $T^\pm\in\SH^{p;3,3}(B)$ and that for any $\lowm\leqslant j\leqslant \upm$, there holds
\begin{equation}\label{e:hol-integrability}
\int_0^{{\bf r}}{|\nu_j(T,r)-\nu_j(T)|\over r}dr<\infty.
\end{equation}
Then $T$ admits a unique tangent current along $B.$
\end{theorem}

\subsection{The main technical result and the proof of Theorem \ref{T:holomorphic-admissible-case}}

One  of the differences between this  section and  Section \ref{S:Local-Case}  is that
the closed $(1,1)$-forms $\alpha,\beta$ may not be positive  here.

But since $V_0\Subset V$, according to \cite[Lemma~5.1]{Nguyen21}, there is some constant $c_1>0$ large enough such that
\begin{itemize}
\item the closed form $\hat\alpha:=c_1\pi^*\omega+\alpha$ is positive on $\Tube(B,0,\bfr)$;\footnote{It is  worth noting that  in \cite[Lemma~5.1]{Nguyen21}
the notation $\hat\alpha'$ is used  instead of $\hat\alpha$ in this  work.}
\item for any $r\in(0,\bfr]$, the closed form $\hat\beta:=c_1 r^2\pi^*\omega+\beta$ is positive on $\Tube(B,r)$.
\end{itemize}

Let $\bfr>0$ be small enough such that $\Tube(B,\bfr)\subset \tau(U)$. Fix $0\leqslant p\leqslant k$. Let $T$ be a real current of degree $2p$ and of order $0$ on $U$. For $0\leqslant j\leqslant \upm$ and $0<s<r\leqslant \bfr$, denote the following mass indicators by
\[
\aligned
\hat\nu_j(T,B,r,\omega,\tau,h)
&=
\frac{1}{r^{2(k-p-j)}}\int_{\Tube(B,r)}\tau_* T\wedge\pi^*\omega^j\wedge\hat\beta^{k-p-j}\\
&=
\frac{1}{r^{2(k-p-j)}}\int_{\Tube(B,r)}\tau_* T\wedge\pi^*\omega^j\wedge(\beta+c_1r^2\pi^*\omega)^{k-p-j},\\
\hat\kappa_j(T,B,s,r,\omega,\tau,h)
&=
\int_{\Tube(B,s,r)}\tau_* T\wedge\pi^*\omega^j\wedge\hat\alpha^{k-p-j}\\
&=
\int_{\Tube(B,s,r)}\tau_* T\wedge\pi^*\omega^j\wedge(\alpha+c_1\pi^*\omega)^{k-p-j}.
\endaligned
\]
These  mass indicators  are  positive, i.e., $\hat\nu_j(T,B,r,\omega,\tau,h)\geq 0$, $\hat\kappa_j(T,B,s,r,\omega,\tau,h)\geq 0$
if $T$ is a positive $(p,p)$-current.
Denote by
\[
\aligned
\nu_j(T,B,\omega,\tau,h)
&:=\lim\limits_{r\to 0+}\nu_j(T,B,r,\omega,\tau,h),\\
\kappa_j^\bullet(T,B,r,\omega,\tau,h)
&:=\limsup\limits_{s\to 0+}\kappa_j(T,B,s,r,\omega,\tau,h),\\
\hat\kappa_j^\bullet(T,B,r,\omega,\tau,h)
&:=\limsup\limits_{s\to 0+}\hat\kappa_j(T,B,s,r,\omega,\tau,h).
\endaligned
\]

For these three mass indicators, see \cite[Section~6.2, (6.1)]{Nguyen21}. For $\hat\nu_j$ with a general admissible map, see also \cite[Section~8.4, (8.25)]{Nguyen21}.
In this section, when there is no confusion, we will omit $B,$ $\tau$ and  abbreviate  $\nu_j(T,B,r,\tau)$, $\nu_j(\ddc T,B,r,\tau)$, $\hat\nu_j(\ddc T,B,r,\tau)$, $\kappa_j(T,B,s,r,\tau)$, $\hat\kappa_j(T,B,s,r,\tau)$ by  $\nu_j(T,r)$, $\nu_j(\ddc T,r)$, $\hat\nu_j(\ddc T,r)$, $\kappa_j(T,s,r)$, $\hat\kappa_j(T,s,r)$
respectively.
Denote by $\nu_j(T):=\lim\limits_{r\to0+}\nu_j(T,r)$ and $\nu_j(\ddc T)$ $:=\lim\limits_{r\to0+}\nu_j(\ddc T,r)$
provided these limits  exist.

We make the convention that $\kappa_j(T,s,r)=0$ for $j>\upm$. Recall that $\upm^+:=\min\{l,k-p-1\}$. So $\upm^+=\upm$ or $\upm-1$. We make the convention that $\nu_j(\ddc T,r)=0$ for $j>\upm^+$.

\begin{lemma}\label{L:nu-nuhat}{\rm (See also \cite[Lemmas 6.1, 6.2]{Nguyen21}) } For $0\leqslant j\leqslant \upm$, there holds that
\[
\aligned
\hat\nu_j(T,r)&=\sum\limits_{d=0}^{k-p-j} \binom{k-p-j}{d}c_1^d\ \nu_{j+d}(T,r),\\
\kappa_j(T,s,r)&=\sum\limits_{d=0}^{k-p-j} \binom{k-p-j}{d}(-c_1)^d\ \hat\kappa_{j+d}(T,s,r).
\endaligned
\]
For $0\leqslant j\leqslant \upm^+$, there holds that
\[
\aligned
\nu_j(\ddc T,r)&=\sum\limits_{d=0}^{k-p-j-1} \binom{k-p-j-1}{d} (-c_1)^d\hat\nu_{j+d}(\ddc T,r),\\
\hat\nu_j(\ddc T,r)&=\sum\limits_{d=0}^{k-p-j-1} \binom{k-p-j-1}{d} c_1^d\nu_{j+d}(\ddc T,r).
\endaligned
\]
\end{lemma}
\proof By a direct computation,  we have that
\[
\aligned
\hat\nu_j(T,r)
&=
\frac{1}{r^{2(k-p-j)}}
\int_{\Tube(B,r)}\tau_*T\wedge\pi^*\omega^{j}\wedge (\beta+c_1\ r^2 \pi^*\omega)^{k-p-j}
\\
&=
\sum\limits_{d=0}^{k-p-j} \binom{k-p-j}{d}c_1^d\
\frac{1}{r^{2(k-p-j-d)}}
\int_{\Tube(B,r)}\tau_*T\wedge\pi^*\omega^{j+d}\wedge \beta^{k-p-j-d}
\\
&=\sum\limits_{d=0}^{k-p-j} \binom{k-p-j}{d}c_1^d\ \nu_{j+d}(T,r),
\endaligned
\]
\[
\aligned
\kappa_j(T,s,r)
&=
\int_{\Tube(B,s,r)}\tau_*T\wedge\pi^*\omega^{j}\wedge (\alpha+c_1\pi^*\omega-c_1\pi^*\omega)^{k-p-j}
\\
&=
\sum\limits_{d=0}^{k-p-j} \binom{k-p-j}{d}(-c_1)^d\ \int_{\Tube(B,s,r)}\tau_*T\wedge\pi^*\omega^{j+d}\wedge \hat\alpha^{k-p-j-d}
\\
&=\sum\limits_{d=0}^{k-p-j} \binom{k-p-j}{d}(-c_1)^d\ \hat\kappa_{j+d}(T,s,r).
\endaligned
\]
Similarly, we obtain  that
\[
\aligned
&\nu_j(\ddc T,r)=\frac{1}{r^{2(k-p-j-1)}}\int_{\Tube(B,r)}\tau_*(\ddc T)\wedge \pi^*\omega^{j}\wedge \beta^{k-p-j-1}
\\
=&\frac{1}{r^{2(k-p-j-1)}}\int_{\Tube(B,r)}\tau_*(\ddc T)\wedge \pi^*\omega^{j}\wedge (\beta+c_1 r^2\pi^*\omega-c_1 r^2\pi^*\omega)^{k-p-j-1}
\\
=&\frac{1}{r^{2(k-p-j-1)}}\sum\limits_{d=0}^{k-p-j-1} \binom{k-p-j-1}{d} \int_{\Tube(B,r)}(-c_1 r^2)^d\ \tau_*(\ddc T)\wedge \pi^*\omega^{j+d}\wedge \hat\beta^{k-p-j-1-d}
\\
=&\sum\limits_{d=0}^{k-p-j-1} \binom{k-p-j-1}{d} (-c_1)^d\hat\nu_{j+d}(\ddc T,r),
\endaligned
\]
\[
\aligned
&\hat\nu_j(\ddc T,r)=\frac{1}{r^{2(k-p-j-1)}}\int_{\Tube(B,r)}\tau_*(\ddc T)\wedge \pi^*\omega^{j}\wedge (\beta+c_1 r^2\pi^*\omega)^{k-p-j-1}
\\
=&\frac{1}{r^{2(k-p-j-1)}}\sum\limits_{d=0}^{k-p-j-1} \binom{k-p-j-1}{d} \int_{\Tube(B,r)}(c_1 r^2)^d\ \tau_*(\ddc T)\wedge \pi^*\omega^{j+d}\wedge \beta^{k-p-j-1-d}
\\
=&\sum\limits_{d=0}^{k-p-j-1} \binom{k-p-j-1}{d} c_1^d\  \nu_{j+d}(\ddc T,r).\qedhere
\endaligned
\]

Consider the functions $\hat\kappa_T,\ \hat\kappa_T^\bullet, \hat\kappa_{\ddc T},\ \hat\kappa_{\ddc T}^\bullet:\ (0,\bfr]\to \R^+$ given by
\begin{equation}\label{e:two-kappa-5}
\aligned
\hat\kappa_T(r)&:=\sum_{j=\lowm}^\upm\hat\kappa_j(T,r/2,r),
&
\hat\kappa_{\ddc T}(r)&:=\sum_{j=\lowm^+}^{\upm^+}\hat\kappa_j(\ddc T,r/2,r),\\
\hat\kappa_T^\bullet(r)&:=\sum_{j=\lowm}^\upm\hat\kappa^\bullet_j(T,r),
&\hat\kappa_{\ddc T}^\bullet(r)&:=\sum_{j=\lowm^+}^{\upm^+}\hat\kappa^\bullet_j(\ddc T,r).
\endaligned
\end{equation}

From \cite[Theorem~3.6~and~Theorem~3.7]{Nguyen21} there holds that $\hat\kappa_T(r)$, $\hat\kappa^\bullet_T(r)$, $\hat\kappa_{\ddc T}(r)$, $\hat\kappa^\bullet_{\ddc T}(r)\to 0$ as $r\to 0.$
Recall also from  \cite[Theorem~13.2]{Nguyen21}  the  following crucial estimate.
\begin{lemma}\label{L:Lelong-ddcT-numbers-equal-0}
For every positive plurisubharmonic $(p,p)$-current T such that $T=T^+-T^-$ on
an open neighborhood of $\overline B$ in $X$ with $T^\pm$ in the class $\SH^{p;3,3}(B),$
 there is some constant $c>0$ such that for $\underline{m}^+\leqslant j \leqslant \overline{m}^+$ and for $0<r\leqslant {\bf r},$ there holds
\[
\left|\int_0^r\frac{\nu_j(\ddc T,t)}{t}\ dt\right|\leqslant c.
\]
In particular, for $\underline{m}^+\leqslant j \leqslant \overline{m}^+,$ we have that
$
\nu_j(\ddc T):=\lim\limits_{t\to 0+}\nu_j(\ddc T,t)=0.$
\end{lemma}
The following technical key proposition is a consequence of combining together  Lelong-Jensen's formula~\eqref{e:Lelong-Jensen},  Lemma \ref{L:Lelong-ddcT-numbers-equal-0}, Lemma~\ref{L:nu-nuhat}
and the integrability condition \eqref{e:hol-integrability}.

\begin{proposition}\label{P:hol-main} Let $T$ be a positive plurisubharmonic $(p,p)$-current such that $T=T^+-T^-$ with $T^\pm\in \SH^{p;3,3}(B).$ Suppose the  integrability condition \eqref{e:hol-integrability} holds. Then the following estimates hold:
\begin{equation*}
\begin{split}
\int_0^{\bf r}\frac{\hat\kappa_j^\bullet(T,r)}{r}\ dr &<+\infty\quad\text{for} \quad \lowm\leq j\leqslant \upm,\\
\int_0^{\bf r}|\log r|\, \frac{\hat\nu_j(\ddc T,r)}{r}\ dr &<+\infty\quad\text{for} \quad \lowm^+\leq j\leqslant \upm^+.
\end{split}
\end{equation*}
\end{proposition}

Taking  for granted Proposition \ref{P:hol-main}, we arrive at the
\proof[End of the proof of Theorem \ref{T:holomorphic-admissible-case} {\rm (Main Theorem I in the holomorphic admissible case)}]
  By Proposition \ref{P:hol-main},  we have that
  \[
\int_0^{\bf r}\frac{\hat\kappa_j^\bullet(T,r)}{r}\ dr<+\infty\quad\text{for any $j\leqslant \upm,$}
\quad \text{and}
\quad
\int_0^{\bf r}\frac{\hat\nu_j(\ddc T,r)}{r}\ dr<+\infty\quad\text{for any $j\leqslant \upm^+.$}
\]
  Therefore, we are able to apply Theorem \ref{T:Local-Crit} locally in a neighborhood in $X$ of any point in $\overline B.$
The result follows.
\endproof

\subsection{Proof of the main  technical  result}

This  subsection is devoted to the proof of  Proposition \ref{P:hol-main}.

\proof
For $0<s<r\leqslant \bfr,$  consider
\[
\aligned
{\Sc}^I_j(s,r)&:=\int_{s}^{r}\left(\frac{1}{t^{2(k-p-j)}}-\frac{1}{r^{2(k-p-j)}}\right)2t^{2(k-p-j)}\frac{\nu_j(\ddc T,t)}{t}dt,\\
{\Sc}^{II}_j(s,r)&:=\left(\frac{1}{s^{2(k-p-j)}}-\frac{1}{r^{2(k-p-j)}}\right)\int_{0}^{s}2t^{2(k-p-j)}\frac{\nu_j(\ddc T,t)}{t}\ dt.
\endaligned
\]
By Lelong-Jensen formula~\eqref{e:Lelong-Jensen} for $0<s<r\leqslant \bfr$ except a countable set of values,
\[
\aligned
\nu_{j}(T,r)-\nu_{j}(T,s)
=\kappa_j(T,s,r)+ \lim\limits_{n\to+\infty}\mathscr{V}(T_n,B,s,r)+ {\Sc}^I_j(s,r) +\Sc^{II}_j(s,r).
\endaligned
\]
Here the vertical term $\lim\limits_{n\to+\infty}\mathscr{V}(T_n,B,s,r)=O(r)$ by Theorem~\ref{T:vertical-boundary-terms}. Unlike the local case, the terms $\kappa_j(T,s,r),{\Sc}^I_j(s,r),{\Sc}^{II}_j(s,r)$ may be no longer positive, since $\alpha,\beta$ may not be positive. Our strategy is using Lemma~\ref{L:nu-nuhat} to translate the estimates for $\hat\nu_j$ and $\hat\kappa_j$, and using a decreasing induction on $j\leqslant\upm$.

By Lemma  \ref{L:Lelong-ddcT-numbers-equal-0} applied to   $T=T^+-T^-$ with $T^\pm\in \SH^{p;3,3}(B)$, there is some constant $c>0$ such that
for $\underline{m}^+\leqslant j \leqslant \overline{m}^+$ and for $0<r\leqslant {\bf r}$ there holds
\[
\left|\int_0^r\frac{\nu_j(\ddc T,t)}{t}\ dt\right|\leqslant c.
\]
As a consequence
\[
\nu_j(\ddc T):=\lim\limits_{t\to 0+}\nu_j(\ddc T,t)=0,
\quad
\text{and}
\quad
\lim\limits_{s\to 0+}\int_0^s \frac{\nu_j(\ddc T,t)}{t}\ dt =0.
\]
Since $\hat\nu_j(\ddc T,t)$ is a linear combination of $\nu_j(\ddc T,t)$, there holds
\[
\hat\nu_j(\ddc T):=\lim\limits_{t\to 0+}\hat\nu_j(\ddc T,t)=0,
\quad
\text{and}
\quad
\lim\limits_{s\to 0+}\int_0^s \frac{\hat\nu_j(\ddc T,t)}{t}\ dt =0.
\]

\begin{lemma}\label{L:hol-Sc^II} It holds that
 \begin{equation}\label{e:hol-inequal-2}
\int_0^{\bfr}\frac{1}{r}\lim\limits_{s\to 0+}{\Sc}^{II}_j(s,r) \  dr =0.
\end{equation}
\end{lemma}
\proof For any integer $N\geqslant 0$ and for any $s\in(0,\bfr]$, using integration by part $\int_0^s f(t)g'(t) dt=[f(t)g(t)]|_0^s-\int_0^s f'(t)g(t) dt$ with $f(t)=t^N$ and $g(t)=\int_0^t\frac{\nu_j(\ddc T,B,\rho)}{\rho} d\rho$, it follows that
\[
\aligned
0
&\leqslant
\left|\int_0^s t^N  \frac{\nu_j(\ddc T,t)}{t} dt\right|\\
&=\Big|\Big\lbrack t^N\ \int_0^t \frac{\nu_j(\ddc T,\rho)}{\rho}d\rho\Big\rbrack \Big|_0^s-
\int_0^s (t^N)' \ \int_0^t \frac{\nu_j(\ddc T,\rho)}{\rho}d\rho\ dt\Big|\\
&\leqslant s^N\ \left|\int_0^s \frac{\nu_j(\ddc T,\rho)}{\rho}d\rho\right| = o(s^N),
\endaligned
\]
where the first  inequality in the last line holds since $\int_0^s (t^N)' \big(\int_0^t \frac{\nu_j(\ddc T,\rho)}{\rho}d\rho\big)\ dt=
O(s^N)$   by Lemma \ref{L:Lelong-ddcT-numbers-equal-0}.
This estimate, applied to $N:=2(k-p-j),$ implies that
\[
\lim\limits_{s\to 0+}\left(\frac{1}{s^{2(k-p-j)}}-\frac{1}{r^{2(k-p-j)}}\right)\int_{0}^{s}2t^{2(k-p-j)}\ \frac{\nu_j(\ddc T,t)}{t}\ dt =0.
\]
This proves \eqref{e:hol-inequal-2}.
\endproof

For $(j,d)\in\N^2$ such that  $0\leq j, d\leq j+d\leq k-p-1,$  consider the function $f_{j,d}:\ [0,\bfr]\to\R^+$ defined by
\begin{equation}
f_{j,d}(r):=\frac{4(k-p-j)}{r^{2(k-p-j)+1}}\int_{t=0}^r t^{2(k-p-j)-1} \Big( \int_{\rho=0}^t\frac{\hat\nu_{j+d}(\ddc T,\rho)}{\rho}\ d\rho\Big) dt \qquad\text{for}\qquad r\in(0,\bfr].
\end{equation}
\begin{lemma}\label{L:hol-Sc^I}\begin{enumerate} \item
If $j=k-p,$ then ${\Sc}^{I}_j(s,r)=0.$
\item If $0\leq j<k-p,$ then
\begin{equation*}
\frac{1}{r}\lim\limits_{s\to 0+}{\Sc}^{I}_j(s,r) =\sum\limits_{d=0}^{k-p-j-1} \binom{k-p-j-1}{d} (-c_1)^d f_{j,d}(r),
\end{equation*}
 and
 \begin{equation*}
 0\leq \int_{0}^{\bfr}f_{j,d}(r)\ dr=2\int_{0}^{\bfr}|\log\rho|\ \frac{\hat\nu_{j+d}(\ddc T,\rho)}{\rho}\ d\rho +O(1).
\end{equation*}
\end{enumerate}
\end{lemma}
\proof
Using integration by part $\int_s^r f(t)g'(t) dt=[f(t)g(t)]|_s^r-\int_s^r f'(t)g(t) dt$ with $f(t)=1-(\frac{t}{r})^{2(k-p-j)}$ and $g(t)=\int_s^t\frac{\nu_j(\ddc T,B,\rho)}{\rho} d\rho$, we obtain that
\[
\aligned
{\Sc}^{I}_j(s,r) =&
\int_{s}^{r}\left(\frac{1}{t^{2(k-p-j)}}-\frac{1}{r^{2(k-p-j)}}\right)2t^{2(k-p-j)}\ \frac{\nu_j(\ddc T,t)}{t}\ dt\\
=
&
2\ \int_{s}^{r}\left(1-\big(\frac{t}{r}\big)^{2(k-p-j)}\right)\frac{\nu_j(\ddc T,t)}{t}\ dt\\
=
&
2\ \underbrace{\left\lbrack\Big(1-\big(\frac{t}{r}\big)^{2(k-p-j)}\Big)\ \int_s^t \frac{\nu_j(\ddc T,\rho)}{\rho}d\rho\right\rbrack \Big|_s^r}_{=0}\\
&
+
\frac{4(k-p-j)}{r^{2(k-p-j)}}\int_s^r t^{2(k-p-j)-1} \ \left(\int_{s}^t\frac{\nu_j(\ddc T,\rho)}{\rho}\ d\rho\right)\ dt.
\endaligned
\]

This implies the first assertion. To prove the second assertion,   we infer from this equality that
\[
\frac{1}{r}\lim\limits_{s\to 0+}{\Sc}^{I}_j(s,r)
=
\frac{4(k-p-j)}{r^{2(k-p-j)+1}}\int_{t=0}^r t^{2(k-p-j)-1} \Big( \int_{\rho=0}^t\frac{\nu_j(\ddc T,\rho)}{\rho}\ d\rho\Big) dt.
\]

Inserting  the third identity of  Lemma~\ref{L:nu-nuhat} into the term  $\nu_j(\ddc T,\rho)$ on the right-hand side, the identity of the second assertion follows.

Since $\hat\nu_{j+d}(\ddc T,\rho)$ is positive, applying Fubini's theorem yields that
\[
\aligned
0&\leqslant
\int_{0}^{\bfr}f_{j,d}(r)\ dr\\
&\quad=4(k-p-j)\int_{r=0}^{\bfr}\frac{1}{r^{2(k-p-j)+1}}\Big(\int_{t=0}^r t^{2(k-p-j)-1}  \int_{\rho=0}^t\big(\frac{\hat\nu_{j+d}(\ddc T,\rho)}{\rho}\ d\rho\big) dt\Big) dr\\
&=4(k-p-j)\int_{\rho=0}^{\bf r} \Bigg(\int_{t=\rho}^{\bf r} t^{2(k-p-j)-1}  \Big(\int_{r=t}^{\bf r}\frac{1}{r^{2(k-p-j)+1}} dr \Big) dt \Bigg)\\
&\qquad\times \frac{\hat\nu_{j+d}(\ddc T,B,\rho)}{\rho}\ d\rho\\
&=\int_{\rho=0}^{\bf r} \Big(\int_{t=\rho}^{\bf r} 2t^{2(k-p-j)-1}\\
&\qquad\times \Big(\frac{1}{t^{2(k-p-j)}}-\frac{1}{\bfr^{2(k-p-j)}} \Big) dt \Big) \frac{\hat\nu_{j+d}(\ddc T,B,\rho)}{\rho}\ d\rho\\
 &=
2\int_{\rho=0}^{\bf r} \Big(\int_{t=\rho}^{\bf r} \Big(\frac{1}{t}-\frac{t^{2(k-p-j)-1}}{\bfr^{2(k-p-j)}} \Big) dt \Big) \frac{\hat\nu_{j+d}(\ddc T,B,\rho)}{\rho}\ d\rho\\
&=2\int_{0}^{\bfr}\Big(\log\frac{\bfr}{\rho}+\frac{1}{2(k-p-j)}\underbrace{\Big(\frac{\rho^{2(k-p-j)}}{\bfr^{2(k-p-j)}}-1\Big)}
_{\in[-1,0]}
\Big)\frac{\hat\nu_{j+d}(\ddc T,\rho)}{\rho}\ d\rho\\
&=2\int_{0}^{\bfr}|\log\rho|\ \frac{\hat\nu_{j+d}(\ddc T,\rho)}{\rho}\ d\rho +O(1),
\endaligned
\]
where the last equality holds since  we have $\int_{0}^{\bfr}\frac{\hat\nu_{j+d}(\ddc T,\rho)}{\rho}\ d\rho=O(1)$ as a consequence of Lemma \ref{L:nu-nuhat} and Lemma \ref{L:Lelong-ddcT-numbers-equal-0}. This completes the proof of the  inequality of the second assertion.
\endproof

\proof[End of the  proof of Proposition \ref{P:hol-main}]
Rewrite the Lelong-Jensen formula~\eqref{e:Lelong-Jensen} as
\[
\nu_j(T,r)-\nu_j(T,s)-O(r)=\kappa_j(T,s,r)+{\Sc}^{I}_j(s,r)+{\Sc}^{II}_j(s,r).
\]
Applying $\int_{r=0}^{\bfr}\frac{1}{r}\lim\limits_{s\to 0+}|\cdots|\ dr$ for both sides of the above equality, and using~ \eqref{e:hol-integrability} and Lemma \ref{L:hol-Sc^II},  we obtain for any $j\leqslant \upm$ that
\begin{equation}\label{e:hol-Lelong-Jensen-Ij}
O(1)=\int_{0}^{\bfr} \left| \frac{\kappa_j^\bullet(T,r)}{r}+\frac{1}{r}\lim\limits_{s\to 0+}{\Sc}^{I}_j(s,r)\right| dr.
\end{equation}

Now we use a decreasing induction on $j\in [0,\upm]$.

We start the induction with the top degree $j=\upm.$ Since $\upm=\min(k-p,l),$ there are two distinct cases.
\\
{\bf Case $j= \upm=k-p$:}
We have $\kappa_j^\bullet(T,r)=\hat\kappa_j^\bullet(T,r)$ and $\nu_j(\ddc T,r)=\hat\nu_j(\ddc T,r)=0,$ and hence
$\int_{0}^{\bfr}2|\log r|\ \frac{\hat\nu_{\upm}(\ddc T,r)}{r}\ dr=0.$
On the other hand, we infer from Lemma \ref{L:hol-Sc^I} (1) and equality \eqref{e:hol-Lelong-Jensen-Ij} that
\[
O(1)=\int_{0}^{\bfr}\frac{\hat\kappa^\bullet_\upm(T,r)}{r}\ dr.
\]
Hence, the inductive proof with  the top degree is completed in this first  case.
\\
{\bf Case $j= \upm=l$ and $l<k-p$:}
Since $\omega^{l+d}=0$ for $d\geq 1,$ it follows that $\hat\nu_{\upm+d}(\ddc T,\rho)=0$  for $d\geq 1$ and $\rho>0.$
Therefore,  by  Lemma \ref{L:hol-Sc^I} (2), we get that
\begin{equation*}
\frac{1}{r}\lim\limits_{s\to 0+}{\Sc}^{I}_\upm(s,r) = f_{\upm,0}(r),
\end{equation*}
 and
 \begin{equation*}
 0\leq \int_{0}^{\bfr}f_{\upm,0}(r)\ dr=2\int_{0}^{\bfr}|\log\rho|\ \frac{\hat\nu_{\upm}(\ddc T,\rho)}{\rho}\ d\rho +O(1).
\end{equation*}
Since $\hat\kappa^\bullet_\upm(T,r)\geq 0,$  it follows from this  and \eqref{e:hol-Lelong-Jensen-Ij} that
\[
\int_{0}^{\bfr}\frac{\hat\kappa^\bullet_\upm(T,r)}{r}\ dr <+\infty
\qquad
\text{and}
\qquad
\int_{0}^{\bfr}|\log r|\ \frac{\hat\nu_{\upm}(\ddc T,r)}{r}\ dr=0.
\]
Hence, the inductive proof with  the top degree is also completed in this second  case.

Now let $0\leq j_0<\upm$ and assume that for all $j_0+1\leqslant j\leqslant \upm$, the following two inequalities hold:
\[
\int_{0}^{\bfr}\frac{\hat\kappa^\bullet_j(T,r)}{r}\ dr <+\infty
\qquad
\text{and}
\qquad
\int_{0}^{\bfr}|\log r|\ \frac{\hat\nu_{j}(\ddc T,r)}{r}\ dr<+\infty.
\]
We need to prove  them for $j=j_0.$

 By Lemma~\ref{L:nu-nuhat} for $j=j_0$, we obtain that
\[
\frac{\kappa_{j_0}^{\bullet}(T,r)}{r}
=
\frac{\hat\kappa_{j_0}^{\bullet}(T,r)}{r}+\sum\limits_{d=1}^{k-p-j_0} \binom{k-p-j_0}{d}(-c_1)^d\ \frac{\hat\kappa_{j_0+d}^\bullet(T,r)}{r}.
\]
By induction hypothesis, for each $d\geqslant 1$, $\frac{\hat\kappa_{j_0+d}^\bullet(T,r)}{r}
$ is integrable, i.e.
$
\int_{0}^{\bfr} \frac{\hat\kappa_{j_0+d}^\bullet(T,r)}{r}\ dr=O(1).
$
Then we have
\[
\int_{0}^{\bfr} \frac{\kappa_{j_0+d}^\bullet(T,r)}{r}\ dr
=
\int_{0}^{\bfr} \frac{\hat\kappa_{j_0+d}^\bullet(T,r)}{r}\ dr+O(1).
\]
Applying Lemma~\ref{L:nu-nuhat}, we get that
\[
\frac{1}{r}\lim\limits_{s\to 0+}{\Sc}^{I}_{j_0}(s,r)
=f_{j_0,0}(r)+\sum\limits_{d=1}^{k-p-j_0-1} \binom{k-p-j_0-1}{d} (-c_1)^d f_{j_0,d}(r).
\]
By induction hypothesis, for each $d\geqslant 1$, $f_{j_0,d}(r)$ is integrable, i.e.
\[
\int_{0}^{\bfr}f_{j_0,d}(r)dr=2\int_{0}^{\bfr}|\log\rho|\ \frac{\hat\nu_{j_0+d}(\ddc T,\rho)}{\rho}\ d\rho +O(1)=O(1).
\]
So $\frac{1}{r}\lim\limits_{s\to 0+}{\Sc}^{I}_{j_0}(s,r)$ is the sum of a positive function with an integrable function. Applying Fubini's theorem to this function, there holds
\[
\int_{0}^{\bfr} \frac{1}{r}\lim\limits_{s\to 0+}{\Sc}^{I}_{j_0}(s,r)\ dr
=2\int_{0}^{\bfr}|\log\rho|\ \frac{\hat\nu_{j_0}(\ddc T,\rho)}{\rho}\ d\rho +O(1).
\]
Inequality  \eqref{e:hol-Lelong-Jensen-Ij} becomes
\[
\aligned
O(1)
&=\int_{0}^{\bfr} \left| \frac{\kappa_{j_0}^\bullet(T,r)}{r}+\frac{1}{r}\lim\limits_{s\to0+} {\Sc}^{I}_{j_0}(s,r)\right| dr\\
&\geqslant
\left|\int_{0}^{\bfr}  \Big(
\frac{\kappa_{j_0}^\bullet(T,r)}{r}+\frac{1}{r}\lim\limits_{s\to0+}{\Sc}^{I}_{j_0}(s,r)
\Big)
\ dr \right|\\
&=
\Big|\int_{0}^{\bfr}
\Big(
\frac{\hat\kappa_{j_0}^\bullet(T,r)}{r} +2 |\log r|\ \frac{\hat\nu_{j_0}(\ddc T,r)}{r}
\Big)
\ dr  \Big|+O(1).
\\
\endaligned
\]
Both the two terms in the last integral are positive. So both of them are finite, i.e.
\[
\int_{0}^{\bfr}\frac{\hat\kappa^\bullet_{j_0}(T,r)}{r}\ dr <+\infty,
\qquad
\text{and}
\qquad
\int_{0}^{\bfr}|\log r|\ \frac{\hat\nu_{j_0}(\ddc T,r)}{r}\ dr<+\infty.
\qedhere
\]
Thus, we have proved the proposition for $j=j_0.$ This  ends the decreasing  induction  and  the proof of the proposition is completed.
\endproof

%%%%%%%%%%%%%%%%%%%%%%%%%%%%%%%%%%%%%%%%%%%%%%%%%%%%%%
%%%%%%%%%%%%%%%%%%%%%%%%%%%%%%%%%%%%%%%%%%%%%%%%%%%%%%
\section{General Case}\label{S:General}

In this section we treat the general case when $\tau$ is strongly admissible. We use the notation $X,V,B,\tau,\alpha,\beta,\hat\alpha,\hat\beta,\nu_j,\hat\nu_j,\kappa,\hat\kappa$ as in the previous sections. Let $T=T^+-T^-$ be a positive plurisubharmonic current such that $T^\pm\in\SH^{p;3,3}(B)$. Since $B,\tau,h$ are fixed, we abbreviate $\nu_j(T,B,r,\tau,h)$ and the other mass indicators by $\nu_j(T,r)$ etc.
We will prove the following stronger version of Theorem~\ref{T:main_1} (Main Theorem I).

\begin{theorem}\label{T:strongly-admissible-case}
{\rm (A stronger version of Theorem~\ref{T:main_1} - Main Theorem I)}
Let $T$ be a positive plurisubharmonic current such that $T=T^+-T^-$ with $T^\pm\in\SH^{p;3,3}(B)$. Let $\tau$ be a strongly admissible map. Suppose that for any $\lowm\leqslant j\leqslant \upm$, there holds
\begin{equation}\label{condition-general}
\int_{r=0}^{\bfr}
\frac{\nu_j(T,r)-\nu_j(T)}{r}
dr<\infty,
\end{equation}
Then $T$ admits a unique tangent current along $B.$
\end{theorem}

The proof is based on the Lelong-Jensen formula~\eqref{e:Lelong-Jensen} \cite[Theorem~4.1]{Nguyen21}, which gives  a link between some mass indicators of $\tau_*T$ and $\ddc (\tau_* T)$ on tubes $\Tube(B,r)$  with $r>0$ small  enough. To prove the uniqueness, we need to estimate certain mass indicators of $ \ddc (\tau_*T)$ on tubes. The main difficulty is that $\ddc(\tau_* T)\neq \tau_*(\ddc T)$ and the current $ \ddc (\tau_*T)$ needs not to be of order 0
when $\tau$ is not holomorphic. To overcome this difficulty, our idea is  to make use of  admissible estimates  developed  in \cite{Nguyen21}.
However, this can be achieved after we establish   quantified versions of  main estimates obtained in \cite{Nguyen21}. This task requires  a lot of works.
This is one of  the main  contributions of the present  work.

The Lelong-Jensen formula is naturally expressed through the mass indicators $\nu_j(T,r)$ and $\kappa_j(T,s,r)$, which integrate $\tau_*T$ against $\beta^{k-p-j}$ and $\alpha^{k-p-j}$ respectively. Unlike the holomorphic case of Section~\ref{S:Holomorphic-Admissible}, here $\tau$ is only strongly admissible, so $\tau_*T$ needs not be positive; consequently $\nu_j$ and $\kappa_j$ needs not be non-negative. The required positivity is instead supplied by the mass indicators $\Mc_j$ and $\Kc_j$, built from the positive representative $T^\#$ and the positive forms $\hat\beta$, $\hat\alpha$. These two families are connected by an admissible estimate (Proposition~\ref{P:kappa-Kc}) which plays the role of Lemma~\ref{L:nu-nuhat} in the holomorphic case.

\subsection{Setup and representative currents}\label{SS:Ex-Stand-Hyp}

In this subsection we recall from \cite[Section~7.1]{Nguyen21} a standard setting for further technical developments.

Consider a strongly admissible map $\tau:\ \bfU\to\tau(\bfU)$ along $B,$ with $\bfU$ a neighborhood of $\overline B$ in $X.$
By shrinking $\bfU$ if necessary, we may fix a finite collection $\Uc=(\bfU_\ell,\tau_\ell)_{1\leq \ell\leq \ell_0}$
of holomorphic admissible maps for $\bfU.$ More precisely,
there is a finite cover of $\overline \bfU$ by open subsets $\bfU_\ell,$ $1\leq \ell\leq \ell_0,$ of $X$
such that there is a holomorphic coordinate system on $\overline \bfU_\ell$ in $X$ and $\bfU_\ell$ is biholomorphic to $\U_\ell:=\tau_\ell(\bfU_\ell)\subset \E$
by a holomorphic admissible map $\tau_\ell.$ By choosing $\bfr>0$ small enough, we may assume without loss of generality that $\overline\Tube(B,\bfr)\Subset \U:=\bigcup_{\ell=1}^{\ell_0} \U_\ell.$
Fix a partition of unity $(\theta_\ell)_{1\leq \ell\leq \ell_0}$ subordinate to the open cover $(\bfU_\ell\cap V)_{1\leq \ell\leq \ell_0}$ of $\overline{\bfU\cap V}$ in $V$ such that $\sum_{1\leq \ell\leq \ell_0} \theta_\ell=1$ on an open neighborhood of $\overline {\bfU\cap V} \subset V.$ We may assume without loss of generality that there are open subsets
$\widetilde V_\ell\subset V$ for $1\leq \ell\leq \ell_0$ such that
\begin{equation}\label{e:supp} \supp(\theta_\ell)\subset  \widetilde V_\ell\Subset \bfU_\ell\cap V \quad\text{and}\quad
\tau( \widetilde V_\ell)\Subset  \U_\ell\quad\text{and}\quad \pi^{-1}(\supp(\theta_\ell))\cap \U\subset \U_\ell.
\end{equation}
For $1\leq \ell\leq \ell_0$ set
\begin{equation}\label{e:tilde-tau_ell}\tilde \tau_\ell:=\tau\circ\tau_\ell^{-1}.
\end{equation}
Thus $\tilde \tau_\ell$ defines a map from $\U_\ell\subset \E$ onto $\tau(\bfU_\ell)\subset \E.$

Recall that $\pi:\ \E\to V$ is the canonical projection.

\begin{definition}\label{D:T-hash}\rm
Let $T$ be a current defined on $\bfU.$ Consider the current $T^{\#}$ defined on $\U$ by the following formula:
\begin{equation}\label{e:T-hash}
T^{\#}:=\sum_{\ell=1}^{\ell_0}  (\pi^*\theta_\ell)\cdot (\tau_\ell)_*( T|_{\bfU_\ell}).
\end{equation}
\end{definition}
By~\eqref{e:supp}, $T^{\#}$ is well-defined. If moreover $T$ is positive, then so is the current $T^{\#}$ \cite[Lemma~7.1]{Nguyen21}.

Let $T$ be a current defined on $\bfU$ and $0\leq s<r\leq \bfr.$ Recall that $\ind_U:\ \E\to \{0,1\}$ is the characteristic function of a subset $U\subset \E.$ Consider the currents $T^{\#}_r$ and $T^{\#}_{s,r}$ defined on $\U$ as follows:
\begin{equation}\label{e:T-hash_r}
T^{\#}_r:=\sum_{\ell=1}^{\ell_0}  (\pi^*\theta_\ell)\cdot (\ind_{\Tube(B,r)}\circ \tilde \tau_\ell )\cdot(\tau_\ell)_*( T|_{\bfU_\ell})\quad\text{and}\quad
T^{\#}_{s,r}:=\sum_{\ell=1}^{\ell_0}  (\pi^*\theta_\ell)\cdot (\ind_{\Tube(B,s,r)}\circ \tilde \tau_\ell )\cdot(\tau_\ell)_*( T|_{\bfU_\ell}).
\end{equation}

The following lemma allows us to replace the integral $\langle \tau_*T,\ind_{\Tube(B,r)}R\rangle$
by a simpler one $\langle T^{\#}_r, R\rangle$, and similarly
$\langle \tau_*T,\ind_{\Tube(B,s,r)}R\rangle$ by $\langle T^{\#}_{s,r}, R\rangle$.
\begin{lemma}\label{L:basic-T-hash-bis}\cite[Lemma~7.11]{Nguyen21}
The following identities hold
 \begin{eqnarray*}\langle \tau_*T,\ind_{\Tube(B,r)}R\rangle -\langle T^{\#}_r, R\rangle &=&\sum_{\ell=1}^{\ell_0}\langle(\tau_\ell)_* T,  (\ind_{\Tube(B,r)}\circ \tilde\tau_\ell)\cdot \big((\tilde\tau_\ell)^*((\pi^*\theta_\ell) R)-((\pi^*\theta_\ell) R)\big)\rangle ,\\
  \langle \tau_*T,\ind_{\Tube(B,s,r)}R\rangle -\langle T^{\#}_{s,r}, R\rangle &=&\sum_{\ell=1}^{\ell_0}\langle(\tau_\ell)_* T,  (\ind_{\Tube(B,s,r)}\circ \tilde\tau_\ell)\cdot \big((\tilde\tau_\ell)^*((\pi^*\theta_\ell) R)-((\pi^*\theta_\ell) R)\big)\rangle .
 \end{eqnarray*}
\end{lemma}

When $T$ is a positive current, the currents $T^{\#}_r$ and $T^{\#}_{s,r}$ are also positive. They are easier to work with than $\tau_*T$, which is not always positive for non-holomorphic $\tau$.

\subsection{Mass indicators and comparison lemmas}\label{SS:mass-indicators}

We recall the following mass indicators defined in~\cite[Section~8.1]{Nguyen21} for a positive current $T$ of bidegree $(p,p)$ defined on $X.$
 For $0\leq j\leq k$ and $0\leq q\leq k-l$ and  $1\leq\ell\leq \ell_0,$ and  for $0<s<r\leq \bfr,$
 \begin{equation}\label{e:local-mass-indicators-bis}
 \begin{split}
 \Mc_j(T,r,\tau_\ell)&:={1\over  r^{2(k-p-j)}}\int (\ind_{\Tube(B,r)}\circ \tilde\tau_\ell)  (\pi^*\theta_\ell)\cdot (\tau_\ell)_*( T|_{\bfU_\ell})
 \wedge\pi^*\omega^j\wedge  \hat\beta^{k-p-j},\\
 \Kc_{q,j}(T,r,\tau_\ell)&:=\int(\ind_{\Tube(B,r)}\circ \tilde\tau_\ell)  (\pi^*\theta_\ell)\cdot (\tau_\ell)_*( T|_{\bfU_\ell})
 \wedge\pi^*\omega^j\wedge  \hat\beta^{k-p-q-j}\wedge \hat \alpha^q,\\
 \Kc_{q,j}(T,s,r,\tau_\ell)&:=\int (\ind_{\Tube(B,s,r)}\circ \tilde\tau_\ell) (\pi^*\theta_\ell)\cdot (\tau_\ell)_*( T|_{\bfU_\ell})
 \wedge\pi^*\omega^j\wedge  \hat\beta^{k-p-q-j}\wedge \hat \alpha^q,\\
 \Kc_{q}(T,s,r,\tau_\ell)&:=\sum\limits_{j:\ 0\leq j\leq k-p-q}\Kc_{q,j}(T,s,r,\tau_\ell).
 \end{split}
 \end{equation}
\begin{remark}\rm  By~\cite[proof of Corollary~4.1]{Nguyen21},   $(\tau_\ell)_*( T|_{\bfU_\ell})
 \wedge\pi^*\omega^\upm$ is of full bidegree $(l,l)$ in $\{dw,d\bar w\}.$
Consequently,
by the bidegree reason, we  deduce  that  $\Mc_j(T,r,\tau_\ell),$ $\Kc_{q,j}(T,r,\tau)$ and $\Kc_{q,j}(T,s,r,\tau)$
are equal to $0$ provided that $j>\upm.$
\end{remark}

  We define   the following  global mass indicators.
 \begin{equation}\label{e:global-mass-indicators}
 \begin{split}
 \Mc_j(T,r)=\Mc_j(T,r,\Uc)&:=\sum_{\ell=1}^{\ell_0}\Mc_j(T,r,\tau_\ell) ,\\
 \Mc^\tot(T,r)=\Mc^\tot(T,r,\Uc)&:=\sum_{j=0}^\upm \Mc_j(T,r),\\
 \Kc_{q,j}(T,r)=    \Kc_{q,j}(T,r,\Uc) &:=\sum_{\ell=1}^{\ell_0}\Kc_{q,j}(T,r,\tau_\ell),\\
 \Kc_{q,j}(T,s,r)=    \Kc_{q,j}(T,s,r,\Uc) &:=\sum_{\ell=1}^{\ell_0}\Kc_{q,j}(T,s,r,\tau_\ell),\\
 \Kc_{q}(T,s,r)=    \Kc_{q}(T,s,r,\Uc) &:=\sum_{\ell=1}^{\ell_0}\Kc_{q}(T,s,r,\tau_\ell).
 \end{split}
 \end{equation}
For later use, let $\mu_j$ be the positive measure on $(0,\bfr]$ determined by
\[
 \mu_j((s,r])=\Kc_j(T,s,r),\qquad
 \Kc_j^\bullet(T,r):=\mu_j((0,r])
   =\lim_{s\to0+}\Kc_j(T,s,r).
\]
The measure is finite on compact radius intervals, and in fact on
$(0,\bfr]$, by \cite[Theorem~13.1]{Nguyen21}.  We use the same notation
for the corresponding indicators of $\ddc T$.
 \begin{lemma}
 \label{L:Mc_j} {\rm (See \cite[Lemma~8.1]{Nguyen21})}
  \begin{equation*}
 \begin{split}
 \Mc_j(T,r)&= {1\over r^{2(k-p-j)}}\int  T^\#_r\wedge\pi^*\omega^j\wedge  \hat\beta^{k-p-j} ,\\
 \Kc_{q,j}(T,r) &=     \int  T^\#_r\wedge
 \pi^*\omega^j\wedge  \hat\beta^{k-p-q-j}\wedge \hat\alpha^q ,\\
 \Kc_{q,j}(T,s,r) &=\int  T^\#_{s,r}
 \wedge\pi^*\omega^j\wedge  \hat\beta^{k-p-q-j}\wedge \hat\alpha^q.
 \end{split}
 \end{equation*}
  \end{lemma}
\proof
It follows  from \eqref{e:local-mass-indicators-bis}, \eqref{e:global-mass-indicators}  and \eqref{e:T-hash_r}.
\endproof

For the current $\ddc T$ (of bidegree $(p+1,p+1)$) and for $\lowm^+\leq j\leq\upm^+$, we define the analogous mass indicators by replacing $T$ with $\ddc T$ and lowering the $\hat\beta$-power by one. For $0<r\leq\bfr$ and $0<s<r\leq\bfr$, set
\begin{equation}\label{e:ddcT-mass-indicators}
\begin{split}
\Mc_j(\ddc T,r)&:={1\over r^{2(k-p-j-1)}}\sum_{\ell=1}^{\ell_0}\int (\ind_{\Tube(B,r)}\circ \tilde\tau_\ell)(\pi^*\theta_\ell)\\
&\quad\cdot (\tau_\ell)_*((\ddc T)|_{\bfU_\ell})\wedge\pi^*\omega^j\wedge \hat\beta^{k-p-j-1},\\
\Kc_j(\ddc T,s,r)&:=\sum_{\ell=1}^{\ell_0}\int (\ind_{\Tube(B,s,r)}\circ \tilde\tau_\ell)(\pi^*\theta_\ell)\\
&\quad\cdot (\tau_\ell)_*((\ddc T)|_{\bfU_\ell})\wedge\pi^*\omega^j\wedge \hat \alpha^{k-p-j-1}.
\end{split}
\end{equation}
Equivalently, by the same computation as in Lemma~\ref{L:Mc_j},
\[
\aligned
\Mc_j(\ddc T,r)&= {1\over r^{2(k-p-j-1)}}\int (\ddc T)^\#_r\wedge\pi^*\omega^j\wedge \hat\beta^{k-p-j-1},\\
\Kc_j(\ddc T,s,r)&=\int (\ddc T)^\#_{s,r}\wedge\pi^*\omega^j\wedge \hat\alpha^{k-p-j-1},
\endaligned
\]
where $(\ddc T)^\#_r,(\ddc T)^\#_{s,r}$ are built   exactly in the same way as $T^\#_r,T^\#_{s,r}$ are built from $T$ in Definition~\ref{D:T-hash}.

 Recall from  \cite[Definition 12.1]{Nguyen21} the following definition.
\begin{definition}\label{D:sup-bis}\rm
Fix an open neighborhood $\bfU$ of $\overline B$ and an open neighborhood $\bfW$ of $\partial B$ in $X$ with $\bfW\subset \bfU.$
Let $\widetilde\SH^{p;3,3}_p(\bfU,\bfW)$ be the  set of all $T\in \SH^{p;3,3}(\bfU,\bfW)$  whose  a sequence of approximating  forms $(T_n)_{n=1}^\infty$
satisfies the following   condition:
 \begin{equation}\label{e:unit-SH-3,3} \|T_n\|_{\bfU}\leq  1 \quad\text{and}\quad \| \ddc T_n\|_{\bfU}\leq 1  \quad\text{and}\quad  \| T_n\|_{\Cc^3(\bfW)}\leq 1.\end{equation}

\end{definition}

 Recall from \cite[Theorem  13.1]{Nguyen21} the following basic mass estimate.
 \begin{theorem}\label{T:basic-estimate}   Let $0\leq p\leq k$ and $\lowm \leq j\leq \upm$ and  $0\leq q\leq k-p-j.$
  Then, there is a constant $c>0$ such that
     $\Kc_{q,j}(T, \bfr)<c$  for all $T\in \widetilde\SH^{p;3,3}(\bfU,\bfW).$
 \end{theorem}

The  following  global inequality
plays a key role in the sequel.

\begin{proposition}\label{P:Kc_j,q}
Let $0\leq p\leq k$ and $\lowm \leq j\leq \upm$ and  $0\leq q\leq k-p-j.$
Then,  there is a constant $c>0$ independent of $T$ such that  $\Kc_{q,j}(T,0, r)\leq  cr^{2(k-p-q -j)}$ for all $0<r\leq\bfr$ and for all
$T\in \widetilde\SH^{p;3,3}(\bfU,\bfW).$
\end{proposition}
\proof
It follows  along the same lines as in the proof of  \cite[Proposition 4.3]{NguyenTruong} using  Theorem \ref{T:basic-estimate}
instead of   \cite[Theorem~8.1]{Nguyen21}.
\endproof

Recall also from  \cite[Proposition~13.2]{Nguyen21} the following  estimate.
\begin{proposition}\label{P:Mc-finite-psh}
Let $0\leq p\leq k$ and $\lowm \leq j\leq \upm.$
 Then, there is a constant $c>0$ such that $\Mc_j(T,r)<c$ for  $0 <r \leq \bfr$ and for all $T\in \widetilde\SH^{p;3,3}(\bfU,\bfW).$
\end{proposition}

\begin{proposition}\label{P:kappa-Kc}
There is a constant $c>0$ such that for every positive plurisubharmonic current $T$ with $T^\pm\in\widetilde\SH^{p;3,3}(\bfU,\bfW)$ and $0<s<r\leq\bfr$, the following assertions hold:
\begin{enumerate}
\item For  $j\in[\lowm,\upm],$ it holds that \begin{equation}\label{e:kappa-Kc}
|\kappa_{j}(T, B,s, r,\tau,h)- \Kc_{k-p-j,j}(T, B,s,r)|\leq    \sum_{ j'} {k-p-j\choose j'} c_1^{k-p-j-j'} \Kc_{k-p-j',j'}(T, B,s, r) +cr^{1\over 4},
\end{equation}
where the sum on the RHS is taken over all $j'\in\N$ such that $\max(0,k-p-l,l-p)\leq j'< k-p-j.$
In particular, for the top index $j=\upm$ (where the corresponding sum is empty), there holds $\big|\kappa_\upm(T,s,r)-\Kc_{k-p-\upm}(T,s,r)\big|\leq cr^{1/4}$.
\item It holds that
\begin{equation}\label{e:nu-Mc-hash}
\big|\nu_j(T,r)-\Mc_j(T,r)\big|\leq cr \quad\text{for $j\in[\lowm,\upm]$}\quad\text{and}\quad\big|\nu_j(\ddc T,r)-\Mc_j(\ddc T,r)\big|\leq cr
 \quad\text{for $j\in[\lowm^+,\upm^+]$}.
\end{equation}
\end{enumerate}
\end{proposition}
\proof
 Estimate \eqref{e:kappa-Kc} follows from combining identity (4.6) and inequality  (4.10) in the proof of Proposition  4.6  in \cite{NguyenTruong}.

We turn to  the proof of assertion (2). The first inequality of \eqref{e:nu-Mc-hash} is an immediate consequence of the admissible estimate $\Mc_j=\nu_j+O(r)$ of~\cite[Lemma~8.9]{Nguyen21}
The second inequality of  \eqref{e:nu-Mc-hash} can be obtained  similarly for the positive closed  current $\ddc T,$  with $k-p-j$ replaced by $k-p-j-1$ throughout (so $j$ ranges over $[\lowm^+,\upm^+]$).
\endproof

We record the direct consequence of~\eqref{condition-general}
\begin{equation}\label{E:nu-integrability}
\int_0^{\bfr}\frac{|\nu_j(T,r)-\nu_j(T)|}{r}\ dr<\infty\qquad\text{for}\qquad \lowm\leq j\leq\upm.
\end{equation}

\subsection{Admissible estimates}\label{SS:admissible-technique}

The goal of this subsection is to estimate some mass indicators of $\ddc(\tau_* T)-\tau_*(\ddc T)$ on tubes. The following admissible estimates developed in \cite[Chapters~11 and 12]{Nguyen21} are essential in this section.

Fix an integer $j$ with $\lowm^+\leq j\leq \upm^+.$
Consider the forms on $\bfU$:
\begin{equation}\label{e:partition-can-forms-j,l}
\Phi:= \pi^*(\omega^j)\wedge \beta^{k-p-j-1} \quad\text{and}\quad \Phi^{(\ell)}:= (\pi^*\theta_\ell)\cdot\pi^*(\omega^j)\wedge \beta^{k-p-j-1}\quad\text{for}\quad
1\leq\ell\leq \ell_0.
\end{equation}
So we have
\begin{equation}\label{e:sum-forms-j,l}
\Phi=\sum_{\ell=1}^{\ell_0} \Phi^{(\ell)}\qquad\text{on}\qquad \bfU.
\end{equation}
For $\ell$ with $1\leq \ell\leq \ell_0$, set $\tilde\tau:=\tilde\tau_\ell.$
For $r\in(0,\bfr],$ set $\H_r:=\Tube (\widetilde V_\ell,r)\subset \E.$

Let $T$ be a positive plurisubharmonic current on $\bfU$ in the class $\SH^{p;3,3}(\bfU,\bfW).$
Consider the current
\begin{equation}\label{e:S_ell}
 S^{(\ell)}:=(\tau_\ell)_*(T|_{\bfU_\ell}).
\end{equation}
By \eqref{e:T-hash} we get that
\begin{equation}
 T^\hash =\sum_{\ell=1}^{\ell_0} (\pi^*\theta_\ell)\cdot S^{(\ell)}.
\end{equation}
Note that $S^{(\ell)}$ is positive plurisubharmonic on $\H_\bfr.$ By \cite[Lemma~11.3]{Nguyen21}, the form $\Phi^{(\ell)}$ is $2j$-negligible and smooth.
By \cite[Proposition~11.10]{Nguyen21},
there are
 \begin{itemize}
 \item [$\bullet$] a function $\Ic^{(\ell)} :\ (0,\bfr]\to\R;$
  \item [$\bullet$] three operators $D^{(\ell)}_{0},$ $D^{(\ell)}_{1},$ $D^{(\ell)}_{2}$ in the class $\widehat\Dc^0_\ell;$
 \item[$\bullet$] three smooth forms: $\Phi^{(\ell)}_{0}$ and $\Phi^{(\ell)}_{2}$ are $(2j-1)$-negligible, while $\Phi^{(\ell)}_{1}$ is $2j$-negligible;
 \end{itemize}
 such that
 for every $0<r_1<r_2\leq\bfr$ and every smooth function $\chi$ on $(0,\bfr],$ there holds
 \begin{equation}\label{e:Stokes-ddc-difference-bis}
 \begin{split}
  \int_{r_1}^{r_2}\chi(t) \Ic^{(\ell)}(t)dt&=
\int_{\Tube(B,r_1,r_2)}\chi(\|y\|) (D^{(\ell)}_{ 1}S^{(\ell)}\wedge \Phi^{(\ell)}_{1})(y)\\
&+\int_{\Tube(B,r_1,r_2)}\chi'(\|y\|) (D^{(\ell)}_{  2}S^{(\ell)}\wedge \Phi^{(\ell)}_{2})(y)\\
&+ \int_{\partial_\hor\Tube(B,r_2) }\chi(r_2)( D^{(\ell)}_{0}S^{(\ell)}\wedge \Phi^{(\ell)}_{ 0})(y)- \int_{\partial_\hor\Tube(B,r_1)} \chi(r_1)(D^{(\ell)}_{ 0}S^{(\ell)}\wedge \Phi^{(\ell)}_{0})(y)  ,
 \end{split}
 \end{equation}
 and that the following inequality holds
 for all $0<r\leq \bfr:$
  \begin{equation}\label{e:inequal-ddc-difference-bis}
 {1\over  r^{2(k-p-j)} } \int_{r\over 2}^r\big| \langle  \ddc [(\tilde\tau_\ell)_* S^{(\ell)}] -(\tilde\tau_\ell)_*(\ddc  S^{(\ell)}),\Phi^{(\ell)}  \rangle_{\tilde \tau (\H_t)}
 -  \Ic^{(\ell)}(t) \big|dt
  \leq
\sum_{m=\lowm}^\upm \nu_m( S^{(\ell)},B,r,\id).
 \end{equation}

The following auxiliary results are needed.
\begin{lemma}\label{L:partition} {\rm (See \cite[Lemma~12.1]{Nguyen21})}
The following equalities hold:
  \begin{eqnarray*}
     (\tilde\tau_\ell)_* S^{(\ell)}&=&\tau_*T \qquad \text{and}\quad (\tilde\tau_\ell)_*(\ddc  S^{(\ell)})=\tau_*(\ddc T)\quad\text{on}\quad \bfU_\ell,\\
     \sum_{\ell=1}^{\ell_0}  \ddc[ (\tilde\tau_\ell)_* S^{(\ell)}]\wedge \Phi^{(\ell)}  &=&\ddc (\tau_*T)\wedge \Phi\quad\text{and}\quad
      \sum_{\ell=1}^{\ell_0} (\tilde\tau_\ell)_*(  \ddc S^{(\ell)})\wedge \Phi^{(\ell)}  = \tau_*(\ddc T)\wedge \Phi
      \quad\text{on}\quad \bfU.
  \end{eqnarray*}
\end{lemma}

Consider two functions $\chi_1,\chi_2: (0,r]\to \R^+$ defined by
  \begin{equation}\label{e:chi_1-chi_2}\chi_1(t):= {t\over  r^{2(k-p-j)} }\quad\text{and}\quad
  \chi_2(t):={1\over  t^{2(k-p-j)-1} } \quad\text{for}\quad t\in (0,r].
  \end{equation}
  \begin{lemma}\label{L:Ic-1-and-2}\cite[Lemma~12.3]{Nguyen21}
Under the above hypotheses and notations, let $0<r\leq \bfr.$
  Then there is a constant $c$ independent of $T$ and $r$ such that for all $1\leq \ell\leq \ell_0$ and for
  all $0<s<r:$
  \begin{eqnarray*}
  \big |\int_{\Tube(B,s,r)}\chi(\|y\|) (D^{(\ell)}_{ 1}S^{(\ell)}\wedge \Phi^{(\ell)}_{1})(y)\big|  &\leq & c\sum_{n=0}^\infty {r\over 2^n}\Mc^\tot(T,{r\over 2^n}),\\
  \big|  \int_{\Tube(B,s,r)}\chi'(\|y\|) (D^{(\ell)}_{2}S^{(\ell)}\wedge \Phi^{(\ell)}_{2})(y) \big|&\leq & c\sum_{n=0}^\infty {r\over 2^n}\Mc^\tot(T,{r\over 2^n}).
  \end{eqnarray*}
  Here $\chi$ is either the function $\chi_1$ or the function $\chi_2$ given in \eqref{e:chi_1-chi_2}.
 \end{lemma}

\begin{lemma}\label{L:Ic-0}\cite[Lemma~12.2]{Nguyen21}
Under the above hypotheses and notations, there is a constant $c$ independent of $T$ such that for all $1\leq \ell\leq \ell_0$ and for all $0<r\leq \bfr:$
  \begin{equation*}
   {1\over  r^{2(k-p-j)} } \int_{r\over 2}^r\big|  \int_{\partial_\hor\Tube(B,t) }( D^{(\ell)}_{0}S^{(\ell)}\wedge \Phi^{(\ell)}_{0}) \big|dt\leq  cr\Mc^\tot(T,r).
  \end{equation*}
 \end{lemma}

In general, we may not have estimates for $\big| \int_{\partial_\hor\Tube(B,t) }( D^{(\ell)}_{0}S^{(\ell)}\wedge \Phi^{(\ell)}_{0}) \big|$ for each $t$. But these estimates hold along a favorable sequence tending to $0$.

\begin{definition}\rm\label{D:favorable-seq}
A sequence $\{t_n\}_{n\geqslant 1}$ in $(0,\bfr]$ is called a {\it favorable sequence} if there is a constant $c>0$ such that for every $n\geqslant 1$ and every $1\leqslant \ell\leqslant \ell_0,$
\begin{enumerate}
\item[(1)] $t_n\in\big(\frac{\bfr}{2^{n+1}},\frac{\bfr}{2^n}\big)$;
\item[(2)] $\big|\int_{\partial_\hor\Tube(B,t_n)}(D^{(\ell)}_{0}S^{(\ell)}\wedge \Phi^{(\ell)}_{0})\big|\leq c\,t_n^{2(k-p-j)}.$
\end{enumerate}
\end{definition}

\begin{corollary}\label{C:existence-favorable-seq}
There exists a favorable sequence.
\end{corollary}
\proof For each $n\geqslant 1$ and for any $\lambda>0$, define
\[
E_{\lambda,\ell,n}:=\big\{t\in\big(\frac{\bfr}{2^{n+1}},\frac{\bfr}{2^n}\big)~\big|~\big| \int_{\partial_\hor\Tube(B,t) }( D^{(\ell)}_{0}S^{(\ell)}\wedge \Phi^{(\ell)}_{0}) \big| > \lambda t^{2(k-p-j)}\big\}.
\]
Proposition~\ref{P:Mc-finite-psh} bounds $\Mc^\tot(T,r)$ uniformly.
Consequently Lemma~\ref{L:Ic-0} and Chebyshev's inequality show that, for
any $\epsilon\in(0,1)$, there is some $\lambda(\epsilon)>0$ such that the
Lebesgue measure
$|E_{\lambda(\epsilon),\ell,n}|<\epsilon\bfr2^{-n-1}$.  Taking
$\epsilon<1/\ell_0$ leaves a positive-measure complement after union over
$1\leq\ell\leq\ell_0$.  Choosing $t_n$ in that complement proves the
corollary. \endproof

\begin{lemma}\label{L:simultaneous-favorable}
Let \(f_1,\ldots,f_N\) be non-negative measurable functions such that
\[
 \int_0^{\bfr}f_m(r){dr\over r}<\infty
 \qquad(1\leq m\leq N).
\]
There is a favorable sequence which, in addition, satisfies the horizontal-boundary
conditions simultaneously for all the finitely many indices \(j\) and charts
\(\ell\), avoids any prescribed countable set of radii and the atoms of
finitely many prescribed positive measures, and satisfies
\[
 \sum_{n\geq1}f_m(t_n)<\infty
 \qquad(1\leq m\leq N).
\]
\end{lemma}
\proof
In the proof of Corollary~\ref{C:existence-favorable-seq}, choose the exceptional-set
threshold separately for each of the finitely many pairs \((j,\ell)\), so
that their union occupies at most one half of each interval
\(J_n=(\bfr2^{-n-1},\bfr2^{-n})\).  The remaining set
\(G_n\subset J_n\) has \(dr/r\)-measure bounded below by a fixed positive
constant.  Averaging the finite sum \(\sum_{m=1}^N f_m\) over \(G_n\),
followed by Chebyshev's inequality, gives a positive-measure subset of
\(G_n\) on which
\[
 \sum_{m=1}^N f_m(t_n)
 \leq C\int_{J_n}\sum_{m=1}^N f_m(r){dr\over r}.
\]
Choose \(t_n\) in this subset after removing the prescribed countable set
and the atoms.  Summing in \(n\) proves the assertion.
\endproof

\subsection{Lelong-Jensen formula and the terms $\Sc^I_j,\Sc^{II}_j$}

Recall the Lelong-Jensen formula \cite[Theorem~4.1]{Nguyen21}: for $0<s<r\leqslant\bfr$ except for a countable set of values and for $\lowm^+\leq j\leq\upm^+$, there holds
\[
\aligned
{1\over r^{2(k-p-j)}} &\int_{\Tube(B,r)} \tau_* T\wedge \pi^*\omega^j\wedge\beta^{k-p-j}
\\
&- {1\over s^{2(k-p-j)}} \int_{\Tube(B,s)} \tau_* T\wedge \pi^*\omega^j\wedge \beta^{k-p-j}\\
 =& \, O(r)+
    \int_{\Tube(B,s,r)} \tau_* T\wedge \pi^*\omega^j\wedge  \alpha^{k-p-j}\\
 &
+  \int_{s}^{r} \big( {1\over t^{2(k-p-j)}}-{1\over r^{2(k-p-j)}}  \big)2tdt\int_{\Tube(B,t)} \ddc (\tau_* T) \wedge \pi^*\omega^j\wedge \beta^{k-p-j-1}
  \\
 &
 + \big( {1\over s^{2(k-p-j)}}-{1\over r^{2(k-p-j)}}  \big) \int_{0}^{s}2tdt\int_{\Tube(B,t)} \ddc (\tau_*T)\wedge \pi^*\omega^j\wedge \beta^{k-p-j-1}\\
=& \, O(r)+
    \int_{\Tube(B,s,r)} \tau_* T\wedge \pi^*\omega^j\wedge  \alpha^{k-p-j}\\
 &
+  \sum\limits_{\ell=1}^{\ell_0}\int_{s}^{r} \big( {1\over t^{2(k-p-j)}}-{1\over r^{2(k-p-j)}}  \big)2tdt\int_{\Tube(B,t)} \ddc [(\tilde\tau_{\ell})_* S^{(\ell)}] \wedge \Phi^{(\ell)}
  \\
 &
 + \sum\limits_{\ell=1}^{\ell_0}\big( {1\over s^{2(k-p-j)}}-{1\over r^{2(k-p-j)}}  \big) \int_{0}^{s}2tdt\int_{\Tube(B,t)} \ddc [(\tilde\tau_{\ell})_* S^{(\ell)}] \wedge \Phi^{(\ell)}.
 \endaligned
\]
Using Lemma \ref{L:partition} we can rewrite the formula as
\[
\aligned
\nu_j(T,r)&-\nu_j(T,s)= \, O(r)+ \kappa_j(T,s,r)\\
&
+  \sum\limits_{\ell=1}^{\ell_0} \int_{s}^{r} \big( {1\over t^{2(k-p-j)}}-{1\over r^{2(k-p-j)}}  \big)2tdt\int_{\Tube(B,t)} \ddc [(\tilde\tau_\ell)_* S^{(\ell)}]\wedge \Phi^{(\ell)}
  \\
 &
 + \sum\limits_{\ell=1}^{\ell_0}  \big( {1\over s^{2(k-p-j)}}-{1\over r^{2(k-p-j)}}  \big) \int_{0}^{s}2tdt\int_{\Tube(B,t)} \ddc [(\tilde\tau_\ell)_* S^{(\ell)}]\wedge \Phi^{(\ell)}.
\endaligned
\]
Denote by
\[
\aligned
\Sc^{I}_j(s,r)&:=\sum\limits_{\ell=1}^{\ell_0} \int_{s}^{r} \big( {1\over t^{2(k-p-j)}}-{1\over r^{2(k-p-j)}}  \big)2tdt\int_{\Tube(B,t)} \ddc [(\tilde\tau_\ell)_* S^{(\ell)}]\wedge \Phi^{(\ell)} ,
  \\
\Sc^{II}_j(s,r)&:=\sum\limits_{\ell=1}^{\ell_0}  \big( {1\over s^{2(k-p-j)}}-{1\over r^{2(k-p-j)}}  \big) \int_{0}^{s}2tdt\int_{\Tube(B,t)} \ddc [(\tilde\tau_\ell)_* S^{(\ell)}]\wedge \Phi^{(\ell)},
\endaligned
\]
and by
\[
\aligned
\widetilde{\Sc}^{I}_j(s,r)&:=\sum\limits_{\ell=1}^{\ell_0} \int_{s}^{r} \big( {1\over t^{2(k-p-j)}}-{1\over r^{2(k-p-j)}}  \big)2tdt\int_{\Tube(B,t)} (\tilde\tau_\ell)_* (\ddc S^{(\ell)})\wedge \Phi^{(\ell)} ,
\\
\widetilde{\Sc}^{II}_j(s,r)&:=\sum\limits_{\ell=1}^{\ell_0}  \big( {1\over s^{2(k-p-j)}}-{1\over r^{2(k-p-j)}}  \big) \int_{0}^{s}2tdt\int_{\Tube(B,t)} (\tilde\tau_\ell)_* (\ddc S^{(\ell)})\wedge \Phi^{(\ell)}.
\endaligned
\]
Then the Lelong-Jensen formula can be written as
\begin{equation}\label{e:6-LJ-beta}
\nu_j(T,r)-\nu_j(T,s)= O(r)+ \kappa_j(T,s,r) + \Sc^{I}_j(s,r)+\Sc^{II}_j(s,r).
\end{equation}
If \(j=k-p\) satisfies $\lowm\leq j\leq\upm$, the exponent of the term involving $\ddc T$ is zero
and the Lelong--Jensen formula reduces to
\[
 \nu_j(T,r)-\nu_j(T,s)=O(r)+\kappa_j(T,s,r).
\]

In the remaining part of this section, we fix a favorable sequence $\{t_n\}_{n\geqslant 1}$ in the sense of Definition~\ref{D:favorable-seq} and Corollary~\ref{C:existence-favorable-seq}, avoiding the countable set of exceptional values in the Lelong-Jensen formula. Take $s=t_n$ and $r=t_1$. Then
\[
\nu_j(T,t_1)-\nu_j(T,t_n)=O(t_1)+\kappa_j(T,t_n,t_1) + \Sc^{I}_j(t_n,t_1)+\Sc^{II}_j(t_n,t_1).
\]
We follow the method given in \cite[Chapter 13]{Nguyen21}.
\begin{lemma}\label{L:Sc-tilde-diff} For any $1\leq m<n$,
\[
\Sc^{I}_j(t_n,t_m)-\widetilde{\Sc}^{I}_j(t_n,t_m)=O(t_m),
\quad
\Sc^{II}_j(t_n,t_m)-\widetilde{\Sc}^{II}_j(t_n,t_m)=O(t_m),
\]
\end{lemma}
\proof It suffices to write the proof for $m=1$; the estimates below are
uniform and replacing $t_1$ by $t_m$ gives the general case. By
\eqref{e:inequal-ddc-difference-bis},
\[
\aligned
&\big|\Sc^{I}_j(t_n,t_1)-\widetilde{\Sc}^{I}_j(t_n,t_1)\big|\\
&=\Big|\sum\limits_{\ell=1}^{\ell_0}\int_{t_n}^{t_1} \big( {1\over t^{2(k-p-j)}}-{1\over t_1^{2(k-p-j)}}  \big)2t
\int_{\Tube(B,t)} (\ddc [(\tilde\tau_\ell)_* S^{(\ell)}]-(\tilde\tau_\ell)_* (\ddc S^{(\ell)}))\wedge \Phi^{(\ell)}
dt\Big|
\\
&= O(t_1)+\Big|\sum\limits_{\ell=1}^{\ell_0}\int_{t_n}^{t_1} \big( {1\over t^{2(k-p-j)}}-{1\over t_1^{2(k-p-j)}}  \big)2t\Ic^{(\ell)}(t)dt\Big|.
\endaligned
\]
Take $\chi(t):=\big( {1\over t^{2(k-p-j)}}-{1\over t_1^{2(k-p-j)}}  \big)2t$. By \eqref{e:Stokes-ddc-difference-bis}
\[
\aligned
&\int_{t_n}^{t_1} \big( {1\over t^{2(k-p-j)}}-{1\over t_1^{2(k-p-j)}}  \big)2t\Ic^{(\ell)}(t)dt\\
=&
\int_{\Tube(B,t_n,t_1)}\chi(\|y\|) (D^{(\ell)}_{ 1}S^{(\ell)}\wedge \Phi^{(\ell)}_{1})(y)+\int_{\Tube(B,t_n,t_1)}\chi'(\|y\|) (D^{(\ell)}_{  2}S^{(\ell)}\wedge \Phi^{(\ell)}_{2})(y)\\
&+ \int_{\partial_\hor\Tube(B,t_1) }\chi(t_1)( D^{(\ell)}_{0}S^{(\ell)}\wedge \Phi^{(\ell)}_{ 0})(y)- \int_{\partial_\hor\Tube(B,t_n)} \chi(t_n)(D^{(\ell)}_{ 0}S^{(\ell)}\wedge \Phi^{(\ell)}_{0})(y).
\endaligned
\]
By Lemma~\ref{L:Ic-1-and-2},
\[
\aligned
\int_{\Tube(B,t_n,t_1)}\chi(\|y\|) (D^{(\ell)}_{ 1}S^{(\ell)}\wedge \Phi^{(\ell)}_{1})(y)&=O(t_1),
\\
\int_{\Tube(B,t_n,t_1)}\chi'(\|y\|) (D^{(\ell)}_{  2}S^{(\ell)}\wedge \Phi^{(\ell)}_{2})(y)&=O(t_1).
\endaligned
\]
By Corollary~\ref{C:existence-favorable-seq}
\[
\aligned
\int_{\partial_\hor\Tube(B,t_1) }\chi(t_1)( D^{(\ell)}_{0}S^{(\ell)}\wedge \Phi^{(\ell)}_{ 0})(y)&=O(t_1),
\\
\int_{\partial_\hor\Tube(B,t_n)} \chi(t_n)(D^{(\ell)}_{ 0}S^{(\ell)}\wedge \Phi^{(\ell)}_{0})(y)&=O(t_n)=O(t_1).
\endaligned
\]
This concludes the first estimate. For the second estimate,
\[
\aligned
&\big|\Sc^{II}_j(t_n,t_1)-\widetilde{\Sc}^{II}_j(t_n,t_1)\big|\\
&=
\Big|
\sum\limits_{\ell=1}^{\ell_0}  \big( {1\over t_n^{2(k-p-j)}}-{1\over t_1^{2(k-p-j)}}  \big) \int_{0}^{t_n}2tdt
\int_{\Tube(B,t)} (\ddc [(\tilde\tau_\ell)_* S^{(\ell)}]-(\tilde\tau_\ell)_* (\ddc S^{(\ell)}))\wedge \Phi^{(\ell)}
\Big|
\\
&= O(t_1)+
\Big|
\sum\limits_{\ell=1}^{\ell_0}  \big( {1\over t_n^{2(k-p-j)}}-{1\over t_1^{2(k-p-j)}}  \big) \int_{0}^{t_n}2t \Ic^{(\ell)}(t) dt
\Big|
\\
&=O(t_1)+
\lim\limits_{n'\to\infty}\Big|
\sum\limits_{\ell=1}^{\ell_0}  \big( {1\over t_n^{2(k-p-j)}}-{1\over t_1^{2(k-p-j)}}  \big) \int_{t_{n'}}^{t_n}2t \Ic^{(\ell)}(t) dt
\Big|.
\endaligned
\]
For any $n'\geqslant n$, by \eqref{e:Stokes-ddc-difference-bis} where $\chi(t)=t$, there holds
\[
\aligned
\int_{t_{n'}}^{t_n}t \Ic^{(\ell)}(t) dt
=&
\int_{\Tube(B,t_{n'},t_n)}\|y\| (D^{(\ell)}_{ 1}S^{(\ell)}\wedge \Phi^{(\ell)}_{1})(y)+\int_{\Tube(B,t_{n'},t_n)} (D^{(\ell)}_{  2}S^{(\ell)}\wedge \Phi^{(\ell)}_{2})(y)\\
&+ \int_{\partial_\hor\Tube(B,t_n) }t_n( D^{(\ell)}_{0}S^{(\ell)}\wedge \Phi^{(\ell)}_{ 0})(y)- \int_{\partial_\hor\Tube(B,t_{n'})} t_{n'}(D^{(\ell)}_{ 0}S^{(\ell)}\wedge \Phi^{(\ell)}_{0})(y).
\endaligned
\]
By Lemma~\ref{L:Ic-1-and-2},
\[
\aligned
\int_{\Tube(B,t_{n'},t_n)}\|y\| (D^{(\ell)}_{ 1}S^{(\ell)}\wedge \Phi^{(\ell)}_{1})(y)&=O(t_n^{2(k-p-j)+1}),
\\
\int_{\Tube(B,t_{n'},t_n)} (D^{(\ell)}_{  2}S^{(\ell)}\wedge \Phi^{(\ell)}_{2})(y)&=O(t_n^{2(k-p-j)+1}).
\endaligned
\]
By Corollary~\ref{C:existence-favorable-seq}
\[
\aligned
\int_{\partial_\hor\Tube(B,t_n) }t_n( D^{(\ell)}_{0}S^{(\ell)}\wedge \Phi^{(\ell)}_{ 0})(y)&=O(t_n^{2(k-p-j)+1}),
\\
\int_{\partial_\hor\Tube(B,t_{n'})} t_{n'}(D^{(\ell)}_{ 0}S^{(\ell)}\wedge \Phi^{(\ell)}_{0})(y)&=O(t_{n'}^{2(k-p-j)+1})=O(t_n^{2(k-p-j)+1}).
\endaligned
\]
Thus the limit
\[
\lim\limits_{n'\to\infty}\Big|
\sum\limits_{\ell=1}^{\ell_0}  \big( {1\over t_n^{2(k-p-j)}}-{1\over t_1^{2(k-p-j)}}  \big) \int_{t_{n'}}^{t_n}2t \Ic^{(\ell)}(t) dt
\Big|=O(t_1). \qedhere
\]
\endproof

Combining~\eqref{e:6-LJ-beta} with Lemma~\ref{L:Sc-tilde-diff}, we have for every $1\leq m<n$:
\begin{equation}\label{e:6-LJ-favorable}
\nu_j(T,t_m)-\nu_j(T,t_n)=O(t_m)+\kappa_j(T,t_n,t_m)+\widetilde\Sc^{I}_j(t_n,t_m)+\widetilde\Sc^{II}_j(t_n,t_m).
\end{equation}

\begin{lemma}\label{L:6-source-replacement}
Let $\lowm^+\leq j\leq\upm^+$, put $s=t_n$, $r=t_m$ with
$m<n$.  Define
\[
 \mathfrak{S}^{I}_j(s,r):=\int_s^r
 2\left(1-\left({\rho\over r}\right)^{2(k-p-j)}\right)
 \Mc_j(\ddc T,\rho){d\rho\over\rho}
\]
and
\[
 \mathfrak{S}^{II}_j(s,r):=
 2\left(s^{-2(k-p-j)}-r^{-2(k-p-j)}\right)
 \int_0^s\rho^{2(k-p-j)-1}\nu_j(\ddc T,\rho)\,d\rho .
\]
Then
\begin{equation}\label{e:6-source-replacement}
 \nu_j(T,r)-\nu_j(T,s)
 =\kappa_j(T,s,r)+\mathfrak{S}^{I}_j(s,r)
  +\mathfrak{S}^{II}_j(s,r)+O(r).
\end{equation}
The term $O(r)$ is uniform for favorable radii $s<r$.
For fixed $r$, $\mathfrak{S}^{II}_j(s,r)\to0$ as $s\to0+$.
\end{lemma}
\proof
Lemma~\ref{L:partition} and the definition of $\nu_j(\ddc T,\rho)$ give
\[
 \widetilde\Sc^I_j(s,r)
 =\int_s^r2\left(1-\left({\rho\over r}\right)^{2(k-p-j)}\right)
 \nu_j(\ddc T,\rho){d\rho\over\rho},
 \qquad
 \widetilde\Sc^{II}_j(s,r)=\mathfrak{S}^{II}(s,r).
\]
By~\eqref{e:nu-Mc-hash},
\[
 \left|\widetilde\Sc^I_j(s,r)-\mathfrak{S}^{I}(s,r)\right|
 \leq C\int_s^r\rho\,{d\rho\over\rho}\leq Cr.
\]
Together with~\eqref{e:6-LJ-favorable}, this proves
\eqref{e:6-source-replacement}.  Finally,
Lemma~\ref{L:Lelong-ddcT-numbers-equal-0} gives
$\nu_j(\ddc T,\rho)\to0$.  Hence
\[
 |\mathfrak{S}^{II}(s,r)|
 \leq {1\over k-p-j}\left(1+\left({s\over r}\right)^{2(k-p-j)}\right)
 \sup_{0<\rho\leq s}|\nu_j(\ddc T,\rho)|\longrightarrow0.
\]
\endproof

\subsection{Proof of the Main Theorem I}

We are now ready to prove Theorem \ref{T:strongly-admissible-case}. We first establish an equivalence for the non-negative mass indicators $\Kc_j$.

\begin{lemma}\label{L:equivalence-Local-Crit}
Let $T$ be as in Theorem~\emph{\ref{T:strongly-admissible-case}} and fix a favorable sequence $\{t_n\}$ avoiding the atoms of the measures $\mu_j$. For any $\lowm\leqslant j\leqslant\upm$, the following are equivalent:
\begin{enumerate}
\item $\sum\limits_{n=1}^{\infty}n\,\Kc_{k-p-j}(T,t_{2n+1},t_{2n-1})<+\infty;$
\item  $\sum\limits_{n=1}^{\infty}n\,\Kc^\bullet_{k-p-j}(T,t_{2n-1})<+\infty;$
\item $\int_0^{\bfr}\Kc_{k-p-j}^\bullet(T,r)/r\ dr<+\infty.$
\end{enumerate}
In particular, either condition implies the convergence of the same
series without the factor $n$.
\end{lemma}
\proof
Let $\mu_j$ be the positive measure determined by
$\mu_j((s,r])=\Kc_{k-p-j}(T,s,r)$ and put $r_n:=t_{2n-1}$.  The favorable sequence avoids
the atoms of the finitely many measures.  Fubini's theorem gives
\[
 \int_0^{t_1}{\Kc_{k-p-j}^\bullet(T,r)\over r}\,dr
 =\int_{(0,t_1]}\log {t_1\over\rho}\,d\mu_j(\rho).
\]
For $\rho\in(r_{n+1},r_n]$, the logarithm is comparable to $n$, since
$2\leq r_n/r_{n+1}\leq8$.  Splitting the last integral over these annuli
proves the equivalence on $(0,t_1]$.  The remaining interval
$[t_1,\bfr]$ contributes a finite amount by local finiteness.  The final
assertion follows from non-negativity and $n\geq1$.
\endproof

Equality~\eqref{e:6-LJ-favorable} is available only when its endpoints are
favorable radii.  We therefore replace the continuous functional used in the
holomorphic case by a series over these radii.  Fubini's theorem will be applied
to the non-negative terms only after the identities for fixed endpoints have been
formed.
The key step in the proof of Theorem~\ref{T:strongly-admissible-case} is the following proposition.

\begin{proposition}\label{P:6-kappa-bullet}
Let $T$ be a positive plurisubharmonic current such that $T=T^+-T^-$ with $T^{\pm}\in\SH^{p;3,3}(B)$. Let $\tau$ be a strongly admissible map. Suppose that for any $\lowm\leqslant j\leqslant \upm$, the condition \eqref{condition-general} holds. Then there exists a favorable sequence $\{t_n\}_{n\geqslant 1}$ in the sense of Definition~\ref{D:favorable-seq} and Corollary~\ref{C:existence-favorable-seq}, chosen simultaneously for the finitely many estimates used below, such that for any $\lowm\leqslant j\leqslant \upm$,
\begin{equation}\label{e:6-kappa-finite}
\int_0^{\bfr}{\Kc_{k-p-j}^\bullet(T,r)\over r}\,dr<+\infty,
\qquad
\sum_{n=1}^{\infty}n\,\Kc_{k-p-j}(T,t_{2n+1},t_{2n-1})<+\infty.
\end{equation}
In particular the same series without the factor $n$ converges.
For any $\lowm^+\leqslant j\leqslant \upm^+$, there holds
\begin{equation}\label{e:6-ddc-finite}
\int_0^{\bfr}\frac{|\log r|\ \Mc_j(\ddc T,r)}{r}\ dr<+\infty.
\end{equation}
\end{proposition}

\proof[Proof of Proposition~\ref{P:6-kappa-bullet}]
Put \(\Lambda_j(r):=|\nu_j(T,r)-\nu_j(T)|\).  Condition
\eqref{condition-general} and Lemma~\ref{L:simultaneous-favorable}, applied
to the finite family \(\{\Lambda_j:\lowm\leq j\leq\upm\}\), give one
favorable sequence $\{t_n\}_{n=1}^\infty$ for all indices and charts such that
\[
 \sum_n\Lambda_j(t_n)<\infty.
\]
We choose it outside the Lelong--Jensen exceptional radii and the atoms of
the finitely many measures.  Condition~(1) in Definition~\ref{D:favorable-seq} also
gives \(\sum_nt_n^{1/4}<\infty\).

Fix \(n\geq1\).  We use \(t_{2n-1}\) as the outer radius and
\(t_{2n'-1}\), where \(n'>n\), as the inner radius.  For
\(j\leq\upm^+\), Lemma~\ref{L:6-source-replacement} gives
\begin{equation}\label{e:6-fixed-endpoint-error}
\begin{split}
 \nu_j(T,t_{2n-1})-\nu_j(T,t_{2n'-1})
 &=\kappa_j(T,t_{2n'-1},t_{2n-1})
   +\mathfrak{S}^{I}_j(t_{2n'-1},t_{2n-1})\\
 &\quad+\mathfrak{S}^{II}_j(t_{2n'-1},t_{2n-1})+O(t_{2n-1}).
\end{split}
\end{equation}
For \(j>\upm^+\), the same formula holds with
\(\mathfrak{S}^{I}_j=\mathfrak{S}^{II}_j=0\).

Inequality~\eqref{e:kappa-Kc} and
\cite[Theorem~13.1]{Nguyen21} bound
\(\kappa_j(T,t_{2n'-1},t_{2n-1})\) uniformly in \(n'\).  Since
\(\mathfrak{S}^{I}_j(t_{2n'-1},t_{2n-1})\) increases as \(n'\) tends to
infinity,~\eqref{e:6-fixed-endpoint-error} shows that it is bounded.  Thus
\[
 \mathfrak{S}^{I}_j(0,t_{2n-1})
 :=\lim_{n'\to\infty}\mathfrak{S}^{I}_j(t_{2n'-1},t_{2n-1})<\infty.
\]
Passing, for each fixed \(n\) and \(j\), to a subsequence along which the
bounded  indicator converges, and using
\(\mathfrak{S}^{II}_j(t_{2n'-1},t_{2n-1})\to 0\), we obtain
\begin{equation}\label{e:6-fixed-endpoint-limit}
\left|
 \lim_{n'\to\infty}\kappa_j(T,t_{2n'-1},t_{2n-1})
 +\mathfrak{S}^{I}_j(0,t_{2n-1})
\right|
\leq \Lambda_j(t_{2n-1})+Ct_{2n-1}.
\end{equation}
Here and below the limit is taken along that subsequence.  Letting the inner radius tend to zero in
\eqref{e:kappa-Kc} gives
\begin{equation}\label{e:6-discrete-Ic-estimate}
\left|
 \lim_{n'\to\infty}\kappa_j(T,t_{2n'-1},t_{2n-1})
 -\Kc_{k-p-j}^\bullet(T,t_{2n-1})
\right|
\leq c\sum_{m=j+1}^{\upm}\Kc_{k-p-m}^\bullet(T,t_{2n-1})
     +ct_{2n-1}^{1/4}.
\end{equation}
Since both \(\Kc_j^\bullet\) and \(\mathfrak{S}^{I}_j\) are non-negative,
\eqref{e:6-fixed-endpoint-limit} and
\eqref{e:6-discrete-Ic-estimate} imply
\[
 \Kc_{k-p-j}^\bullet(T,t_{2n-1})+\mathfrak{S}^{I}_j(0,t_{2n-1})
 \leq c\sum_{m=j+1}^{\upm}\Kc_{k-p-m}^\bullet(T,t_{2n-1})
      +ct_{2n-1}^{1/4}+\Lambda_j(t_{2n-1})+ct_{2n-1}.
\]
Summing in \(n\) and applying decreasing induction on \(j\), starting at
\(\upm\), yields
\begin{equation}\label{e:6-discrete-sums}
 \sum_{n\geq1}\Kc_{k-p-j}^\bullet(T,t_{2n-1})<\infty,
 \qquad
 \sum_{n\geq1}\mathfrak{S}^{I}_j(0,t_{2n-1})<\infty
 \quad(\lowm\leq j\leq\upm).
\end{equation}
Lemma~\ref{L:equivalence-Local-Crit} turns the first conclusion into both
claims in~\eqref{e:6-kappa-finite}.  For $\Mc_j(\ddc T,\rho)$, Fubini's theorem
and the bounds \(2\leq t_{2n-1}/t_{2n+1}\leq8\) give
\begin{equation}\label{e:6-shell-log-comparison}
\begin{split}
 1+\sum_{n\geq1}\mathfrak{S}^{I}_j(0,t_{2n-1})
 &\asymp 1+\sum_{n\geq1}n
   \int_{t_{2n+1}}^{t_{2n-1}}
   \Mc_j(\ddc T,\rho){d\rho\over\rho}\\
 &\asymp 1+\sum_{n\geq1}
   \int_{t_{2n+1}}^{t_{2n-1}}
   |\log\rho|\,\Mc_j(\ddc T,\rho){d\rho\over\rho}.
\end{split}
\end{equation}
Indeed, if \(\rho\in(t_{2n+1},t_{2n-1}]\), then
\(|\log\rho|\asymp n\).  Moreover, the sum of the kernels
\[
 2\left(1-\left({\rho\over t_{2m-1}}\right)^{2(k-p-j)}\right),
 \qquad 1\leq m\leq n,
\]
is bounded above by \(2n\) and below by a fixed positive multiple of
\(n-1\).  The first shell contributes only a finite term and is absorbed by
the constants in~\eqref{e:6-shell-log-comparison}.  This proves
\eqref{e:6-ddc-finite} for \(\lowm\leq j\leq\upm^+\).

There can be one further index.  Namely,
\(\lowm^+\in\{\lowm-1,\lowm\}\).  If
\(j=\lowm^+=\lowm-1\leq\upm^+\), bidegree forces the \(T\)-level
endpoint and the corona terms at this index to vanish.  The computation in
Lemma~\ref{L:6-source-replacement} therefore contains only
\[
 \mathfrak{S}^{I}_j(t_{2n'-1},t_{2n-1})
 =\int_{t_{2n'-1}}^{t_{2n-1}}
 2\left(1-\left({\rho\over t_{2n-1}}\right)^{2(k-p-j)}\right)
 \Mc_j(\ddc T,\rho){d\rho\over\rho}.
\]
Letting \(n'\to\infty\) gives
\[
 0\leq\mathfrak{S}^{I}_j(0,t_{2n-1})\leq Ct_{2n-1}.
\]
Thus \(\sum_n\mathfrak{S}^{I}_j(0,t_{2n-1})<\infty\), and
\eqref{e:6-shell-log-comparison} proves
\eqref{e:6-ddc-finite} at this index.  These indices exhaust the full range
\([\lowm^+,\upm^+]\); if that interval is empty, assertion~\eqref{e:6-ddc-finite} is
vacuous.  Finally, the uniform bounds for the mass indicators on the compact
radius interval \([t_1,\bfr]\) show that the integral over this interval is finite.
\endproof
\begin{lemma}\label{L:6-ddc-kappa-comparison}
For \(\lowm^+\leq q\leq\upm^+\) and \(0<r\leq\bfr\), there is a
constant \(c>0\) such that
\begin{equation}\label{e:6-ddc-kappa-comparison}
 \big|\kappa_q^\bullet(\ddc T,r)\big|
 \leq c\left(\sum_{m=\lowm^+}^{\upm^+}
 \Mc_m(\ddc T,r)+r^{1/4}\right).
\end{equation}
Consequently,~\eqref{e:6-ddc-finite} implies
\[
 \int_0^{\bfr}{|\kappa_q^\bullet(\ddc T,r)|\over r}\,dr<\infty .
\]
\end{lemma}
\proof
The current \(\ddc T\) is positive and closed.  The mass-indicator estimate
\cite[Theorem~8.1]{Nguyen21}, applied to \(\ddc T\), followed by  Proposition~\ref{P:kappa-Kc}, gives
\[
 \Kc_q^\bullet(\ddc T,r)
 \leq c\sum_{j=\lowm^+}^{\upm^+}\Mc_j(\ddc T,r)+cr.
\]
Applying the corona comparison in the same proposition, with \(p\) replaced by
\(p+1\), proves~\eqref{e:6-ddc-kappa-comparison}.  Since we may take
\(\bfr<e^{-1}\), condition~\eqref{e:6-ddc-finite} implies
\[
 \int_0^{\bfr}\Mc_j(\ddc T,r){dr\over r}<\infty
 \qquad\text{for}\qquad \lowm^+\leq j\leq\upm^+.
\]
Dividing~\eqref{e:6-ddc-kappa-comparison} by \(r\), integrating, and using
\(\int_0^{\bfr}r^{-3/4}\,dr<\infty\) proves the last assertion.
\endproof

\proof[Proof of Theorem~\ref{T:strongly-admissible-case}]
Proposition~\ref{P:6-kappa-bullet} gives
\begin{equation}\label{e:6-Kc-finite}
 \int_0^{\bfr}{\Kc_{k-p-j}^\bullet(T,r)\over r}\,dr<\infty
 \quad(\lowm\leq j\leq\upm),\qquad
 \int_0^{\bfr}{|\log r|\,\Mc_q(\ddc T,r)\over r}\,dr<\infty
 \quad(\lowm^+\leq q\leq\upm^+).
\end{equation}
We verify the three hypotheses of Theorem~\ref{T:Local-Crit} in every local
holomorphic chart meeting \(\overline B\).
Fix a point of \(\overline B\).  After shrinking a chart, one of the
partition functions satisfies \(\theta_\ell\geq c>0\) there.  Positivity of
the representative current then bounds the mass indicator in that chart by a
constant times the corresponding sum in
\eqref{e:6-Kc-finite}.  Thus the estimates below pass to the local
holomorphic coordinates required in Theorem~\ref{T:Local-Crit}.

First, applying Tangent Theorem  I (Theorem 1.5) in \cite{Nguyen21} yields
\(\nu_j(T,r)\to\nu_j(T)\), hence
\(\limsup_{r\to0+}\nu_j(T,r)<\infty\).  Second, letting the inner endpoint
tend to zero in~\eqref{e:kappa-Kc}, dividing by \(r\), and using the
first part of~\eqref{e:6-Kc-finite} gives
\[
 \int_0^{\bfr}{|\kappa_j^\bullet(T,r)|\over r}\,dr<\infty
 \qquad(\lowm\leq j\leq\upm).
\]
In the local holomorphic coordinates these indicators are non-negative, so
this is condition~(2) of Theorem~\ref{T:Local-Crit}.  Third,
Lemma~\ref{L:6-ddc-kappa-comparison} and the second part of
\eqref{e:6-Kc-finite} give
\[
 \int_0^{\bfr}{|\kappa_q^\bullet(\ddc T,r)|\over r}\,dr<\infty
 \qquad(\lowm^+\leq q\leq\upm^+).
\]

Theorem~\ref{T:Local-Crit} therefore gives a unique tangent current in every
chart.  The local tangent currents agree on overlaps by uniqueness, and a
partition of unity patches them to a unique tangent current along \(B\).
\endproof

%%%%%%%%%%%%%%%%%%%%%%%%%%%%%%%%%%%%%%%%%%%%%%%%%%%%%%%%%%%%%%%%%%%%%%%%%%%%%%%%
%%%%%%%%%%%%%%%%%%%%%%%%%%%%%%%%%%%%%%%%%%%%%%%%%%%%%%%%%%%%%%%%%%%%%%%%%%%%%%%%%

\section{Semi-local criterion}\label{S:Semi-local-context}

The main purpose of this section is to prove Theorem~\ref{T:main_2} (Main Theorem II).

 \subsection{Technique of admissible  estimates}\label{SS:technique-admissible}

 We recall some  elements of the  technique of admissible  estimates which has been developed in \cite[Chapters~7 and~8]{Nguyen21}
 (see also \cite[Section 5]{Nguyen25} for a refinement).

Let $\omega$ be  a Hermitian  metric  on $V.$
Let $\bfj=(j_1,j_2,j_3,j_4)$ with $j_1,j_3,j_4\in\N $ and $j_2\in{1\over 4}\N,$ and
$k-p-j_1-j_3\geq 0.$ Let $0\leq s<r\leq\bfr.$ Consider a positive current $T$  on $\bfU.$  Define
\begin{equation}\label{e:I_bfj}\begin{split}  I_{\bfj}(s,r)&:=\int_{\Tube(B,s,r)}\tau_*T\wedge \varphi^{j_2}(c_1-c_2\varphi)^{j_4}\hat\beta^{k-p-j_1-j_3}\wedge
(\pi^*\omega)^{j_3}\wedge \hat\alpha^{j_1},\\
I^\hash_{\bfj}(s,r)&:=\int_{\Tube(B,s,r)}T^\hash_{s,r}\wedge \varphi^{j_2}(c_1-c_2\varphi)^{j_4}\hat\beta^{k-p-j_1-j_3}\wedge
(\pi^*\omega)^{j_3}\wedge \hat\alpha^{j_1}.
\end{split}
\end{equation}
We define  $I_\bfj(r)$ and $I^\hash_\bfj(r)$ similarly  replacing the current $T^\hash_{s,r}$ (resp.  the domain of integration $\Tube(B,s,r)$) by
$T^\hash_r$  (resp. $\Tube(B,r)$).
\begin{remark}\label{R:I_bfj}
 \rm  Observe that $\Kc_{j,q}(T,r)=I^\hash_{(q,0,j,0)}(r)$ and $\Kc_{j,q}(T,s,r)=I^\hash_{(q,0,j,0)}(s,r).$
\end{remark}
 Let $\omega^{(j_3)}$ be a  $\Cc^1$-smooth  real  $(1,1)$-form  on $V_0.$ Define also
\begin{equation}\label{e:wide_I_bfj}\begin{split}  \widetilde I_{\bfj}(s,r)&:=\int_{\Tube(B,s,r)}\tau_*T\wedge \varphi^{j_2}(c_1-c_2\varphi)^{j_4}\hat\beta^{k-p-j_1-j_3}\wedge
(\pi^*\omega^{(j_3)})\wedge \hat\alpha^{j_1},\\
\widetilde I^\hash_{\bfj}(s,r)&:=\int_{\Tube(B,s,r)}T^\hash_{s,r}\wedge \varphi^{j_2}(c_1-c_2\varphi)^{j_4}\hat\beta^{k-p-j_1-j_3}\wedge
(\pi^*\omega^{(j_3)})\wedge \hat\alpha^{j_1}.
\end{split}
\end{equation}
We define  $ \widetilde I_\bfj(r)$ and $ \widetilde I^\hash_\bfj(r)$ similarly  replacing the current $T^\hash_{s,r}$ (resp.  the domain of integration $\Tube(B,s,r)$) by
$T^\hash_r$  (resp. $\Tube(B,r)$).

Recall  from \cite[Lemma~8.4]{Nguyen21} the  following technical  key result.
\begin{lemma}\label{L:spec-wedge}  There are   constants $c,c_0$ independent of $T$    such that the   following inequality holds for  $0<s<r<\bfr:$
 \begin{equation*}
|I_\bfj(s,r)- I^\hash_\bfj(s,r)|^2 \leq c\big(\sum_{\bfj'} I^\hash_{\bfj'}(s-c_0s^2,r+c_0r^2)\big)\big ( \sum_{\bfj''} I^\hash_{\bfj''}(s-c_0s^2,r+c_0r^2) \big).
\end{equation*}
Here, on the RHS:
\begin{itemize} \item[$\bullet$] the first sum  is taken over a finite number of multi-indices    $\bfj'=(j'_1,j'_2,j'_3,j'_4)$ as above  such that  $j'_1\leq  j_1$  and $j'_2\geq j_2;$ and either ($j'_3\leq j_3$) or ($j'_3>j_3$ and $j'_2\geq j_2+{1\over 2}$).
\item  the second sum   is taken over  a finite number of multi-indices $\bfj''=(j''_1,j''_2,j''_3,j''_4)$ as above   such that   either  ($j''_1< j_1$)
or ($j''_1=j_1$ and $j''_2\geq {1\over 4}+j_2$) or ($j''_1=j_1$ and $j''_3<j_3$).
\end{itemize}
\end{lemma}

\subsection{Preparatory results}

\begin{proposition}\label{P:main} Let $T\in \SH^{p;3,3} (B).$ Let $0\leq p\leq k$ and $\lowm \leq j\leq \upm$ and set $\bfj:=(k-p-j,0,j,0).$
Let $0\leq s<r\leq \bfr.$
Then   $|I_\bfj (s,r) - I^\hash_\bfj(s,r)|\leq  cr^{1/4}.$
\end{proposition}
\proof
Applying  Lemma
\ref{L:spec-wedge} and using Proposition \ref{P:Kc_j,q}, the proof follows along the same lines as those given in   \cite[Proposition 4.5]{NguyenTruong}.
\endproof

The following is  the counterpart in the class of positive plurisuhharmonic  currents of  \cite[Proposition 4.6]{NguyenTruong}
\begin{proposition}\label{P:main-bis}  There is a constant $c>0$  such that for every   current
   $T\in \widetilde\SH^{p;3,3}(\bfU,\bfW)$ and $0\leq s<r\leq \bfr,$ the following   assertions hold:
  \begin{enumerate}
   \item
  $$    c^{-1}\big(\sum_{j=\lowm}^\upm \Kc_{k-p-j,j}(T, B,s,r) +r^{1\over 4} \big)\leq  \sum_{j=\lowm}^\upm |  \kappa_j(T, B,s, r,\tau,h)|+ r^{1\over 4}  \leq c\big(\sum_{j=\lowm}^\upm \Kc_{k-p-j,j}(T, B,s,r) +r^{1\over 4} \big).$$
\item For every $i\in I,$
\begin{equation*}\begin{split}   & c^{-1}\big(\sum_{j=\lowm}^\upm \Kc_{k-p-j,j}(T, B_i\cap B,s,r) +r^{1\over 4} \big)\leq  \sum_{j=\lowm}^\upm |  \kappa_j(T,B_i\cap  B,s, r,\tau,h)|+ r^{1\over 4} \\
&\leq c\big(\sum_{j=\lowm}^\upm \Kc_{k-p-j,j}(T, B_i\cap B,s,r) +r^{1\over 4}  \big).\end{split}\end{equation*}
  \end{enumerate}
 \end{proposition}
\proof
Applying  Lemma
\ref{L:spec-wedge} and using Proposition \ref{P:main}, the proof follows along the same lines as those given in   \cite[Proposition 4.6]{NguyenTruong}.
\endproof

\begin{proposition}\label{P:main-bisbis}  There are constants $c>0$ and $\lambda_j>0$ for $\lowm\leq j\leq \upm$   such that for every   current
   $T\in \widetilde\SH^{p;3,3}(\bfU,\bfW)$ and $0\leq s<r\leq \bfr,$ the following   assertions hold:
  \begin{enumerate}
   \item
  $$    c^{-1}\big(\sum_{j=\lowm}^\upm \Kc_{k-p-j,j}(T, B,s,r) +r^{1\over 4} \big)\leq  \sum_{j=\lowm}^\upm \lambda_j \kappa_j(T, B,s, r,\tau,h)+ r^{1\over 4}  \leq c\big(\sum_{j=\lowm}^\upm \Kc_{k-p-j,j}(T, B,s,r) +r^{1\over 4} \big).$$
\item For every $i\in I,$
\begin{equation*}\begin{split}   & c^{-1}\big(\sum_{j=\lowm}^\upm \Kc_{k-p-j,j}(T, B_i\cap B,s,r) +r^{1\over 4} \big)\leq  \sum_{j=\lowm}^\upm \lambda_j \kappa_j(T,B_i\cap  B,s, r,\tau,h)+ r^{1\over 4} \\
&\leq c\big(\sum_{j=\lowm}^\upm \Kc_{k-p-j,j}(T, B_i\cap B,s,r) +r^{1\over 4}  \big).\end{split}\end{equation*}
  \end{enumerate}
 \end{proposition}
\proof  Let $0\leq q_0\leq \upm$ and  set $j_0:= k-p-q_0.$
  So
\begin{equation} \label{e:I_vs_Kc}\kappa_{j_0}(T, B,s, r,\tau,h)= I_{q_0,0,j_0,0}(T,s,r) \quad \text{and}\quad  I^\hash_{j_1,0,q_0+j_0-j_1,0}(T,s,r)=\Kc_{ k-p-j_1,j_1}(T, B,s,r).
\end{equation}
We set
\begin{equation}\label{e:Cal-I}
\begin{split}
 \Ic_{j_0}(T,s,r)&:=\kappa_{j_0}(T, B,s, r,\tau,h)- \sum_{\lowm\leq j_1<q_0} {q_0\choose j_1} (-1)^{q_0-j_1}c_1^{q_0-j_1} \Kc_{k-p-j_1,j_1}(T, B,s, r)\\
 &-\Kc_{k-p-j_0,j_0}(T, B,s,r).
 \end{split}
\end{equation}
By Proposition \ref{P:main},  $\Kc^-_{q_0}(T,s,r)\lesssim r^2$ and $\Kc_q(T,s,r)\lesssim 1.$ Hence,
\begin{equation}\label{e:P-Lc-bullet_finite(8)}
 |\Ic_{j_0}(T,s,r)|\leq    cr^{1\over 4}
 .
\end{equation}
We  will prove by decreasing induction on $j_0:\  \lowm\leq j_0\leq \upm$ that there are constants $c>0$ and $\lambda_j>0$ such that
\begin{equation}\label{e:induction}   c^{-1}\big(\sum_{j=\lowm}^{j_0} \Kc_{k-p-j,j}(T, B,s,r) +r^{1\over 4} \big)\leq  \sum_{j=\lowm}^{j_0} \lambda_j\kappa_j(T, B,s, r,\tau,h)+ r^{1\over 4}  \leq c\big(\sum_{j=\lowm}^{j_0} \Kc_{k-p-j,j}(T, B,s,r) +r^{1\over 4} \big).
\end{equation}
Applying \eqref{e:Cal-I} and \eqref{e:P-Lc-bullet_finite(8)} for $j=\upm$ yields that
\begin{equation*}
|\kappa_{\lowm}(T, B,s, r,\tau,h)-  \Kc_{k-p-\lowm,\lowm}(T, B,s, r)|\leq    cr^{1\over 4}.
\end{equation*}
This  proves \eqref{e:induction} for $j_0=\upm.$

Suppose \eqref{e:induction} for $j_0+1.$ We need to show  \eqref{e:induction} for $j_0.$
 Putting  \eqref{e:Cal-I} and \eqref{e:P-Lc-bullet_finite(8)} together, we get that
 \begin{eqnarray*}
 \kappa_{j_0}(T, B,s, r,\tau,h)+r^{1\over 4}&\leq& c( \sum_{\lowm\leq j_1<q_0} {q_0\choose j_1} c_1^{q_0-j_1} \Kc_{k-p-j_1,j_1}(T, B,s, r)+\Kc_{k-p-j_0,j_0}(T, B,s,r)+r^{1\over 4}),\\
 \Kc_{k-p-j_0,j_0}(T, B,s,r)+r^{1\over 4}&\leq& c( \sum_{\lowm\leq j_1<q_0} {q_0\choose j_1} c_1^{q_0-j_1} \Kc_{k-p-j_1,j_1}(T, B,s, r)+\kappa_{j_0}(T, B,s, r,\tau,h)+r^{1\over 4}).
 \end{eqnarray*}
 This, combined with  the  induction hypothesis (that is, \eqref{e:induction} for $j_0+1$),
 completes the proof of \eqref{e:induction} for $j_0.$  The proof of assertion (1) is thereby completed.

The proof of assertion (2) is  similar.
\endproof
\subsection{Proof of the Main Theorem II}

The following result is needed.
\begin{lemma}\label{L:comparison-two-tau-two-h} {\rm (Nguyen  \cite[Lemma 11.3]{Nguyen25})} Let $\tau'_i$ be a  strongly admissible  map for $B_i,$ and $h'_i$   a Hermitian metric  on $\E|_{\overline B_i}$ for $i\in I.$ Let $T$ be a positive  $(p,p)$-current on $X.$
Then the following assertions hold:
\begin{enumerate}
 \item There is a constant $c>0$ independent of $T $ such that such for every $i\in I,$
$$c^{-1}\Kc_{j,k-p-j}(T,B,0,c^{-1} r,\tau'_i,h')\leq \Kc_{j,k-p-j}(T,B,0,r,\tau_i,h)\leq c\Kc_{j,k-p-j}(T,B,0,cr,\tau'_i,h').$$
\item  The  following integrals  are  either simultaneously finite or  simultaneously infinite:  $$ \sum_{j=\lowm}^\upm \int_0^{\bfr} {\Kc_{j,k-p-j}(T,B_i\cap B ,0,r,\tau_i,h)\over  r}dr\quad\text{and}\quad  \sum_{j=\lowm}^\upm \int_0^{\bfr} {\Kc_{j,k-p-j}(T,B_i\cap B,0,r,\tau'_i,h')\over  r}dr.$$
\end{enumerate}
\end{lemma}

\proof[End of the proof of Theorem~\ref{T:main_2} {\rm (Main Theorem II)}]
By Proposition \ref{P:main-bisbis}  there is a constant $c>0$  such that for every
   $T\in \widetilde\SH^{p;3,3} (\bfU,\bfW)$ and $0<r\leq \bfr,$
\begin{equation*}\sum_{j=\lowm}^\upm \Kc_{k-p-j,j}(T, B_i\cap B,0,r) \leq c\big( \sum_{j=\lowm}^\upm \lambda_j  \kappa^\bullet_j(T,B_i\cap  B, r,\tau,h)+ r^{1\over 4} \big).
\end{equation*}
This,  combined with  the assumption  for $i,$ implies that
\begin{equation*} \int_0^{r_0} {
      \sum_{j=\lowm}^\upm    \Kc_{k-p-j,j}(T, B_i\cap B,0,r)        \over r}dr
   \lesssim  \sum_{j=\lowm}^\upm\int_0^{r_0} \lambda_j{  \kappa_j(T,B_i\cap  B,r/2, r,\tau,h)\over r}dr
   +\int_0^{r_0}{r^{-3\over 4}}dr
   .
  \end{equation*}
  Hence, the result follows.
\endproof
%%%%%%%%%%%%%%%%%%%%%%%%%%%%%%%%%%%%%%%%%%%%%%%%%%%%%%%%%%%%%%%%%%%%%%%%%%%%%%%%%%%%
%%%%%%%%%%%%%%%%%%%%%%%%%%%%%%%%%%%%%%%%%%%%%%%%%%%%%%%%%%%%%%%%%%%%%%%%%%%%%%%%%%%%
\section{Optimality of the sufficient condition on uniqueness}\label{S:Optimality}
This section proves Theorem~\ref{T:prescribed-set-optimality-intro} (Theorem~\ref{T:projective-prescribed-set-optimality} - Main Theorem III),
and Theorem~\ref{T:binomial-conservation-intro} (Proposition~\ref{P:FS-binomial-conservation}), together with the
intermediate Lowest and descending optimality statements below.

When $V=\{0\}\subset\C^k$ and $p=1$, Kiselman \cite{Kiselman} and Blel--Demailly--Mouzali \cite{BlelDemaillyMouzali} constructed explicit examples showing that condition~(ii) in Theorem~\ref{T:BDM} is optimal.
The latter construction also characterizes the tangent currents of a positive closed $(1,1)$-current; see \cite[Theorem~4.1]{BlelDemaillyMouzali}.
We refer to this input as the \emph{K-BDM construction}.

Throughout this section,
\[
X=\P^k,\qquad V=\P^l\subset X, \qquad 1\leq p\leq k-1,
\]
where $V$ is the standard linear subspace.
Fix $h$ on $N_{V/X}$ to be the product Fubini--Study metric specified below.
The admissible index set is
\[
\mathcal J:=\{\lowm,\lowm+1,\ldots,\upm\}.
\]
We normalize the Fubini--Study form $\omega$ on $V$ by $\int_V\omega^l=1$.
Once the holomorphic admissible map $\tau$ has been chosen below, it remains fixed throughout this section.
We therefore suppress $\omega$, $\tau$, and $h$ from the mass-indicator notation and write
\[
\nu_j(T,V,r):=\nu_j(T,V,r,\omega,\tau,h), \qquad \nu_j(T,V):=\lim_{r\to0+}\nu_j(T,V,r).
\]

We define regular and $\eta$-critical indices for a given current $T$ with respect to a continuous function $\eta:(0,r_0]\to[0,+\infty)$ with $\eta(r)\to 0$ as $r\to 0+$, to describe which indices among $\mathcal J$ satisfies our summability condition of the uniqueness in the previous sections and which does not satisfy.
\begin{definition}
\label{D:regular-critical-indices} For the fixed triple $(k,l,p)$, let $T$ be a positive closed $(p,p)$-current on $X$ such that $\nu_j(T,V)$ exists for every $j\in\mathcal J$.
Fix $r_0>0$ sufficiently small and a continuous increasing function $\eta:(0,r_0]\to[0,+\infty)$ such that $\eta(r)\to0$ as $r\to0+$.
An index $j\in\mathcal J$ is called \emph{regular for $T$} if
\[
\int_0^{r_0}{|\nu_j(T,V,r)-\nu_j(T,V)|\over r}\,dr<+\infty,
\]
and \emph{$\eta$-critical for $T$} if
\[
\int_0^{r_0}\eta(r){|\nu_j(T,V,r)-\nu_j(T,V)|\over r}\,dr<+\infty, \qquad \int_0^{r_0}{|\nu_j(T,V,r)-\nu_j(T,V)|\over r}\,dr=+\infty.
\]
These notions depend only on the behavior as $r\to0+$ and hence are unchanged if $r_0$ is decreased.
\end{definition}

We first prove the following result by extending the K-BDM construction to the present setting.

\begin{theorem}\label{T:lowest-optimality-intro}
For every function $\eta$ as in Definition~\ref{D:regular-critical-indices}, there is a positive closed $(p,p)$-current $T$ on $X$, with non-unique tangent currents along $V$, such that
\[
\{j\in\mathcal J:j\text{ is $\eta$-critical for }T\}
=\begin{cases}
\{\lowm\}=\{0\},&p>l,\\
\{\lowm,\lowm+1\}=\{l-p,l-p+1\},&p\leq l,
\end{cases}
\]
and every remaining index is regular for $T$.
\end{theorem}

We refer to this property of the lowest set as \emph{Lowest optimality}.
In the second case $\lowm+1\leq\upm$, since $p\geq1$ and $k-l\geq1$.
This construction proves only Lowest optimality and leaves open the optimality question for the other admissible indices.
The modification in Corollary~\ref{C:top-indicator-not-sufficient} leaves the critical indices unchanged.

As a first step, we require a given index $j$ to be $\eta$-critical and every index above $j$ to be regular, without imposing a condition below $j$.
We say that $j$ \emph{satisfies descending optimality} if, for every function $\eta$ as in Definition~\ref{D:regular-critical-indices}, there is a positive closed $(p,p)$-current $T$ on $X$, with non-unique tangent currents along $V$, satisfying these requirements.
We have the following result.

\begin{theorem}\label{T:descending-optimality-intro}
The following statements hold.
\begin{enumerate}
\item If $p>l$, every $j\in\mathcal J$ satisfies descending optimality.
\item If $p\leq l$, every $j\in\mathcal J$ with $j\geq\lowm+1$ satisfies descending optimality.
\end{enumerate}
\end{theorem}

There is a geometric reason why we have to treat the case $p\leq l$ separately.
For the fixed product Fubini--Study metric, the indicator deviations satisfy the following binomial conservation law.

\begin{theorem}\label{T:binomial-conservation-intro}
{\rm (Proposition~\ref{P:FS-binomial-conservation})}
Assume $p\leq l$.
For every positive closed $(p,p)$-current $T$ on $X$, one has
\[
\sum_{j=l-p}^{\upm}\binom{k-l}{j-(l-p)}
\bigl(\nu_j(T,V,r)-\nu_j(T,V,s)\bigr)=0
\]
for $0<s<r<r_0$ with both $s$ and $r$ outside the usual countable exceptional set of radii.
\end{theorem}

Consequently, if every index except one is regular, the remaining index is regular as well.
Thus, when $p\leq l$, there cannot be exactly one $\eta$-critical index while all the other indices are regular.
In particular, $\lowm$ does not satisfy descending optimality.
Together with Theorem~\ref{T:descending-optimality-intro}, this determines exactly which indices satisfy descending optimality.

We now ask which subsets of $\mathcal J$ can occur as the set of $\eta$-critical indices of a current with non-unique tangent currents, with every remaining index regular.
Recall from Definition~\ref{D:prescribed-set-optimality} that a nonempty set $\mathcal S\subset\mathcal J$ \emph{satisfies prescribed-set optimality} if, for every function $\eta$ as above, there is a positive closed $(p,p)$-current $T$ on $X$, with non-unique tangent currents along $V$, such that the indices in $\mathcal S$ are $\eta$-critical and all others are regular.
The following theorem gives the complete answer.

\begin{theorem}\label{T:prescribed-set-optimality-intro}
{\rm (Theorem~\ref{T:projective-prescribed-set-optimality} - Main Theorem III)}
The following statements hold.
\begin{enumerate}
\item If $p>l$, every nonempty subset $\mathcal S\subset\mathcal J$ satisfies prescribed-set optimality.
\item If $p\leq l$, a nonempty subset $\mathcal S\subset\mathcal J$ satisfies prescribed-set optimality if and only if $|\mathcal S|\geq2$.
\end{enumerate}
\end{theorem}

We first describe the projective geometry in Subsection~\ref{SS:projective-geometry} and develop the K-BDM construction in Subsection~\ref{SS:K-BDM-shells}.
The proofs of Theorems~\ref{T:lowest-optimality-intro}, \ref{T:descending-optimality-intro}, and~\ref{T:binomial-conservation-intro} are given in Subsections~\ref{SS:raising-bidegree}, \ref{SS:common-smooth-alternating}, and~\ref{SS:binomial-conservation}, respectively.
To prove Theorem~\ref{T:prescribed-set-optimality-intro}, we construct singletons and adjacent pairs in Subsection~\ref{SS:singletons-adjacent-pairs}, and then use finite positive sums in Subsection~\ref{SS:prescribed-set-classification}.

\begin{figure}[H]
\centering
\begin{minipage}[t]{0.29\textwidth}
\centering
\begin{tikzpicture}[
  x=0.72cm,y=0.72cm,
  every node/.append style={font=\scriptsize},
  bound/.style={draw=blue!72!black,densely dashed,line width=1.05pt},
  admissible/.style={fill=black!78},
  critical/.style={draw=red!72!black,line width=1.05pt}
]
  \draw[->,line width=.65pt] (-.35,0) -- (3.55,0)
    node[below right=1pt] {$j$};
  \draw[->,line width=.65pt] (0,-.35) -- (0,3.55)
    node[above left=1pt] {$l$};
  \foreach \x in {0,...,3}{
    \draw (\x,.07) -- (\x,-.07);
    \node[below=3pt] at (\x,0) {$\x$};
  }
  \foreach \y in {1,...,3}{
    \draw (.07,\y) -- (-.07,\y);
    \node[left=3pt] at (0,\y) {$\y$};
  }
  \draw[bound] (0,0) -- (0,1) -- (2,3);
  \draw[bound] (0,0) -- (3,3);
  \node[blue!72!black,above left=2pt] at (2,3) {$\lowm$};
  \node[blue!72!black,above right=2pt] at (3,3) {$\upm$};
  \foreach \ll in {0,...,3}{
    \pgfmathtruncatemacro{\lo}{max(0,\ll-1)}
    \pgfmathtruncatemacro{\hi}{min(\ll,3)}
    \foreach \jj in {\lo,...,\hi}{
      \fill[admissible] (\jj,\ll) circle (1.7pt);
      \draw[critical] (\jj,\ll) circle (3.0pt);
    }
  }
\end{tikzpicture}

\smallskip
{\small (a) $p=1$, $k=4$: \textsection\,\ref{SS:K-BDM-shells}}
\end{minipage}\hfill
\begin{minipage}[t]{0.335\textwidth}
\centering
\begin{tikzpicture}[
  x=0.55cm,y=0.55cm,
  every node/.append style={font=\scriptsize},
  bound/.style={draw=blue!72!black,densely dashed,line width=1.05pt},
  admissible/.style={fill=black!78},
  critical/.style={draw=red!72!black,line width=1.05pt}
]
  \draw[->,line width=.65pt] (-.55,0) -- (4.75,0)
    node[below right=1pt] {$j$};
  \draw[->,line width=.65pt] (0,-.55) -- (0,6.75)
    node[above left=1pt] {$l$};
  \foreach \x in {0,...,4}{
    \draw (\x,.12) -- (\x,-.12);
    \node[below=3pt] at (\x,0) {$\x$};
  }
  \foreach \y in {1,...,6}{
    \draw (.12,\y) -- (-.12,\y);
    \node[left=3pt] at (0,\y) {$\y$};
  }
  \draw[bound] (0,0) -- (0,3) -- (3,6);
  \draw[bound] (0,0) -- (4,4) -- (4,6);
  \node[blue!72!black,above left=2pt] at (3,6) {$\lowm$};
  \node[blue!72!black,right=3pt] at (4,5.3) {$\upm$};
  \foreach \ll in {0,...,6}{
    \pgfmathtruncatemacro{\lo}{max(0,\ll-3)}
    \pgfmathtruncatemacro{\hi}{min(\ll,4)}
    \foreach \jj in {\lo,...,\hi}{
      \fill[admissible] (\jj,\ll) circle (1.7pt);
    }
  }
  \foreach \ll/\jj in {0/0,1/0,2/0,3/0,3/1,4/1,4/2,
    5/2,5/3,6/3,6/4}{
    \draw[critical] (\jj,\ll) circle (3.0pt);
  }
\end{tikzpicture}

\smallskip
{\small (b) $p=3$, $k=7$: \textsection\,\ref{SS:raising-bidegree}}
\end{minipage}\hfill
\begin{minipage}[t]{0.335\textwidth}
\centering
\begin{tikzpicture}[
  x=0.55cm,y=0.55cm,
  every node/.append style={font=\scriptsize},
  bound/.style={draw=blue!72!black,densely dashed,line width=1.05pt},
  admissible/.style={fill=black!78},
  critical/.style={draw=red!72!black,line width=1.05pt}
]
  \draw[->,line width=.65pt] (-.55,0) -- (4.75,0)
    node[below right=1pt] {$j$};
  \draw[->,line width=.65pt] (0,-.55) -- (0,6.75)
    node[above left=1pt] {$l$};
  \foreach \x in {0,...,4}{
    \draw (\x,.12) -- (\x,-.12);
    \node[below=3pt] at (\x,0) {$\x$};
  }
  \foreach \y in {1,...,6}{
    \draw (.12,\y) -- (-.12,\y);
    \node[left=3pt] at (0,\y) {$\y$};
  }
  \draw[bound] (0,0) -- (0,3) -- (3,6);
  \draw[bound] (0,0) -- (4,4) -- (4,6);
  \node[blue!72!black,above left=2pt] at (3,6) {$\lowm$};
  \node[blue!72!black,right=3pt] at (4,5.3) {$\upm$};
  \foreach \ll in {0,...,6}{
    \pgfmathtruncatemacro{\lo}{max(0,\ll-3)}
    \pgfmathtruncatemacro{\hi}{min(\ll,4)}
    \foreach \jj in {\lo,...,\hi}{
      \fill[admissible] (\jj,\ll) circle (1.7pt);
    }
  }
  \foreach \ll/\jj in {0/0,1/1,2/0,2/2,3/0,3/3,
    4/1,4/2,4/4,5/2,5/4,6/3,6/4}{
    \draw[critical] (\jj,\ll) circle (3.0pt);
  }
\end{tikzpicture}

\smallskip
{\small (c) $p=3$, $k=7$: \textsection\,\ref{SS:prescribed-set-classification}}
\end{minipage}

\smallskip
{\scriptsize\tikz[baseline=-.5ex]{\fill[black!78] (0,0) circle (1.7pt);}
 admissible index\qquad
 \tikz[baseline=-.5ex]{\fill[black!78] (0,0) circle (1.7pt);
   \draw[red!72!black,line width=1.05pt] (0,0) circle (3pt);}
 $\eta$-critical index.}
\end{figure}

The two blue dashed polygonal lines represent $j=\lowm=\max(0,l-p)$ and $j=\upm=\min(l,k-p)$, and the solid dots are precisely the admissible indices.
The $(1,1)$-current constructed in Subsection~\ref{SS:K-BDM-shells} has exactly the circled $\eta$-critical indices in the first panel.
The $(p,p)$-current constructed in Subsection~\ref{SS:raising-bidegree} has exactly those in the second panel, as asserted in Theorem~\ref{T:lowest-optimality-intro}.
Theorem~\ref{T:prescribed-set-optimality-intro} gives more general prescribed sets of $\eta$-critical indices, such as those in the third panel.

\subsection{Projective geometry}\label{SS:projective-geometry}

\begin{lemma}\label{L:linear-holomorphic-tube}
Let $X=\P^k$ and let $V=\P^l\subset X$ be the standard linear subspace.
Let $W=\{z=0\}\simeq\P^{k-l-1}$ be the complementary standard linear subspace.
Then $U:=X\setminus W$ is a neighborhood of $V$, and there is a holomorphic admissible biholomorphism $\tau:U\longrightarrow N_{V/X}$.
\end{lemma}

\proof Write $[z:y]=[z_0:\cdots:z_l:y_1:\cdots:y_{k-l}]$, so that $V=\{y=0\}$.
The open set $U$ is covered by $\Omega_i=\{z_i\ne0\}$.
Its affine coordinates are
\begin{equation}\label{E:7-projective-optimality-3}
w^{(i)}_a={z_a\over z_i},\qquad \xi^{(i)}_b={y_b\over z_i}.
\end{equation}
Put $\widetilde F=\C^{k-l}$.
The standard tangent-space description gives
\begin{equation}\label{E:7-projective-optimality-2}
N_{V/X,[L]}\simeq\operatorname{Hom}(L,\widetilde F), \qquad \mathbb E:=N_{V/X} \simeq\mathcal O_V(1)\otimes\widetilde F.
\end{equation}
For the standard frame $s_i=z/z_i$ of $\mathcal O_V(-1)$, the fibre coordinates $\eta_a^{(i)}$ in the dual frame satisfy
\[
\eta_a^{(j)}={z_i\over z_j}\eta_a^{(i)}, \qquad \xi_a^{(j)}={z_i\over z_j}\xi_a^{(i)}.
\]
Hence $(w^{(i)},\xi^{(i)})\mapsto(w^{(i)},\eta^{(i)}=\xi^{(i)})$ glues to a biholomorphism $\tau:U\to\mathbb E$ whose restriction and normal differential along $V$ are the identity.
Thus $\tau$ is admissible.
\endproof

Projectivizing \eqref{E:7-projective-optimality-2} cancels the line-bundle factor and gives the canonical identification
\[
\P(\mathbb E)\simeq V\times\P(\widetilde F) \simeq V\times\P^{k-l-1}.
\]
Let $\omega_{\ver}$ be the normalized Fubini--Study form on the second factor, and use the same notation for its pullback to $\mathbb E\setminus V$.
Equip $\mathcal O_V(1)$ with the dual Fubini--Study metric and $\widetilde F$ with a fixed Euclidean metric.
Their tensor product is the fixed metric $h$ on $\mathbb E$.
In the coordinates $w=(w_a)_{a\ne i}$ and $\xi=(\xi_1,\ldots,\xi_{k-l})$,
\[
\|\xi\|_h^2 =\frac{|\xi_1|^2+\cdots+|\xi_{k-l}|^2}{1+|w|^2}.
\]
Consequently, on $\mathbb E\setminus V$,
\begin{equation}\label{E:7-product-FS-alpha}
\alpha=\ddc\log\|\xi\|_h^2 =2\omega_{\ver}-\pi^*\omega.
\end{equation}
Set
\begin{equation}\label{E:7-projective-optimality-4}
\beta=\ddc\|\xi\|_h^2, \qquad t=t(\xi):=-\log\|\xi\|_h, \qquad \xi\in\mathbb{E}.
\end{equation}
Then $t(A_a\xi)=t(\xi)-\log|a|$.
Under $U\simeq\mathbb E$, the projective fibre coordinate satisfies $[\xi]=[y]$.
Hence $\omega_{\ver}$, and more generally every smooth form in the projective fibre direction, extends smoothly across $W$.

The next Lemma on the Skoda extension across the complementary plane will be used many times in the construction of $T$ in this section.
\begin{lemma}
\label{L:7-Skoda-globalization} Let $0\ne H_Z\subset\widetilde F=\C^{k-l}$ be a linear subspace and put $Z:=\P(\C^{l+1}\oplus H_Z)\simeq\P^d$, where $d>l$.
Put $W_Z:=Z\cap W$, $U_Z:=Z\setminus W_Z$, let $\pi_Z:U_Z\simeq N_{V/Z}\to V$ be the projection, and let $\Omega_Z$ be a Fubini--Study form.
If a positive closed $(q,q)$-current $R$ on $U_Z$ satisfies near $W_Z$
\[
0\leq R\leq C\sum_{a=0}^{\min(l,q)} (\pi_Z^*\omega)^a\wedge\Omega_Z^{q-a},
\]
then its trivial extension is positive and closed on $Z$, with the same germ, mass indicators, and tangent currents along $V$.
\end{lemma}

\proof On $y_\beta\ne0$, put $x=(z_0/y_\beta,\ldots,z_l/y_\beta)\in\C^{l+1}$.
Here $W_Z=\{x=0\}$ and $\pi_Z(x,\zeta)=[x]$, whence
\[
(\pi_Z^*\omega)^a\wedge\Omega_Z^{d-a} \leq C_a|x|^{-2a}d\operatorname{Vol},\qquad \int_0^\epsilon r^{2(l+1)-1-2a}\,dr<+\infty \quad(0\leq a\leq l).
\]
Wedging the assumed bound with $\Omega_Z^{d-q}$ therefore shows that $R$ has locally finite mass near $W_Z$.
Skoda's extension theorem~\cite{Skoda} applies; the last assertion follows from $W_Z\cap V=\varnothing$.
\endproof

\subsection{The Kiselman and Blel--Demailly--Mouzali (K-BDM) shells}\label{SS:K-BDM-shells}

We first construct the K-BDM positive closed $(1,1)$-current $S$.
Its shell mass supplies the required integrability behavior, while its dilates have two distinct limits.

Choose $b_n\in[0,1]$ so that $|b_{n+1}-b_n|\to0$ and both $0$ and $1$ are cluster values.
Choose $\delta_n\downarrow0$ such that
\begin{equation}\label{E:7-projective-optimality-5}
\delta_{n+1}<\frac15\delta_n, \qquad \sum_{n\geq1}\eta\big(e^{-5/\delta_{n-1}}\big)<+\infty.
\end{equation}
This is possible since $\eta(r)\to0$; omitting the finitely many initial scales has no effect on the construction.

Under the identification $\P(\mathbb E)\simeq V\times\P(\widetilde F)$ from Subsection~\ref{SS:projective-geometry}, if $k-l\geq2$, choose a nonconstant real smooth function $f$ on $\P(\widetilde F)$, sufficiently small in $C^2$, so that
\[
\omega_{FS}+s\,\ddc f\geq0, \qquad 0\leq s\leq1.
\]
Set $F(\xi)=f([\xi])$.
If $k-l=1$, choose instead such an $f$ on $V$ and put $F=\pi^*f$.
In either case define
\begin{equation}\label{E:7-projective-optimality-6}
u_n=-(1+\delta_n)t+b_nF-3n, \qquad u=\big(\sup_{n\geq0}u_n\big)^*.
\end{equation}
In the local frame $e_i$, write $\xi=e_i\otimes v$ and $\|e_i\|_h=e^{-\psi_i/2}$.
Then $t=-\log|v|+\psi_i(w)/2$, and, for $k-l\geq2$,
\[
\ddc u_n= \ddc\big(\log|v|+b_nf([v])\big) +\delta_n\ddc\log|v| -{1+\delta_n\over2}\pi^*\ddc\psi_i.
\]
The first two terms are positive and the last one has a uniform horizontal lower bound.
The same conclusion is immediate in the case $k-l=1$.
Hence, for a constant $C>0$ independent of $n$,
\begin{equation}\label{E:7-projective-optimality-7}
S:=C\pi^*\omega+\ddc u
\end{equation}
is a positive closed $(1,1)$-current on $\mathbb E$.

This current is also global on $X$.
Since $\delta_n$ decreases, $F$ is bounded, and the term $-3n$ penalizes later branches, after reindexing $u_0$ is the unique winning branch for $t\ll0$, so that $u=u_0=-(1+\delta_0)t+b_0F$ there.
By \eqref{E:7-product-FS-alpha}, on this outer end
\[
S=\left(C-{1+\delta_0\over2}\right)\pi^*\omega +(1+\delta_0)\omega_{\ver}+b_0\ddc F.
\]
For $k-l\geq2$, the last two terms extend smoothly in the $W$-directions; for $k-l=1$, $F=\pi^*f$.
Since $S\geq0$, in both cases $S\leq C'(\pi^*\omega+\Omega_X)$ near $W$, for a Fubini--Study form $\Omega_X$ on $X$.
Lemma~\ref{L:7-Skoda-globalization} therefore gives a positive closed current on $X$, still denoted by $S$, with the same germ along $V$.

After discarding finitely many indices, the term $(b_{n+1}-b_n)F$ has norm less than $1$.
The comparison in \cite[Chapter~4]{BlelDemaillyMouzali} then applies without change.
The functions $u_n,u_{n+1}$ can compete only in
\[
\mathcal C_n:=\{e^{-5/\delta_n}\leq\|\xi\|_h \leq e^{-2/\delta_n}\},
\]
whereas on
\[
\mathcal C'_n:=\{e^{-2/\delta_n}<\|\xi\|_h <e^{-5/\delta_{n-1}}\}
\]
one has $u=u_n$.
The top indicator of the $(1,1)$-current $S$ is
\begin{equation}\label{E:7-projective-optimality-8}
\nu_l(S,V,r)={1\over r^{2(k-l-1)}} \int_{\{\|\xi\|_h<r\}} S\wedge\pi^*\omega^l\wedge\beta^{k-l-1},
\end{equation}
and, up to the fixed normalization of $\ddc$,
\begin{equation}\label{E:7-projective-optimality-9}
\nu_l(S,V,r)=1+\delta_n \quad\hbox{on }\mathcal C'_n, \qquad 1+\delta_{n+1}\leq\nu_l(S,V,r)\leq1+\delta_n \quad\hbox{on }\mathcal C_n.
\end{equation}
The parameter $b_n$ does not contribute to this mass indicator.
For $k-l\geq2$ this follows from Stokes' formula
\[
\int_{\P(\widetilde F)}\ddc f\wedge\omega_{FS}^{k-l-2}=0,
\]
and for $k-l=1$ from $\pi^*(\ddc f\wedge\omega^l)=0$ by bidegree.
It follows from \eqref{E:7-projective-optimality-5} and the same shell summation as in \cite[Theorem~4.1]{BlelDemaillyMouzali} that
\begin{equation}\label{E:7-projective-optimality-10}
\int_0^{r_0}\eta(r) {\nu_l(S,V,r)-1\over r}\,dr<+\infty.
\end{equation}

On the other hand, every constant-winner annulus contributes a fixed positive amount to the corresponding unweighted integral.
Indeed,
\[
\int_{e^{-2/\delta_n}}^{e^{-5/\delta_{n-1}}} \bigl(\nu_l(S,V,r)-1\bigr){dr\over r} =\delta_n\left({2\over\delta_n}-{5\over\delta_{n-1}}\right) =2-5{\delta_n\over\delta_{n-1}}>1.
\]
Hence
\begin{equation}\label{E:7-projective-optimality-10-divergence}
\int_0^{r_0}{\left|\nu_l(S,V,r)-1\right|\over r}\,dr=+\infty.
\end{equation}

Choose $a_n\to0$ in $\mathcal C'_n$, with logarithmic distance from both boundary components tending to infinity.
On every compact subset of $\mathbb{E}\setminus V$ one then has, for large $n$,
\[
A_{a_n}^*S=C\pi^*\omega+\ddc\big(-(1+\delta_n)t+b_nF\big).
\]
Taking subsequences on which $b_n\to0$ and $b_n\to1$ gives respectively
\begin{equation}\label{E:7-projective-optimality-11}
S^{(0)}=C\pi^*\omega+\ddc(-t), \qquad S^{(1)}=C\pi^*\omega+\ddc(-t+F).
\end{equation}
The local masses are uniformly bounded and both currents have vertical Lelong coefficient $1$, so the convergence extends across the zero section without an additional zero-section component.
The two limits are different: their difference is $\ddc F$; on a projective fibre this restricts to $\ddc f$ if $k-l\geq2$, while for $k-l=1$ it equals $\pi^*\ddc f$.
Since $A_{a_n}^*=(A_{a_n^{-1}})_*$, these are tangent currents in the convention of the preceding sections.

Since $\delta_n\to0$, one has $\nu_l(S,V)=1$.
Equations \eqref{E:7-projective-optimality-10} and \eqref{E:7-projective-optimality-10-divergence} therefore show that the index $l$ is $\eta$-critical, while \eqref{E:7-projective-optimality-11} gives non-unique tangent currents.
If $p=1$ and $p>l$, then $l=0$ and $\mathcal J=\{\lowm\}=\{0\}$, so this is precisely the required critical-index data.
If $p=1$ and $p\leq l$, then
\[
\lowm=l-1,\qquad \upm=l,\qquad \mathcal J=\{l-1,l\}.
\]
On $\mathbb E\setminus V$, formula~\eqref{E:7-product-FS-alpha} and the identities $\omega_{\ver}^{k-l}=0$ and $(\pi^*\omega)^{l+1}=0$ give
\begin{equation}\label{E:lowest-two-indicator-forms}
(\pi^*\omega)^{l-1}\wedge\alpha^{k-l}
=-(k-l)(\pi^*\omega)^l\wedge\alpha^{k-l-1}.
\end{equation}
Wedging with $S$ and applying the Lelong--Jensen formula on $\Tube(V,s,r)$, then letting $s\to0+$ through nonexceptional radii, gives for almost every $r$
\[
\nu_{l-1}(S,V,r)-\nu_{l-1}(S,V) =-(k-l)\bigl(\nu_l(S,V,r)-1\bigr).
\]
Thus $l-1$ and $l$ have the same weighted and unweighted integrability status, and both are $\eta$-critical.
Thus $S$ satisfies Lowest optimality in bidegree $(1,1)$.

\begin{figure}[htbp]
\centering
\begin{tikzpicture}[
  x=0.90cm,
  y=0.90cm,
  >=Latex,
  every node/.style={font=\small},
  paneltitle/.style={font=\small\bfseries,align=center},
  annotation/.style={font=\scriptsize,align=center},
  panel/.style={draw=black!22,rounded corners=3pt,line width=.45pt,fill=black!1}
]
\path[panel] (-7.55,.15) rectangle (7.55,6.55);
\node[paneltitle] at (0,6.08)
  {(a) Kiselman and Blel--Demailly--Mouzali};

\begin{scope}[shift={(-3.65,3.03)},scale=.95]
  \draw[->,gray!60] (-2.90,0) -- (2.90,0);
  \draw[->,gray!60] (0,-2.71) -- (0,2.90);

  \path[fill=blue!15,draw=blue!55] (0,0) circle (2.60);
  \path[fill=white,draw=blue!42,dashed] (0,0) circle (2.18);
  \path[fill=red!14,draw=red!55] (0,0) circle (1.84);
  \path[fill=white,draw=red!42,dashed] (0,0) circle (1.52);
  \path[fill=blue!18,draw=blue!58] (0,0) circle (1.26);
  \path[fill=white,draw=blue!42,dashed] (0,0) circle (1.02);
  \path[fill=red!18,draw=red!58] (0,0) circle (.82);
  \path[fill=white,draw=red!42,dashed] (0,0) circle (.64);
  \fill (0,0) circle (1.1pt);
  \node[below left=1pt] at (0,0) {$0$};

  \draw[->,thick] (-2.52,-2.36) -- (-1.54,-1.42);
  \node[annotation,fill=white,inner sep=1.5pt]
    at (-2.13,-2.55) {dilation};
\end{scope}

\draw[blue!65,line width=2.2pt] (.35,4.55) -- (1.05,4.55);
\node[anchor=west,blue!70!black] at (1.22,4.55) {$\ddc u=T_1$};
\draw[red!65,line width=2.2pt] (.35,3.95) -- (1.05,3.95);
\node[anchor=west,red!70!black] at (1.22,3.95) {$\ddc u=T_0$};
\node[annotation,text width=5.9cm] at (2.60,2.80)
  {$A_{a_n}^*(\ddc u)\longrightarrow T_0,T_1$\\[3pt]
   two tangent limits at $0$};

\path[panel] (-7.55,-6.85) rectangle (7.55,-.15);
\node[paneltitle] at (0,-.62)
  {(b) Linear projective case};

\begin{scope}[shift={(-3.65,-3.78)},scale=1.08]
  \foreach \y in {1.55,-1.85}{
    \path[fill=blue!15,draw=blue!55] (-2.55,\y) rectangle ++(5.10,.30);
  }
  \foreach \y in {1.04,-1.30}{
    \path[fill=red!14,draw=red!55] (-2.55,\y) rectangle ++(5.10,.26);
  }
  \foreach \y in {.62,-.84}{
    \path[fill=blue!18,draw=blue!58] (-2.55,\y) rectangle ++(5.10,.22);
  }
  \foreach \y in {.26,-.44}{
    \path[fill=red!18,draw=red!58] (-2.55,\y) rectangle ++(5.10,.18);
  }

  \draw[very thick,black!75] (-2.72,0) -- (2.72,0);
  \node[annotation,fill=white,inner sep=1.3pt] at (2.88,0) {$V$};
  \draw[<->,thick] (-2.70,-2.56) -- (-2.70,2.75);
  \node[annotation,rotate=90,fill=black!1,inner sep=1.3pt]
    at (-2.96,0) {normal dilation $A_\lambda$};

  \node[blue!70!black,annotation,fill=white,inner sep=1.3pt]
    (upperSone) at (-1.55,2.50) {$S^{(1)}$};
  \draw[->,blue!60] (upperSone.south) -- (-1.55,1.87);
  \node[red!70!black,annotation,fill=white,inner sep=1.3pt]
    (upperSzero) at (1.55,2.50) {$S^{(0)}$};
  \draw[->,red!60] (upperSzero.south) -- (1.55,1.32);
\end{scope}

\node[annotation] at (2.55,-2.25) {$\mathbb{E}=N_{V/X}$};
\node[annotation,text width=5.9cm] at (2.55,-3.45)
  {$A_{a_n}^*S\longrightarrow S^{(0)},S^{(1)}$\\[3pt]
   two tangent limits along $V$};
\end{tikzpicture}
\caption{K-BDM shells at a point and along $V$.  Normal dilations select
two distinct subsequential tangent limits.}
\end{figure}
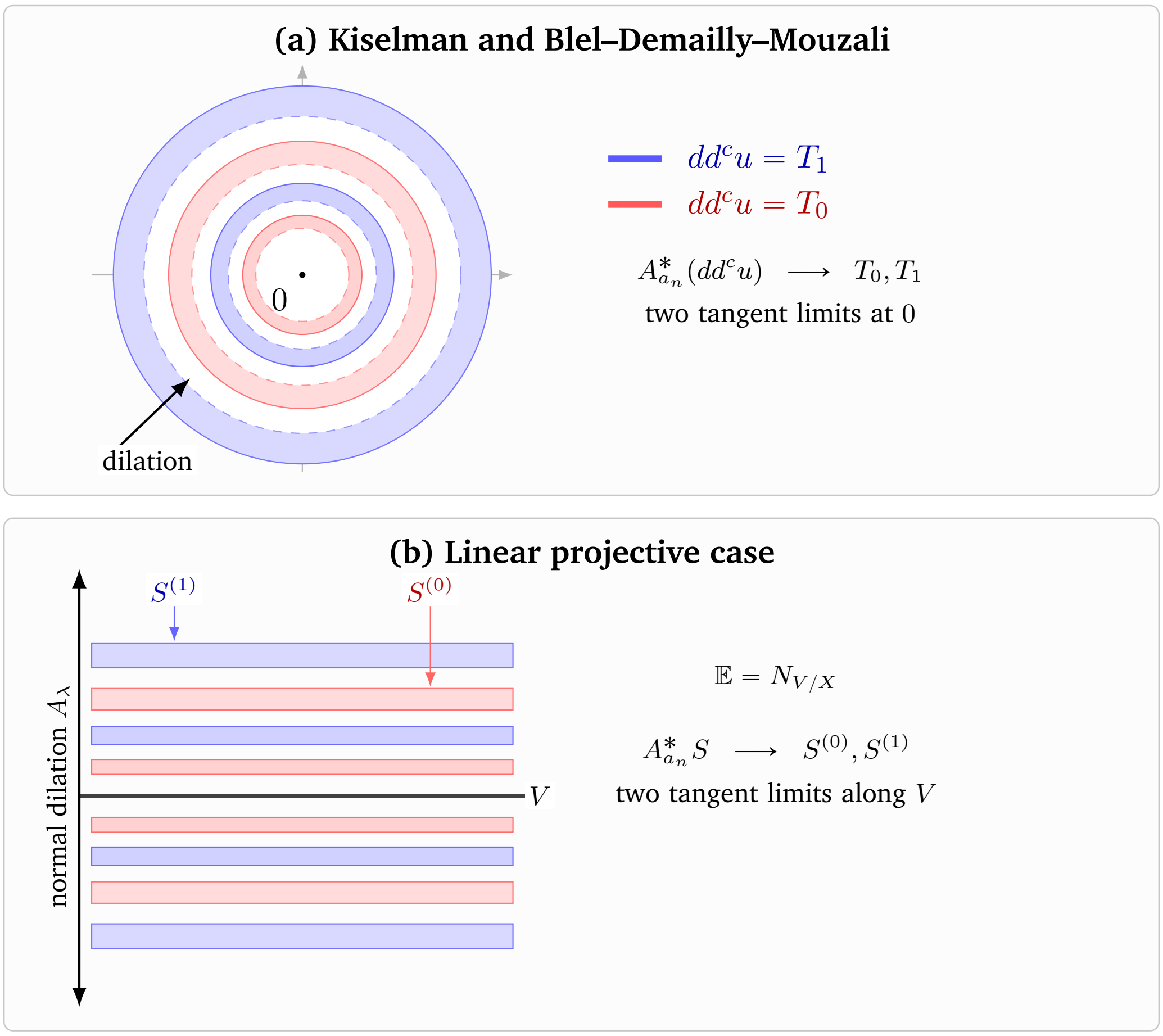

\subsection{Raising the bidegree and Lowest optimality}\label{SS:raising-bidegree}

\begin{theorem}
\label{T:projective-optimality} {\rm (Theorem~\ref{T:lowest-optimality-intro})} The lowest set $\{\lowm\}$ when $p>l$ or  $\{\lowm,\lowm+1\}$ when $p\leqslant l$, satisfies Lowest optimality.
\end{theorem}

\proof[Proof of Theorem~\ref{T:projective-optimality} {\rm (Theorem~\ref{T:lowest-optimality-intro})}] The case $p=1$ was proved in Subsection~\ref{SS:K-BDM-shells}.
Assume $p>1$.
We raise the bidegree of $S$ by one of two elementary procedures, each preserving positivity, closedness, and the two distinct tangent limits.

\smallskip
\noindent
{\it First case: $l+1\geq p$.}
On $U\simeq\mathbb E$, wedge the normal-bundle representative of $S$ with $p-1$ copies of the Fubini--Study form on the base and set
\begin{equation}\label{E:7-projective-optimality-13}
R=S\wedge\pi^*\omega^{p-1}.
\end{equation}
This is a positive closed $(p,p)$-current on $U$.
Since the normal dilations act only in the fibres, they commute with $\pi$ and leave $\pi^*\omega$ fixed.
Consequently the two subsequential limits are
\[
R^{(i)}=S^{(i)}\wedge\pi^*\omega^{p-1}, \qquad i=0,1.
\]
They are still different.
When $k-l\geq2$, their difference has a nonzero vertical part coming from $\ddc F$.
When $k-l=1$, the function $F$ has the form $F=\pi^*f$ for a function $f$ on $V$, and we choose $f$ so that $\ddc f\wedge\omega^{p-1}\ne0$.

\smallskip
\noindent
{\it Second case: $l+1<p$.}
There are not enough horizontal directions on $V$ to use \eqref{E:7-projective-optimality-13}.
Choose instead the standard linear subspace
\[
Y=\P^{k-p+l+1}\subset X, \qquad V\subset Y.
\]
Let $\mathbb E_Y=N_{V/Y}$, $\mathbb E_X=N_{V/X}=\mathbb E$, and let $\iota:\mathbb E_Y\hookrightarrow\mathbb E_X$ be the induced embedding.
The bundle projections fit into the diagram
\[
\begin{CD} \mathbb E_Y @>{\iota}>> \mathbb E_X\\
@V{\pi_Y}VV                 @VV{\pi}V\\
V @>{\mathrm{id}_V}>> V. \end{CD}
\]
In particular,
\[
\pi\circ\iota=\pi_Y, \qquad \iota^*\pi^*\omega=\pi_Y^*\omega.
\]

Since $\operatorname{codim}_X Y=p-l-1$ and $\operatorname{rank}\mathbb E_Y=k-p+1\geq2$, perform the preceding $(1,1)$ shell construction in $\mathbb E_Y$, obtaining $S_Y$, and define
\begin{equation}\label{E:7-projective-optimality-14}
R=\iota_*\big(S_Y\wedge\pi_Y^*\omega^l\big).
\end{equation}
The current inside the parentheses has bidegree $(l+1,l+1)$, while the push-forward adds $(p-l-1,p-l-1)$; hence
\[
(l+1)+(p-l-1)=p,
\]
so $R$ has bidegree $(p,p)$.
Normal dilation commutes with $\iota$, so
\[
R^{(i)}=\iota_*\big(S_Y^{(i)}\wedge\pi_Y^*\omega^l\big), \qquad i=0,1.
\]
These limits are different because the vertical difference is nonzero and $\pi_Y^*\omega^l$ supplies positive horizontal volume.

Both normal-bundle currents above have global representatives on $X$.
Indeed, the outer bound for $S$ in Subsection~\ref{SS:K-BDM-shells}, wedged with $\pi^*\omega^{p-1}$, gives the bound in Lemma~\ref{L:7-Skoda-globalization}; terms of base degree greater than $l$ vanish.
This globalizes \eqref{E:7-projective-optimality-13}.
For \eqref{E:7-projective-optimality-14}, apply the same lemma on $Y$ to $S_Y\wedge\pi_Y^*\omega^l$ across $W_Y:=Y\cap W$, and then push forward by $i_Y:Y\hookrightarrow X$.
These operations do not alter the germs in \eqref{E:7-projective-optimality-13}-- \eqref{E:7-projective-optimality-14}, and hence do not alter the indicators or tangent limits computed above.
We use $R$ for both a global current and its normal-bundle representative.

We now compute exactly which indicator deviations retain the shell defect.
No normalization is needed for this calculation.
Suppose first that $p>l$, so that
\[
\lowm=0,\qquad \upm=\min(l,k-p).
\]
If $l+1=p$, then $R=S\wedge\pi^*\omega^l$; if $l+1<p$, then $R$ is given by \eqref{E:7-projective-optimality-14}.
In both cases the horizontal factor of degree $l$ gives
\[
R\wedge\pi^*\omega^j=0\qquad(j\geq1).
\]
Hence every admissible deviation with $1\leq j\leq\upm$ vanishes identically.
At the lowest index $j=\lowm=0$, Fubini's theorem and, in the second construction, the projection formula give
\[
\nu_0(R,V,r)= \begin{cases} \nu_l(S,V,r),&l+1=p,\\
\nu_l(S_Y,V,r),&l+1<p, \end{cases}
\]
where the product metric on $\mathbb E_X$ is chosen to restrict to the metric used on $\mathbb E_Y$.

Suppose next that $p\leq l$, so that
\[
\lowm=l-p,\qquad \upm=\min(l,k-p).
\]
Then $R=S\wedge\pi^*\omega^{p-1}$, and therefore
\[
R\wedge\pi^*\omega^j=0\qquad(j\geq\lowm+2=l-p+2).
\]
Thus all admissible deviations with $\lowm+2\leq j\leq\upm$ vanish identically, whereas Fubini's theorem gives
\[
\nu_{\lowm+1}(R,V,r)=\nu_{l-p+1}(R,V,r)=\nu_l(S,V,r).
\]
Likewise, $\nu_{\lowm}(R,V,r)=\nu_{l-1}(S,V,r)$.
The two-indicator calculation~\eqref{E:lowest-two-indicator-forms} therefore gives
\[
\nu_{\lowm}(R,V,r)-\nu_{\lowm}(R,V) =-(k-l)\bigl(\nu_{\lowm+1}(R,V,r)-\nu_{\lowm+1}(R,V)\bigr)
\]
for almost every $r$.

The weighted estimate \eqref{E:7-projective-optimality-10}, the unweighted divergence \eqref{E:7-projective-optimality-10-divergence}, and their identical analogues for $S_Y$ therefore identify exactly the critical indices
\begin{equation}\label{E:7-raised-KBDM-critical-indices}
\{\hbox{$\eta$-critical indices of }R\} = \begin{cases} \{\lowm\}=\{0\},&p>l,\\
\{\lowm,\lowm+1\}=\{l-p,l-p+1\},&p\leq l. \end{cases}
\end{equation}
Every remaining admissible index is regular; in fact, its deviation is identically zero.
At the same time, the two currents $R^{(0)}$ and $R^{(1)}$ constructed above are different, so $R$ still has non-unique tangent currents.

Together with the case $p=1$, this proves Theorem~\ref{T:projective-optimality}.
\endproof
Thus bidegree raising preserves nonuniqueness and produces exactly the critical-index data required by Lowest optimality, but it usually does not make the top index $\eta$-critical.
Under the present assumption $p>1$, the top index in \eqref{E:7-raised-KBDM-critical-indices} is $\eta$-critical only when $l=0$ or $k-l=1$.
In particular, if $l>0$, $p>1$, and $k-l>1$, then
\begin{equation}\label{E:7-raised-top-vanishing}
\nu_\upm(R,V,r)\equiv0.
\end{equation}

These examples establish Lowest optimality.
We next examine what they show about optimality at the other admissible indices.

\subsection{Optimality at other indices}\label{SS:partial-indicator}

The raised K-BDM current $R$ has exactly the $\eta$-critical indices in~\eqref{E:7-raised-KBDM-critical-indices}.
Every remaining indicator is constant.
The following corollary shows that the top indicator can even be normalized to $1$ without changing the indicator deviations.

\begin{corollary}
\label{C:top-indicator-not-sufficient} Assume $l\geq1$, $p\geq2$, and $k-l\geq2$.
There is a positive closed $(p,p)$-current $T$ on $X$, with non-unique tangent currents, such that
\[
\nu_j(T,V,r)\equiv\nu_j(T,V)
\]
for every $j\in\mathcal J\setminus\{0\}$ if $p>l$, and for every $j\in\mathcal J\setminus\{l-p,l-p+1\}$ if $p\leq l$.
Moreover, the top indicator may be normalized so that
\[
\nu_\upm(T,V,r)\equiv1.
\]
\end{corollary}

\proof[Proof of Corollary~\ref{C:top-indicator-not-sufficient}] Let $R$ be the raised K-BDM current.
Under the hypotheses of the corollary, \eqref{E:7-raised-top-vanishing} applies.
Let $i_V:V\hookrightarrow X$.
When $p\leq k-l$, choose a linear subspace $H\subset\C^{k-l}$ of codimension $p$ and put $Z_H:=\P(\C^{l+1}\oplus H)\subset X$.
Define the global positive closed conic current
\[
Q= \begin{cases} [Z_H],&p\leq k-l,\\
(i_V)_*\omega^{p-(k-l)},&p>k-l. \end{cases}
\]
In the first case its normal representative along $V$ is $[\mathcal O(1)\otimes H]$.
Rescale it so that $\nu_\upm(Q,V,r)\equiv1$, and put
\[
T=Q+R.
\]
Then $\nu_\upm(T,V,r)\equiv1$.
Every normal dilation fixes $Q$, whereas $R$ has the two distinct tangent limits $R^{(0)}$ and $R^{(1)}$.
Consequently $Q+R^{(0)}$ and $Q+R^{(1)}$ are distinct tangent currents of $T$.
Since every indicator of $Q$ is independent of $r$, one has
\[
\nu_j(T,V,r)-\nu_j(T,V) =\nu_j(R,V,r)-\nu_j(R,V)=0
\]
for every index outside the $\eta$-critical set in \eqref{E:7-raised-KBDM-critical-indices}.
This proves all assertions of the corollary.
\endproof

Thus even a constant nonzero top indicator does not ensure uniqueness of tangent currents.
Adding $Q$ leaves every indicator deviation unchanged, so the $\eta$-critical indices of $T$ are still exactly those of $R$.
This construction proves only Lowest optimality and leaves open the optimality question for the other admissible indices.
We now ask which subsets of $\mathcal J$ can occur as the set of $\eta$-critical indices of a current with non-unique tangent currents, with every remaining index regular.

\begin{definition}
\label{D:7-prescribed-set-optimality} Let $\varnothing\ne\mathcal S\subset\mathcal J$.
We say that \emph{$\mathcal S$ satisfies prescribed-set optimality} if, for every continuous increasing function $\eta:(0,r_0]\to[0,+\infty)$ with $\eta(r)\to0$ as $r\to0+$, there is a positive closed $(p,p)$-current $T_{\mathcal S}$ on $X$, with non-unique tangent currents, such that the indices in $\mathcal S$ are $\eta$-critical and all others are regular.
When $\mathcal S=\{j\}$, we say that \emph{$j$ satisfies singleton optimality}.
\end{definition}

As a first step, we require a given index $j$ to be $\eta$-critical and every index above $j$ to be regular, without imposing a condition below $j$.
This leads to descending optimality.

\begin{definition}\label{D:descending-optimality} Let $j\in\mathcal J$.
We say that \emph{$j$ satisfies descending optimality} if, for every continuous increasing function $\eta:(0,r_0]\to[0,+\infty)$ with $\eta(r)\to0$ as $r\to0+$, there is a positive closed $(p,p)$-current $T$ on $X$, with non-unique tangent currents, such that $j$ is $\eta$-critical and every admissible index $j'>j$ is regular.
No condition is imposed below $j$.
\end{definition}

For this purpose we use currents of the form
\[
S_c^q\wedge(\pi^*\omega)^{p-q}
\]
built from a common smooth alternating $(1,1)$-current $S_c$.
The common construction will also allow us to take finite positive sums in the proof of prescribed-set optimality.

\subsection{Common smooth alternating currents and descending optimality}\label{SS:common-smooth-alternating}

\begin{theorem}
\label{T:projective-descending-optimality} {\rm (Theorem~\ref{T:descending-optimality-intro})} The following statements hold.
\begin{enumerate}
\item If $p>l$, every $j\in\mathcal J$ satisfies descending optimality.
\item If $p\leq l$, every $j\in\mathcal J$ with $j\geq\lowm+1$ satisfies descending optimality.
\end{enumerate}
\end{theorem}

We construct a smooth function $\chi$ alternating between two endpoint forms, a nonintegrable tail $g$ for which $\eta(e^{-t})g$ is integrable, and its sublinear primitive $G$.
Together they give positive level currents with two common tangent subsequences.

\begin{lemma}
\label{L:smooth-plateau-interpolation} For every continuous increasing function $\eta$ with $\eta(r)\to0$ as $r\to0+$, there are consecutive intervals $I_n=[t_n,t_{n+1}]$, with $|I_n|=t_{n+1}-t_n\to+\infty$, and a smooth function $\chi:[t_1,+\infty)\to[0,1]$ such that
\begin{equation}\label{E:7-common-skeleton-1}
|I_{n+1}|\geq2|I_n|,\qquad \eta(e^{-t_n})\leq2^{-n}.
\end{equation}
Moreover,
\[
\begin{aligned} \chi&=0 &&\text{on }[t_n,t_n+|I_n|/8] \cup[t_n+7|I_n|/8,t_{n+1}],\\
\chi&=1 &&\text{on }[t_n+3|I_n|/8,t_n+5|I_n|/8], \end{aligned}
\]
and
\[
\int_{I_n}\bigl(|\chi'|^2+|\chi''|\bigr)\,dt \leq {C\over|I_n|}.
\]
We call such a function $\chi$ an \emph{alternating function} adapted to $\eta$ and the intervals $\{I_n\}$.
\end{lemma}

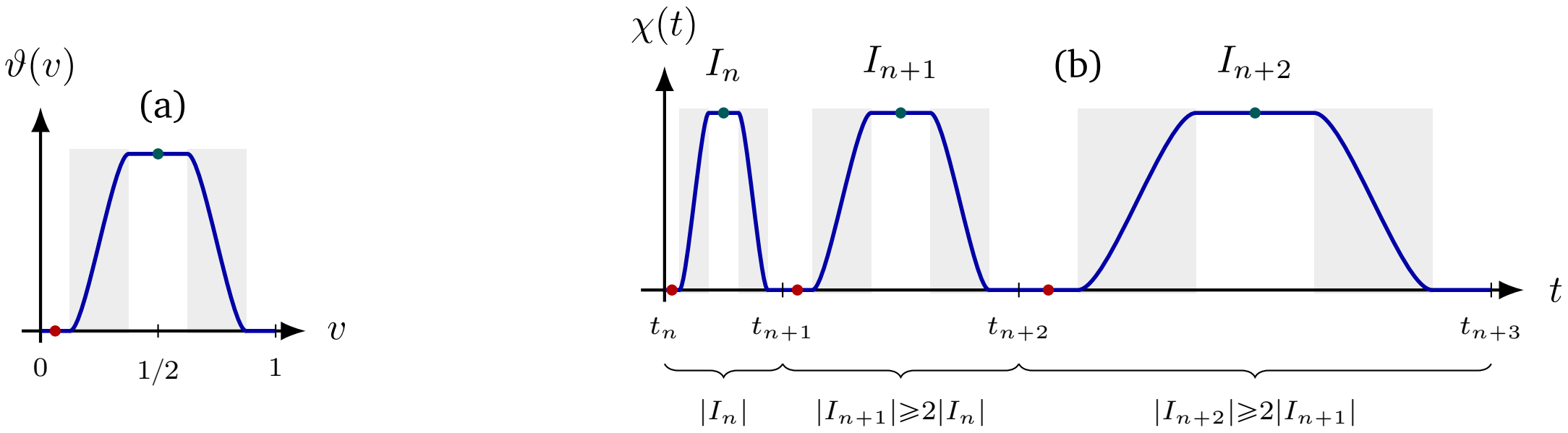
\begin{figure}[htbp]
\centering
\begin{minipage}[c]{0.24\textwidth}
\centering
\begin{tikzpicture}[x=2.15cm,y=1.35cm,>=Latex,font=\footnotesize]
  \fill[gray!14] (0.125,-0.02) rectangle (0.375,1.23);
  \fill[gray!14] (0.625,-0.02) rectangle (0.875,1.23);
  \draw[->,thick] (-0.08,0)--(1.13,0) node[right=1pt] {$v$};
  \draw[->,thick] (0,-0.08)--(0,1.52)
       node[above=1pt] {$\vartheta(v)$};
  \draw[blue!65!black,line width=1.05pt]
    (0,0)--(0.125,0)
    .. controls (0.19,0) and (0.31,1.2) .. (0.375,1.2)
    --(0.625,1.2)
    .. controls (0.69,1.2) and (0.81,0) .. (0.875,0)
    --(1,0);
  \foreach \xx/\lab in {0/0,0.5/{1/2},1/1}{
    \draw (\xx,0.045)--(\xx,-0.045);
    \node[below=3pt] at (\xx,0) {$\scriptstyle \lab$};
  }
  \fill[red!70!black] (0.0625,0) circle (1.45pt);
  \fill[teal!70!black] (0.5,1.2) circle (1.45pt);
  \node at (0.52,1.52) {\textup{(a)}};
\end{tikzpicture}
\end{minipage}\hfill
\begin{minipage}[c]{0.72\textwidth}
\centering
\begin{tikzpicture}[x=0.72cm,y=1.35cm,>=Latex,font=\footnotesize]
  \foreach \a/\b in {
    0.1875/0.5625,0.9375/1.3125,
    1.875/2.625,3.375/4.125,
    5.25/6.75,8.25/9.75}
    \fill[gray!14] (\a,-0.02) rectangle (\b,1.23);
  \draw[->,thick] (-0.30,0)--(10.92,0) node[right=2pt] {$t$};
  \draw[->,thick] (0,-0.08)--(0,1.52) node[above=1pt] {$\chi(t)$};
  \draw[blue!65!black,line width=1.05pt]
    (0,0)--(0.1875,0)
    .. controls (0.285,0) and (0.465,1.2) .. (0.5625,1.2)
    --(0.9375,1.2)
    .. controls (1.035,1.2) and (1.215,0) .. (1.3125,0)
    --(1.5,0);
  \draw[blue!65!black,line width=1.05pt]
    (1.5,0)--(1.875,0)
    .. controls (2.07,0) and (2.43,1.2) .. (2.625,1.2)
    --(3.375,1.2)
    .. controls (3.57,1.2) and (3.93,0) .. (4.125,0)
    --(4.5,0);
  \draw[blue!65!black,line width=1.05pt]
    (4.5,0)--(5.25,0)
    .. controls (5.64,0) and (6.36,1.2) .. (6.75,1.2)
    --(8.25,1.2)
    .. controls (8.64,1.2) and (9.36,0) .. (9.75,0)
    --(10.5,0);
  \foreach \xx/\lab in {
    0/{t_n},1.5/{t_{n+1}},4.5/{t_{n+2}},10.5/{t_{n+3}}}{
    \draw (\xx,0.05)--(\xx,-0.05);
    \node[below=3pt] at (\xx,0) {$\scriptstyle \lab$};
  }
  \foreach \xx in {0.09375,1.6875,4.875}
    \fill[red!70!black] (\xx,0) circle (1.45pt);
  \foreach \xx in {0.75,3,7.5}
    \fill[teal!70!black] (\xx,1.2) circle (1.45pt);
  \node[above=3pt] at (0.75,1.23) {$I_n$};
  \node[above=3pt] at (3,1.23) {$I_{n+1}$};
  \node[above=3pt] at (7.5,1.23) {$I_{n+2}$};
  \node at (5.25,1.52) {\textup{(b)}};
  \draw[decorate,decoration={brace,mirror,amplitude=3.5pt}]
    (0,-0.50)--(1.5,-0.50)
    node[midway,below=5pt] {$\scriptstyle |I_n|$};
  \draw[decorate,decoration={brace,mirror,amplitude=3.5pt}]
    (1.5,-0.50)--(4.5,-0.50)
    node[midway,below=5pt]
      {$\scriptstyle |I_{n+1}|\geq2|I_n|$};
  \draw[decorate,decoration={brace,mirror,amplitude=3.5pt}]
    (4.5,-0.50)--(10.5,-0.50)
    node[midway,below=5pt]
      {$\scriptstyle |I_{n+2}|\geq2|I_{n+1}|$};
\end{tikzpicture}
\end{minipage}
\caption{{\rm (a)} The smooth function $\vartheta$.
{\rm (b)} Its rescaled copies on three consecutive intervals. The gray intervals are transition windows.}
\label{F:common-smooth-skeleton}
\end{figure}

\proof Choose the endpoints successively so that \eqref{E:7-common-skeleton-1} holds.
Fix a smooth function $\vartheta$ which is identically $0$ near $[0,1/8]\cup[7/8,1]$, identically $1$ near $[3/8,5/8]$, and whose derivatives are supported compactly in $(1/8,3/8)\cup(5/8,7/8)$.
The rescaled copies defining $\chi$ glue smoothly because $\vartheta$ is constant near $0$ and $1$.
Rescaling gives
\[
\int_{I_n}|\chi'|^2\,dt ={1\over|I_n|}\int_0^1|\vartheta'|^2\,dv, \qquad \int_{I_n}|\chi''|\,dt ={1\over|I_n|}\int_0^1|\vartheta''|\,dv.
\]
The plateau assertions and the derivative estimate are immediate.
\endproof

For later use, define
\begin{equation}\label{E:7-common-skeleton-4}
t_n^{(0)}:=t_n+{|I_n|\over16},\qquad t_n^{(1)}:=t_n+{|I_n|\over2},\qquad r_n^{(i)}:=e^{-t_n^{(i)}}\quad(i=0,1).
\end{equation}
These points lie deep in the $0$- and $1$-plateaus, respectively.
Assume $k-l\geq2$ and use the data above from now on.

We next choose the projective data.
Recall that $\omega_{\ver}$ is the normalized Fubini--Study form on the second factor of $\P(\mathbb E)\simeq V\times\P^{k-l-1}$.
Choose simultaneously a real-valued smooth function $\phi$ on $\P^{k-l-1}$ and an element $a_1\in\mathbb U(k-l)$ such that $\|\phi\|_{C^2}$ is sufficiently small,
\[
\int_{\P^{k-l-1}}\phi\,\omega_{\ver}^{k-l-1}=0, \qquad \omega_{\ver}+\ddc\phi>0,
\]
and
\[
\bigl(\omega_{\ver}+\ddc\phi\bigr)^j \ne \bigl[a_1^*(\omega_{\ver}+\ddc\phi)\bigr]^j \qquad(1\leq j\leq\min(p,k-l-1)).
\]
Such a simultaneous choice exists because positivity is open and each of the finitely many equalities excluded above is a proper closed condition.

Let $a_s\in\mathbb U(k-l)$, $0\leq s\leq1$, be a smooth path from $a_0=\operatorname{id}$ to the chosen endpoint $a_1$, acting projectively on $\P^{k-l-1}$, and define
\begin{equation}\label{E:7-FS-unitary-path}
\begin{gathered} f_s:=a_s^*\phi=\phi\circ a_s,\qquad \Theta_s:=a_s^*(\omega_{\ver}+\ddc\phi) =\omega_{\ver}+\ddc f_s>0,\qquad 0\leq s\leq1,\\
\Theta_0^j\ne\Theta_1^j \qquad(1\leq j\leq\min(p,k-l-1)). \end{gathered}
\end{equation}
Choose constants $\varepsilon,M>0$ such that, for every $s\in[0,1]$,
\[
\Theta_s\geq4\varepsilon\omega_{\ver}, \qquad \left|{\partial f_s\over\partial s}\right| +\left|{\partial^2f_s\over\partial s^2}\right| +\left\|d_\zeta{\partial f_s\over\partial s}\right\|_{\omega_{\ver}} \leq M.
\]
Here $d_\zeta$ differentiates in the projective-fibre variable.

\begin{lemma}
\label{L:7-projective-energy-cancellation} For $0\leq v\leq k-l-1$, set
\[
I_v(s):= \int_{\P^{k-l-1}}{\partial f_s\over\partial s}\, \Theta_s^v\wedge\omega_{\ver}^{k-l-1-v}.
\]
Then
\begin{equation}\label{E:7-FS-block-unitary-energy}
I_v(s)=0,\qquad 0\leq v\leq k-l-1,\quad 0\leq s\leq1.
\end{equation}
\end{lemma}

\proof Set
\[
\mathcal E_v(s) :=\frac1{v+1}\sum_{q=0}^v \int_{\P^{k-l-1}} f_s\,\Theta_s^q\wedge\omega_{\ver}^{k-l-1-q}.
\]
Since $d\Theta_s/ds=\ddc(\partial_s f_s)$, integration by parts and $\ddc f_s=\Theta_s-\omega_{\ver}$ give the telescoping identity
\[
{d\mathcal E_v\over ds} ={1\over v+1}\left[I_0+\sum_{q=1}^v \bigl(I_q+q(I_q-I_{q-1})\bigr)\right]=I_v.
\]
On the other hand, $f_s=a_s^*\phi$, $\Theta_s=a_s^*\Theta_0$, and $a_s^*\omega_{\ver}=\omega_{\ver}$, so a change of variables gives
\[
\int_{\P^{k-l-1}} f_s\,\Theta_s^q\wedge\omega_{\ver}^{k-l-1-q} = \int_{\P^{k-l-1}} \phi\,\Theta_0^q\wedge\omega_{\ver}^{k-l-1-q}.
\]
Thus $\mathcal E_v$ is constant and $I_v=0$.
\endproof

\begin{lemma}\label{L:common-smooth-logarithmic-skeleton} For the intervals and the function $\chi$ supplied by Lemma~\ref{L:smooth-plateau-interpolation}, and for every prescribed $K>0$, there is a smooth nonnegative function $g$ on $[t_1,+\infty)$ such that
\begin{equation}\label{E:7-common-skeleton-2}
\begin{aligned} &g\notin L^1(dt),\qquad \eta(e^{-t})g(t)\in L^1(dt),\\
&g^2+|\chi'|^2+|\chi''|\in L^1(dt). \end{aligned}
\end{equation}
Moreover,
\begin{equation}\label{E:7-common-skeleton-3}
-g'\geq K(|\chi''|+|\chi'|^2),\qquad g(t)\longrightarrow0\qquad(t\to+\infty).
\end{equation}
\end{lemma}

\proof By the rescaled construction of $\chi$, on each $I_n$ one may choose a nonnegative function $\gamma_n\in\Cc^\infty_c(I_n)$, supported in the two transition regions, such that
\[
\gamma_n\geq |\chi''|+|\chi'|^2,\qquad 0\leq \gamma_n\leq {C\over |I_n|^2}.
\]
After multiplying all $\gamma_n$ by one constant sufficiently large in terms of $K$, put
\begin{equation}\label{E:7-common-skeleton-5}
\gamma|_{I_n}:=\gamma_n,\qquad g(t)=\int_t^{+\infty}\gamma(v)\,dv.
\end{equation}
Choose the transition masses comparable with $|I_n|^{-1}$.
Geometric growth gives $\gamma\in L^1$, while $-g'=\gamma$ and the common multiplication factor gives \eqref{E:7-common-skeleton-3}.
On $I_n$,
\[
\sup_{I_n}g\leq {C\over|I_n|},\qquad \int_{I_n}g\,dt\asymp1,\qquad \int_{I_n}g^2\,dt=O(|I_n|^{-1}).
\]
These estimates and Lemma~\ref{L:smooth-plateau-interpolation} prove all unweighted assertions in \eqref{E:7-common-skeleton-2}-- \eqref{E:7-common-skeleton-3}.
Since $\eta(e^{-t})\leq2^{-n}$ on $I_n$,
\[
\int_{t_1}^{+\infty}\eta(e^{-t})g(t)\,dt \leq\sum_n2^{-n}\int_{I_n}g\,dt<+\infty.
\]
\endproof

Choose $K>0$ sufficiently large in terms of $\varepsilon$ and $M$, as required by the positivity estimate below, and let $g$ be supplied by Lemma~\ref{L:common-smooth-logarithmic-skeleton} for this value of $K$.
Define
\[
G(t):=\int_{t_1}^{t}g(v)\,dv, \qquad t\geq t_1.
\]
Then
\begin{equation}\label{E:7-common-skeleton-6}
G'(t)=g(t),\qquad G(t)=o(t)\quad(t\to+\infty).
\end{equation}
The sublinear estimate follows by averaging $g(v)\to0$.

\begin{figure}[htbp]
\centering
\begin{tikzpicture}[x=0.76cm,y=1.16cm,>=Latex,font=\footnotesize]
  \foreach \a/\b in {
    0.1875/0.5625,0.9375/1.3125,
    1.875/2.625,3.375/4.125,
    5.25/6.75,8.25/9.75}
    \fill[gray!14] (\a,-0.02) rectangle (\b,1.58);
  \foreach \xx in {1.5,4.5}
    \draw[gray!55,dashed] (\xx,-0.02)--(\xx,1.58);
  \draw[->,thick] (-0.28,0)--(10.92,0) node[right=2pt] {$t$};
  \draw[->,thick] (0,-0.09)--(0,1.76)
       node[above=1pt] {$g(t)$};
  \draw[blue!65!black,line width=1.05pt]
    (0,1.32)--(0.1875,1.32)
    .. controls (0.285,1.32) and (0.465,1.02) .. (0.5625,1.02)
    --(0.9375,1.02)
    .. controls (1.035,1.02) and (1.215,0.68) .. (1.3125,0.68)
    --(1.875,0.68)
    .. controls (2.07,0.68) and (2.43,0.51) .. (2.625,0.51)
    --(3.375,0.51)
    .. controls (3.57,0.51) and (3.93,0.35) .. (4.125,0.35)
    --(5.25,0.35)
    .. controls (5.64,0.35) and (6.36,0.27) .. (6.75,0.27)
    --(8.25,0.27)
    .. controls (8.64,0.27) and (9.36,0.19) .. (9.75,0.19)
    --(10.5,0.19);
  \node[anchor=west] at (0.38,1.67)
       {$\scriptstyle g\asymp |I_n|^{-1}$};
  \node[above=2pt] at (3.00,0.68)
       {$\scriptstyle g\asymp |I_{n+1}|^{-1}$};
  \node[above=2pt] at (7.50,0.35)
       {$\scriptstyle g\asymp |I_{n+2}|^{-1}$};
  \node at (8.10,1.14)
       {$\scriptstyle \int_{I_n}g(t)\,dt\asymp1$};
  \node at (3.05,1.26) {$\scriptstyle -g'=\gamma$};
  \foreach \xx/\lab in {
    0/{t_n},1.5/{t_{n+1}},4.5/{t_{n+2}},10.5/{t_{n+3}}}{
    \draw (\xx,0.05)--(\xx,-0.05);
    \node[below=3pt] at (\xx,0) {$\scriptstyle \lab$};
  }
\end{tikzpicture}
\caption{The function $g$, which decreases only in the gray transition
windows.}
\label{F:radial-majorant}
\end{figure}
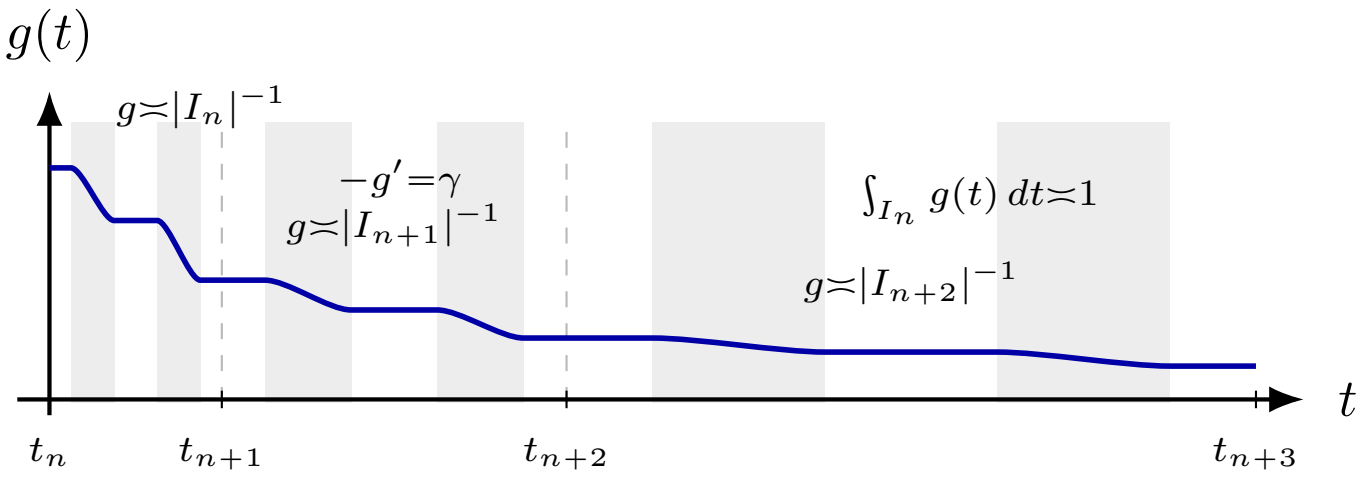

\begin{figure}[htbp]
\centering
\begin{tikzpicture}[x=0.76cm,y=1.16cm,>=Latex,font=\footnotesize]
  \foreach \a/\b in {
    0.1875/0.5625,0.9375/1.3125,
    1.875/2.625,3.375/4.125,
    5.25/6.75,8.25/9.75}
    \fill[gray!14] (\a,-0.02) rectangle (\b,1.58);
  \foreach \xx in {1.5,4.5}
    \draw[gray!55,dashed] (\xx,-0.02)--(\xx,1.58);
  \draw[->,thick] (-0.28,0)--(10.92,0) node[right=2pt] {$t$};
  \draw[->,thick] (0,-0.09)--(0,1.76)
       node[above=1pt] {$G(t)$};
  \draw[teal!70!black,line width=1.05pt]
    (0,0.20)
    .. controls (0.48,0.34) and (1.02,0.48) .. (1.50,0.56)
    .. controls (2.42,0.71) and (3.58,0.85) .. (4.50,0.91)
    .. controls (6.25,1.03) and (8.75,1.18) .. (10.50,1.26);
  \node at (7.75,1.48)
       {$\scriptstyle G(t)=o(t)\quad(t\to+\infty)$};
  \node at (2.35,0.47)
       {$\scriptstyle G'(t)=g(t)$};
  \foreach \xx/\lab in {
    0/{t_n},1.5/{t_{n+1}},4.5/{t_{n+2}},10.5/{t_{n+3}}}{
    \draw (\xx,0.05)--(\xx,-0.05);
    \node[below=3pt] at (\xx,0) {$\scriptstyle \lab$};
  }
\end{tikzpicture}
\caption{The radial primitive $G$ of $g$.}
\label{F:radial-primitive}
\end{figure}
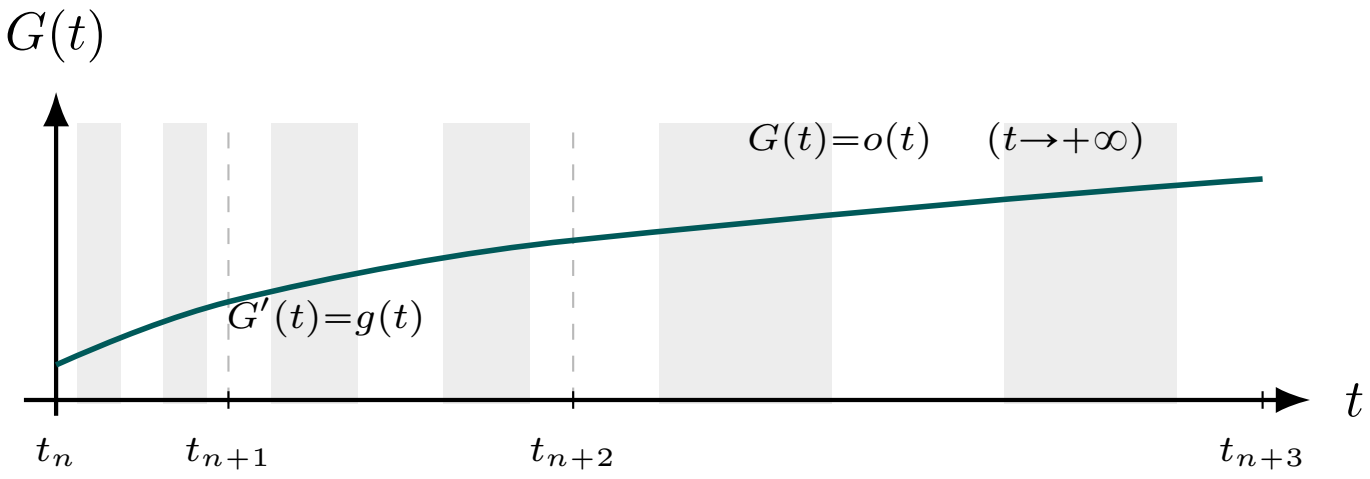

Recall that $t(\xi)=-\log\|\xi\|_h$ and $\alpha=2\ddc(-t)$.
Define
\begin{equation}\label{E:7-upper-triangular-blocks-9}
\Psi(\xi) :=-t-G(t)+f_{\chi(t)}([\xi]).
\end{equation}
For $c>0$, define on the punctured tube $\{t\geq t_1\}$ the auxiliary closed $(1,1)$-form
\[
S_c:=\left(c+\frac12\right)\pi^*\omega+\ddc\Psi.
\]
The shift by $1/2$ is chosen so that, for every fixed $s$,
\[
\left(c+\frac12\right)\pi^*\omega +\ddc(-t)+\ddc_\zeta f_s =c\pi^*\omega+\Theta_s.
\]
For every
\[
j\in[\max(0,l-p+1),\upm],
\]
consider on the same punctured tube the current
\begin{equation}\label{E:7-upper-triangular-blocks-10}
T_{j,c}:=2^{-(k-p-j)} S_c^{p-l+j}\wedge\pi^*\omega^{l-j}.
\end{equation}
Its positive closed extension will also be denoted by $T_{j,c}$ and called the \emph{level-$j$ alternating current with parameter $c$}.
For a current $R$ and $j'\in\mathcal J$, write
\[
\Delta_{j'}(R;t) :=\nu_{j'}(R,V,e^{-t})-\nu_{j'}(R,V).
\]
The logarithmic substitution $r=e^{-t}$ is introduced because, with $t_0=-\log r_0$ and $dr/r=-dt$,
\[
\int_0^{r_0} {\left|\nu_{j'}(R,V,r)-\nu_{j'}(R,V)\right|\over r}\,dr =\int_{t_0}^{+\infty}|\Delta_{j'}(R;t)|\,dt.
\]
Thus radial integrability is exactly $\Delta_{j'}(R;\cdot)\in L^1(dt)$.

\begin{proposition}
\label{P:FS-alternating-extension} For every $c>0$ and every $j\in[\max(0,l-p+1),\upm]$, the form $S_c$ is positive and closed on a sufficiently small punctured tube, and the current $T_{j,c}$ defined by~\eqref{E:7-upper-triangular-blocks-10} admits a positive closed trivial extension across $V$.
Moreover, for every finite nonempty set $C_0\subset(0,+\infty)$, after discarding finitely many initial intervals in the common skeleton, all $T_{j,c}$ with $c\in C_0$ admit positive closed extensions to $X$.
\end{proposition}

\proof[Proof of Proposition~\ref{P:FS-alternating-extension}] Use the coordinates \((w,\xi)\) from \eqref{E:7-projective-optimality-3}; on \(\xi_{k-l}\ne0\), write \(\lambda=\xi_{k-l}\), \(\zeta_b=\xi_b/\xi_{k-l}\).
Then
\[
-t=\log|\lambda|+\frac12\log(1+|\zeta|^2) -\frac12\log(1+|w|^2).
\]
Put \(s=\chi(t)\) and
\begin{equation}\label{E:7-q-definition}
q_t:=g(t)-\chi'(t)\partial_s f_s.
\end{equation}
Uniform bounds on the projective path give
\begin{equation}\label{E:7-q-uniform-bounds}
\|q_t\|_{C^0}\leq C(g+|\chi'|),\qquad \|d_\zeta q_t\|_{C^0}\leq C|\chi'|.
\end{equation}
A direct chain-rule calculation, using \(\ddc(-t)=\omega_{\ver}-\frac12\pi^*\omega\), gives
\begin{align}\label{E:7-full-Sc-decomposition}
S_c={}&\left(c-\frac{q_t}{2}\right)\pi^*\omega +\Theta_s+q_t\omega_{\ver}\notag\\
&-\chi'(t)\left( d(-t)\wedge d_\zeta^c\partial_s f_s +d_\zeta\partial_s f_s\wedge d^c(-t)\right)\notag\\
&+\left(-g'(t)+\chi''(t)\partial_s f_s +\chi'(t)^2\partial_s^2f_s\right) d(-t)\wedge d^c(-t).
\end{align}
This formula records the horizontal, projective, mixed, and radial blocks.
Cauchy--Schwarz and \(\Theta_s\geq4\varepsilon\omega_{\ver}\) give
\[
-\chi'\bigl( d(-t)\wedge d_\zeta^c\partial_s f_s +d_\zeta\partial_s f_s\wedge d^c(-t)\bigr) \geq-\varepsilon\omega_{\ver} -C|\chi'|^2d(-t)\wedge d^c(-t),
\]
while the last line of \eqref{E:7-full-Sc-decomposition} is bounded below by
\[
\bigl[-g'-C(|\chi''|+|\chi'|^2)\bigr] d(-t)\wedge d^c(-t).
\]
Since \(q_t\to0\), after shrinking the tube (for the fixed \(c>0\)) and choosing \(K>C\) in Lemma~\ref{L:common-smooth-logarithmic-skeleton}, we obtain
\[
S_c\geq\frac c2\pi^*\omega+2\varepsilon\omega_{\ver} +\bigl[-g'-C(|\chi''|+|\chi'|^2)\bigr] d(-t)\wedge d^c(-t)\geq0.
\]
Thus \(S_c\) is positive and closed.
On a coordinate ball, choose a smooth function $H_c$ with
\[
\ddc H_c=\left(c+\frac12\right)\pi^*\omega.
\]
Then
\[
S_c=\ddc(H_c+\Psi),\qquad H_c+\Psi=-t-G(t)+O(1),\qquad {H_c+\Psi\over -t}\longrightarrow1.
\]
Hence $H_c+\Psi$ is plurisubharmonic on the punctured tube and locally bounded above near $V$.
Its upper-semicontinuous extension is plurisubharmonic; its complex Hessian is therefore a positive closed extension of $S_c$ across $V$.

Let $\Omega$ be a smooth K\"ahler form on the tube.
The decomposition \eqref{E:7-full-Sc-decomposition} and integration over the logarithmic shells give, for every $t_{\mathrm{in}}>t_0$, where $t_{\mathrm{in}}$ denotes the inner endpoint of the logarithmic shells,
\[
\begin{aligned} &\int_{\Tube(V,e^{-t_{\mathrm{in}}},e^{-t_0})} S_c^{p-l+j}\wedge\Omega^{k-p+l-j}\\
&\qquad\leq C\left[ 1+\int_{t_0}^{t_{\mathrm{in}}} \bigl(|g'(t)|+|\chi''(t)|+|\chi'(t)|^2\bigr)\,dt \right]\leq C'. \end{aligned}
\]
Here $p-l+j\leq k-l$, and the last bound follows from Lemmas~\ref{L:smooth-plateau-interpolation} and \ref{L:common-smooth-logarithmic-skeleton}.
Thus $S_c^{p-l+j}$ has locally finite mass near $V$, and Skoda's extension theorem~\cite{Skoda} (see also \cite{Sibony}) shows that
\[
\mathbf 1_{\mathbb E\setminus V}S_c^{p-l+j}
\]
is positive and closed across $V$.
We use this trivial extension; when $p-l+j=k-l$, this excludes adding a positive current supported on $V$.

Thus the trivial extension $T_{j,c}$ is positive and closed near $V$.

For the simultaneous global assertion, fix a finite nonempty $C_0\subset(0,+\infty)$ and move $t_1$ to a later endpoint so that
\[
g_1:=g(t_1)<2\min_{c\in C_0}c,\qquad \sup_{t\geq t_1}\|q_t\|_{C^0} <\min\left\{\min_{c\in C_0}c,\varepsilon\right\}.
\]
This is possible because $g,\chi'\to0$, and it makes the preceding positivity estimate simultaneous for all $c\in C_0$; finite truncation changes neither tail integrability nor the tangent limits.

Put $s_1:=\chi(t_1)$ and extend $\chi$, $g$, and $G$ to $t\leq t_1$ by
\[
\chi(t)=s_1,\qquad g(t)=g_1,\qquad G(t)=G(t_1)+g_1(t-t_1).
\]
Since $\chi$ and $g$ are constant near $t_1$ and $G'=g$, these continuations glue smoothly.
Using $\ddc(-t)=\omega_{\ver}-\frac12\pi^*\omega$ and $\ddc f_{s_1}=\Theta_{s_1}-\omega_{\ver}$ gives on the outer end
\[
S_c=\left(c-\frac{g_1}{2}\right)\pi^*\omega +\Theta_{s_1}+g_1\omega_{\ver}.
\]
This is positive.
Its vertical terms are smooth near $W$, so the expansion of $T_{j,c}$ satisfies Lemma~\ref{L:7-Skoda-globalization}; terms of base degree greater than $l$ vanish.
After the extension across $V$ above, the lemma with $Z=X$ extends $T_{j,c}$ to $X$.
Everything changed lies away from $V$, so the indicators and tangent limits are unchanged.
\endproof

\begin{proposition}\label{P:FS-indicator-expansion} \label{P:FS-above-level-vanishing} \label{P:FS-target-indicator} Fix $c>0$ and $j\in[\max(0,l-p+1),\upm]$, and put
\[
m:=p-l+j,\qquad N:=k-p-j,\qquad \rho_j:=\min(j,m).
\]
Then $m\geq1$, $N\geq0$, and $m+N=k-l$.
For every $j'>j$,
\begin{equation}\label{E:7-upper-triangular-blocks-3}
\nu_{j'}(T_{j,c},V,r)\equiv0.
\end{equation}
If $0\leq d\leq\rho_j$ (equivalently, $j-d\in\mathcal J$), then, outside the exceptional radii,
\begin{equation}\label{E:7-upper-triangular-blocks-4}
\Delta_{j-d}(T_{j,c};t) =D_{j,d}(c)g(t)+\mathcal R_{j,c,j-d}(t),
\end{equation}
where
\begin{equation}\label{E:7-FS-block-coefficient}
D_{j,d}(c) =m\sum_{a=0}^{d}(-1)^{d-a}2^a \binom{m-1}{a}\binom{N+d}{d-a}c^a
\end{equation}
and
\begin{equation}\label{E:7-level-remainder-bound}
|\mathcal R_{j,c,j-d}(t)| \leq C_{j,d}(1+c)^{\rho_j} \bigl(g(t)^2+|\chi'(t)|^2\bigr).
\end{equation}
In particular, the remainder is in $L^1(dt)$ and
\begin{equation}\label{E:7-elementary-target-expansion}
\Delta_j(T_{j,c};t)=m g(t)+\mathcal R_{j,c,j}(t).
\end{equation}
Consequently, $j-d$ is regular when $D_{j,d}(c)=0$ and is $\eta$-critical when $D_{j,d}(c)\ne0$.
\end{proposition}

\proof The factor $\pi^*\omega^{l-j}$ in $T_{j,c}$ proves \eqref{E:7-upper-triangular-blocks-3} by horizontal degree.
Fix now $d$ with $0\leq d\leq\rho_j$.
Orient the circle fibres by complex rotation and use
\begin{equation}\label{E:7-FS-circle-normalization}
\oint d^c(-t)=1,\qquad \int_V\omega^l=1,\qquad \int_{\P^{k-l-1}}\omega_{\ver}^{k-l-1}=1.
\end{equation}
Lelong--Jensen and closedness give
\begin{equation}\label{E:7-target-Lelong-Jensen}
\Delta_{j-d}(T_{j,c};t) =2^{-N}\int_{\Tube(V,0,e^{-t})} S_c^m\wedge\pi^*\omega^{l-d}\wedge\alpha^{N+d}.
\end{equation}
Expand
\[
S_c^m=\sum_a\binom ma\left(c+\frac12\right)^a (\pi^*\omega)^a\wedge(\ddc\Psi)^{m-a}.
\]
Terms with $a>d$ vanish by horizontal degree.
The possible endpoint $a=m=d$ also vanishes because $\pi^*\omega^l\wedge\alpha^{k-l}=0$.
Every remaining term is the exterior derivative of
\begin{equation}\label{E:7-level-Stokes-primitive}
\binom ma\left(c+\frac12\right)^a d^c\Psi\wedge(\ddc\Psi)^{m-a-1} \wedge\pi^*\omega^{l-d+a}\wedge\alpha^{N+d}.
\end{equation}

Put $s=\chi(t)$ and $q_t=g(t)-\chi'(t)\partial_s f_s$.
On the boundary $\{t(\xi)=t\}$,
\begin{equation}\label{E:7-level-boundary-restrictions}
\begin{aligned} \iota_t^*d^c\Psi &=(1+q_t)d^c(-t)+d_\zeta^cf_s,\\
\iota_t^*\ddc\Psi &=\Theta_s-\frac12\pi^*\omega+\frac{q_t}{2}\alpha +d_\zeta q_t\wedge d^c(-t),\\
d_\zeta q_t&=-\chi'(t)d_\zeta(\partial_s f_s). \end{aligned}
\end{equation}
At the inner endpoint $t=t_{\mathrm{in}}$, $q_{t_{\mathrm{in}}},d_\zeta q_{t_{\mathrm{in}}}\to0$ as $t_{\mathrm{in}}\to+\infty$.
Although $\chi(t_{\mathrm{in}})$ need not converge, the boundary functional with $q=0$ depends only on $[\Theta_s]=[\omega_{\ver}]$ and hence is independent of $s$; it cancels the constant part at the outer endpoint.

We next mark the single factor linear in $q$.
Summing its possible positions in \eqref{E:7-level-Stokes-primitive} and using
\[
\left(c+\frac12\right)\pi^*\omega+\frac12\alpha =c\pi^*\omega+\omega_{\ver}
\]
gives, by cohomological binomial recombination, the pure-$g$ coefficient
\[
m2^{-N}\int_{V\times\P^{k-l-1}} (c\pi^*\omega+\Theta_s)^{m-1} \wedge\pi^*\omega^{l-d}\wedge\alpha^{N+d}.
\]
It is independent of $s$.
Selecting $a$ horizontal factors from the first power and $d-a$ from $\alpha=2\omega_{\ver}-\pi^*\omega$ yields
\[
\begin{aligned} &m2^{-N}\sum_{a=0}^d \binom{m-1}{a}c^a\binom{N+d}{d-a} (-1)^{d-a}2^{N+a}\\
&\hspace{35mm}=D_{j,d}(c), \end{aligned}
\]
with all circle, base, and fibre volumes equal to one by \eqref{E:7-FS-circle-normalization}.

For each horizontal-degree choice, the terms linear in $\chi'$ coming from $q_t$ and $d_\zeta q_t$ combine, after projective integration by parts, into a finite sum of the quantities $I_v(s)$ from Lemma~\ref{L:7-projective-energy-cancellation}; all vanish.
Taylor's formula leaves only $O(q_t^2)$ and $O(|\chi'||q_t|)$.
The bounds \eqref{E:7-q-uniform-bounds} give $O(g^2+|\chi'|^2)$, while horizontal degree bounds its coefficient by $C_{j,d}(1+c)^{\rho_j}$.
This proves \eqref{E:7-upper-triangular-blocks-4}--\eqref{E:7-level-remainder-bound}.

Finally $D_{j,0}=m>0$.
Since $g\notin L^1(dt)$, $\eta(e^{-t})g\in L^1(dt)$, and the remainder is integrable, a zero coefficient gives a regular index.
For a nonzero coefficient,
\[
|D_{j,d}(c)|g(t) \leq |\Delta_{j-d}(T_{j,c};t)| +|\mathcal R_{j,c,j-d}(t)|
\]
gives the required unweighted divergence, while the weighted integral is finite.
Thus the index is $\eta$-critical.
\endproof

\begin{proposition}
\label{P:FS-alternating-tangent-limits} For every $c>0$ and every $j\in[\max(0,l-p+1),\upm]$, the two sequences of dilations admit subsequences such that
\[
(A_{1/r_n^{(i)}})_*T_{j,c} \longrightarrow\mathbb T_{j,c}^{(i)},\qquad i=0,1,
\]
and
\[
\mathbb T_{j,c}^{(0)}\ne\mathbb T_{j,c}^{(1)}.
\]
The extraction may be chosen simultaneously for all $j$ and for any fixed finite set of positive parameters $c$.
Thus $T_{j,c}$ has non-unique tangent currents along $V$.
\end{proposition}

\proof[Proof of Proposition~\ref{P:FS-alternating-tangent-limits}] Consider the two subsequences of dilations centered at $V$,
\[
(A_{1/r_n^{(0)}})_* \quad\hbox{and}\quad (A_{1/r_n^{(1)}})_*,
\]
where the radii are defined in~\eqref{E:7-common-skeleton-4}.

Every fixed logarithmic window about $t_n^{(i)}$ eventually lies in the corresponding constant plateau.
On it $\chi=i$, $\chi'=\chi''=0$, and $g\to0$.
Since
\[
t(A_{r_n^{(i)}}\xi)=t(\xi)+t_n^{(i)},
\]
normal dilation and the definition of $\Psi$ give the following local convergence on $\mathbb E\setminus V$:
\[
(A_{1/r_n^{(i)}})_*S_c \longrightarrow c\pi^*\omega+\Theta_i.
\]
The sequences have locally uniformly bounded mass near $V$.
A diagonal extraction gives simultaneous limits for the finitely many levels and any fixed finite parameter set, with $\mathbb T_{j,c}^{(i)}$ satisfying
\begin{equation}\label{E:7-elementary-tangent-limits}
\mathbb T_{j,c}^{(i)}|_{\mathbb E\setminus V} =2^{-(k-p-j)} (c\pi^*\omega+\Theta_i)^{p-l+j} \wedge\pi^*\omega^{l-j}.
\end{equation}
In~\eqref{E:7-elementary-tangent-limits}, the component of maximal nonzero projective degree is a positive multiple of
\[
\Theta_i^{\min(p-l+j,k-l-1)} \wedge\pi^*\omega^{p-\min(p-l+j,k-l-1)}.
\]
The two endpoint forms have different powers of this degree by \eqref{E:7-FS-unitary-path}.
Hence the two limits are different already on $\mathbb E\setminus V$, and the full cluster currents are different as well.
\endproof

\proof[Proof of Theorem~\ref{T:projective-descending-optimality} {\rm (Theorem~\ref{T:descending-optimality-intro})}] If $k-l=1$, then necessarily $p\leq l$ and $\mathcal J=\{\lowm,\upm\}$, so only $j=\upm$ occurs in the assertion.
That index satisfies descending optimality by the rank-one K-BDM construction in Subsections~\ref{SS:K-BDM-shells}--\ref{SS:raising-bidegree}: the weighted integral is finite, while the constant-winner calculation gives a fixed positive contribution from every annulus to the corresponding unweighted integral.
If $k-l\geq2$, the relevant indices are exactly $j\in[\max(0,l-p+1),\upm]$.
Apply the last assertion of Proposition~\ref{P:FS-alternating-extension} with $C_0=\{1\}$; the assertion for the resulting global currents $T_{j,1}$ follows from Propositions~\ref{P:FS-indicator-expansion} and \ref{P:FS-alternating-tangent-limits}.

\endproof

The construction makes the indices above $j$ regular, but some indices below $j$ may still be $\eta$-critical.
To realize a prescribed set, we must also make the unwanted lower indices regular.
The next subsection shows that, when $p\leq l$, they cannot all be made regular while $j$ remains $\eta$-critical.

\subsection{Binomial conservation and its consequences}\label{SS:binomial-conservation}

In the K-BDM construction, the two lowest indicator deviations are related by~\eqref{E:lowest-two-indicator-forms}.
There is a geometric reason for this relation, which also explains why we have to treat the case $p\leq l$ separately.
For the fixed product Fubini--Study metric, all indicator deviations satisfy the following binomial conservation law.

\begin{theorem}\label{T:FS-binomial-conservation} {\rm (Theorem~\ref{T:binomial-conservation-intro} - Proposition~\ref{P:FS-binomial-conservation})} Assume $p\leq l$.
Outside the usual countable exceptional set of radii, every positive closed $(p,p)$-current $T$ satisfies
\begin{equation}\label{E:7-binomial-conservation}
\sum_{j=l-p}^{\upm}\binom{k-l}{j-(l-p)} \bigl(\nu_j(T,V,r)-\nu_j(T,V,s)\bigr)=0.
\end{equation}
\end{theorem}

\proof[Proof of Theorem~\ref{T:FS-binomial-conservation} {\rm (Theorem~\ref{T:binomial-conservation-intro} - Proposition~\ref{P:FS-binomial-conservation})}] For $h$, \eqref{E:7-product-FS-alpha} gives
\begin{equation}\label{E:7-binomial-conservation-1}
\alpha+\pi^*\omega=2\omega_{\ver},\qquad \omega_{\ver}^{k-l}=0,
\end{equation}
where the second identity follows because the projective fibre has dimension $k-l-1$.
Closedness of $T$, holomorphicity of $\tau$, and the Lelong--Jensen formula give
\begin{equation}\label{E:7-binomial-conservation-2}
\nu_j(T,V,r)-\nu_j(T,V,s) =\int_{\Tube(V,s,r)}T\wedge\pi^*\omega^j \wedge\alpha^{k-p-j}
\end{equation}
for $l-p\leq j\leq\upm$.
For $\upm<j\leq k-p$ the right-hand side vanishes by horizontal degree.
Adding these zero terms and applying the binomial theorem yields
\[
\begin{split} &\sum_{j=l-p}^{\upm}\binom{k-l}{j-(l-p)} \bigl(\nu_j(T,V,r)-\nu_j(T,V,s)\bigr)\\
&\quad=\int_{\Tube(V,s,r)}T\wedge\pi^*\omega^{l-p} \wedge(\alpha+\pi^*\omega)^{k-l}\\
&\quad=2^{k-l}\int_{\Tube(V,s,r)} T\wedge\pi^*\omega^{l-p}\wedge\omega_{\ver}^{k-l}=0. \end{split}
\]
This is~\eqref{E:7-binomial-conservation}.
\endproof

Letting $s\to0+$ through nonexceptional radii expresses any one indicator deviation as a linear combination of the others.
Consequently, if every index except one is regular, the remaining index is regular as well.

\begin{corollary}
\label{C:FS-singleton-obstruction} If $p\leq l$, no $j\in\mathcal J$ satisfies singleton optimality.
In particular, $\lowm=l-p$ does not satisfy descending optimality.
\end{corollary}

\proof Let $s\to0$ through nonexceptional radii in \eqref{E:7-binomial-conservation}.
If all deviations except the one at $j_0\in\mathcal J$ are integrable after division by $r$, then
\[
\nu_{j_0}(T,V,r)-\nu_{j_0}(T,V) =-{1\over\binom{k-l}{j_0-(l-p)}} \sum_{\substack{j=l-p\\j\ne j_0}}^{\upm} \binom{k-l}{j-(l-p)} \bigl(\nu_j(T,V,r)-\nu_j(T,V)\bigr)
\]
is integrable after division by $r$ as well.
This contradicts the unweighted divergence required for singleton optimality.
\endproof

Together with Theorem~\ref{T:projective-descending-optimality}, this determines exactly which indices satisfy descending optimality.
It also shows that prescribed-set optimality is impossible for a singleton when $p\leq l$.
We shall construct singletons when $p>l$ and adjacent pairs when $p\leq l$, and then use finite positive sums to obtain the other prescribed sets.

\subsection{Singletons and adjacent pairs}\label{SS:singletons-adjacent-pairs}\label{SS:prescribed-sets}

We now use the beta distribution to isolate one index when $p>l$ and one adjacent pair when $p\leq l$.
To keep positivity on a common tube, the actual currents are finite positive quadrature sums, not improper averages over parameters whose positivity tubes may shrink as $c\downarrow0$.

Recall that $\mathrm B(a,b)=\Gamma(a)\Gamma(b)/\Gamma(a+b)$.
For $j\in[\max(0,l-p+1),\upm]$, put
\[
K:=k-p-j,\qquad L:=p-l+j, \qquad K+L=k-l,
\]
and, for $\sigma\in\{1,2\}$, define the probability measure
\begin{equation}\label{E:7-beta-measure}
d\mu_j^{(\sigma)}(c) =\frac{2^{K+1}c^K(1+2c)^{-(K+L+\sigma)}} {\mathrm B(K+1,L+\sigma-1)}\,dc,\qquad c>0.
\end{equation}

\begin{lemma}
\label{L:7-beta-quadrature} For $0\leq a,d\leq L+\sigma-2$,
\begin{equation}\label{E:7-beta-integrals}
\int c^d\,d\mu_j^{(\sigma)} =\frac{\binom{K+d}{d}} {2^d\binom{L+\sigma-2}{d}},\qquad \int\left(c+\frac12\right)^a d\mu_j^{(\sigma)} =\frac1{2^a} \frac{\binom{K+L+\sigma-1}{a}} {\binom{L+\sigma-2}{a}}.
\end{equation}
For every $\rho\leq L+\sigma-2$, there is a finite positive probability measure
\begin{equation}\label{E:7-beta-quadrature}
\widehat\mu_j^{(\sigma)} =\sum_{q=1}^{M}\gamma_q\delta_{c_q}, \qquad \gamma_q>0,\quad c_q>0,
\end{equation}
coinciding with $\mu_j^{(\sigma)}$ on all polynomials of degree at most $\rho$.
\end{lemma}

\proof The substitution $y=2c/(1+2c)$ turns \eqref{E:7-beta-measure} into the beta density with parameters $K+1$ and $L+\sigma-1$, while $c=y/[2(1-y)]$ and $c+1/2=1/[2(1-y)]$.
Euler's beta integral gives \eqref{E:7-beta-integrals}.
The final assertion is the finite-dimensional positive quadrature theorem applied to $1,c,\ldots,c^\rho$.
All nodes may be chosen in the support $(0,+\infty)$.
\endproof

Below, fix $\widehat\mu_j^{(1)}$ with $\rho=j$ in the singleton case and $\widehat\mu_j^{(2)}$ with $\rho=L$ in the adjacent-pair case.
There are only finitely many admissible levels and quadrature nodes.
We apply the last assertion of Proposition~\ref{P:FS-alternating-extension} once to their union and henceforth use global representatives on $X$ for every level current occurring below.

\begin{definition}
\label{D:FS-singleton-form}\rm Assume $p>l$ and let $j\in\mathcal J$.
On $\mathbb E\setminus V$, define
\begin{equation}\label{E:7-explicit-singleton-current}
T^{(j)} := {1\over2^{k-p-j}} \sum_{a=0}^{j} \frac{p-l+j}{p-l+j-a}\, \frac1{2^a}\binom{k-l}{a} (\pi^*\omega)^{l-j+a}\wedge (\ddc\Psi)^{p-l+j-a}.
\end{equation}
\end{definition}

\begin{proposition}
\label{P:FS-explicit-singleton} Assume $p>l$.
For every $j\in\mathcal J$, the normal-bundle form $T^{(j)}$ has the following properties.
\begin{enumerate}
\item It is the germ along $V$ of a positive closed current on $X$, still denoted by $T^{(j)}$.
\item For every $j'\in\mathcal J$, its indicator deviations satisfy
\begin{equation}\label{E:7-singleton-block}
\Delta_{j'}(T^{(j)};t) = \begin{cases} (p-l+j)g(t)+\mathcal R^{(j)}_j(t),&j'=j,\\[2pt]
\mathcal R^{(j)}_{j'}(t),&j'\ne j, \end{cases} \qquad \mathcal R^{(j)}_{j'}\in L^1(dt).
\end{equation}
\item Along the two common subsequences,
\begin{equation}\label{E:7-singleton-tangent-limits}
(A_{1/r_n^{(i)}})_*T^{(j)} \longrightarrow \mathbb T^{(j,i)} :=\int\mathbb T_{j,c}^{(i)}\,d\widehat\mu_j^{(1)}(c), \qquad i=0,1,
\end{equation}
and $\mathbb T^{(j,0)}\ne\mathbb T^{(j,1)}$.
\end{enumerate}
\end{proposition}

\proof[Proof of Proposition~\ref{P:FS-explicit-singleton}] Here $L-1=p-l+j-1\geq j$, so the stated quadrature exists by Lemma~\ref{L:7-beta-quadrature}.
Since $T_{j,c}$ is a polynomial of degree at most $j$ in $c$, \eqref{E:7-beta-integrals} gives
\[
\begin{aligned} T^{(j)} &=\int T_{j,c}\,d\widehat\mu_j^{(1)}(c) =\int T_{j,c}\,d\mu_j^{(1)}(c),\\
\int c^d\,d\widehat\mu_j^{(1)}(c) &=\frac{\binom{k-p-j+d}{d}} {2^d\binom{p-l+j-1}{d}},\qquad 0\leq d\leq j. \end{aligned}
\]
Indeed, the second identity in \eqref{E:7-beta-integrals} and
\[
\frac{\binom{p-l+j}{a}}{\binom{p-l+j-1}{a}} =\frac{p-l+j}{p-l+j-a}
\]
give exactly \eqref{E:7-explicit-singleton-current}.
The first integral is a finite positive sum of the global currents $T_{j,c}$ fixed above; hence $T^{(j)}$ is a positive closed current on $X$.

Averaging \eqref{E:7-FS-block-coefficient} gives
\[
\int D_{j,d}(c)\,d\widehat\mu_j^{(1)}(c) =(p-l+j)\binom{k-p-j+d}{d} \sum_{a=0}^d(-1)^{d-a}\binom da = \begin{cases} p-l+j,&d=0,\\
0,&1\leq d\leq j. \end{cases}
\]
This is the $d$-th finite difference of the constant function $1$.
The finite averages of the remainders in \eqref{E:7-upper-triangular-blocks-4} remain in $L^1(dt)$, proving \eqref{E:7-singleton-block}.

Finally, the common extraction and finite quadrature sum give \eqref{E:7-singleton-tangent-limits}.
Its maximal nonzero projective-degree component is a strictly positive multiple of
\[
\Theta_i^{\min(p-l+j,k-l-1)} \wedge\pi^*\omega^{p-\min(p-l+j,k-l-1)}.
\]
The endpoint powers differ by \eqref{E:7-FS-unitary-path}; hence the two tangent limits are distinct.
\endproof

We now treat the case $p\leq l$.
When $k-l=1$, one has $\mathcal J=\{l-p,\upm\}$, and the K-BDM construction in Subsections~\ref{SS:K-BDM-shells}--\ref{SS:raising-bidegree} realizes this unique adjacent pair.
We therefore assume $k-l\geq2$ below.

\begin{definition}\label{D:FS-adjacent-pair-form}\rm Assume $p\leq l$ and $k-l\geq2$.
For $j\in[l-p+1,\upm]$, define on $\mathbb E\setminus V$
\begin{equation}\label{E:7-explicit-adjacent-current}
\begin{split} T_{j-1,j} ={}&{1\over 2^{k-p-j}(j-l+p)\binom{k-l}{j-(l-p)}}\\
&{}\times \sum_{a=0}^{j-l+p} {1\over2^a}\binom{k-l+1}{a} (\pi^*\omega)^{l-j+a}\wedge (\ddc\Psi)^{j-l+p-a}. \end{split}
\end{equation}
\end{definition}

\begin{proposition}\label{P:FS-adjacent-pairs} Assume $p\leq l$ and $k-l\geq2$.
For every $j\in[l-p+1,\upm]$, the normal-bundle form $T_{j-1,j}$ has the following properties.
\begin{enumerate}
\item It is the germ along $V$ of a positive closed current on $X$, still denoted by $T_{j-1,j}$.
\item For every $j'\in\mathcal J$,
\begin{equation}\label{E:7-upper-triangular-blocks-6}
\Delta_{j'}(T_{j-1,j};t) = \begin{cases} \dfrac{g(t)}{\binom{k-l}{j-(l-p)}}+ \mathcal R^{[j]}_j(t),&j'=j,\\[8pt]
-\dfrac{g(t)}{\binom{k-l}{j-1-(l-p)}}+ \mathcal R^{[j]}_{j-1}(t),&j'=j-1,\\[8pt]
\mathcal R^{[j]}_{j'}(t),&j'\in\mathcal J\setminus\{j-1,j\}, \end{cases} \qquad \mathcal R^{[j]}_{j'}\in L^1(dt).
\end{equation}
\item Along the two common subsequences,
\begin{equation}\label{E:7-adjacent-tangent-limits}
(A_{1/r_n^{(i)}})_*T_{j-1,j} \longrightarrow \mathbb T_{j-1,j}^{(i)} :={1\over(j-l+p)\binom{k-l}{j-(l-p)}} \int\mathbb T_{j,c}^{(i)} d\widehat\mu_j^{(2)}(c), \qquad i=0,1,
\end{equation}
and $\mathbb T_{j-1,j}^{(0)}\ne\mathbb T_{j-1,j}^{(1)}$.
\end{enumerate}
In particular, the pair $\{j-1,j\}$ satisfies prescribed-set optimality.
\end{proposition}

\proof[Proof of Proposition~\ref{P:FS-adjacent-pairs}] Put $L=j-(l-p)$ and $K=k-p-j$, so $L\geq1$ and $K+L=k-l$.
Apply Lemma~\ref{L:7-beta-quadrature} with $\sigma=2$ and $\rho=L$.
The second identity in \eqref{E:7-beta-integrals} gives
\[
T_{j-1,j} ={1\over L\binom{K+L}{L}} \int T_{j,c}\,d\widehat\mu_j^{(2)}(c) ={1\over L\binom{K+L}{L}} \int T_{j,c}\,d\mu_j^{(2)}(c).
\]
Indeed, expanding either integral gives \eqref{E:7-explicit-adjacent-current}.
The quadrature integral is a finite positive sum of the global level currents fixed above and therefore gives the asserted positive closed current on $X$.

For $0\leq d\leq L$, the first identity in \eqref{E:7-beta-integrals}, together with
\[
{L\binom{L-1}{a}\over\binom La}=L-a, \qquad \binom{K+a}{a}\binom{K+d}{d-a} =\binom{K+d}{d}\binom da,
\]
reduces the normalized coefficient of $g$ to
\begin{equation}\label{E:7-adjacent-finite-difference}
{\binom{K+d}{d}\over L\binom{K+L}{L}} \sum_{a=0}^d(-1)^{d-a}\binom da(L-a).
\end{equation}
The sum is the $d$-th finite difference of $L-a$ and equals $L,-1,0$ for $d=0,1,\geq2$.
Using $(K+1)/(L\binom{K+L}{L})=\binom{K+L}{L-1}^{-1}$, \eqref{E:7-adjacent-finite-difference} equals
\[
\begin{cases} \binom{k-l}{j-(l-p)}^{-1},&d=0,\\[2pt]
-\binom{k-l}{j-1-(l-p)}^{-1},&d=1,\\[2pt]
0,&d\geq2. \end{cases}
\]
Finite averaging of \eqref{E:7-upper-triangular-blocks-4} therefore gives \eqref{E:7-upper-triangular-blocks-6}, with $L^1$ remainders.

The same finite sum and the common extraction give \eqref{E:7-adjacent-tangent-limits}.
At maximal nonzero projective degree, the difference of the two limits is a strictly positive multiple of the nonzero endpoint difference in \eqref{E:7-FS-unitary-path}; hence the limits are distinct.
\endproof

\subsection{Proof of the Main Theorem III}\label{SS:prescribed-set-classification}

We now use finite positive sums of the currents constructed above to realize every nonempty prescribed set when $p>l$, and every prescribed set containing at least two indices when $p\leq l$.
When $k-l\geq2$, all summands use the same function $g$ and the same two tangent subsequences.
This allows us to compute the indicator deviations and to verify that the two tangent limits remain different.

Finally we arrive at the strongest result in this section.
It determines exactly which prescribed subsets of $\mathcal J$ satisfy optimality.

\proof[Proof of Theorem~\ref{T:prescribed-set-optimality-intro}{\rm (1)} {\rm (Theorem~\ref{T:projective-prescribed-set-optimality}(1) - Main Theorem III)}] Assume \(p>l\) and let \(\varnothing\ne\mathcal S\subset\mathcal J\).
The finite sum
\[
T_{\mathcal S}:=\sum_{j\in\mathcal S}T^{(j)}
\]
is a positive closed current on $X$.
By \eqref{E:7-singleton-block},
\[
\Delta_q(T_{\mathcal S};t) =(p-l+q)\mathbf1_{\mathcal S}(q)g(t) +\mathcal R_q^{\mathcal S}(t),\qquad \mathcal R_q^{\mathcal S}\in L^1(dt).
\]
If \(q\in\mathcal S\), exactly the summand \(T^{(q)}\) contributes a nonintegrable term at \(q\); all other summands are integrable there.
If \(q\notin\mathcal S\), every summand is integrable.
Moreover,
\[
(p-l+q)g\leq|\Delta_q(T_{\mathcal S};\cdot)| +|\mathcal R_q^{\mathcal S}| \qquad(q\in\mathcal S),
\]
so the divergent term cannot cancel.
Hence the \(\eta\)-critical indices are exactly \(\mathcal S\).
Along the two common subsequences the tangent limits are \(\sum_{j\in\mathcal S}\mathbb T^{(j,i)}\), \(i=0,1\).
At the largest projective degree, their difference is a positive multiple of the nonzero endpoint difference; the limits are distinct.
\endproof

\proof[Proof of Theorem~\ref{T:prescribed-set-optimality-intro}{\rm (2)} {\rm (Theorem~\ref{T:projective-prescribed-set-optimality}(2) - Main Theorem III)}] Necessity is Corollary~\ref{C:FS-singleton-obstruction}.
If $k-l=1$, then $\mathcal J=\{l-p,\upm\}$ is the only eligible set.
For the rank-one K-BDM current $T$, conservation gives $\Delta_{l-p}(T;t)=-\Delta_\upm(T;t)$, so both indices are $\eta$-critical.
Assume henceforth $k-l\geq2$, and put $b_j:=\binom{k-l}{j-(l-p)}$ for $j\in\mathcal J$.
By \eqref{E:7-upper-triangular-blocks-6}, after rescaling the $j$-th coordinate of every leading $g$-coefficient vector by $b_j$, the vector associated with the adjacent current $T_{a-1,a}$ is
\[
e_a-e_{a-1},\qquad \lowm<a\leq\upm,
\]
where $e_j$ is the $j$-th coordinate vector.
These vectors form a basis of
\[
H:=\left\{(x_\lowm,\ldots,x_\upm): \sum_{j=\lowm}^{\upm}x_j=0\right\}.
\]

Let $\mathcal S\subset\mathcal J$ with $|\mathcal S|\geq2$, and set $s_*:=\max\mathcal S$.
The vector
\[
v_{\mathcal S} :=(|\mathcal S|-1)e_{s_*} -\sum_{q\in\mathcal S\setminus\{s_*\}}e_q
\]
belongs to $H$, is supported exactly on $\mathcal S$, and has the positive edge expansion
\begin{equation}\label{E:7-prescribed-set-positive-basis-expansion}
v_{\mathcal S} =\sum_{q\in\mathcal S\setminus\{s_*\}} \sum_{a=q+1}^{s_*}(e_a-e_{a-1}).
\end{equation}
Correspondingly, define
\begin{equation}\label{E:7-upper-triangular-blocks-15}
T_{\mathcal S} :=\sum_{q\in\mathcal S\setminus\{s_*\}} \sum_{a=q+1}^{s_*}T_{a-1,a}.
\end{equation}
This finite sum is a positive closed current on $X$.
Equations \eqref{E:7-upper-triangular-blocks-6} and \eqref{E:7-prescribed-set-positive-basis-expansion} give
\begin{equation}\label{E:7-prescribed-set-edge-difference}
\Delta_j(T_{\mathcal S};t) ={(v_{\mathcal S})_j\over b_j}g(t) +\mathcal R_j^{\mathcal S}(t), \qquad j\in\mathcal J,
\end{equation}
where $\mathcal R_j^{\mathcal S}\in L^1(dt)$ is the corresponding finite sum of remainders.
The coefficient of $g$ is nonzero exactly on $\mathcal S$, so precisely those indices are $\eta$-critical.
Along the common subsequences, the tangent limits are the corresponding finite sums of $\mathbb T_{a-1,a}^{(i)}$.
At maximal projective degree their difference is a positive multiple of the nonzero endpoint difference, hence is nonzero.
This proves part~{\rm (2)}.
\endproof

%%%%%%%%%%%%%%%%%%%%%%%%%%%%%%%%%%%%%%%%%%%%%%%%%%%%%%%%%%%%%%%%%%%%%%%%%%%%%%%%%%%%%%%%%%%%%%%%%%%%%%%%%%%%%%%%%%%%%%%%%%
%%%%%%%%%%%%%%%%%%%%%%%%%%%%%%%%%%%%%%%%%%%%%%%%%%%%%%%%%%%%%%%%%%%%%%%%%%%%%%%%%%%%%%%%%%%%%%%%%%%%%%%%%%%%%%%%%%%%%%%%%%

 \section{Applications}\label{S:Applications}

In this  section we combine the results of the previous  sections with the technique and the method introduced  in \cite{Nguyen25} in order to develop
 further  the intersection theory of positive  currents.

 \subsection{Dinh-Sibony intersection theory}\label{SS:Dinh-Sibony-intersection-theory}

 Fisrt we place ourselves in the context of Subsection    \ref{SS:Dinh-Sibony}.
  Let $\E$ be the normal
vector bundle to $V$ in $X$ and $\pi:\ \E\to V$ be the  canonical projection.
Consider a point $x\in V.$ If $\Tan_x(X)$  and $\Tan_x(V)$ denote, respectively, the tangent spaces of $X$ and of $V$ at $x,$
the  fiber $\E_x$ of $\E$ over $x$ is canonically  identified  with the quotient space $\Tan_x(X)/\Tan_x(V).$

For $\lambda \in \C^\ast ,$ let $A_\lambda :\ \E \to  \E$ be the multiplication by $\lambda$ in fibers of $\E,$
see \eqref{e:A_lambda}.
We identify $V$ with the zero section of $\E.$
Let $\pi_0:\ \overline \E:=\P(\E\oplus\C)\to V$ be its canonical compactification.

Here is  a complement to Theorem  \ref{T:Dinh-Sibony}.
\begin{theorem}\label{T:Dinh-Sibony-bisbis}{\rm  (Dinh-Sibony \cite[Theorems 1.1, 4.6   and Definition 4.8]{DinhSibony18})}  Let $X,$ $V,$ $\E,$  $\overline \E,$ $A_\lambda$  be as above. Let  $\tau$ be an admissible map long $V,$  see Definition \ref{D:admissible-maps}.
Let $T$ be  a positive closed $(p,p)$-current on $X.$
Assume in addition  that $X$ is  K\"ahler and  $\supp(T)\cap V$ is  compact.  Let  $\bfc^\DS(T,V)\in H^{p,p}_\comp(\overline\E,\C)$ (or simply by $\bfc^\DS(T)$  if there is  no confusion on $V$),  be  the  total  tangent class of $T$  along $V$ (or equivalently,  Dinh-Sibony (total) cohomology class of $T$ along $V$)  provided  by  Theorem  \ref{T:Dinh-Sibony} (2).
Let $-h_{\overline \E}$ denote the  tautological class of the bundle $\pi_0:\  \overline \E\to  V.$ Then, by  Leray-Hirsch  theorem (see for example \cite{BottTu}), we have the following   decomposition
of Dinh-Sibony   class $\bfc^\DS(T,V)$:
$$
\bfc^\DS(T,V)=\sum_{j=\lowm}^\upm \pi_0^*(\bfc^\DS_j(T,V))\smile  h_{\overline \E}^{j-l+p},
$$
where  $\bfc^\DS_j(T,V)$  is a class in  $H^{2l-2j}_\comp(V,\C).$ Moreover, this decomposition is  unique.
\end{theorem}

\begin{remark}
 \rm   When $T$ is the current of integration  on a complex analytic set $S$  on $X,$  the result in  \cite{Nguyen26}  identifies  $\bfc^\DS_j(T,V)$   with some  multiplicity of $S$ along $V.$ It is  worth noting that    the  work  \cite{Nguyen26} does not require the assumption that
 $S\cap V$ is  compact in $V.$ In fact, the  work  \cite{Nguyen26}  generalizes  the classical work of Thie in \cite{Thie}.
\end{remark}

\begin{definition}\label{D:hor-dim} {\rm (Dinh-Sibony \cite[Definition 3.7]{DinhSibony18}) } \rm
Let $X,V$ be  as  in Theorem \ref{T:Dinh-Sibony}.
 Let $T$  be a positive closed  $(p,p)$-current on $X$ such that $\supp(T)\cap V$ is compact.
 If $\bfc^\DS(T,V)\not=0,$ then we define {\rm the horizontal dimension} (or  {\rm h-dimension} for short) of $T$  along $V$ to be  the  maximal $j:\ \lowm\leq j\leq \upm$  such that $\bfc^\DS_j(T,V)\not=0,$   otherwise (i.e.  $\bfc^\DS(T,V)=0$)
 we define  by convention the h-dimension of $T$ to be simply $\lowm.$
 Denote by  $\hbar$   the h-dimension of $T.$

 We say that the h-dimension of $T$ is  minimal precisely if $\hbar=\lowm.$
\end{definition}

\begin{theorem}\label{T:Dinh-Sibony-hor}{\rm (Dinh-Sibony \cite[Lemma  3.8]{DinhSibony18}) } Let $X,V$ be  as  in Theorem \ref{T:Dinh-Sibony}.
Let $T$  be a positive closed  $(p,p)$-current on $X$  such that $\supp(T)\cap V$ is compact. Let $\hbar$  be the h-dimension of $T$ along $V.$
Let $R$ be a tangent  current to $T$ along $V.$
 Then the following  assertions hold:
 \begin{itemize}
 \item  If  $R\not=0,$ then  $\hbar$  is also  the maximal  $j$ such that $R\wedge \pi^*\omega^j\not=0,$
 otherwise  (i.e. $R$=0) we have  $\hbar=\lowm.$
 \item
The class $\bfc^\DS_\hbar(T,V)$ is pseudo-effective  compactly supported in $V$, i.e., it contains a positive closed current  compactly supported in $V.$
\end{itemize}
\end{theorem}

The rest of the  subsection is  devoted to the following  situation.  We fix an integer $m\geq 2$  and   let $\Delta:=\{(x,\ldots,x):\ x\in X\}$  be the diagonal of $X^m, $ and
 let $\pi:\ \E\to\Delta$ be the normal bundle to $\Delta$ in $X^m.$

\begin{theorem}\label{T:DS-wedge-prod}{\rm (Dinh-Sibony  \cite[Lemma 3.4 and Definition 5.9]{DinhSibony18})}
 Let $X$ be a  compact K\"ahler manifold. For $1\leq j\leq m,$  let $T_j$ be a positive closed  current of bidegree $(p_j,p_j)$ on $X.$
 Consider $\T:=T_1\otimes\ldots\otimes T_m$ which is  a positive  closed  $(p,p)$-current on  $X^m,$
 where $p:=p_1+\cdots+p_m.$
  Suppose that the horizontal dimension of $\T$ along $\Delta$ is minimal, i.e. $\hbar= k-p.$
   Then, for every  tangent current $T_\infty$ to $\T$ along $\Delta,$
 there exists a unique positive  closed  $(p,p)$-current $S$ on $\Delta$  such that $\T_\infty=\pi^* S.$
\end{theorem}

  \begin{definition}  \label{D:DS-wedge-prod}\rm
  Suppose  that
 \begin{enumerate}
   \item There exists a unique tangent current $\T_\infty$ to $\T$ along $\Delta$;

   \item The horizontal dimension of $\T$ along $\Delta$ is minimal, i.e. $\hbar= k-p.$

  \end{enumerate}
   Then
  we  say that {\it $T_1,\ldots,T_m$ are  wedgeable in the sense  of the   theory of tangent and density currents.}
    By Theorem  \ref{T:DS-wedge-prod}   there exists a unique positive  closed  $(p,p)$-current $S$ on $\Delta$  such that $\T_\infty=\pi^* S.$   Identifying $\Delta$ to $X,$
  Dinh-Sibony \cite[Definition 5.9]{DinhSibony18} define  $T_1\curlywedge\ldots  \curlywedge T_m:=S.$
\end{definition}

Theorem \ref{T:DS-wedge-prod} and  Definition  \ref{D:DS-wedge-prod} permit us  to  define  the intersection of positive closed currents $T_j$ of arbitrary bidegree $(p_j,p_j).$   This is  an important  contribution to
the  intersection theory of positive closed currents.

For the sake of completeness, we cite   the following fundamental cohomological  formula although it is not needed in the sequel.

\begin{theorem}\label{T:Dinh-Sibony-product} {\rm  (Dinh-Sibony \cite[p. 546, l.-11]{DinhSibony18})}
Under the assumptions and notations in Theorem \ref{T:DS-wedge-prod}, suppose that the horizontal dimension of $\T$ along $\Delta$ is minimal.
    Then, for every   tangent current $T_\infty$ to $\T$ along $\Delta,$ let $S$ be the  unique positive closed  $(p,p)$-current  on $X\simeq \Delta$  such that $T_\infty=\pi^* S $  provided by Theorem \ref{T:DS-wedge-prod},  the following  cohomology identity holds:
    $$
    \{S\}=\{T_1\}\smile\{T_2\}\smile\cdots\smile\{T_m\}.
    $$
\end{theorem}

 \subsection{New intersection results}\label{SS:Nguyen-intersection-theory}

 This  subsection is  devoted to several new results obtained by  the second named author in \cite{Nguyen26b}.

Recall from  \cite[Theorem 1.7]{Nguyen21}  and \cite[Theorem 2.5]{Nguyen25}  the following   existence  result.

 \begin{theorem}\label{T:Nguyen-1}
  Let $X$ be a compact K\"ahler  manifold and  $V\subset X$ be a submanifold.
  For $0\leq j\leq \upm,$  let $\omega^{(j)}$ be  a  closed  smooth real $(j,j)$-form on $V.$
  Let $T$ be  a   positive pluriharmonic  $(p,p)$-current  on  an open neighborhood of $V$ in  $X.$
  Then  the following  assertions  hold:
  \begin{enumerate}
  \item For every $\lowm\leq j\leq \upm,$  the following limit  exists and is  finite
  $$    \nu(T,V,\omega^{(j)},h):=\lim\limits_{r\to 0+}\nu(T,V,\omega^{(j)},r,\tau ,h)                              $$
   for  all strongly  admissible maps  $\tau$     for $V$ and for all  Hermitian  metrics  $h$ on $\E.$

\item The family
of currents $T_\lambda:= (A_\lambda)_* \tau_* (T )$ is relatively compact and any limit current, for
$\lambda\to\infty,$ is a positive closed $(p, p)$-current on $\E$ whose trivial extension is a
positive closed $(p, p)$-current on $\overline \E.$   Such a limit current $R$ is  called a {\rm tangent current to $T$ along $V.$}

\item All tangent  currents $T_\infty$  are  $V$-conic positive plurisubharmonic   on $ \E.$

\item  $T_\infty$
 defines a  class $\{T_\infty\}$ in $H^{p,p}(\overline\E).$
    We denote $\{T_\infty\}$ by $\bfc^\DS(T,V)$ (or simply by $\bfc^\DS(T)$  if there is  no confusion on $V$), and call it  {\rm the  total  tangent class of $T$  along $V$}, or equivalently, {\rm  Dinh-Sibony (total) cohomology class of $T$ along $V.$}
In fact, $\bfc^\DS(T,V)\in H^{p,p}(\overline\E,\R).$
Therefore, by  Leray-Hirsch  theorem,
  we have the following   unique decomposition
of Dinh-Sibony   class $\bfc^\DS(T,V)$ as in Theorem \ref{T:Dinh-Sibony}:
$$
\bfc^\DS(T,V)=\sum_{j=\lowm}^\upm \pi_0^*(\bfc^\DS_j(T,V))\smile  h_{\overline \E}^{j-l+p},
$$
where  $\bfc^\DS_j(T,V)$  is a class in  $H^{l-j,l-j}(V,\C).$
  \end{enumerate}
 \end{theorem}

 \begin{corollary}\label{C:Nguyen-Siu-AB}
    Under  the assumption  of Theorem \ref{T:Nguyen-1}, then    $\nu(T,V,\omega^{(\hbar)},h)$  is  totally intrinsic, i.e.  it is independent of  the choice  of both   $\tau$ and $h.$ So we will denote  $\nu(T,V,\omega^{(\hbar)},h)$ simply by  $\nu(T,V,\omega^{(\hbar)}).$
 \end{corollary}

\begin{theorem}\label{T:Nguyen-hor}{\rm (See \cite[Lemma  3.8 and Theorem 2.12]{Nguyen25}) } Let $X,V$ be  as  in Theorem \ref{T:Nguyen-1}.
Let $T$  be a positive pluriharmonic  $(p,p)$-current on $X.$   Let $\hbar$  be the h-dimension of $T$ along $V.$
Let $R$ be a tangent  current to $T$ along $V.$
 Then the following  assertions hold:
 \begin{enumerate}  \item If  $R\not=0,$ then  $\hbar$  is also  the maximal  $j$ such that $R\wedge \pi^*\omega^j\not=0,$
 otherwise  (i.e. $R$=0) we have  $\hbar=\lowm.$
 \item
The horizontal dimension of $T$ along $V$ is  also the smallest integer $\hbar\in[\lowm,\upm]$ such that
   $\nu(T,B,\omega^q,h)=0$ for $\hbar<q\leq \upm.$ Here, $\omega$ is a K\"ahler form on $V.$

 \end{enumerate}
\end{theorem}

 Here is  the  result. 

\begin{theorem}\label{T:Dinh-Sibony-product-improved} {\rm  (Nguyen \cite[Theorem 1.9]{Nguyen26b})}
 Let $X$ be a  compact K\"ahler manifold and $m\geq 2.$ For $1\leq j\leq m-1,$  let $T_j$ be a positive closed  current of bidegree $(p_j,p_j)$ on $X.$  Let $T_m$ be  a positive $\ddc$-closed current of bidegree $(p_m,p_m).$
 Consider $\T:=T_1\otimes\ldots\otimes T_m$ which is  a positive   $\ddc$-closed  $(p,p)$-current on  $X^m,$
 where $p:=p_1+\cdots+p_m.$
  Suppose that the horizontal dimension of $\T$ along $\Delta$ is minimal.
    Then, for every   tangent current $T_\infty$ to $\T$ along $\Delta,$ there exists a unique positive  $\ddc$-closed  $(p,p)$-current $T$ on $X\simeq \Delta$  such that $T_\infty=\pi^* T, $ and moreover, the following  cohomology identity holds:
    $$
    \{T\}=\{T_1\}\smile\{T_2\}\smile\cdots\smile\{T_m\}.
    $$
\end{theorem}

As  a by-product, Theorem \ref{T:Dinh-Sibony-product-improved} allows us  to define  the following concept of intersection of $(m-1)$ positive closed currents with a positive pluriharmonic current on compact K\"ahler manifold.

  \begin{definition}  \label{D:DNS-wedge-prod}   {\rm  (Nguyen \cite[Definition  1.10]{Nguyen26b})}
  We  say that $m$ positive   currents  $T_1,\ldots, T_m$  on a compact K\"ahler manifold $X$ as  in the  assumption of
  Theorem  \ref{T:Dinh-Sibony-product-improved}  are  {\it wedgeable in the sense  of  the theory of tangent and density currents}  if the following two conditions are fulfilled:
  \begin{enumerate}
  \item The horizontal dimension $\hbar$ of $\T$ along $\Delta$ is minimal, i.e., $\hbar=k-p$ (see Theorem \ref{T:Nguyen-hor} below);
  \item There exists a unique tangent current $T_\infty$ to $\T$ along $\Delta.$
 \end{enumerate}
  Identifying $\Delta$ to $X,$
  we    define {\it the  wedge-product in the sense of the theory of tangent and density currents} $T_1\curlywedge\ldots  \curlywedge T_m$ to be
  the unique positive  closed  $(p,p)$-current $T$ on $X\simeq \Delta$ provided by  Theorem \ref{T:Dinh-Sibony-product-improved} such that $T_\infty=\pi^* T.$
\end{definition}

 \subsection{An effective criterion for the intersection of currents }\label{SS:Fourth-main-results}

 Let $(X,\omega)$  be a  K\"ahler manifold of dimension $k.$
 Consider $m$ integers $p_1,\ldots, p_m\geq 1$  such that   $p:=p_1+\ldots+p_m\leq k.$
 Let $\Delta:=\{(x,\ldots,x):\ x\in X\}$  be the diagonal of $X^m,$ and $\omega_\Delta$ be a K\"ahler form on $\Delta,$   and $\tau$  be a  strongly admissible map  along $\Delta$ in $X^m.$
 Let $\pi:\ \E\to\Delta$ be the normal bundle to $\Delta$ in $X^m.$
 Let $h$ be a Hermitian metric on $\E.$
Let $\dist(\bfx,\Delta)$ be the distance  from a point  $\bfx\in X^m$ to $\Delta.$
Fix  a  compact set $K  \subset \Delta$ and a  relatively compact open neighborhood  $U$ of $\Delta$ in $X^m.$ We may assume that  $\dist(\cdot,\Delta)\leq 1/2$ on $U.$  So $-\log\dist(\cdot,\Delta) \cdot\T$
is a positive $(p,p)$-current on $U\subset X^m.$ By identifying $\Delta$ with $X,$ we may identity $K\subset\Delta$ with a subset in $X.$
 Recall  from \eqref{e:Lelong-log-bullet-numbers} the  functional  $\kappa^\bullet_j.$

  \begin{theorem}\label{T:Nguyen-intersection} {\rm  (Theorem \ref{T4:Nguyen-intersection} - Main Theorem IV)}
  Let
  $T_j\in \CL^{p_j}(X)$ for $1\leq j\leq m-1$ and  $T_m\in \PH^{p_m}(X)$ with $m\geq 2,$ and
consider $\T:=T_1\otimes\ldots\otimes T_m\in \PH^p(X^m).$
  Suppose that  $K:=\supp(T_1)\cap \ldots\cap T_m$ is a compact set in $X.$
  \begin{enumerate}
   \item $\kappa^\bullet_j(-\log\dist(\cdot,\Delta)\cdot\T,\Delta,\omega_\Delta,\bfr,\tau,h)<\infty$ for some  $\bfr>0$ and for all  $ k-p< j\leq k-\max_{1\leq i\leq m} p_i$;

   \item  $\nu_j(\T,\Delta,\omega_\Delta,\tau,h)=0$ for all  $ k-p<j\leq k-\max_{1\leq i\leq m} p_i.$
   \end{enumerate}
  Then   $T_1\curlywedge\ldots  \curlywedge T_m$  exists in the sense of  the theory of tangent currents (see Definition \ref{D:DS-wedge-prod}).
  \end{theorem}

\begin{remark}   \label{R:check-condition-independent-of-choices}
  \rm  Assumption (1) can be  checked using  an arbitrary  finite  cover of $\Delta$ by  local holomorphic charts $(B_i)_{i\in I}$ in $\Delta,$ and over  each chart $B_i$ we may use an arbitrary Hermitian  metric $h_i$ for $\E|_{B_i}$     (see Remark \ref{R:four-equivalent-conds} and Lemma \ref{L:comparison-two-tau-two-h}).
  More  concretely, assumption (1) is equivalent  to  the  following: $\kappa^\bullet_j(-\log\dist(\cdot,\Delta)\cdot\T,B_i,\omega_\Delta,\bfr,\tau_i,h_i)<\infty$ for some  $\bfr>0$ and for all  $ k-p< j\leq k-\max_{1\leq s\leq m} p_s$ and $i\in I.$
\end{remark}
\begin{remark}\rm
Theorem  \ref{T:Nguyen-intersection} provides a more general  result  than  Theorem 2.19 in \cite{Nguyen25}. Indeed, it relaxes the closedness  assumption on $T_m$ to a weaker (pluriharmonicity)  assumption. Its  proof employs the technique and the method   developed  in \cite{Nguyen21,Nguyen25}  which are designed for  the proof of \cite[Theorem 2.19] {Nguyen25} while using the uniqueness of tangent currents for  positive pluriharmonic currents established in the Main Theorem II (Theorem \ref{T:main_2}). This theorem is  newer    than the corresponding  Theorem \ref{T:CL-2}  which is  used in  the proof of \cite[Theorem 2.19] {Nguyen25} and which is    designed only for positive closed currents.
\end{remark}

\subsection{A criterion for the uniqueness of tangent  currents}
The  following result  provides a relevant ``local'' sufficient  condition for    the uniqueness of the tangent currents.
It is very convenient in practice.

For a $(p,p)$-current $T$ on $X$ consider the
current $\widehat T$ on $X$ defined by
\begin{equation}\label{e:widehat-T} \widehat T(x)=-\log\dist(x,V)\cdot T(x),\qquad x\in X,
\end{equation}
where $\dist(x,V)$ is  the distance from $x$ to $V$ with respect to a fixed smooth Hermitian metric on $X.$

\begin{theorem}\label{T:unique-tangent-current} Let $X$ be a complex manifold of dimension $k.$
Let $V\subset  X$ be   a  K\"ahler submanifold  of dimension $l,$ and  $\omega$ a K\"ahler form on $V,$
and $B\subset V$
a  relatively compact piecewise  $\Cc^2$-smooth open subset  admitting a  strongly admissible map.
Suppose in addition   that   $\overline B$ can be covered  by a finite collection of    $\Cc^2$-smooth  domains $(B_i)_{i\in I}$ with $B_i\Subset V$  such that $B_i\cap B$ is  a  $\Cc^2$-smooth open subset in $V.$  Let $\tau_i$ be a  strongly admissible  map for $B_i,$ and $h_i$   a Hermitian metric  on $\E|_{\overline B_i}$ for $i\in I.$
Let $T$ be a positive plurisubharmonic current of bidegree $(p,p)$
 such that
     $T =T^+-T^-$ on a  neighborhood of $\overline B$ in $X,$
 where $T^\pm\in \SH^{p;3,3} (B),$ and that
    for all $i\in I,$
    \begin{equation}\label{e:Nguyen}\kappa^\bullet_j( \widehat T,B_i\cap B,\omega, \bfr,\tau_i,h_i) <\infty \qquad\text{ for all}\qquad \lowm\leq j\leq \upm    .
    \end{equation}
Then $T$ admits a  unique  tangent  current along $B$.
\end{theorem}

 We follows  the method developed in the proof of \cite[Theorem 11.1]{Nguyen25} which relies on admissible estimates.
 Recall the  setting of the inequalities of  mass indicators developed in Subsection \ref{SS:technique-admissible}.

 The following   technical   result is needed.

\begin{lemma}\label{L:normal-ves-hash-widehat-T}  {\rm  (\cite[Lemma 5.12]{Nguyen25})} Let $\lowm \leq j\leq \upm$ and set $\bfj:=(k-j,0,j,0)$  and  write, according \eqref{e:I_bfj},
\begin{equation*}
\begin{split}
I_j(\widehat T,r)&:= I_\bfj(\widehat T,r),\ I_j(\widehat T,s,r):= I_\bfj(\widehat T,s,r) \\
I^\hash_j(\widehat T,r) &:= I^\hash_\bfj(\widehat T,r),\ I^\hash_j(\widehat T,s,r) := I^\hash_\bfj(\widehat T,s,r).
\end{split}
\end{equation*}
Let $0\leq s<r\leq \bfr.$
Then  there  is  a constant $c$ independent of $T$, $s,r$ such that
\begin{equation*}
\begin{split}
 |I_{j} (\widehat T, r)- I^\hash_{j}(\widehat T,r)|&\leq cr^{1\over 4}(\log r)^{1/2}\big(\sum_{i:\ i\geq j} I^\hash_i(\widehat T,r+c_0r^2)\big),\\
 |I_{j} (\widehat T, s,r)- I^\hash_{j}(\widehat T,s,r)|&\leq cr^{1\over 4}(\log r)^{1/2}\big(\sum_{i:\ i\geq j} I^\hash_i(\widehat T,s-c_0s^2,r+c_0r^2)\big).
\end{split}\end{equation*}
\end{lemma}

\proof[Proof of Theorem  \ref{T:unique-tangent-current}]
We follow the argument given in the proof of \cite[Theorem 11.1]{Nguyen25}.

Applying  Lemma \ref{L:normal-ves-hash-widehat-T}, assumption \eqref{e:Nguyen}
implies that  $I^\hash_{j}(\widehat T,B_i\cap B,0,r,\tau_i,h_i)<\infty,$ that is,
\begin{equation}\label{e:Kc-widehat-inequ}\Kc_{k-p-j,j}(\widehat T,B_i\cap B,0,r,\tau_i,h_i)<\infty\qquad\text{for all}\qquad\lowm\leq j\leq \upm.
\end{equation}
Fix  $j$ with $\lowm\leq j\leq \upm .$  Write
 \begin{equation}\label{e:int_kappa-i_j-over-r}    \int_0^{\bfr} {\Kc_{k-p-j,j}(T,B_i\cap B,\omega,r,\tau_i,h_i)\over  r}dr =  \sum_{n=0}^\infty \int_{\bfr\over 2^{n+1}}^{\bfr\over 2^n} {\Kc_{k-p-j,j}(T,B_i\cap B,\omega,r,\tau_i,h_i)\over  r}dr.
 \end{equation}
 Since  we have,  for  $r\in[{\bfr\over 2^{n+1}},{\bfr\over 2^n} ], $
\begin{eqnarray*}
\Kc_{k-p-j,j}\big(T,B_i\cap B,\omega,{\bfr\over 2^{n+1}} ,\tau_i,h_i\big)&\leq& \Kc_{k-p-j,j}\big(T,B_i\cap B,\omega,r,\tau_i,h_i\big)\\
&\leq& \Kc_{k-p-j,j}\big(T,B_i\cap B,\omega,{\bfr\over 2^n} ,\tau_i,h_i\big),
\end{eqnarray*}
 the RHS of \eqref{e:int_kappa-i_j-over-r} is  dominated by
\begin{equation*}    \sum_{n=0}^\infty \int_{\bfr\over 2^{n+1}}^{\bfr\over 2^n} {\Kc_{k-p-j,j}\big(T,B_i\cap B,\omega,{\bfr\over 2^n},\tau_i,h_i\big)\over  r}dr= \ln{2}\cdot  \sum_{n=0}^\infty  \Kc_{k-p-j,j}\big(T,B_i\cap B,\omega,{\bfr\over 2^n},\tau_i,h_i\big) .
 \end{equation*}
 Rewrite the sum on the RHS as
 \begin{equation*}      \sum_{n=0}^\infty \sum_{q=n}^\infty \Kc_{k-p-j,j}\big(T,B_i\cap B,\omega,{\bfr\over 2^{q+1}},{\bfr\over 2^{q}},\tau_i,h_i\big)=  \sum_{q=0}^\infty (q+1) \Kc_{k-p-j,j}\big(T,B_i\cap B,\omega,{\bfr\over 2^{q+1}},{\bfr\over 2^{q}},\tau_i,h_i\big).
 \end{equation*}
 Since for each $q\in\N,$  $|\log\dist(y,V)-q|\leq  c$ for  $y\in\Tube(B_i\cap B, {\bfr\over 2^{q+1}},{\bfr\over 2^{q}}),$
 it follows that
  \begin{equation*}     (q+1)  \Kc_{k-p-j,j}\big(T,B_i\cap B,\omega,{\bfr\over 2^{q+1}},{\bfr\over 2^{q}},\tau_i,h_i\big)\lesssim
    \Kc_{k-p-j,j}\big(\widehat T,B_i\cap B,\omega,{\bfr\over 2^{q+1}},{\bfr\over 2^{q}},\tau_i,h_i\big).
 \end{equation*}
 Hence,  the last sum is  dominated by  $\Kc_{k-p-j,j}\big(\widehat T,B_i\cap B,\omega,0,\bfr,\tau_i,h_i\big),$ which is  in turn finite by   \eqref{e:Kc-widehat-inequ}. By  Section \ref{S:Semi-local-context},
 condition \eqref{e:Nguyen} is  equivalent to
 the following appearing in \eqref{e:int_kappa-i_j-over-r}:
  \begin{equation*}     \int_0^{\bfr} {\Kc_{k-p-j,j}(T,B_i\cap B,\omega,r,\tau_i,h_i)\over  r}dr <\infty, \qquad\text{ for all}\qquad \lowm\leq j\leq \upm   .
 \end{equation*}
 Therefore, condition \eqref{e:Nguyen} implies the  condition  of Theorem \ref{T:main_2}.
\endproof
\begin{remark}\rm
 \label{R:four-equivalent-conds}
 In fact,  the  method of the proof of the above theorem also shows that for every $i\in I$ and for every $j_0\in\N$ with
 $\lowm\leq j_0\leq \upm,$ the  following four conditions  are  equivalent:
 \begin{enumerate}
  \item  \begin{equation*}
  \int_0^{\bfr} {\kappa^\bullet_j(T,B_i\cap B,\omega, r,\tau_i,h_i)\over  r}dr <\infty \qquad\text{ for all}\qquad j_0\leq j\leq \upm    .
 \end{equation*}
 \item \begin{equation*}
\kappa^\bullet_j( \widehat T,B_i\cap B,\omega, \bfr,\tau_i,h_i) <\infty \qquad\text{ for all}\qquad j_0\leq j\leq \upm    .
    \end{equation*}
 \item $$ \sum_{j=j_0}^\upm \int_0^{\bfr} {\Kc_{k-p-j,j}(T,B_i\cap B,\omega,0,r,\tau,h)\over  r}dr<\infty.$$
 \item $$\sum_{j=j_0}^\upm  \Kc_{k-p-j,j}(\widehat T,B_i\cap B,\omega,0,r,\tau,h)\leq \infty.$$
 \end{enumerate}
\end{remark}
We give here  the  following consequence   which captures the  essential points of the above  Theorem \ref{T:unique-tangent-current} in the  special but important context where the ambient manifold $X$ is K\"ahler. We expect that  this  explicit statement  will be useful in practice.
\begin{corollary}\label{C:unique-tangent-current}
 Let $X,V$ be as above   and  suppose that $X$ is K\"ahler and that $(V,\omega)$ is K\"ahler  and  that $B\subset V$ is
a  relatively compact piecewise  $\Cc^2$-smooth open subset.  Let $T$ be a  positive plurisubharmonic current of bidegree $(p,p)$ on $X$ such that there is a neighborhood $W$ of $\partial B$ in $X$ such that the restriction of $T$ on $W$ is    a $\Cc^3$-smooth form and that
    for all $i\in I,$    $$ \kappa^\bullet_j( \widehat   T,B_i\cap B,\bfr,\tau_i,h_i) <\infty \qquad\text{ for all}\qquad \lowm\leq j\leq \upm    .$$
Then $T$  admits a unique  tangent current  along $B.$
\end{corollary}

 The following  auxiliary result will be  useful in the next subsection.
\begin{lemma}
  \label{L:Kc_j,q-log}
Let $T\in \SH^{p;3,3} (B).$
Let  $\lowm \leq j\leq \upm$ and  $0\leq q\leq k-p-j-1.$
Then   $\Kc_{q,j}(\widehat T, r,\tau,h)\leq  cr^{2(k-p-q -j)}|\log{r}|.$
\end{lemma}
\proof
We argue as in the proof of \cite[Proposition 4.3]{NguyenTruong} (which in turn relies on  \cite[Theorem 6.2]{Nguyen25}) making  the obviously necessary changes and taking into account expression \eqref{e:widehat-T}.
Consequently, we can show  that $\Kc_{q,j}(\widehat S,0, r,\tau,h)\leq  cr^{2(k-p-q -j)}|\log{r}|$
for all smooth   positive  plursubharmonic $(p,p)$-currents $S\in \widetilde \SH^{p;3,3}(\bfU,\bfW),$ where $c>0$ is a constan independent of $S.$
Since $S$ is smooth, we  infer that
$$\Kc_{q,j}(\widehat S, r,\tau,h) = \Kc_{q,j}(\widehat S,0, r,\tau,h)  \leq  cr^{2(k-p-q -j)}|\log{r}|,$$
Using an approximation of $T$ by smooth  positive  plurisubharmonic $(p,p)$-currents $S$'s, the result follows.
\endproof

 \subsection{Proof of the Main Theorem  IV }

We keep the  hypothesis and  the notationn  in
 Subsection \ref{SS:Fourth-main-results}.
 Let $(X,\omega)$  be a  K\"ahler manifold of dimension $k.$
 Consider $m \geq 2$ integers $p_1,\ldots, p_m\geq 1$  such that   $p:=p_1+\ldots+p_m\leq k.$
 Let $h$ be a Hermitian metric on $\E.$
 Using formula \eqref{e:alpha-beta-spec} we define  $\alpha$ and $\beta$ on $\E.$
Let $\dist(\bfx,\Delta)$ be the distance  from a point  $\bfx\in X^m$ to $\Delta.$

 Let  $T_j\in \CL^{p_j}(X)$ for $1\leq j\leq m-1$ and  $T_m\in \PH^{p_m}(X)$   with  $p:=p_1+\ldots+p_m\leq k=\dim(X).$
 Consider  the compact subset $K:=\supp(T_1)\cap \ldots\cap \supp(T_m)\subset  X.$
 Consider $\T:=T_1\otimes\ldots\otimes T_m\in \PH^p(X^m).$

 Identifying $X$ to the diagonal $\Delta$ of $X^m,$
we may assume that  $\dist(\cdot,\Delta)\leq 1/2$ on a  relatively compact open neighborhood $U$  of $K$ in $X^m.$   So
$$\widehat\T:=-\log\dist(\cdot,\Delta) \cdot\T$$
is a positive $(p,p)$-current on $X^m.$

 In this context, $\lowm=k-p$ and  $\upm=\min(k,mk-p).$

 The  last lemma of the  section shows  that the finiteness condition of the minimal dimension is superflous.
 \begin{lemma}\label{L:min-dim-finite-cond-is-superflous}
  Suppose that assumption (1) of  Theorem
  \ref{T:Nguyen-intersection} is  fulfilled, that is,
  $$\kappa^\bullet_j(-\log\dist(\cdot,\Delta)\cdot\T,\Delta,\omega_\Delta,\bfr,h)<\infty\quad\text{for some  $\bfr>0$ and for all}\quad   k-p< j\leq k-\max_{1\leq i\leq m} p_i.$$
  Then the above  inequality also holds for $j=k-p,$ that is,
  $$\kappa^\bullet_{k-p}(-\log\dist(\cdot,\Delta)\cdot\T,\Delta,\omega_\Delta,\bfr,h)<\infty.$$
 \end{lemma}
 \proof
 We argue as in the proof of \cite[Lemma 11.11]{Nguyen25}
  using  a local computation  and  \eqref{e:local-mass-indicators-bis} and  applying   Lemma \ref{L:Kc_j,q-log} and Lemma \ref{L:normal-ves-hash-widehat-T}
  and applying \cite[Lemma 11.10]{Nguyen25}.
 \endproof

We arrive at  the
 \proof[End of the  proof of Theorem \ref{T:Nguyen-intersection} (Main Theorem IV)]
 By Lemma \ref{L:min-dim-finite-cond-is-superflous}, condition (1) of the theorem implies
 condition \eqref{e:Nguyen}. Therefore, by Theorem \ref{T:unique-tangent-current}, there exists a unique  tangent current to $\T$ along  $\Delta.$

 On the  other hand, by Theorem  \ref{T:Nguyen-hor} (2),  condition (2) of the theorem implies that the horizontal dimension of $\T$ along  $\Delta$ is  minimal, i.e. $\hbar=\lowm=k-p.$ Then  by Theorem \ref{T:Dinh-Sibony-product-improved} and  by Definition \ref{D:DNS-wedge-prod}, $T_1\curlywedge\ldots\curlywedge T_m$ exists in the sense of  the theory of tangent current.
This  completes the proof.
 \endproof


\small

\begin{thebibliography}{99}
\sloppy

\bibitem{AlessandriniBassanelli93}
Alessandrini, Lucia; Bassanelli, Giovanni:
Plurisubharmonic currents and their extension across analytic subsets. 
{\it Forum Math.} {\bf 5} (1993), no. 6, 577--602.

\bibitem{AlessandriniBassanelli96}  Alessandrini, Lucia; Bassanelli, Giovanni: Lelong numbers of positive plurisubharmonic currents. {\it  Results Math.}  {\bf 30} (1996), no. 3-4, 191--224.

\bibitem{Bassanelli}
Bassanelli, Giovanni: A cut-off theorem for plurisubharmonic currents. {\it Forum Math.} {\bf 6} (1994), no. 5, 567--595. 


 \bibitem{BedfordLyubichSmillie}
 Bedford, Eric; Lyubich, Mikhail; Smillie, John: Distribution of periodic points of polynomial diffeomorphisms of $\C^2.$ {\it Invent. Math.}
  {\bf 114} (1993), no. 2, 277--288. 


\bibitem{BedfordTaylor}
 Bedford, Eric.; Taylor, Bert Alan: A new capacity for plurisubharmonic functions. {\it Acta. Math.}
  {\bf 149} (1982),  no. 1-2, 1--40.




\bibitem{BerndtssonSibony}  
Berndtsson, Bo; Sibony, Nessim: The $\overline\partial$-equation on a positive current.
{\it Invent. Math.} {\bf 147} (2002), no. 2, 371--428. 


\bibitem{Blel89}
Blel, Mongi:  C\^one tangent \`a un courant positif ferm\'e de type $(1,1).$ (French) [Tangent cone of a nonnegative closed $(1,1)$ current]. {\it C. R. Acad. Sci. Paris S\'er. I Math.} {\bf 309} (1989), no. 8, 543--546.

\bibitem{BlelDemaillyMouzali}
 Blel, Mongi; Demailly, Jean-Pierre; Mouzali, Mokhtar:  Sur l'existence du c\^one tangent \`a un courant positif ferm\'e.
 (French) [Existence of the tangent cone of a closed positive current]\textcolor{red}{.} {\it  Ark. Mat.}  {\bf  28} (1990), no. 2, 231--248. 
 
 



\bibitem{BottTu}
 Bott, Raoul; Tu, Loring W.: Differential forms in algebraic topology. {\it Graduate Texts in Mathematics,} {\bf 82.} Springer-Verlag, New York-Berlin, 1982. xiv+331 pp.







 \bibitem{Dabbek GhiloufiHbil}  Dabbek, Khalifa; Ghiloufi, Noureddine; Hbil, Jawhar:
   On the tangent cones to plurisubharmonic currents.
{\it  Bull. Sci. Math.}  {\bf 140} (2016), no. 5, 562--574.
 

 \bibitem{Demailly92} Demailly, Jean-Pierre:
 Courants positifs et th\'eorie de l'intersection (French), {\it  Gaz.
Math.} {\bf 53} (1992), 131--159.

  \bibitem{Demailly93} Demailly, Jean-Pierre: Monge-Amp\`ere operators, Lelong numbers and intersection theory. Complex analysis and geometry, 115--193, Univ. Ser. Math., Plenum, New York, 1993.
 
 \bibitem{Demailly12}  Demailly, Jean-Pierre:  Complex  Analytic and Differential  Geometry. Manuscript available at
{\tt  http://www-fourier.ujf-grenoble.fr/$\sim$demailly/books.html,} (2012).
 
 
 
 
\bibitem{DinhNguyenNguyen} Dinh, Tien-Cuong; Nguy\^en, Duc-Bao; Nguy\^en, Vi\^et-Anh: Siu’s analyticity theorem for  positive pluriharmonic  currents.
{\tt math.arXiv:2606.29680,} 13 pages.

 
 \bibitem{DinhNguyenSibony}
 Dinh, Tien-Cuong; Nguy\^en, Vi\^et-Anh; Sibony, Nessim: Unique Ergodicity for foliations on compact K\"ahler surfaces.  {\it Duke Math. J.}  {\bf 171} (2022), no. 13, 2627--2698.
 
 \bibitem{DinhNguyenVu}
  Dinh, Tien-Cuong; Nguy\^en, Vi\^et-Anh; Vu, Duc-Viet: Super-potentials, densities of currents and number of periodic points for holomorphic maps.
  {\it Adv. Math.}  {\bf  331} (2018), 874--907. 
 
 \bibitem{DinhNguyenTruong15}
  Dinh, Tien-Cuong; Nguy\^en, Vi\^et-Anh; Truong, Tuyen Trung: Equidistribution for meromorphic maps with dominant topological degree.
  {\it Indiana Univ. Math. J.}  {\bf  64} (2015), no. 6, 1805--1828.
 
 
 \bibitem{DinhNguyenTruong17}
  Dinh, Tien-Cuong; Nguy\^en, Vi\^et-Anh; Truong, Tuyen Trung: Growth of the number of periodic points for meromorphic maps. {\it Bull. Lond. Math. Soc.}
  {\bf 49} (2017), no. 6, 947--964.
  
  
\bibitem{DinhSibony04} Dinh, Tien-Cuong; Sibony, Nessim:
Regularization of currents and entropy. {\it Ann. Sci. \'Ecole Norm. Sup. (4)}  {\bf  37} (2004), no. 6, 959--971.
 
 
\bibitem{DinhSibony09}
 Dinh, Tien-Cuong; Sibony, Nessim:
 Super-potentials of positive closed currents, intersection theory and dynamics. {\it Acta Math.}  {\bf 203} (2009), no. 1, 1--82.
 
  
\bibitem{DinhSibony10}
  Dinh, Tien-Cuong; Sibony, Nessim: Dynamics in several complex variables: endomorphisms of projective spaces and polynomial-like mappings. {\it Holomorphic dynamical systems,} 165--294, Lecture Notes in Math., {\bf 1998}, Springer, Berlin, 2010.
 
 
 
 \bibitem{DinhSibony16}
 Dinh, Tien-Cuong; Sibony, Nessim:
   Equidistribution of saddle periodic points for H\'enon-type automorphisms of $\C^k.$  {\it Math. Ann.} {\bf 366} (2016), no. 3-4, 1207--1251.
   
\bibitem{DinhSibony18}
 Dinh, Tien-Cuong; Sibony, Nessim: Density of positive closed currents, a theory of non-generic intersections.  {\it  J. Algebraic Geom.}  {\bf 27} (2018), 497--551.
 
 
 
\bibitem{DinhSibony18b}
 Dinh, Tien-Cuong; Sibony, Nessim:  Unique ergodicity for foliations in $\P^2$
with an invariant curve. {\it Invent. Math.} {\bf  211} (2018), no. 1,  1--38. 

 

\bibitem{FornaessSibony95}
Forn{\ae}ss, John Erik; Sibony, Nessim:
Oka's inequality for currents and applications.
{\it Math. Ann.}  {\bf  301} (1995), no. 3, 399--419.
 
 
 
\bibitem{FornaessSibony05}
 Forn\ae ss, John Erik; Sibony, Nessim:   Harmonic currents of finite energy and laminations. {\it Geom. Funct. Anal.} {\bf  15} (2005), no. 5, 962--1003.
 
 \bibitem{FornaessSibony08}
  Forn\ae ss, John Erik; Sibony, Nessim: Riemann surface laminations with singularities.
{\it J. Geom. Anal.} {\bf 18} (2008), no. 2, 400--442.

 \bibitem{FornaessSibony10}
  Forn\ae ss, John Erik; Sibony, Nessim:
  Unique ergodicity of harmonic currents on singular foliations of $\P^2.$ {\it Geom. Funct. Anal.}  {\bf  19} (2010), no. 5, 1334--1377.
   


\bibitem{GongStolovitch}
 Gong, Xianghong; Stolovitch, Laurent: Equivalence of neighborhoods of embedded compact complex manifolds and higher codimension foliations. {\it Arnold Math. J.}  {\bf 8} (2022), no. 1, 61--145.

 \bibitem{GriffithsHarris}
  Griffiths, Phillip; Harris, Joseph:  Principles of algebraic geometry. Pure and Applied Mathematics. {\it Wiley-Interscience [John Wiley \& Sons], New York,} 1978. xii+813 pp.
 
 \bibitem{Harvey}  Harvey, Reese:
 Holomorphic chains and their boundaries. {\it Several complex variables (Proc. Sympos. Pure Math., Vol. XXX, Part 1, Williams Coll., Williamstown, Mass., 1975),} pp. 309--382. 
 {\it Amer. Math. Soc., Providence, R. I.,} 1977.

 
 
 \bibitem{HawariHbilGhiloufi}  Hawari, Haithem; Hbil, Jawhar; Ghiloufi, Noureddine:
 Existence of the directional tangent cone to a positive current.
{\it Complex Var. Elliptic Equ. }  {\bf 59} (2014), no. 9, 1236--1248.
 
 \bibitem{Hwang}  Hwang, Jun-Muk: An application of Cartan's equivalence method to Hirschowitz's conjecture on the formal principle. {\it Ann. of Math. (2) }  {\bf 189} (2019), no. 3, 979--1000.


 
 \bibitem{HuynhKaufmannVu} Dinh Tuan Huynh;  Kaufmann, Lucas; Vu, Duc-Viet:
 Intersection of $(1,1)$-currents and the domain of definition of the Monge-Amp\`ere operator. 
 {\it Indiana Univ. Math. J.}  {\bf 72} (2023), no. 1, 239--261. 
 
 \bibitem{HuynhVu}
   Huynh, Dinh Tuan; Vu, Duc-Viet: On the set of divisors with zero geometric defect. {\it J. Reine Angew. Math.}  {\bf 771} (2021),
   193--213.
  
  \bibitem{Kaufmann} Kaufmann, Lucas: Self-intersection of foliation cycles on complex manifolds.  {\it  Internat. J. Math.}  {\bf  28} (2017), no. 8, 1750054, 18 pp. 
  
 \bibitem{KaufmannVu}
  Kaufmann, Lucas; Vu, Duc-Viet:  Density and intersection of $(1,1)$-currents. {\it J. Funct. Anal.}  {\bf  277} (2019), no. 2, 392--417.
  
 \bibitem{Kiselman}
  Kiselman, Christer O.: Tangents of plurisubharmonic functions. {\it International Symposium in Memory of Hua Loo Keng, Vol. II (Beijing, 1988),} 157--167, {\it Springer, Berlin,} 1991.
  
  \bibitem{Lelong}  Lelong, Pierre: Int\'egration sur un ensemble analytique complexe. (French) {\it Bull. Soc. Math. France} {\bf 85} (1957), 239--262.
  
 \bibitem{Lelong68}
  Lelong, Pierre: Fonctions plurisousharmoniques et formes diff\'erentielles positives. (French) {\it Gordon \& Breach, Paris-London-New York (Distributed by Dunod \'editeur, Paris}) 1968 ix+79 pp.
  
  \bibitem{Nguyen21} Nguy\^en, Vi\^et-Anh: Positive plurisubharmonic currents. I: Generalized Lelong numbers and Tangent theorems. Monograph manuscript, July 11, 2026.
   
  
 
 \bibitem{Nguyen25} Nguy\^en, Vi\^et-Anh:  The  generalized Lelong numbers and intersection theory.   
  {\tt math.arXiv:2501.02150,}   78 pages.

  
 \bibitem{Nguyen26} Nguy\^en, Vi\^et-Anh:  Thie  type theorems and  generalized Lelong numbers for complex analytic sets. 20 pages.


 \bibitem{Nguyen26b} Nguy\^en, Vi\^et-Anh:   Cohomology of density and  intersection of currents.
 33 pages.

  \bibitem{NguyenTruong}  Nguy\^en, Vi\^et-Anh;  Truong, Tuyen Trung: Uniqueness  of tangent  currents for positive closed currents.  
{\tt math.arXiv:2502.06532, } 35 pages.

 \bibitem{Sibony}  Sibony, Nessim: Quelques probl\`emes de prolongement de courants en analyse complexe. (French) [Some extension problems for currents in complex analysis]. {\it Duke Math. J.}  {\bf 52} (1985), no. 1, 157--197.
 
  \bibitem{Siu}
   Siu, Yum Tong: Analyticity of sets associated to Lelong numbers and the extension of closed positive currents. {\it Invent. Math.}  {\bf 27} (1974), 53--156.
   
   
\bibitem{Skoda} Skoda, Henri: Prolongement des courants, positifs, ferm\'es de masse finie. (French) [Extension of closed, positive currents of finite mass] {\it Invent. Math.}
{\bf 66} (1982), no. 3, 361--376. 



\bibitem{Thie} Thie, Paul R.: The Lelong number of a point of a complex analytic set. {\it Math. Ann.}  {\bf 172} (1967), 269--312.
 
 
 


 
\bibitem{Vu21a}
Vu, Duc-Viet: Densities of currents on non-K\"ahler manifolds. {\it  Int. Math. Res. Not. IMRN.} (2021), no. 17, 13282--13304.
 
 \bibitem{Vu21b} Vu, Duc-Viet:  Density currents and relative non-pluripolar products. {\it Bull. London. Math. Soc.}
{\bf 53} (2021), no. 2, 548--559. 
   
   
  \bibitem{Vu22}
Vu, Duc-Viet: Exotic periodic points. {\it Commun. Contemp. Math.}
 {\bf 24} (2022), no. 5, Paper No. 2150029, 15 pp.


\end{thebibliography}
\end{document}